\documentclass[11pt]{article}
\usepackage{fix-cm}

\usepackage[margin=1in]{geometry}
\usepackage{amsmath,amssymb,amsthm,booktabs,array,longtable}
\usepackage[numbers,sort&compress]{natbib}
\usepackage{mathtools}
\usepackage{microtype}
\usepackage{graphicx}
\usepackage{caption}
\usepackage[LGR,OT1]{fontenc}
\newcommand{\FigureFamily}{DejaVuSans-TLF}
\newcommand{\FigureTitleSize}{7.63}
\newcommand{\FigureLabelSize}{6.68}
\newcommand{\FigureLegendSize}{6.68}
\newcommand{\FigureNoteSize}{5.72}
\newcommand{\FigureTickSize}{4.77}
\newcommand{\FigureScale}{1}
\newcommand{\EllipsoidPlotWidth}{.96}
\newcommand{\SwissPlotWidth}{.64}
\DeclareMathVersion{plot}
\SetSymbolFont{operators}{plot}{OT1}{\FigureFamily}{m}{n}
\DeclareSymbolFont{plotletters}{OT1}{\FigureFamily}{m}{it}
\DeclareSymbolFont{plotsymbols}{TS1}{\FigureFamily}{m}{n}
\DeclareMathSymbol{\PlotLeftArrow}{\mathrel}{plotsymbols}{24}
\DeclareMathSymbol{\PlotDagger}{\mathord}{plotsymbols}{132}
\DeclareMathAlphabet{\PlotGreek}{LGR}{\FigureFamily}{m}{it}
\makeatletter
\newcommand{\FigureFont}[1]{\fontfamily{\FigureFamily}\mdseries\upshape
  \fontsize{\fpeval{#1/\FigureScale}bp}{\fpeval{1.2*#1/\FigureScale}bp}\selectfont
  \mathversion{plot}\mathcode`-=\numexpr"2000+256*\symplotsymbols+61\relax
  \mathcode`/="002F \mathcode`.="002E \mathcode`,="602C
  \let\gets\PlotLeftArrow\let\dagger\PlotDagger
  \@tfor\letter:=abcdefghijklmnopqrstuvwxyzABCDEFGHIJKLMNOPQRSTUVWXYZ\do{\mathcode\expandafter`\letter=\numexpr"7000+256*\symplotletters+\expandafter`\letter\relax}\def\alpha{\PlotGreek{a}}\def\epsilon{\PlotGreek{e}}\let\varepsilon\epsilon
  \def\theta{\PlotGreek{j}}\def\mu{\PlotGreek{m}}\def\nu{\PlotGreek{n}}\def\pi{\PlotGreek{p}}\def\phi{\PlotGreek{f}}\def\psi{\PlotGreek{y}}}
\makeatother
\newcommand{\FigureTitle}{\FigureFont{\FigureTitleSize}}
\newcommand{\FigureLabel}{\FigureFont{\FigureLabelSize}}
\newcommand{\FigureLegend}{\FigureFont{\FigureLegendSize}}
\newcommand{\FigureNote}{\FigureFont{\FigureNoteSize}}
\newcommand{\FigureTick}{\FigureFont{\FigureTickSize}}
\newsavebox{\introtimeplots}
\DeclareCaptionFormat{introtime}{\hangindent=-\dimexpr\wd\introtimeplots+1em\relax
  \hangafter=-\numexpr\dimexpr\ht\introtimeplots+\dp\introtimeplots\relax/\baselineskip+1\relax
  \makebox[0pt][l]{\makebox[\linewidth][r]{\raisebox{\dimexpr\ht\strutbox-\height\relax}[0pt][0pt]{\usebox{\introtimeplots}}}}#1#2#3\par}
\newcommand{\benchmarktitle}[1]{\mbox{\FigureTitle #1}}
\newcommand{\walltimecoordinate}{-\log_{10}(T/(1\,\mathrm{s}))}
\newcommand{\weightedtimecoordinate}{-\log_{10}(T_{\rm hw}/(1\,\mathrm{TFLOP}))}
\newcommand{\timingPair}[2]{\ifnum\value{figure}=\getrefnumber{#1}\relax
    We plot TFLOPS-adjusted time \(T_{\rm hw}\) (TFLOP).
    Figure~\ref{#2} gives wall-clock time \(T\) (s).\else
    We plot wall-clock time \(T\) (s).
    Figure~\ref{#1} gives TFLOPS-adjusted time \(T_{\rm hw}\) (TFLOP).\fi}
\usepackage{pgfplots}
\usepgfplotslibrary{groupplots}
\usetikzlibrary{arrows.meta,positioning,calc,shapes.geometric}
\newcommand{\dotkey}[2]{\tikz[baseline=-.5ex]{\definecolor{methodcolor}{HTML}{#1}\fill[methodcolor] (0,0) circle (2.25pt);
    \ifnum#2>0 \draw[black,line width=.55pt] (0,0) circle (2.25pt);\fi
    \ifnum#2=2 \fill[white] (0,0) circle (1.3pt);
               \fill[black] (0,0) circle (.75pt);\fi
    \ifnum#2=3 \draw[black,line width=.55pt] (0,0) circle (3.85pt);\fi
  }\enspace}
\newcommand{\stoppedkey}{\tikz[baseline=-.5ex]\draw[black!55,line width=.7pt] (-2pt,-2pt) rectangle (2pt,2pt);\enspace Stopped trajectory}
\newcommand{\frontierkey}{\tikz[baseline=-.5ex]{\draw[black!65,densely dotted,line width=.7pt] (0,0)--(14pt,0);}\enspace Pareto frontier}
\newcommand{\cloudaxis}[3][accuracy (digits)]{\begin{tikzpicture}[x=1bp,y=1bp,inner sep=0pt,outer sep=0pt]
    \path[use as bounding box] (0,0) rectangle (48,#3);
    \node[rotate=90,font=\FigureLabel] at (14,{#3/2}) {#1};
    \foreach \tick in {0,2,...,14}
      \node[anchor=east,font=\FigureTick] at (46,{6.2+#2*\tick/15.35}) {\(\tick\)};
  \end{tikzpicture}}
\newcommand{\fasterarrow}[1]{\draw[overlay,black!85,line width=1bp,-{Latex[length=6bp,width=4.5bp]}]
    ([xshift=#1+7bp,yshift=-23bp]panel.north west) -- ++(40bp,0)
    node[midway,above=1.5bp,inner sep=1bp,outer sep=0pt,fill=white,font=\FigureNote] {faster};}
\newcommand{\timescalegrid}[5]{\def\tickx{#1+#2*\tick}\def\firsttick{#3}\def\addedticks{#4}\tikzset{time grid/.style={draw=black!13.33,blend mode=darken,#5}}}
\newcommand{\cloudwallscale}{\timescalegrid{159.026}{27.435}{-5}{-4,-2,0,2}{line width=.5bp,dash pattern=on 1.85bp off .8bp}}
\newcommand{\cloudweightedscale}{\timescalegrid{164.185}{22.6905}{-7}{-7,-5,-3,-1,1,3}{line width=.52bp}}
\newcommand{\timegrid}[4]{\begin{scope}[overlay,shift={(#1,#2)}]
    \foreach \tick in \addedticks {\ifnum\tick<\numexpr#4+1\relax
        \draw[time grid] ({\tickx},0) -- ++(0,#3);
        \draw[black,line width=.8bp] ({\tickx},0) -- ++(0,-3.5);
      \fi}
  \end{scope}}
\newcommand{\timelabels}[3]{\foreach \tick in {\firsttick,...,#3}
    \node[font=\FigureTick] at ({#1+\tickx},#2) {\(\tick\)};}
\newcommand{\timepanel}[2]{\begin{tikzpicture}[x=1bp,y=1bp,inner sep=0pt,outer sep=0pt]
    \node[anchor=south west] (panel) at (0,0) {#1};
    #2\end{tikzpicture}}
\usepackage{placeins}
\usepackage{algorithm}
\usepackage{algpseudocode}
\AddToHook{env/algorithmic/begin}{\small}
\algrenewcommand{\alglinenumber}[1]{#1:}
\usepackage{hyperref}
\definecolor{iioPareto}{HTML}{17BECF}
\definecolor{mopAbsPareto}{HTML}{E6550D}
\definecolor{mopLoosePareto}{HTML}{F16913}
\definecolor{mopRelPareto}{HTML}{D73027}
\definecolor{mopRefPareto}{HTML}{A50F15}
\definecolor{famotSacPareto}{HTML}{006D77}
\definecolor{famotPlusPlusPareto}{HTML}{E31A1C}
\definecolor{famotFp32Pareto}{HTML}{0072B2}
\definecolor{famotSacLegacyPareto}{HTML}{4C8E93}
\definecolor{haloPareto}{HTML}{D40087}
\definecolor{flashSinkhornPareto}{HTML}{009E73}
\definecolor{ottPareto}{HTML}{17A2B8}
\definecolor{bdrsPareto}{HTML}{1554D1}
\definecolor{hirefPareto}{HTML}{00534E}
\definecolor{lcnPareto}{HTML}{94B800}
\definecolor{swapPareto}{HTML}{332288}
\definecolor{nystromPareto}{HTML}{7570B3}
\definecolor{nfftPareto}{HTML}{4E6578}
\definecolor{screenkhornPareto}{HTML}{777777}
\definecolor{baselinePareto}{HTML}{333333}
\definecolor{pyfamotPareto}{HTML}{A6761D}
\definecolor{pyfamotPlusPareto}{HTML}{66A61E}
\definecolor{pyfamotPlusModelnetPareto}{HTML}{406813}
\definecolor{pyfamotPlusMultiPareto}{HTML}{E6AB02}
\definecolor{pyCheckExtra}{HTML}{F4511E}
\definecolor{pyCheckOther}{HTML}{93B2C9}
\definecolor{pyfamotPlusPlusMultiPareto}{HTML}{F4511E}
\definecolor{mopMultiEpsPareto}{HTML}{FF9700}
\colorlet{mopRadius2Pareto}{mopMultiEpsPareto}
\definecolor{fotPareto}{HTML}{CC79A7}
\definecolor{fotMergedPareto}{HTML}{E8A4C7}
\definecolor{fotStabilizedPareto}{HTML}{E8A4C7}
\definecolor{gilbertFixedPareto}{HTML}{69513F}
\definecolor{gilbertContinuePareto}{HTML}{A68B37}
\definecolor{shieldCplexPareto}{HTML}{4E79A7}
\definecolor{shieldLemonPareto}{HTML}{59A14F}
\definecolor{gpuMarkerBlack}{HTML}{000000}
\definecolor{mopDefault}{HTML}{E67E22}
\definecolor{mopAbsolute}{HTML}{E53935}
\definecolor{mopRelative}{HTML}{FF8C00}
\definecolor{mopReference}{HTML}{99000D}
\definecolor{mopOriginal}{HTML}{D94801}
\definecolor{shielding}{HTML}{3949AB}
\definecolor{flashSinkhornTwo}{HTML}{7B2CBF}
\pgfplotsset{
  compat=1.18,
  title style={font=\FigureTitle},
  label style={font=\FigureLabel},
  legend style={font=\FigureLegend},
  tick label style={font=\FigureTick},
  single thread/.style={line width=0.45pt,mark size=2.2pt},
  parallel solver/.style={line width=1.1pt,mark size=2.2pt},
  accuracy four/.style={mark=o,mark options={solid,fill=white}},
  accuracy tightest/.style={mark=star,mark size=2.8pt,mark options={solid}},
  mop default/.style={mopDefault,single thread,mark=triangle,
    mark options={solid,fill=white}},
  mop absolute/.style={mopAbsolute,single thread,accuracy four},
  mop relative/.style={mopRelative,single thread,accuracy four},
  mop reference/.style={mopReference,single thread,accuracy tightest},
  mop certificate/.style={mopReference,single thread,densely dotted,accuracy tightest},
  mop original/.style={mopOriginal,single thread,mark=square,
    mark options={solid,fill=white}},
  shielding cplex/.style={shielding,single thread,accuracy tightest},
  shielding lemon/.style={shielding!55,single thread,mark=diamond,
    mark options={solid,fill=white}},
  bdrs absolute/.style={teal,parallel solver,dashed,accuracy four},
  bdrs tight/.style={teal!55!black,parallel solver,dashed,accuracy tightest},
  halo published/.style={gray,parallel solver,dashed,mark=x},
  halo grid/.style={black!70,parallel solver,dashdotted,mark=+},
  flashsinkhorn two/.style={flashSinkhornTwo,parallel solver,dashed,
    mark=diamond,mark options={solid,fill=white}}
}
\algnewcommand{\LineIf}[2]{\State\algorithmicif\ #1\ \algorithmicthen\ #2}

\newtheorem{theorem}{Theorem}[section]
\newtheorem*{informaltheorem}{Informal theorem}
\newtheorem{proposition}[theorem]{Proposition}
\newtheorem{lemma}[theorem]{Lemma}
\newtheorem{corollary}[theorem]{Corollary}
\theoremstyle{definition}

\newtheorem{definition}[theorem]{Definition}
\theoremstyle{remark}
\newtheorem{remark}[theorem]{Remark}
\numberwithin{equation}{section}

\newcommand{\R}{\mathbb{R}}
\newcommand{\cP}{\mathcal{P}}
\newcommand{\cA}{\mathcal{A}}
\newcommand{\supp}{\operatorname{supp}}

\newcommand{\cost}{\operatorname{cost}}
\newcommand{\notationlabel}[1]{\leavevmode\phantomsection\label{not:#1}}

\hypersetup{colorlinks=true,linkcolor=blue,citecolor=blue,urlcolor=blue}

\title{\underline{Mu}ltiscale \underline{M}etric \underline{O}ptimal \underline{T}ransport (MuMOT): \\ scalable computation with certified cost accuracy for intrinsically low-dimensional distributions}
\author{Mauro Maggioni\\[.5ex]
  \parbox[t]{.47\textwidth}{\centering\small
    Department of Mathematics,\\
    Department of Applied Mathematics and Statistics,\\
    Johns Hopkins University,\\
    Baltimore, U.S.A.}\hspace{.03\textwidth}\parbox[t]{.47\textwidth}{\centering\small
    Prisma Analytics Inc.,\\
    Baltimore, U.S.A.}\\[.5ex]
  \small\href{mailto:mauromaggioni@icloud.com}{\texttt{mauromaggioni@icloud.com}}}
\date{December 17, 2026}

\tikzset{linear growth/.style={draw=black,line width=1pt,dash pattern=on 4pt off 2.5pt}}
\newcommand{\linearTimeGuide}[3][262144]{\addplot[forget plot,mark=none,/tikz/linear growth]
    coordinates {(#2,{#2/#1}) (#3,{#3/#1})};}
\newcommand{\swissFactor}[1]{}
\newcommand{\swissGuideDivisor}{262144}
\newcommand{\swissTimeTwo}[1]{\addplot[swiss cpp=2] coordinates {
    (1024,{0.21494712517597\swissFactor{1024}}) (4096,{0.11127933394164\swissFactor{4096}}) (16384,{0.25896183424629\swissFactor{16384}}) (65536,{0.84211950004101\swissFactor{65536}})
    (262144,{2.2850036672316\swissFactor{262144}}) (1048576,{7.1536872079596\swissFactor{1048576}}) (4194304,{22.852162125986\swissFactor{4194304}}) #1
  };
  \addplot[swiss py=2] coordinates {
    (1024,{0.022963375085965\swissFactor{1024}}) (4096,{0.12570650107227\swissFactor{4096}}) (16384,{0.43643162492663\swissFactor{16384}}) (65536,{1.4494686247781\swissFactor{65536}})
    (262144,{4.7806738750078\swissFactor{262144}}) (1048576,{19.968772707973\swissFactor{1048576}}) (4194304,{60.491926333867\swissFactor{4194304}})
  };
}
\newcommand{\swissTimeFour}[1]{\addplot[swiss cpp=4] coordinates {
    (1024,{0.23222091607749\swissFactor{1024}}) (4096,{0.17338158376515\swissFactor{4096}}) (16384,{1.0652156681754\swissFactor{16384}}) (65536,{5.6264798750635\swissFactor{65536}})
    (262144,{29.676896417979\swissFactor{262144}}) (1048576,{93.732788959052\swissFactor{1048576}}) (4194304,{435.42305462621\swissFactor{4194304}}) #1
  };
  \addplot[swiss py=4] coordinates {
    (1024,{0.034587583038956\swissFactor{1024}}) (4096,{0.2140533758793\swissFactor{4096}}) (16384,{1.5524200419895\swissFactor{16384}}) (65536,{8.7030519999098\swissFactor{65536}})
    (262144,{50.874911958119\swissFactor{262144}}) (1048576,{141.06419766694\swissFactor{1048576}}) (4194304,{428.30259208404\swissFactor{4194304}})
  };
}

\newcommand{\swissTimeFourFull}{\swissTimeFour{(134217728,{12530.764683791902\swissFactor{134217728}})}
}
\newcommand{\swissTimeTwoFull}{\linearTimeGuide[\swissGuideDivisor]{4096}{1073741824}
\swissTimeTwo{(67108864,{1046.556839083787\swissFactor{67108864}}) (134217728,{1098.3112807918806\swissFactor{134217728}}) (1073741824,{8871.423934082966\swissFactor{1073741824}})}
}
\newcommand{\peakMemorySeries}{\addplot[forget plot,mark=none,/tikz/linear growth] coordinates {
  (16384,0.03125) (1073741824,2048)
};
\addplot[mem other cpp,mem group={memHetero!62},forget plot] coordinates {
  (16384,0.2009277344) (65536,0.6387939453) (1048576,8.539215088) (4194304,19.29693604)
};
\addplot[mem other py,mem group={memHetero!62},forget plot] coordinates {
  (1048576,4.217254639)
};
\addplot[mem other cpp,mem group={memDot!62},forget plot] coordinates {
  (4096,0.1015777588) (4096,0.1055755615) (4096,0.1102294922) (16384,0.142868042) (16384,0.1440429688)
  (16384,0.1783599854) (65536,0.3213195801) (65536,0.3337402344) (65536,0.3506622314) (65536,0.3508605957)
  (65536,0.4643707275) (65536,0.467376709) (65536,0.4787902832) (262144,1.083374023) (262144,1.108978271)
  (262144,1.115615845) (262144,1.127197266) (262144,1.142608643) (262144,1.180206299) (262144,1.35168457)
  (262144,1.494873047) (262144,1.503616333) (262144,1.678970337) (262144,1.910964966) (1048576,3.08543396)
  (1048576,3.852630615) (1048576,5.23538208) (1048576,5.423309326) (1048576,5.607406616) (1048576,5.662139893)
  (1048576,6.607177734)
};
\addplot[mem other py,mem group={memDot!62},forget plot] coordinates {
  (4096,0.2853393555) (4096,0.3023986816) (4096,0.3141174316) (16384,0.3408050537) (16384,0.3864898682)
  (16384,0.440246582) (65536,0.6779327393) (65536,0.7598571777) (65536,0.9444885254) (262144,1.994110107)
  (262144,2.192657471) (262144,3.093383789) (1048576,3.744598389) (1048576,4.204940796) (1048576,4.574768066)
};
\addplot[mem other cpp,mem group={memModel!62},forget plot] coordinates {
  (1024,0.0982208252) (1024,0.09838867188) (1024,0.09848022461) (1024,0.09851074219) (1024,0.09861755371)
  (1024,0.09866333008) (1024,0.09872436523) (1024,0.09878540039) (1024,0.09892272949) (2048,0.1034240723)
  (2048,0.1035308838) (2048,0.1035614014) (2048,0.104385376) (2048,0.1045684814) (2048,0.1060791016)
  (2048,0.1065216064) (2048,0.1068115234) (2048,0.1074676514) (4096,0.1154632568) (4096,0.1158599854)
  (4096,0.1165466309) (4096,0.1187591553) (4096,0.1187896729) (4096,0.118850708) (4096,0.1189880371)
  (4096,0.1191253662) (4096,0.1191711426) (8192,0.1331176758) (8192,0.1378326416) (8192,0.1428070068)
  (8192,0.1430206299) (8192,0.1431274414) (8192,0.1432952881) (8192,0.1437225342) (8192,0.1469573975)
  (8192,0.1484680176) (16384,0.1879730225) (16384,0.1895751953) (16384,0.1905670166) (16384,0.1935424805)
  (16384,0.1940002441) (16384,0.1941375732) (16384,0.1941680908) (16384,0.1942596436) (16384,0.1943206787)
  (16384,0.1960601807) (16384,0.1960601807) (16384,0.1965332031) (16384,0.199432373) (16384,0.2004852295)
  (16384,0.2028045654) (16384,0.202911377) (16384,0.2032775879) (16384,0.2038879395) (16384,0.2052764893)
  (16384,0.2054290771) (16384,0.2057647705) (32768,0.2906036377) (32768,0.2942504883) (32768,0.3201599121)
  (32768,0.3220672607) (32768,0.3336334229) (32768,0.3343353271) (32768,0.3400726318) (32768,0.354888916)
  (32768,0.3585357666) (65536,0.4683380127) (65536,0.4948425293) (65536,0.5043487549) (65536,0.5096130371)
  (65536,0.5192565918) (65536,0.5242004395) (65536,0.5352630615) (65536,0.5369567871) (65536,0.5399627686)
  (65536,0.5413818359) (65536,0.5463256836) (65536,0.5493011475) (65536,0.5540313721) (65536,0.5586547852)
  (65536,0.5625457764) (65536,0.5640106201) (65536,0.5704345703) (65536,0.5751800537) (65536,0.5770721436)
  (65536,0.5788269043) (65536,0.5833892822) (131072,0.9420623779) (131072,1.015945435) (131072,1.035949707)
  (131072,1.036529541) (131072,1.116760254) (131072,1.11869812) (131072,1.138153076) (131072,1.153305054)
  (131072,1.16583252) (262144,1.401107788) (262144,1.554168701) (262144,1.598190308) (262144,1.796585083)
  (262144,1.815109253) (262144,1.819030762) (262144,1.823974609) (262144,1.825790405) (262144,1.830078125)
  (262144,1.838668823) (262144,1.840667725) (262144,1.841033936) (262144,1.848693848) (262144,1.872360229)
  (262144,1.926437378) (262144,1.927246094) (262144,1.930770874) (262144,1.933135986) (262144,1.943618774)
  (262144,1.944366455) (262144,1.949325562) (524288,3.201950073) (524288,3.758056641) (524288,3.832641602)
  (524288,3.998260498) (524288,4.036880493) (524288,4.106414795) (524288,4.155502319) (524288,4.16015625)
  (524288,4.287887573) (1048576,4.87197876) (1048576,4.970367432) (1048576,5.00894165) (1048576,5.412612915)
  (1048576,5.500732422) (1048576,5.524520874) (1048576,5.584182739) (1048576,5.599304199) (1048576,6.01802063)
  (1048576,6.104476929) (1048576,7.04359436) (1048576,7.460479736) (1048576,7.517242432) (1048576,7.541900635)
  (1048576,7.553451538) (1048576,7.614486694) (1048576,7.675140381) (1048576,7.686264038) (1048576,7.719604492)
  (1048576,7.723373413) (1048576,7.754684448) (2097152,15.66838074) (2097152,16.13247681) (2097152,16.3493042)
  (2097152,16.36122131) (2097152,16.49569702) (2097152,16.67572021) (2097152,17.2288208) (2097152,17.41242981)
  (2097152,17.43334961)
};
\addplot[mem other py,mem group={memModel!62},forget plot] coordinates {
  (1024,0.2848052979) (1024,0.2849121094) (1024,0.2850799561) (1024,0.2851409912) (1024,0.2852935791)
  (1024,0.286026001) (1024,0.286026001) (1024,0.2861175537) (1024,0.2865600586) (2048,0.2861175537)
  (2048,0.2861175537) (2048,0.2862548828) (2048,0.2863311768) (2048,0.2865600586) (2048,0.2868652344)
  (2048,0.2873840332) (2048,0.2874298096) (2048,0.2877197266) (4096,0.2933197021) (4096,0.2934417725)
  (4096,0.2936096191) (4096,0.2936706543) (4096,0.2937469482) (4096,0.293762207) (4096,0.2937927246)
  (4096,0.2938232422) (4096,0.2966308594) (8192,0.1409606934) (8192,0.1424560547) (8192,0.1436920166)
  (8192,0.1437072754) (8192,0.1461334229) (8192,0.147064209) (8192,0.1478271484) (8192,0.1499938965)
  (8192,0.1522216797) (16384,0.1849517822) (16384,0.1871337891) (16384,0.1874389648) (16384,0.1888580322)
  (16384,0.1900482178) (16384,0.1920776367) (16384,0.1974487305) (16384,0.2055664062) (16384,0.2071380615)
  (16384,0.2085113525) (32768,0.2672271729) (32768,0.2675628662) (32768,0.2738952637) (32768,0.2753143311)
  (32768,0.279296875) (32768,0.2950592041) (32768,0.2959442139) (32768,0.3508148193) (32768,0.3561706543)
  (65536,0.4342498779) (65536,0.4530792236) (65536,0.4611358643) (65536,0.4700927734) (65536,0.4722290039)
  (65536,0.4788665771) (65536,0.4824066162) (65536,0.5053253174) (65536,0.5081481934) (65536,0.5393676758)
  (131072,0.6740112305) (131072,0.7157745361) (131072,0.7286529541) (131072,0.7321472168) (131072,0.7359771729)
  (131072,0.7380981445) (131072,0.7587127686) (131072,0.7915039062) (131072,0.8146057129) (262144,1.210037231)
  (262144,1.21585083) (262144,1.224838257) (262144,1.234588623) (262144,1.243377686) (262144,1.245300293)
  (262144,1.262695312) (262144,1.296737671) (262144,1.317703247) (262144,1.33416748) (524288,2.081039429)
  (524288,2.194335938) (524288,2.208618164) (524288,2.214157104) (524288,2.216842651) (524288,2.233657837)
  (524288,2.252532959) (524288,2.313308716) (524288,2.368881226) (1048576,3.967010498) (1048576,4.033996582)
  (1048576,4.091125488) (1048576,4.107147217) (1048576,4.107650757) (1048576,4.117858887) (1048576,4.120239258)
  (1048576,4.132583618) (1048576,4.159683228)
};
\addplot[mem other cpp,mem group={memSwiss!62},forget plot] coordinates {
  (4096,0.1185150146) (4096,0.1217346191) (16384,0.1957092285) (16384,0.1960754395) (65536,0.4287567139)
  (65536,0.5661010742) (262144,1.481842041) (262144,1.873138428) (1048576,4.93069458) (1048576,7.798706055)
  (4194304,21.45188904)
};
\addplot[mem other py,mem group={memSwiss!62},forget plot] coordinates {
  (4096,0.2938995361) (16384,0.3725128174) (65536,0.6179656982) (262144,1.388793945) (1048576,4.209381104)
};
\addplot[mem cpp,mem group={memHetero},forget plot] coordinates {
  (1024,0.09934997559) (4096,0.1206512451) (16384,0.209487915) (65536,0.6614227295) (262144,2.179641724)
  (524288,4.215301514) (1048576,8.597335815) (2097152,15.66937256) (4194304,33.37217712)
};
\addplot[mem cpp,mem group={memDot},forget plot] coordinates {
  (4096,0.112121582) (16384,0.1901855469) (65536,0.5218811035) (262144,1.921066284) (1048576,6.675048828)
};
\addplot[mem cpp,mem group={memModel},forget plot] coordinates {
  (1024,0.09944152832) (2048,0.1080780029) (4096,0.1203460693) (8192,0.1585845947) (16384,0.207611084)
  (32768,0.3616027832) (65536,0.583770752) (131072,1.175643921) (262144,1.95866394) (524288,4.289627075)
  (1048576,7.834472656) (2097152,17.55612183)
};
\addplot[mem other cpp,mem group={memSwiss!62},forget plot] coordinates {(1073741824,310.6942596)};
\addplot[mem cpp,mem group={memSwiss},forget plot] coordinates {
  (1024,0.1069030762) (4096,0.124710083) (16384,0.2038726807) (65536,0.5722503662) (262144,1.990310669)
  (1048576,7.972396851) (4194304,21.61428833) (67108864,38.3959198) (134217728,182.5133209) (1073741824,311.2215271)
};
\addplot[mem py,mem group={memHetero},forget plot] coordinates {
  (1024,0.2856903076) (4096,0.2941741943) (16384,0.346786499) (65536,0.6038513184) (262144,1.486923218)
  (524288,2.263793945) (1048576,4.274078369) (4194304,15.96662903)
};
\addplot[mem py,mem group={memDot},forget plot] coordinates {
  (4096,0.3152770996) (16384,0.4438934326) (65536,0.9753417969) (262144,3.240814209) (1048576,5.37260437)
};
\addplot[mem py,mem group={memModel},forget plot] coordinates {
  (1024,0.2883758545) (2048,0.2890319824) (4096,0.2971038818) (8192,0.1573486328) (16384,0.216583252)
  (32768,0.3788604736) (65536,0.5517883301) (131072,0.8211669922) (262144,1.335464478) (524288,2.515853882)
  (1048576,4.204940796)
};
\addplot[mem py,mem group={memSwiss},forget plot] coordinates {
  (1024,0.2886199951) (4096,0.2959747314) (16384,0.3727111816) (65536,0.6209564209) (262144,1.611541748)
  (1048576,4.241821289) (4194304,15.79498291)
};
}

\begin{document}
\maketitle

\begin{abstract}
We study unregularized optimal transport between discrete measures on metric spaces, with particular attention to point clouds concentrated near low-dimensional sets.
We introduce Multiscale Metric Optimal Transport (MuMOT), which uses transport plans and dual potentials on successive partitions to select pairs of cells and certify the cost of a feasible plan on the original atoms.
For cost \(\rho^p\), where \(\rho\) is a metric and \(p\ge1\), we bound the difference between the \(p\)th roots of the plan cost and the optimum by the primal--dual gap on the complete cell problem in the same units plus twice the sum of the marginal \(L^p\) quantization errors.
At fixed requested accuracy, we give conditions under which the cascade stops before the finest level with \(O(N\log^2(2N))\) work and \(O(N)\) storage, where \(N\) is the total number of atoms.
For squared Euclidean cost and two-sided quadratic bounds on the population dual slack, the expected squared \(W_2\) error relative to the population plan is of the order of the marginal sampling error once the expected certified cost gap is at most of that order; we also derive a score that selects the product refinement with least Kullback--Leibler divergence to the entropic optimizer among the plans saved at successive levels, therefore tying MuMOT multiscale approximations to regularized entropic optimizers.
In comparisons with CPU and GPU solvers across problem sizes and requested accuracies, MuMOT accounts for much of the high-accuracy portion of the empirical time--accuracy Pareto frontiers at fixed problem size.
On the S-surface to Swiss roll transport problem with \(2^{30}\) points per cloud, MuMOT++ certifies a relative cost gap of \(8.49\times10^{-3}\) in \(2.5\) hours on an Apple M3 Ultra, using \(311\)~GiB of peak resident memory.
\end{abstract}

\noindent\textbf{Keywords:} optimal transport; multiscale algorithms; optimization; multiscale geometric analysis.

\setcounter{tocdepth}{2}

\section{Introduction}

Monge asked in 1781 how to build a prescribed embankment from excavated soil while minimizing the work of hauling it~\citep{monge1781deblais}.
Kantorovich introduced a relaxation of this optimal transport (OT) problem that allowed a source to divide its mass among several destinations~\citep{kantorovich1942translocation}.
In an early application of linear optimization, \citet{dantzig1951transport} used the simplex method to solve the discrete optimal transport (OT) problem.
Many modern applications require computing many OT plans, each of which maps many sources and target masses.
In image retrieval we compare colour or texture distributions~\citep{rubner2000emd}, and in imaging we use transport for shape interpolation~\citep{mccann1997convexity,solomon2015convolutional}, histogram regression and colour transfer~\citep{bonneel2016barycentric}.
Wasserstein distances enter two-sample tests on finite spaces~\citep{sommerfeld2018inference}, and entropically regularized OT gives a formulation of maximum-likelihood deconvolution under Gaussian noise for model classes closed under domination~\citep{rigollet2018deconvolution}.
In statistical physics, diffusion in a potential is a Wasserstein gradient flow~\citep{jordan1998variational}.
Wasserstein losses account for distances between labels in multilabel prediction~\citep{frogner2015wasserstein}, and transport aligns source and target distributions for domain adaptation~\citep{courty2017domain}.
Generative models use the dual formulation of the Wasserstein-1 distance~\citep{arjovsky2017wgan}, differentiable Sinkhorn losses~\citep{genevay2018generative} or couplings between minibatches of noise and data for flow matching~\citep{tong2024flowmatching}.
We need the plan itself to infer developmental trajectories from single-cell profiles~\citep{schiebinger2019developmental}, to model worker--job matching~\citep{galichon2016optimal}, and to study effective dynamics of particle systems~\citep{karris2024linearized,vandecasteele2026timesteppers}.

For \(n\) sources and \(m\) targets, Kantorovich's formulation is a linear program (LP)~\citep{schrijver2002transport,peyre2019computational}.
There is an optimal plan using at most \(n+m-1\) of the \(nm\) pairs.
We seek a small set of pairs supporting a plan whose cost we can certify for the complete problem.

Network simplex~\citep{ahuja1993networkflows} and operator splitting on graphics processing units (GPUs)~\citep{xu2026bdrs} solve the discrete LP.
Multiscale methods use a coarse plan at level $j$ to select pairs at the finer level $j+1$~\citep{gerber2017multiscale}, and dual feasibility on suitable neighbourhoods of the pairs carrying mass can imply the omitted dual inequalities~\citep{schmitzer2016sparsemultiscale}.
Low-rank methods restrict the nonnegative rank of the plan~\citep{scetbon2021lowrank}.
The entropically regularized objective~\eqref{eq:entropic-objective} penalizes the mutual information between source and target indices.
For pair costs \(c_{ik}\) and regularization strength \(\varepsilon_{\rm ent}>0\), Sinkhorn iterations alternately scale the rows and columns of the Gibbs kernel \(K_{ik}\coloneqq\exp(-c_{ik}/\varepsilon_{\rm ent})\) to match the prescribed source and target masses, respectively~\citep{cuturi2013sinkhorn}.
For squared Euclidean costs on low-dimensional point clouds, GPU implementations can screen whole blocks of the kernel~\citep{ye2026flashsinkhorn2}.
At fixed regularization strength, even an exact match of both marginals can leave a large relative excess cost for the unregularized problem (Remark~\ref{rem:sinkhorn-marginal-residuals}).
We therefore compare the resulting plans by their costs for the original problem.

\paragraph{The transport problem.}
\notationlabel{metric}We study unregularized transport between finite probability measures on a metric space \((\mathsf X,\rho)\).
\notationlabel{sizes}Let \(\delta_x\) denote unit mass at \(x\) and \(N\coloneqq n+m\).
\notationlabel{atoms}We take \[ \mu\coloneqq\sum_{i=1}^{n}a_i\delta_{x_i},\qquad \nu\coloneqq\sum_{k=1}^{m}b_k\delta_{y_k}, \qquad a_i,b_k>0,\quad \sum_i a_i=\sum_k b_k=1. \]
Let \(a,b\) be the mass vectors and \(\mathbf1\) a vector of ones.
\notationlabel{cost}For \(p\ge1\), put \(c(x,y)\coloneqq\rho(x,y)^p\), \(c_{ik}\coloneqq c(x_i,y_k)\) and \(c_{\max}\ge\max_{i,k}c_{ik}\).
We use the maximum cost unless we specify a larger bound.
\notationlabel{distance}We charge unit work for scalar operations, including fixed powers and roots, and \(c_{\mathrm{dist}}\) for a distance or cost evaluation.
For the usual \(\ell_q\) distances on \(\R^D\) we have \(c_{\mathrm{dist}}=O(D)\).
We count one word per scalar or index and assume constant workspace for a metric evaluation.
\notationlabel{plan}A plan \(\pi\) sends mass \(\pi_{ik}\) from \(x_i\) to \(y_k\).
The Wasserstein distance is given by~\citep{villani2009optimal,peyre2019computational} \begin{equation} W_p(\mu,\nu)^p \coloneqq\min_{\pi\ge0} \sum_{i,k}\rho(x_i,y_k)^p\pi_{ik}, \qquad \pi\mathbf 1=a,\quad \pi^\top\mathbf 1=b. \label{eq:ot} \end{equation}
\notationlabel{value}Write \(V^\star\coloneqq W_p(\mu,\nu)^p\) and \(\cost(\pi)\coloneqq\int c\,d\pi\).
\notationlabel{couplings}We denote the set of couplings with these marginals by \(\Pi(\mu,\nu)\), retaining atom indices at coincident locations.
For general measures we use Borel probability couplings.
For a measurable map \(T\), \(T_\#\mu\) denotes the law of \(T(X)\) for \(X\sim\mu\).

\notationlabel{dual}The \emph{dual potentials} \(\phi\in\R^n\) and \(\psi\in\R^m\) assign real values to the source and target atoms, respectively.
If \(\phi_i-\psi_k\le c_{ik}\) for every pair \(i,k\), the potentials are \emph{dual feasible} and their dual value \(D(\phi,\psi)\coloneqq a^\top\phi-b^\top\psi\) is a lower bound on \(V^\star\).

\paragraph{Our contribution.}
We introduce \emph{\underline{Mu}ltiscale \underline{M}etric \underline{O}ptimal \underline{T}ransport} (MuMOT) for finding OT costs and plans between finite probability measures.
We are particularly interested in measures supported on low-dimensional sets in high-dimensional spaces (LDHD regime), which are used to model high-dimensional data with dependencies among the coordinates~\citep{tenenbaum2000global,roweis2000nonlinear,coifman2005diffusion,niyogi2008finding,fefferman2016testing,aizenbud2025local,yao2025fitting,nakada2020adaptive}.
Their dimension controls rates of learning manifolds~\citep{genovese2012minimax,maggioni2016multiscale,aamari2019nonasymptotic,liao2019adaptive}, of regressing functions on manifolds~\citep{liao2021regression,wu2026conditional,wu2026manifoldindex}, of approximation in Wasserstein distance~\citep{weed2019sharp,divol2022measure} and the analysis of generative diffusion models~\citep{chen2023score,potaptchik2025linear}.
For each measure we construct a hierarchy of partitions adapted to the geometry of its support.
A plan is \emph{basic} if its positive pairs form a forest.
The pairs inherited from a basic plan support a feasible plan at the next finer level.
Under bounded branching between consecutive levels their number grows at most linearly in the number of finer cells.

\notationlabel{excesscost}Since the objective is to compute the optimal cost $V^\star$ (and an associated optimal plan, if requested), for a feasible plan of cost \(P\) and \(V^\star>0\), we measure accuracy by the \emph{relative excess cost} \(\epsilon_{\rm cost}\coloneqq(P-V^\star)/V^\star\).
Even with exact marginals and zero duality gap on the allowed pairs, \(\epsilon_{\rm cost}\) can be arbitrarily large.
In one pass through the atoms MuMOT refines a basic plan at level \(j\) and computes its cost \(P\) with at most \(n+m-1\) cost evaluations.
For a lower bound \(L\) on \(V^\star\), we retain one potential of the same LP and apply \(c\)-transforms, \(\phi_i\coloneqq\min_k\{c_{ik}+\psi_k\}\) for fixed \(\psi\) or \(\psi_k\coloneqq\max_i\{\phi_i-c_{ik}\}\) for fixed \(\phi\), which enforce all \(nm\) dual constraints on the atoms.
Geometric bounds let us discard whole groups of pairs without evaluating their costs.
\notationlabel{target}We specify the \emph{requested accuracy} \(\epsilon_{\rm tol}\) as an upper bound on the relative excess cost.
Higher requested accuracy corresponds to a smaller \(\epsilon_{\rm tol}\).
For \(L>0\), \(\epsilon_{\rm cost}\le(P-L)/L\), so \(P\le(1+\epsilon_{\rm tol})L\) certifies the requested accuracy without a finer solve.

\begin{figure}[!b]
  \sbox{\introtimeplots}{\raisebox{-0sp}[7983631sp][0sp]{\makebox[18471978sp][l]{\includegraphics{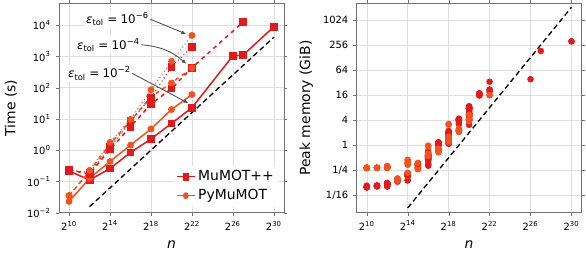}}}}
  \captionsetup{format=introtime,singlelinecheck=false,skip=0pt}
  \caption{\textbf{Left.}
  Cumulative time to certify a relative transport cost gap of at most \(\epsilon_{\rm tol}\) for the S-surface to Swiss roll.
  Red squares denote MuMOT++ and red-orange circles PyMuMOT.
  Solid, dashed and dotted curves correspond to \(\epsilon_{\rm tol}=10^{-2},10^{-4},10^{-6}\), respectively.
  We use one CPU thread through \(n=m=2^{22}\) and multiple threads at the three larger sizes.
  At \(n=m=2^{30}>10^9\) points per cloud, MuMOT++ attains \(\epsilon_{\rm tol}=10^{-2}\) in single precision using \(310.69\)~GiB and \(4.2\) CPU cores on average.
  \textbf{Right.}
  Peak resident memory for \(n\) points per cloud or pixels per image.
  We show complete and partial runs on DOTmark images, ModelNet10 point clouds, heterogeneous measures and samples from the S-surface and the Swiss roll.
  Only the S-surface to Swiss roll runs extend beyond \(n=2^{22}\), with different thread counts, precision and requested accuracies.
  The black dashed lines show linear growth in \(n\).
  Figure~\ref{fig:runtime-by-size-hardware-work} gives TFLOPS-adjusted time for the single-thread runs in Figure~\ref{fig:matched-accuracy-runtime-by-size}.
  Figure~\ref{fig:peak-memory-by-size} gives memory use by dataset.}
  \label{fig:intro-time-memory}
\end{figure}

Our comparisons of PyMuMOT and MuMOT++ include clouds of \(2^{20}\) points each, with ambient dimension ranging from \(2\) to \(1024\).
The requested accuracies include \(10^{-2},10^{-4},10^{-6}\) and \(10^{-10}\).
For example, on the S-surface and the Swiss roll in \(\R^3\) with \(2^{20}\) points per cloud, MuMOT++ and PyMuMOT certify \(10^{-4}\) in \(94\) and \(141\)~s, respectively, each on a single Apple M3 Ultra core (Figure~\ref{fig:intro-time-memory}).
PyMuMOT certifies \(10^{-2}\) in \(20\)~s, with peak resident memory of \(1\)~GiB through this check and \(4\)~GiB over the entire run.

With \(n=m=2^{30}>10^9\) points per cloud, MuMOT++ on a Mac Studio certifies \(10^{-2}\) in \(2.5\) hours, using \(4.2\) Apple M3 Ultra cores on average and \(311\)~GiB of peak resident memory.
For comparison, storing a single dense \(n\times m\) matrix with four bytes per entry would require \(2^{62}\) bytes, or \(4.61\) exabytes, exceeding the combined memory of \(57\) million \(80\)~GB H100 GPUs.
Even one FP32 operation per pair per iteration would take \(4.78\) hours per iteration at the nominal peak rate of \(67\)~TFLOPS of a single H100 SXM (Appendix~\ref{app:hardware-time}).
Figure~\ref{fig:runtime-by-size-hardware-work} gives more extensive comparisons, where MuMOT is run on a single CPU thread.
To our knowledge, this is one the largest OT problems considered in the literature to date, if not the largest, and likely the largest one solved with certified accuracy, and the largest one solved on a desktop machine.

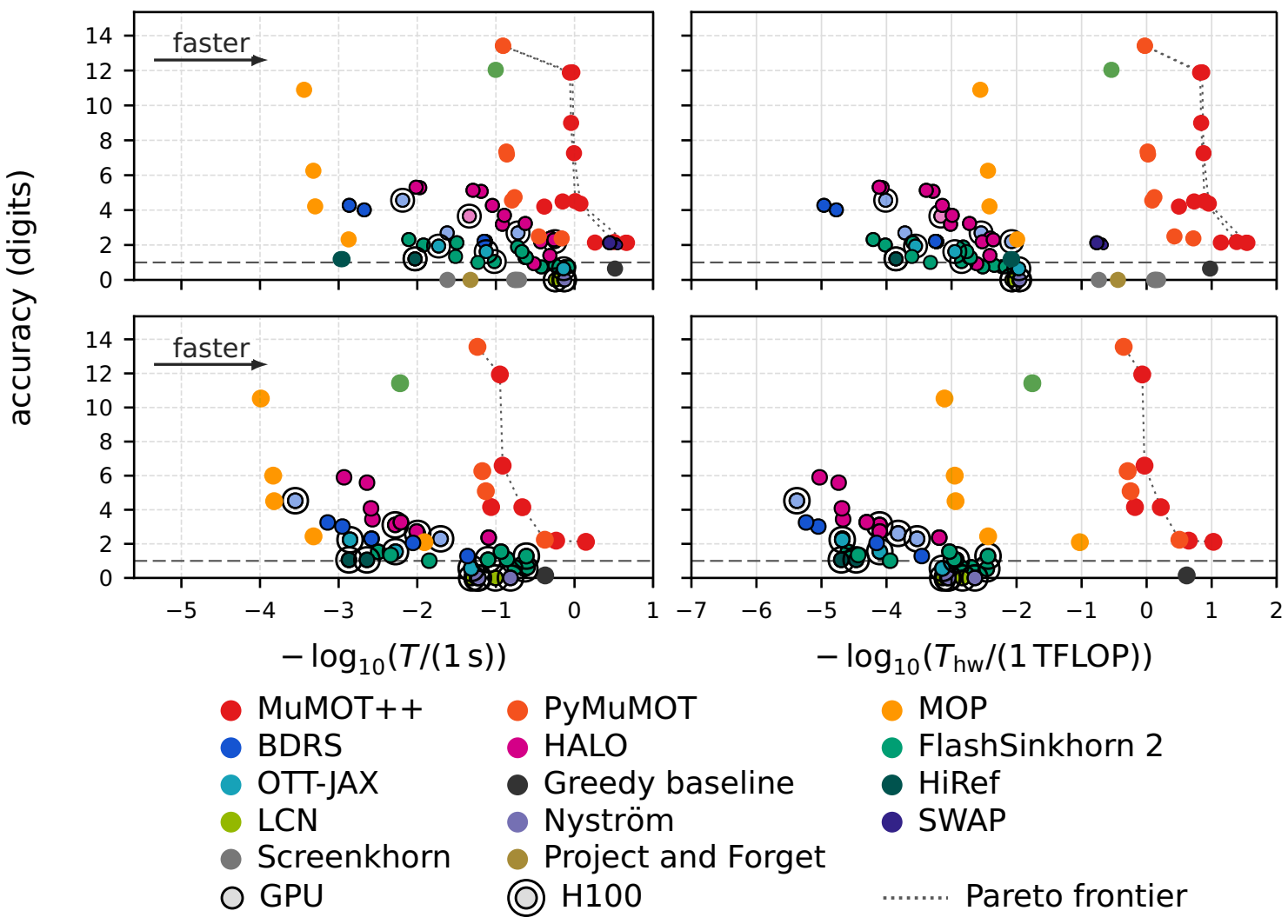
\begin{figure}[!b]
\sbox{\introtimeplots}{\begin{minipage}[t]{.60\linewidth}
\centering
\resizebox{\linewidth}{!}{\def\FigureScale{.6176}\begin{tikzpicture}[x=1bp,y=1bp,inner sep=0pt,outer sep=0pt,font=\FigureTick]
\newcommand{\intropanel}[3]{\node[anchor=south west] (panel) at (#1,#2) {#3};
  \draw[line width=.8bp] ([yshift=2.8bp]panel.south east) -- ([yshift=-6.2bp]panel.north east);}
\node[anchor=south east] at (0,104) {\cloudaxis[]{93.50}{106}};
\node[anchor=south east] at (0,0) {\cloudaxis[]{91.33}{103.73}};
\node[rotate=90,font=\FigureLabel] at (-34,104) {accuracy (digits)};
\intropanel{0}{104}{\includegraphics[clip,viewport=307.58 388.05 494.04 494.05]{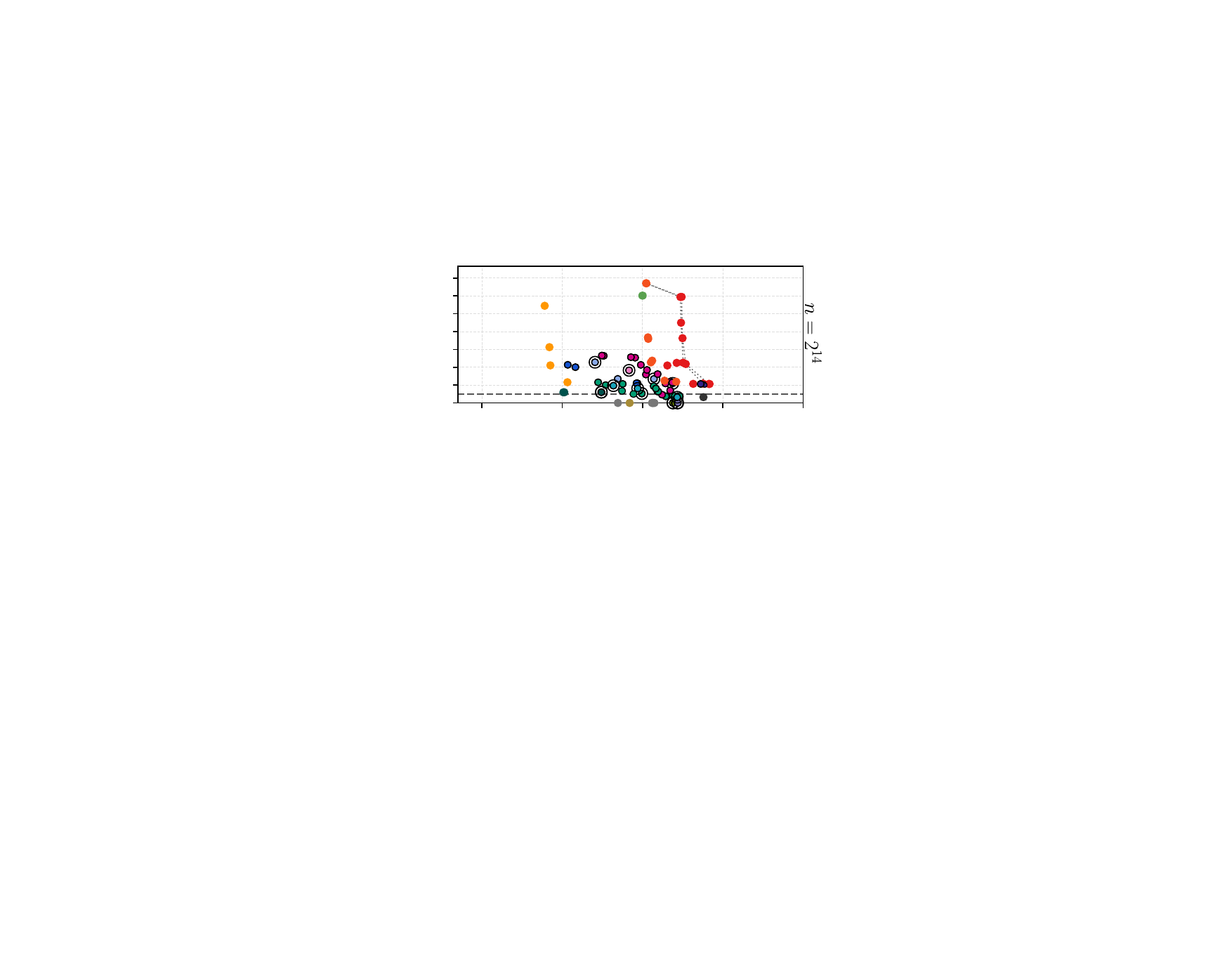}}
\cloudwallscale
\timegrid{0}{110.24}{93.50}{1}
\fasterarrow{5.3bp}
\intropanel{194.46}{104}{\includegraphics[clip,viewport=307.58 388.05 517.145 494.05]{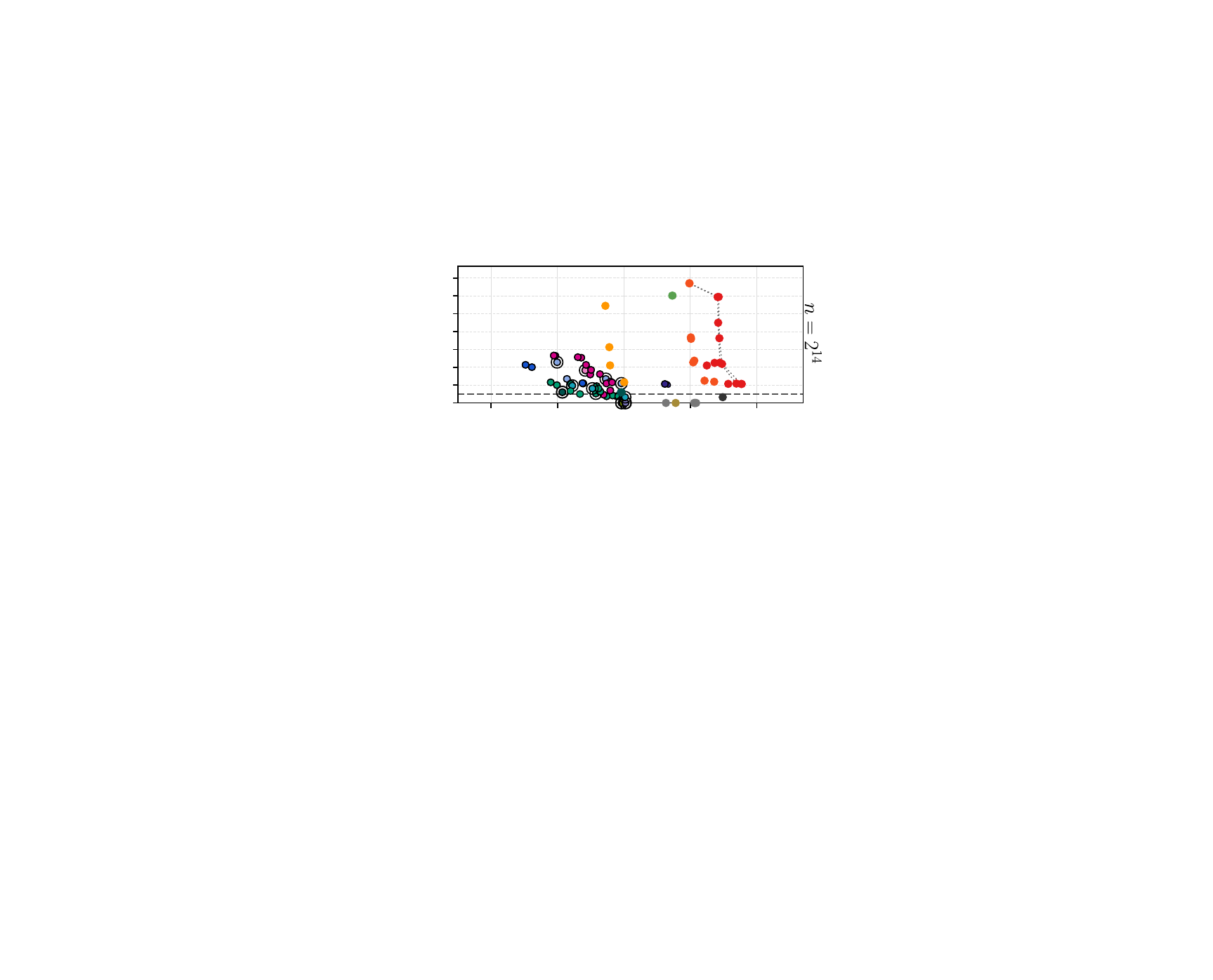}}
\intropanel{0}{0}{\includegraphics[clip,viewport=48 382.46 234.46 486.19]{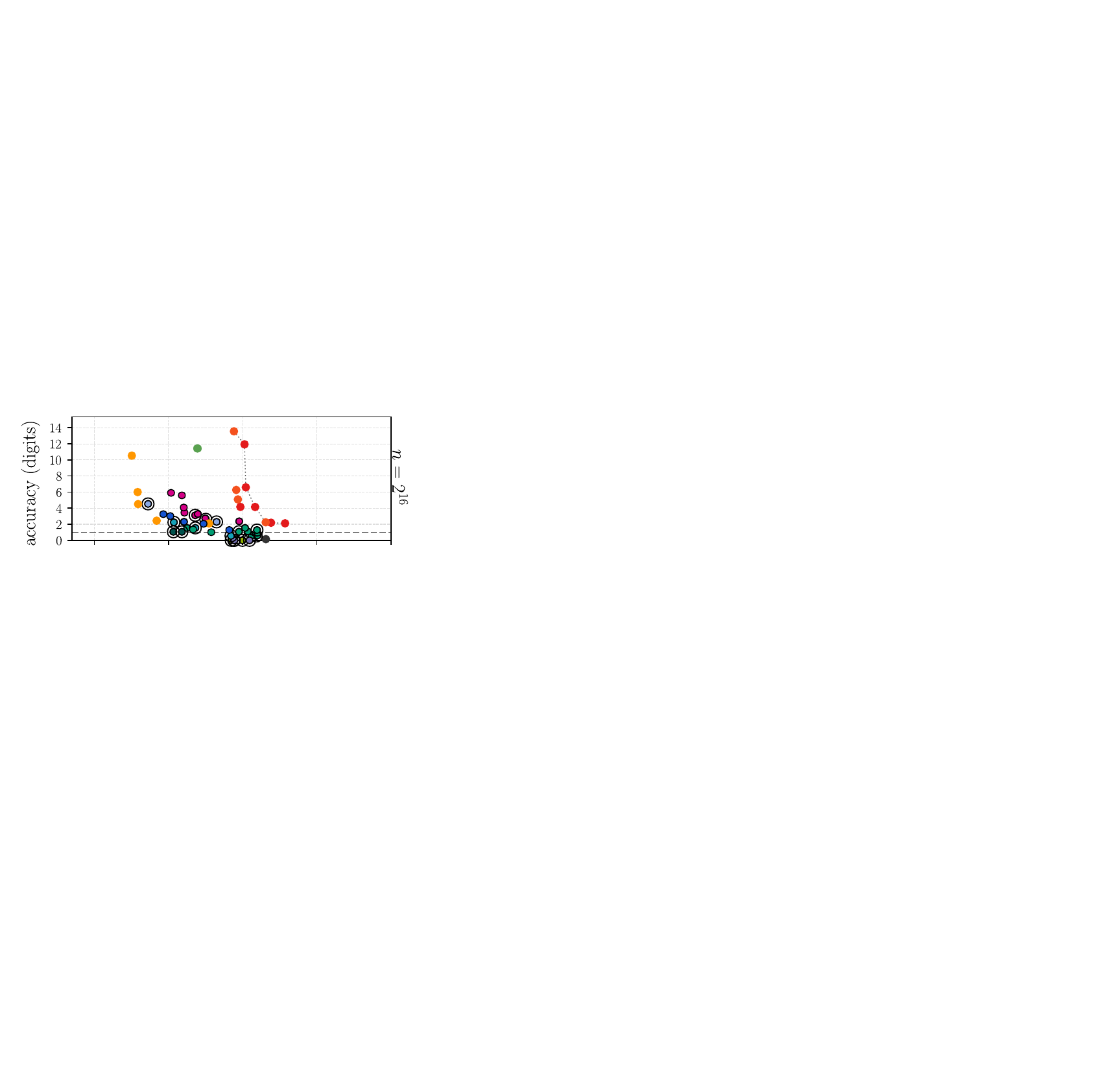}}
\timegrid{0}{6.20}{91.33}{1}
\fasterarrow{5.3bp}
\intropanel{194.46}{0}{\includegraphics[clip,viewport=48 382.46 257.565 486.19]{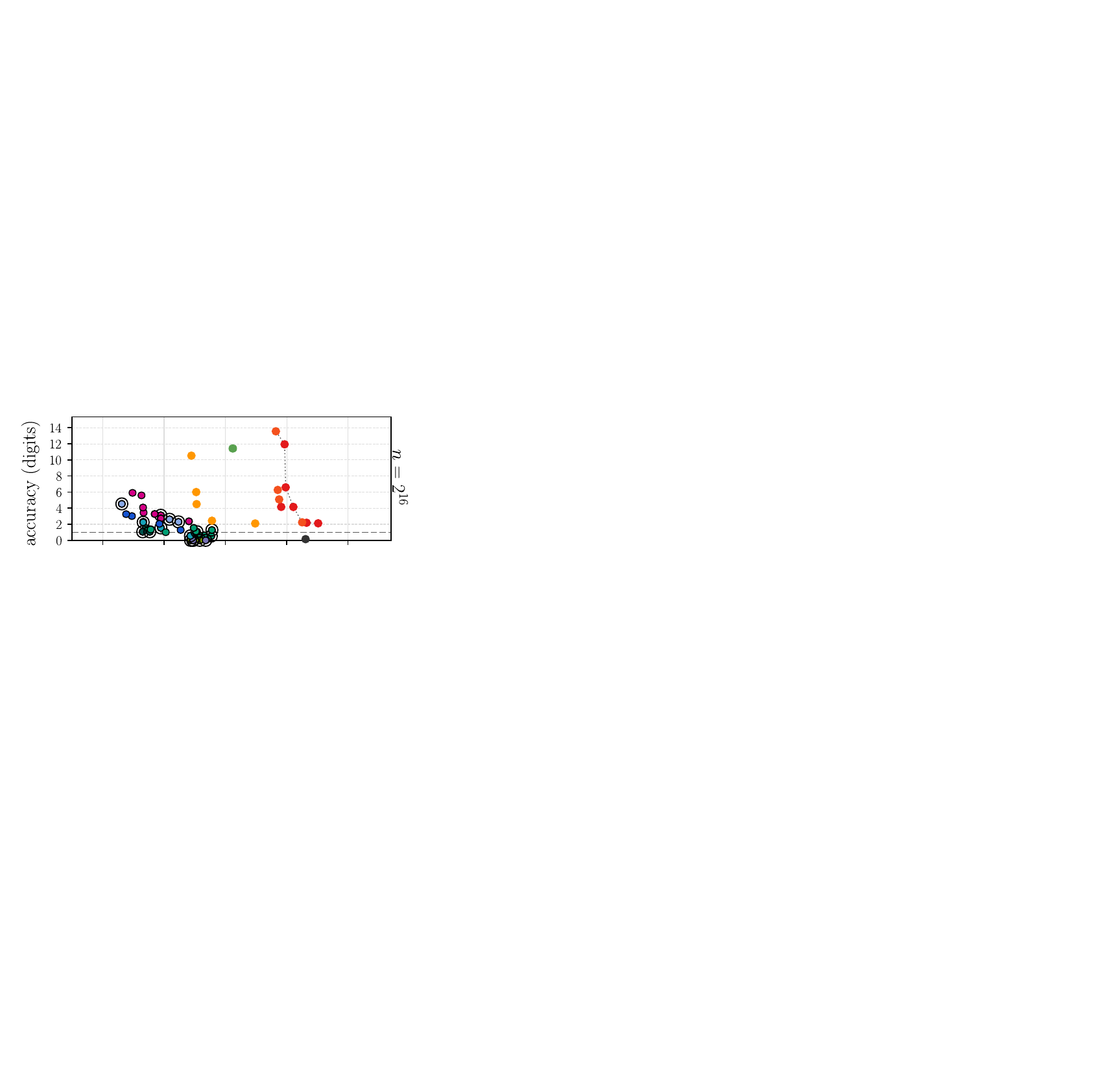}}
\timelabels{0}{-5}{1}
\cloudweightedscale
\timegrid{194.46}{110.24}{93.50}{2}
\timegrid{194.46}{6.20}{91.33}{2}
\timelabels{194.46}{-5}{2}
\node[font=\FigureLabel] at (95.9,-22) {\(\walltimecoordinate\)};
\node[font=\FigureLabel] at (301.92,-22) {\(\weightedtimecoordinate\)};
\end{tikzpicture}}\par\smallskip
{\FigureLegend
\hspace*{.11\linewidth}\begin{tabular}{@{}lll@{}}
\dotkey{E31A1C}{0}MuMOT++ & \dotkey{F4511E}{0}PyMuMOT & \dotkey{FF9700}{0}MOP\\
\dotkey{1554D1}{0}BDRS & \dotkey{D40087}{0}HALO & \dotkey{009E73}{0}FlashSinkhorn 2\\
\dotkey{17A2B8}{0}OTT-JAX & \dotkey{333333}{0}Greedy baseline & \dotkey{00534E}{0}HiRef\\
\dotkey{94B800}{0}LCN & \dotkey{7570B3}{0}Nystr\"om & \dotkey{332288}{0}SWAP\\
\dotkey{777777}{0}Screenkhorn & \dotkey{A68B37}{0}Project and Forget & \\
\dotkey{DDDDDD}{1}GPU & \dotkey{DDDDDD}{3}H100 & \frontierkey
\end{tabular}}
\end{minipage}}
\captionsetup{format=introtime,singlelinecheck=false,skip=0pt}
\caption{Accuracy in transport cost for point clouds in \(\R^3\).
\textbf{Top.}
In the \mbox{ModelNet10} data set of shapes, we sample two meshes per class, with \mbox{\(n=2^{14}\)} points per mesh.
We plot the geometric means of times and relative gap bounds over all ten classes and show the chair pair separately.
\mbox{\textbf{Bottom.}}
We sample \mbox{\(n=2^{16}\)} points on the S-surface and as many on the Swiss roll, then centre each cloud.
At larger \(n\) fewer solvers attain the requested accuracy within the allotted time (Section~\ref{sec:benchmarks}).
\textbf{Left.}
Wall-clock time \(T\) in seconds.
\textbf{Right.}
TFLOPS-adjusted time \(T_{\rm hw}\) in TFLOP.
All MuMOT runs in this figure use one Apple M3 Ultra core.
One unit to the right corresponds to a tenfold decrease in \(T\) or \(T_{\rm hw}\), respectively.
The dashed line marks one certified digit (\(\epsilon_{\rm bound}=10^{-1}\) in~\eqref{eq:relative-plan-gap}).
Filled circles show the certified accuracy of saved plans, including intermediate plans.
The dotted Pareto frontiers compare eligible plans on or above the dashed line (Section~\ref{sec:reporting}).
MOP~\citep{gerber2017multiscale} is competitive at some accuracies in TFLOPS-adjusted time.
Figures~\ref{fig:matched-accuracy-digits-inverse-log-time} and~\ref{fig:matched-hardware-work} extend the two columns to other inputs.}
\label{fig:intro-accuracy-time}
\end{figure}

Figure~\ref{fig:intro-accuracy-time} compares the accuracy in transport cost attained by MuMOT and other solvers on two point-cloud benchmarks.
Figures~\ref{fig:matched-hardware-work} and~\ref{fig:public-hardware-work} extend this comparison to additional sizes and to images.
As MuMOT passes from coarser to finer scales, a single run yields plans and cost bounds at several requested accuracies.
We plot each saved plan at the cumulative time taken to certify its accuracy (Section~\ref{sec:reporting}).
On both benchmarks MuMOT attains ten certified digits on one CPU core and accounts for much of the Pareto frontier at high accuracy.

Several of the other methods use a GPU.
We therefore report both wall-clock time \(T\) and \emph{TFLOPS-adjusted time} \(T_{\rm hw}\).
We compute \(T_{\rm hw}\) by multiplying \(T\) in seconds by the hardware's nominal peak rate for dense FP32 arithmetic in trillions of floating-point operations per second (TFLOPS).
The result, in trillions of floating-point operations (TFLOP), measures the arithmetic capacity available during the run (Appendix~\ref{app:hardware-time}).
When comparing many pairs of measures, we can also run MuMOT on several pairs simultaneously, one per CPU core, as in Appendix~\ref{sec:benchmark-configurations}.

MuMOT builds on the multiscale algorithm (MOP) of \citet{gerber2017multiscale} and on ideas and algorithms from multiscale methods for the geometric analysis of high-dimensional data~\citep{maggioni2026geometric}, including geometric multi-resolution analysis~\citep{allard2012multiscale,liao2019adaptive}, multiscale singular value decomposition~\citep{little2017multiscale} and multiscale regression on unknown manifolds~\citep{liao2021regression}.
We summarize the main differences from MOP (Appendix~\ref{par:mop-comparison}).
\begin{itemize}
\item MOP can certify optimality at the current level.
MuMOT certifies the cost on the atoms even when the plan at level \(j\) is suboptimal.
\item Both methods use the plan at level \(j\) to select pairs at level \(j+1\).
MuMOT also uses the cell potentials to select additional pairs and initialize the network simplex.
\item For powers \(p\ge1\) of a distance, we bound the cost error after refinement in terms of the duality gap on all cell pairs and the distances of atoms to cell centres (Theorem~\ref{thm:certificate}).
\item We give conditions on the hierarchy, searches and cell solves for near-linear work and linear storage in \(n+m\), including certification (Theorem~\ref{thm:cascade-work}).
\item We relate the mean squared \(W_2\) error of the refined plan to the marginal sampling errors and the computed gap (Theorem~\ref{thm:statistical-plan-scale}).
\end{itemize}

\paragraph{Main results.}
We seek a plan on the original atoms of cost at most \((1+\epsilon_{\rm tol})V^\star\) while solving transport problems only between cells.
Even an exact solve on the selected cell pairs leaves two difficulties.
The same cell transfers can have different costs on the atoms, and the potentials may violate dual constraints on omitted pairs.

We call \(\pi\in\Pi(\mu,\nu)\) a \emph{refinement} of the plan at level \(j\) if it preserves all its cell transfers.
We construct a sparse refinement and certify its cost using one potential from the restricted solve.
For the analysis we fix one potential and maximize the dual value over the other subject to all cell constraints.
Let \(d_j\) be this maximum and \(g_j\coloneqq P_j-d_j\), where \(P_j\) is the cost of the plan at level \(j\).

\begin{informaltheorem}[A sparse plan and a certificate on the original atoms]
Let \(c=\rho^p\), \(p\ge1\), and let \(\Delta>0\) bound the distances from source atoms or centres to target atoms or centres.
Given a feasible basic plan at level \(j\), a single pass through the lists of atoms produces a refinement \(\widetilde\pi_j\) with at most \(n+m-1\) positive entries.

The retained potential gives a lower bound \(L_{\rm tr}\) on \(V^\star\) such that for \emph{every} refinement of cost \(P\), \[ 0\le \underbrace{P-V^\star}_{\textup{excess cost}}\le \underbrace{P-L_{\rm tr}}_{\textup{transform gap}}\le \underbrace{g_j}_{\textup{gap at level }j}+\underbrace{2L_c Q_j}_{\mathclap{\textup{quantization}}},\qquad L_c\coloneqq p\Delta^{p-1}. \]
Here \(Q_j\) is the sum, over the two measures, of the \(L^p\) distances from atoms to their centres.
\end{informaltheorem}

Theorem~\ref{thm:certificate} applies to every refinement, so we use the \(O(n+m)\) construction of Lemma~\ref{lem:lift} without solving within blocks.
We can compute \(L_{\rm tr}\) by \(c\)-transforms on the atoms without evaluating \(d_j\).
Algorithm~\ref{alg:certify} can stop before these transforms if a cheaper test suffices.
Any lower bound \(L\le V^\star\) with \(P\le(1+\epsilon_{\rm tol})L\) certifies the plan.

For example, in transport from the S-surface to the Swiss roll, PyMuMOT first certified \(10^{-4}\) at level \(9\) for each of \(n=m=2^{18},2^{20},2^{22}\), before reaching singletons (Section~\ref{sec:experiment-inclusion}).
For the largest problem, with \(2^{44}\) atom pairs, the relative gap \((P-L)/L\) was \(9.30\times10^{-5}\).

\paragraph{Resolution sufficient for certification.}
If the cell radii are at most \(h\), then \(Q_j\le2h\), so \(P-L_{\rm tr}\le g_j+4L_c h\).
Thus \(g_j=O(h)\) suffices for the same \(O(h)\) bound as an exact solve on all cell pairs.
For squared Euclidean cost, Proposition~\ref{prop:warm-start} gives \(P-L_{\rm tr}=O(h^2)\) when the reduced costs satisfy the quadratic growth condition~\eqref{eq:parent-slack-growth} uniformly up to an error of order \(h^2\).

Fix \(p,\Delta\) and a positive lower bound on \(V^\star\).
For \(0<\epsilon_{\rm tol}\le1\) it suffices to take \(h\) a small enough multiple of \(\epsilon_{\rm tol}\) in the first case and of \(\sqrt{\epsilon_{\rm tol}}\) in the second.
Suppose each set of centres has bounded diameter and separation at least a fixed multiple of \(h\) in a space of doubling dimension \(d\).
By packing, the total number \(K_j\) of source and target cells at these resolutions satisfies \[ K_j=O(\epsilon_{\rm tol}^{-d})\quad\textup{for the linear bound},\qquad K_j=O(\epsilon_{\rm tol}^{-d/2})\quad\textup{for the quadratic bound}. \]
Thus at fixed requested accuracy the required number of cells can remain bounded as \(N\) grows.
Theorem~\ref{thm:atom-stop} accounts for the test schedule and numerical errors.

\paragraph{Work and storage.}
Suppose MuMOT stops at level \(j\) before reaching singletons.
Under the settings and the assumptions on branching and cell counts of Section~\ref{sec:complexity}, basic plans give \(O(K_j)\) allowed pairs in all the solves through level \(j\).
Let \(M_{\le j}^{\mathrm{piv}}\) be the maximum number of network simplex pivots in any solve through level \(j\), including initialization and retries.
For \(N=n+m\), suppose each distance evaluation costs \(O(1)\), hierarchy construction takes \(O(N\log^2(2N))\) work and \(O(N)\) words, and the ball searches make \(M_{\le j}^{\mathrm{nodes}}=O(N\log^2(2N))\) node visits.
Including certification, we obtain \[ O\!\left(N\log^2(2N)+K_j M_{\le j}^{\mathrm{piv}}\right)\textup{ work}\qquad\textup{and}\qquad O(N)\textup{ words of peak storage}. \]

If MuMOT stops no later than a level satisfying the resolution and packing assumptions above, then \(K_j=O(1)\) at fixed requested accuracy, since the cell counts are nondecreasing.
If each solve uses \(O(K_j)\) arcs, including the artificial arcs that initialize the basis (Section~\ref{sec:one-scale}), and visits each basis a bounded number of times, then \(M_{\le j}^{\mathrm{piv}}\le 2^{O(K_j)}\), since a basis is a subset of the arcs.
Even this bound gives \(O(N\log^2(2N))\) work at fixed requested accuracy, with a constant that can grow exponentially in the number of cells.

For higher requested accuracy, a linear pivot bound \(M_{\le j}^{\mathrm{piv}}=O(K_j)\) would give near-linear work for \(K_j=O(\sqrt N)\) and subquadratic work for \(K_j=o(N)\).
In particular, stopping by the resolution in the quadratic estimate under the same packing assumptions would give \(O(N\log^2(2N)+\epsilon_{\rm tol}^{-d})\) work.

For a restricted solve on a graph with edge-disjoint simple cycles, we prove a linear pivot bound starting from a feasible plan carried by a tree basis in each component (Lemma~\ref{lem:pivot-cycles}).
We have no general linear bound for overlapping cycles.

\paragraph{Plan accuracy and sampling error.}
When the measures are empirical, the marginal sampling errors limit the accuracy with which we can estimate the population plan \(\pi^*\).
Let \(s_{n,m}^2\) be the sum of the squared \(W_2\) distances of the empirical marginals from their population counterparts and write \(\mathsf W_2\) for Wasserstein distance on the product space.
For squared Euclidean cost and two-sided quadratic bounds on the population dual slack, Theorem~\ref{thm:statistical-plan-scale} relates the error in the plan to the same gap \(g_j^{\rm atom}\coloneqq P-L\) used for stopping, \[ s_{n,m}^2\le\mathsf W_2(\widetilde\pi_j,\pi^*)^2\le C(s_{n,m}^2+g_j^{\rm atom}). \]
The lower bound holds for every plan with the empirical marginals, since any coupling of two plans induces couplings of their respective marginals.
Once \(\mathbb E g_j^{\rm atom}\) is of order \(\mathbb E s_{n,m}^2\) or smaller, the computed plan attains the smallest possible order of mean squared error in this class.
This holds even when we choose the partitions and stopping level from the data.

\paragraph{Relationships with regularized OT and statistical aspects.}
Entropic regularization of OT goes back to Schr\"odinger's work in 1931--1932 on the most likely evolution of a system of diffusing particles with prescribed initial and final distributions~\citep{schrodinger1931umkehrung,schrodinger1932theorie}.
In the 1960s, Wilson~\citep{wilson1967statistical,wilson1969entropy} modelled the distribution of trips between regions by maximizing entropy subject to prescribed numbers of departures and arrivals in each region and a constraint on total travel cost.
In 1973, \citet{evans1973relationship} proved that the flows obtained by scaling the Gibbs kernel to these marginals converge to an optimal transport plan as \(\varepsilon_{\rm ent}\to0\).
In 2013, \citet{cuturi2013sinkhorn} demonstrated the computational advantages of running Sinkhorn iterations in parallel on GPUs, bringing entropic regularization into widespread use in computational OT, particularly in machine learning.
When we know the measures only through samples, solving the empirical problem more accurately need not improve our estimates of the population cost or map~\citep{forrow2019statistical,huetter2021minimax,pooladian2024entropic}.
In MuMOT we can account for sampling error by choosing the resolution at which to stop (Theorem~\ref{thm:statistical-plan-scale}).
On some inputs we also find that a sequence of unregularized solves can be faster than Sinkhorn, particularly at high accuracy (Figures~\ref{fig:matched-hardware-work}--\ref{fig:runtime-by-size-hardware-work}).

The complexity of Sinkhorn iterations relative to the input size depends on how we specify the costs.\footnote{\citet[p.~7]{cuturi2013sinkhorn} reported ``a quadratic (empirical) time complexity'' for histograms of equal size.
For nonnegative costs, \citet[p.~2]{altschuler2017nearlinear} measured time relative to ``the input size \(n^2\)''.
For OT and related problems, \citet[p.~16]{altschuler2022transport} explained ``nearly-optimal runtime'' by comparing with ``just reading the \(n\times n\) matrix input''.
For Sinkhorn scaling to given marginal accuracy under a scaled cost condition, \citet[following Theorem~1.1]{he2026dimensionfree} wrote, ``This running time is optimal up to logarithmic factors, as merely reading the input matrix already takes \(\Omega(mn)\) time.''}
Reading an arbitrary \(n\times m\) cost matrix in full or writing a dense plan takes at least \(nm\) operations.
For two point clouds in \(\R^D\) and a specified function of Euclidean distance, \(D(n+m)\) coordinates determine all \(nm\) costs.
For fixed \(D\) the input size is therefore linear in \(n+m\), and there exists an optimal plan with at most \(n+m-1\) nonzero entries.
For a general metric, both the input size and the cost \(c_{\mathrm{dist}}\) of evaluating a distance depend on how we represent the metric.
The fast Fourier transform~\citep{cooley1965algorithm} and the fast multipole method~\citep{greengard1987fast} are classical examples of applying dense operators without forming their matrices.
Sinkhorn iterations can also exploit structure in the kernel~\citep{solomon2015convolutional,altschuler2019nystrom,lakshmanan2023nfft}.
MuMOT evaluates costs as needed in refinement, pricing and certification.
For squared Euclidean cost and weighted-mean centres, we show in Sec.~\ref{sec:mumot-entropic-ot} how to use the plans saved in a single MuMOT run to approximate entropic OT plans for a range of regularization strengths.

\vskip0.1cm
The rest of the paper is organized as follows.
In Sec.~\ref{sec:main-results} we describe the key moves of MuMOT and bound the accuracy, work and storage of the algorithm given in Sec.~\ref{sec:algorithms}.
In Sec.~\ref{sec:plan} we relate plan accuracy to the cost gap and sampling error.
We report numerical experiments in Sec.~\ref{sec:benchmarks} and discuss limitations and open questions in Sec.~\ref{sec:obstacles}.
Appendix~\ref{sec:relatedwork} compares MuMOT with earlier methods.
We assume exact arithmetic unless we explicitly account for numerical errors.
Table~\ref{tab:overview-notation} in Appendix~\ref{app:notation} collects the notation, and Appendix~\ref{sec:benchmark-configurations} describes the floating-point tests.

\section{Algorithm overview and main results}
\label{sec:main-results}

\begin{figure}[!b]
\centering
\newcommand{\flowmove}[1]{{\FigureTitle\bfseries #1}}
\newcommand{\flowalg}[1]{{\FigureLabel Alg.\,\ref{alg:#1}}}
\begin{tikzpicture}[font=\FigureLabel,>={Latex[length=1.9mm]},
  box/.style={draw,rounded corners=2pt,align=center,inner xsep=4pt,
    inner ysep=4pt,text width=4.32cm},
  stage/.style={box,fill=black!5,semithick},
  decision/.style={draw,diamond,aspect=3.2,align=center,inner sep=1.8pt},
  flow/.style={->,semithick},branch/.style={font=\FigureLabel,inner sep=1.5pt}]
\node[box,text width=5.05cm] (solve) at (0,0)
  {\flowmove{Cell solve}\enspace{\FigureLabel Algs.\,\ref{alg:cascade}, \ref{alg:solve-scale}, \ref{alg:refine}}\\
  Compute a plan and potentials\\on the allowed pairs at level \(j\).};
\node[box] (start) at (-5.76,0)
  {\flowmove{Initialization}\enspace\flowalg{cascade}\\
  Build and align both hierarchies.\\
  Set \(j\gets j_0\) and allow all pairs.};
\node[decision,aspect=2.6,below=4mm of solve] (price)
  {{\FigureTitle Pricing}\enspace\flowalg{refine}\\
  Select new pairs.};
\node[stage] (extend) at (5.76,0 |- price)
  {\flowmove{Support extension}\enspace\flowalg{refine}\\
  Add pairs with zero mass.\\
  Reuse the basis at level \(j\).};
\node[stage,below=5mm of price,text width=5.05cm] (cert)
  {\flowmove{Certification}\enspace\flowalg{certify}\\
  If scheduled, refine to the atoms\\and compute \(P\) and \(L\).};
\node[decision,aspect=2.25,below=4mm of cert] (test)
  {{\FigureTitle Requested accuracy}\\
  \(\epsilon_{\rm tol}\)\enspace{\FigureLabel\eqref{eq:output-relative-test}}};
\node[box] (success) at (5.76,0 |- test)
  {{\FigureTitle Return} \(\widetilde\pi,P,L\)\enspace\flowalg{cascade}\\
  \(P=0\) or \(\epsilon_{\rm plan}\le\epsilon_{\rm tol}\).};
\node[decision,aspect=2.6,below=5.5mm of test] (finer)
  {{\FigureTitle Level} \(j\)\enspace\flowalg{cascade}};
\node[stage] (refine) at (start |- test)
  {\flowmove{Cell refinement}\enspace\flowalg{solve-scale}\\
  Allow all child pairs of blocks\\with positive mass.};
\node[stage] (propagate) at (start |- cert)
  {\flowmove{Propagate potentials}\enspace\flowalg{solve-scale}\\
  Apply two \(c\)-transforms.\\
  Build the basis and set \(j\gets j+1\).};
\node[box] (unmet) at (5.76,0 |- finer)
  {{\FigureTitle Return} \(\widetilde\pi,P,L\)\enspace\flowalg{cascade}\\
  \(\epsilon_{\rm tol}\) not certified.};
\draw[flow] (start.east)--coordinate[midway] (entry) (solve.west);
\draw[flow] (solve)--(price);
\draw[flow] (price.east)--node[branch,above]{pairs}(extend.west);
\draw[flow] (extend.north)|-(solve.east);
\draw[flow] (price.south)--node[branch,right=1mm]{none}(cert.north);
\draw[flow] (cert)--(test);
\draw[flow] (test.east)--node[branch,above]{passed}(success.west);
\draw[flow] (test.south)--node[branch,right=1mm]{failed or skipped}(finer.north);
\draw[flow] (finer.west)--node[branch,above]{\(j<J\)}(refine.south |- finer.west)--(refine.south);
\draw[flow] (finer.east)--node[branch,above]{\(j=J\)}(unmet.west);
\draw[flow] (refine.north)--(propagate.south);
\draw[semithick] (propagate.north)--(propagate.north |- price.center)-|(entry);
\fill (entry) circle (1.1pt);
\end{tikzpicture}
\caption{MuMOT in plan mode with requested accuracy \(\epsilon_{\rm tol}>0\) in cost (Algorithm~\ref{alg:cascade}).
\textbf{Support extension} (right) adds pairs at level \(j\).
After \textbf{cell refinement} (left) we \textbf{propagate potentials} before the first solve at level \(j+1\).
\textbf{Certification} gives a plan \(\widetilde\pi\) on the atoms, its cost \(P\) and a lower bound \(L\) on \(V^\star\).
We show successful solves and the relative test~\eqref{eq:output-relative-test}.
The numerical tests in Appendix~\ref{sec:benchmark-configurations} may also stop MuMOT at \(j<J\) without a relative certificate.}
\label{fig:flow}
\end{figure}
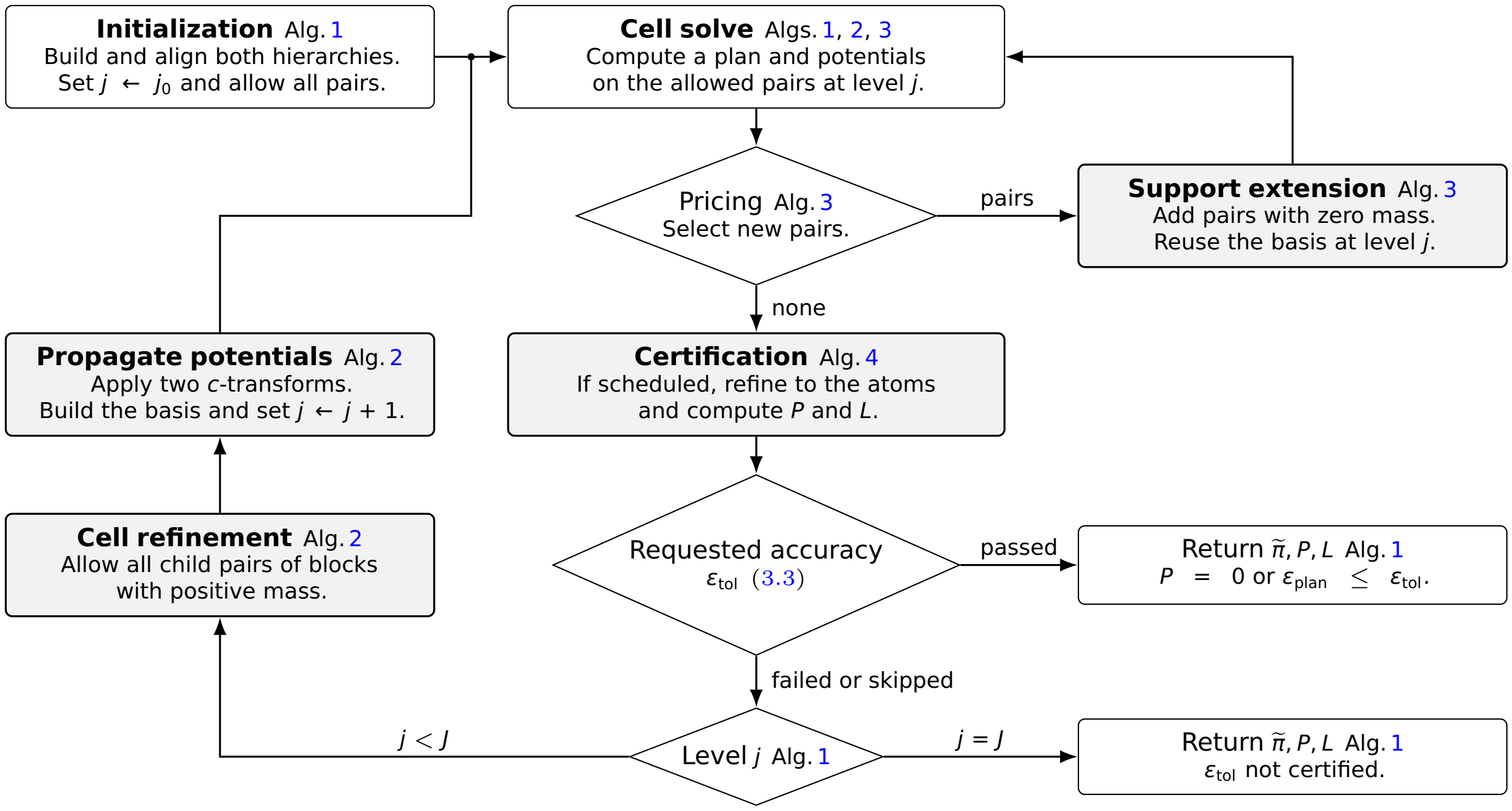

MuMOT solves a sequence of transport problems, each specified by two partitions and a set of allowed pairs of cells.
We can enlarge the set of allowed pairs at fixed partitions, or refine the partitions and use the current plan to select pairs at the next level.
To decide whether a finer solve is needed, we test the cost of a plan on the original atoms (Figure~\ref{fig:flow}).
Table~\ref{tab:moves} summarizes the guarantees for each move and the quantities that determine its cost.

We are particularly interested in measures concentrated near low-dimensional sets in a high-dimensional ambient space.
We adapt the partitions to the data since, at a given resolution, the number of cells can then depend on the intrinsic dimension (Appendix~\ref{sec:quantization-details}).
The cost certificate applies in any dimension.
Section~\ref{sec:gaussian-mixtures-64} compares running times for Gaussian mixtures of ranks \(4\) and \(64\) in \(\R^{64}\).

\subsection{The key moves}
\label{sec:overview}
\notationlabel{levels}For \textbf{initialization} (Algorithm~\ref{alg:cascade}) we construct and align two hierarchies of nested partitions \(\cP_j^X,\cP_j^Y\) of the source and target atoms, respectively.
Each hierarchy runs from one cell at \(j=0\) to singletons at \(j=J\).
We place each cell's mass at its centre, the atom itself for a singleton.
A plan at level \(j\) sends mass from \(C\in\cP_j^X\) to \(D\in\cP_j^Y\) at cost \(c(z_C,z_D)\) per unit mass, where \(z_C,z_D\) denote their centres.
We call \(C\times D\) a block.

We allow all cell pairs at the finest level \(j_0\) for which their number is within a prescribed limit.
Each \textbf{cell solve} uses network simplex to find a feasible plan on the allowed pairs and cell potentials \(\phi_C,\psi_D\).

\textbf{Support extension} (Algorithm~\ref{alg:refine}) keeps the cells fixed.
In \emph{pricing} we seek omitted pairs with \(c(z_C,z_D)<\phi_C-\psi_D\).
We add selected pairs with zero mass and solve again from the current basis.
Some new pairs may still carry no mass.

\textbf{Cell refinement} (Algorithm~\ref{alg:solve-scale}) replaces the cells at level \(j\) by their children at level \(j+1\).
For each block \(C\times D\) of positive mass we allow all pairs of children \(C'\subseteq C,D'\subseteq D\).
These pairs support a feasible plan at level \(j+1\) preserving the mass of each parent block.

We \textbf{propagate potentials} (Algorithm~\ref{alg:solve-scale}) from target cells to source children and then to target children by~\eqref{eq:pyfamot-propagation}.
These potentials satisfy every child constraint.
In the new basis we favour nearly \emph{tight} pairs, those whose dual inequalities are nearly equalities.

\textbf{Certification} (Algorithm~\ref{alg:certify}) leaves the cell problem and solver state unchanged.
At selected levels and always at \(J\) we refine to the atoms, compute the cost \(P\) and bound \(V^\star\) from below by \(L\).
If \(P=0\), or if \(L>0\) and \(\epsilon_{\rm plan}\coloneqq(P-L)/L\le\epsilon_{\rm tol}\), the cost of the returned plan meets the requested accuracy.
Section~\ref{sec:stopping} gives the schedule and the numerical stopping tests.

\begin{figure}[!b]
\centering
\raisebox{0pt}[18589759sp][0pt]{\makebox[24630158sp][l]{\includegraphics{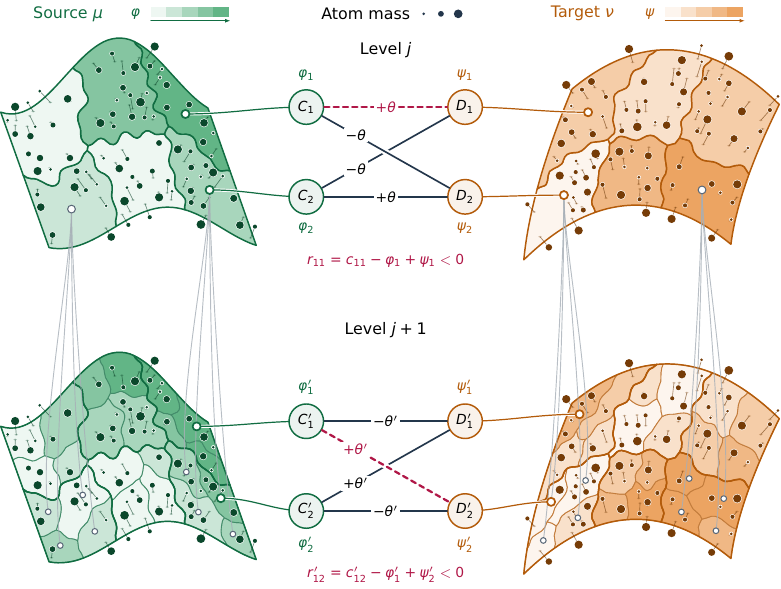}}}
\caption{MuMOT on noisy samples from two surfaces.
\textbf{Left and right.}
Disk area is proportional to atom mass, and short segments show the normal displacements, fixed across levels.
The irregular boundaries on the surfaces depict cover tree cells schematically, with one to seven atoms per fine cell.
Grey curves join selected parent centres to the centres of their four children (open circles).
Darker shades indicate larger values of the source potential \(\phi\) (green) and the target potential \(\psi\) (orange), on separate scales.
\textbf{Centre.}
For the indicated cells \(C_i,D_k\) write \(c_{ik}\coloneqq c(z_{C_i},z_{D_k})\) for the cost between their centres and \(\phi_i,\psi_k\) for their potentials.
Primes refer to the children \(C'_i\subset C_i\) and \(D'_k\subset D_k\) at level \(j+1\).
At each level pricing identifies an omitted pair of negative reduced cost (dashed red) using the potentials of the restricted solve.
The propagated potentials are feasible on all child pairs before that solve (Theorem~\ref{thm:certificate}).
The entering pair closes a cycle with three basis edges (solid).
Alternating changes of mass preserve both marginals, with \(\theta,\theta'\) the largest feasible steps.}
\label{fig:manifold-pivots}
\end{figure}

\paragraph{Pricing after refinement.}
A block that loses all its mass at one level can contain a pair of children that improves the plan at the next (Figure~\ref{fig:manifold-pivots}).
Suppose that at level \(j>j_0\) the pair \((C_1,D_1)\) enters the basis with negative reduced cost \(r_{11}\coloneqq c(z_{C_1},z_{D_1})-\phi_{C_1}+\psi_{D_1}\), closing a cycle with the basic pairs \((C_1,D_2),(C_2,D_2),(C_2,D_1)\).
For the current plan \(\pi_j\), suppose \(0<\pi_j(C_1,D_2)<\pi_j(C_2,D_1)\).
The pivot adds \(\theta\coloneqq\pi_j(C_1,D_2)\) to the two diagonal entries and subtracts it from the two off-diagonal entries.
This empties \(C_1\times D_2\) and changes the cost by \(\theta r_{11}<0\).
If this block stays empty until refinement, we inherit no pairs from it at level \(j+1\).
Pricing can recover \((C'_1,D'_2)\) unless Algorithm~\ref{alg:solve-scale} already added it as a tight pair.

\begin{table}[!ht]
\centering\small
\caption{MuMOT for a basic plan at level \(j\), with \(K_j\) cells and \(N=n+m\) atoms.
Local pricing varies one endpoint at a time with \(k\ge1\) neighbours (Section~\ref{sec:support-extension}).
See Section~\ref{sec:complexity} for total work.}
\label{tab:moves}
\setlength{\tabcolsep}{4pt}
\renewcommand{\arraystretch}{1.10}
\begin{tabular}{@{}>{\raggedright\arraybackslash}p{.18\linewidth}>{\raggedright\arraybackslash}p{.335\linewidth}>{\raggedright\arraybackslash}p{\dimexpr.485\linewidth-4\tabcolsep\relax}@{}}
\toprule
Move & Guarantee & Work or size\\
\midrule
Initialization & All pairs allowed at the initial level & Two hierarchies and a prescribed pair limit\\
\addlinespace
Cell solve & At most \(K_j-1\) positive pairs & Work per pivot at most linear in the number of allowed pairs\\
\addlinespace
Support extension & Feasibility, nonincreasing restricted minimum & \(O(kK_j)\) local tests per pass (Proposition~\ref{prop:dual-localization})\\
\addlinespace
Cell refinement & Mass preserved in each block & \(O(K_{j+1})\) inherited pairs for bounded branching\\
\addlinespace
Propagation of potentials & Dual feasibility on all finer pairs and bound~\eqref{eq:warm-cost-gap} & Two \(c\)-transforms\\
\addlinespace
Certification & Feasible plan and cost bounds on the atoms & \(O(N)\) work for at most \(N-1\) transfers, plus costs and lower bound\\
\bottomrule
\end{tabular}
\end{table}

\subsection{Initialization and cell solves}
\label{sec:cell-solves}
We build the hierarchies independently, repeating the singleton partition as needed to align the levels.
At fixed depth the construction in Remark~\ref{rmk:kmeans} takes \(O(N(D+c_{\rm dist}+\log(2N)))\) work and \(O(DN)\) words.
The accuracy bounds hold for arbitrary nested partitions.

\notationlabel{counts}Put \(K_j^X\coloneqq|\cP_j^X|\), \(K_j^Y\coloneqq|\cP_j^Y|\) and \(K_j\coloneqq K_j^X+K_j^Y\).
Write \(C_j^X(x_i),D_j^Y(y_k)\) for the cells of atoms \(x_i,y_k\), and \(\mathrm{ch}(C),\mathrm{ch}(D)\) for the children of \(C,D\).
\notationlabel{radii}For cells \(C,D\) with centres \(z_C,z_D\), put \[ r_C\coloneqq\max_{i:x_i\in C}\rho(x_i,z_C),\qquad r_D\coloneqq\max_{k:y_k\in D}\rho(y_k,z_D). \]
In \(\R^D\) we use \(\|\cdot\|\) for Euclidean length and, unless otherwise specified, the weighted means \(z_C\coloneqq\sum_{x_i\in C}a_i x_i/\mu(C)\) and \(z_D\coloneqq\sum_{y_k\in D}b_k y_k/\nu(D)\) as centres.
\notationlabel{measures}The masses \(\mu(C),\nu(D)\) of the cells give the measures \(\mu_j\coloneqq\sum_C\mu(C)\delta_{z_C}\) and \(\nu_j\coloneqq\sum_D\nu(D)\delta_{z_D}\).

\notationlabel{pairs}The allowed pairs \(\cA_j\subseteq\cP_j^X\times\cP_j^Y\) form the full product at \(j_0\).
Write \(\supp\pi\) for the positive pairs and set \(D_j(\phi,\psi)\coloneqq\sum_C\mu(C)\phi_C-\sum_D\nu(D)\psi_D\).
When feasible, the restricted LP satisfies
\begin{equation}
\min_{\substack{\pi_j\in\Pi(\mu_j,\nu_j)\\\supp\pi_j\subseteq\cA_j}}\cost_j(\pi_j)
=\max_{\substack{\phi,\psi\\\phi_C-\psi_D\le c(z_C,z_D)\ \forall (C,D)\in\cA_j}}D_j(\phi,\psi).
\label{eq:restricted-lp}
\end{equation}
Here \(\cost_j(\pi_j)\coloneqq\sum_{C,D} c(z_C,z_D)\pi_j(C,D)\), with distinct indices even for coincident centres.
\notationlabel{cellplan}The computed feasible plan \(\widehat\pi_j\) costs \(P_j\coloneqq\cost_j(\widehat\pi_j)\).
The unrestricted minimum is \(V_j^\star\coloneqq W_p(\mu_j,\nu_j)^p\).

\begin{definition}[Basic transport plan]
\label{def:basic-plan}
A feasible plan is \emph{basic} if its positive pairs form a forest in the bipartite graph on the source and target cells.
\end{definition}
\notationlabel{support}Write \(s_j\coloneqq|\supp\widehat\pi_j|\).
For a basic plan \(s_j\le K_j-1\), independently of the number of allowed pairs.
Every feasible restricted problem admits a basic optimum (Appendix~\ref{sec:aux-common}).
Storing the allowed pairs, their costs, the basis, the plan and the potentials takes \(O(K_j+|\cA_j|)\) words.
Each simplex pivot takes \(O(|\cA_j|)\) work with stored costs (Appendix~\ref{sec:proof-complexity}).

\paragraph{Accuracy of a cell solve.}
For each cell pair define the reduced cost
\begin{equation}
r_{CD}\coloneqq c(z_C,z_D)-\phi_C+\psi_D.
\label{eq:reduced}
\end{equation}
Only the pairs in \(\cA_j\) must satisfy \(r_{CD}\ge0\) in~\eqref{eq:restricted-lp}.
\notationlabel{cellgap}For any lower bound \(d_j\le V_j^\star\) put \(g_j\coloneqq P_j-d_j\).
To obtain \(d_j\), fix one potential and optimize the other over all cell constraints.
For fixed \(\psi\) this gives \(\bar\phi_C\coloneqq\min_D\{c(z_C,z_D)+\psi_D\}\) and \(d_j=D_j(\bar\phi,\psi)\).

Suppose the restricted primal and dual variables are feasible with gap at most \(\vartheta\) and \(r_{CD}\ge-\varepsilon\) on every omitted pair, with \(\varepsilon\ge0\).
Since the mass is one, lowering all \(\phi_C\) or raising all \(\psi_D\) by \(\varepsilon\) restores feasibility at a loss of \(\varepsilon\).
Optimizing over the changed potential gives, in either case,
\begin{equation}
0\le P_j-V_j^\star\le g_j\le\vartheta+\varepsilon.
\label{eq:restricted-gap}
\end{equation}
Thus even for an exact restricted solve we must account for the omitted pairs.

\subsection{Support extension}
\label{sec:support-extension}
We enlarge \(\cA_j\) at fixed partitions, assigning zero mass to the new pairs.
The current plan remains feasible and the restricted minimum cannot increase.
The solver keeps its tree basis on the graph augmented by the auxiliary root (Section~\ref{sec:one-scale}).
\notationlabel{pricing}In pricing we seek omitted pairs with \(r_{CD}<-\varepsilon_{\rm price}\) for a tolerance \(\varepsilon_{\rm price}\ge0\).

In \emph{local pricing}, for each positive pair \((C,D)\) we vary one endpoint at a time over the \(k+1\) nearest centres to that endpoint, or all centres if fewer.
Given the neighbour lists, a pass tests at most \(2(k+1)s_j\) pairs with repetitions, hence \(O(kK_j)\) for a basic plan and \(k\ge1\).
The following condition makes this local test sufficient for a bound on the complete problem.

\begin{proposition}[Local pricing under a geometric condition]
\label{prop:dual-localization}
Consider a local pricing pass with \(k\ge1\) and optimal primal and dual variables on the allowed pairs.
For each positive pair \((C,D_0)\), suppose the pass tests all omitted pairs \((C,D)\) with \(D\) among the \(\min\{k+1,K_j^Y\}\) nearest cells to \(D_0\).
Use the distance of this neighbour search in both ball conditions below.
Suppose that for each \(C\), the centres of all target cells \(D\) with \(r_{CD}\le0\) lie in a closed ball of radius \(R_{\rm price}\).
If every closed ball of radius \(2R_{\rm price}\) about a target centre contains at most \(k+1\) target cells, the pass tests every pair with \(r_{CD}<0\).
If none has \(r_{CD}<-\varepsilon_{\rm price}\), then \(P_j-V_j^\star\le g_j\le\varepsilon_{\rm price}\) for either transform in~\eqref{eq:restricted-gap}.
\end{proposition}
\begin{proof}
Each \(C\) sends mass to some \(D_0\), so \(r_{CD_0}=0\) by complementary slackness.
Every violating \(D\) is within \(2R_{\rm price}\) of \(D_0\) and hence in its list, even with ties.
Apply~\eqref{eq:restricted-gap} with \(\vartheta=0\) and \(\varepsilon=\varepsilon_{\rm price}\).
\end{proof}

Stalling or reaching a limit on the number of passes gives no such guarantee.
Even if local pricing misses a violating pair, the test on the atoms in Section~\ref{sec:overview-certificates} remains valid.

\subsection{Cell refinement and propagation of potentials}
\label{sec:main-coarse}
We use the plan at level \(j\) to select pairs at \(j+1\) and its potentials to bound the loss of accuracy.
The bounds hold at any finer level \(j'>j\), including \(J\) for certification.

\paragraph{Refinement of a plan.}
A feasible plan \(\gamma\) at level \(j'\) refines \(\widehat\pi_j\) if it preserves each block mass,
\begin{equation}
\sum_{C'\subseteq C,\,D'\subseteq D}\gamma(C',D')=\widehat\pi_j(C,D)\qquad(C\in\cP_j^X,\ D\in\cP_j^Y),
\label{eq:coarse-plan-preservation}
\end{equation}
where \(C',D'\) range over the finer cells.
At \(j'=j+1\) we inherit all child pairs of every positive block.
These pairs support a refinement, since within each block we can distribute its mass in proportion to the child masses on each side.
We also allow one pair per target child attaining equality in the propagated dual constraint below.

\begin{lemma}[Size of the inherited graph]
\label{lem:inherited-graph}
Let \(b_{j+1}\) be the largest number of children of any cell at level \(j\).
From a basic plan at level \(j\) we inherit at most \(b_{j+1}(K_{j+1}-b_{j+1})\) pairs.
Including the additional tight pairs gives at most \(b_{j+1}(K_{j+1}-b_{j+1})+K_{j+1}^Y\) pairs.
\end{lemma}
Given the positive blocks and child lists we can enumerate the inherited pairs in work linear in their number, hence in \(O(K_{j+1})\) work for bounded branching.

\paragraph{Propagation of potentials.}
Starting with \(\psi\) from the restricted solve, we apply two \(c\)-transforms,
\begin{equation}
\phi^0_{C'}\coloneqq\min_D\{c(z_{C'},z_D)+\psi_D\},\qquad
\psi^0_{D'}\coloneqq\max_{C'}\{\phi^0_{C'}-c(z_{C'},z_{D'})\}.
\label{eq:pyfamot-propagation}
\end{equation}
The second transform enforces the dual inequalities on \emph{all} finer pairs, even if \((\phi,\psi)\) violates some inequalities at level \(j\).
A maximizer supplies the additional tight pair for \(D'\).
To start from \(\phi\) we interchange source and target and use \((-\psi,-\phi)\).
For certification, if the targets are already singletons we may retain \(\psi\) after the first transform.
The cost of propagation depends on the search for the extrema, which can visit every pair even when the inherited graph is sparse (Section~\ref{sec:py-transform}).

\notationlabel{random}Let \(X,Y\) be source and target atoms drawn with probabilities \(a_i,b_k\), respectively, and \(X_j,Y_j\) their cell centres at level \(j\).
\notationlabel{finer}For \(j'>j\) put \begin{equation} E\coloneqq\|\rho(X_{j'},X_j)\|_{L^p}+\|\rho(Y_{j'},Y_j)\|_{L^p},\qquad Q_j\coloneqq\|\rho(X,X_j)\|_{L^p}+\|\rho(Y,Y_j)\|_{L^p}. \label{eq:Qj} \end{equation}
For certification \(j'=J\) and \(E=Q_j\).
\notationlabel{positive}Write \(t_+\coloneqq\max\{t,0\}\), componentwise for vectors and matrices.

\begin{theorem}[Cost and primal--dual gap after refinement]
\label{thm:certificate}
\notationlabel{refinedcost}Let \(c=\rho^p\), \(p\ge1\), and let \(P_{j'}^0\) be the cost of any refinement of \(\widehat\pi_j\) to level \(j'\).
Let \(d_j\) be the value of a feasible dual on all cell pairs with the potential retained in~\eqref{eq:pyfamot-propagation}.
If \(\Delta>0\) bounds source--target distances between centres at the two levels, including across levels, then
\begin{equation}
0\le g_{j\to j'}^0\coloneqq P_{j'}^0-D_{j'}(\phi^0,\psi^0)\le g_j+2L_c E,\qquad L_c\coloneqq p\Delta^{p-1}.
\label{eq:warm-cost-gap}
\end{equation}
In \(W_p\) units, for any \(d_j\le V_j^\star\) and \(g_j=P_j-d_j\),
\begin{equation}
(P_{j'}^0)^{1/p}-(V_{j'}^\star)^{1/p}\le P_j^{1/p}-(d_j)_+^{1/p}+2E\le g_j^{1/p}+2E.
\label{eq:refined-distance}
\end{equation}
\end{theorem}

Refinement increases the primal cost by at most \(L_c E\), and propagation decreases the dual value by at most the same amount (Appendix~\ref{sec:parent-screen-proof}).
At \(j'=j+1\) the restricted optimum on the inherited pairs costs at most as much as any such refinement, so it satisfies the same upper bounds.
They need not hold for the initial simplex basis, which can carry artificial flows (Section~\ref{sec:one-scale}).

\paragraph{A quadratic bound for squared Euclidean cost.}\label{sec:scale-transfer}
We obtain a quadratic bound when small reduced costs localize both endpoints of a pair.
\notationlabel{partners}For each source cell \(A\) choose a target cell receiving mass from \(A\), with centre \(y_A\), and for each target cell \(B\) a source sending mass to \(B\), with centre \(x_B\).
For the restricted potentials suppose \begin{equation} S_{AB}\coloneqq\|z_B-y_A\|^2+\|z_A-x_B\|^2\le\kappa(r_{AB}+\eta)\quad\textup{for all }A,B,\qquad r_{AB}\le\eta\quad\textup{on }\supp\widehat\pi_j, \label{eq:parent-slack-growth} \end{equation} with \(\kappa>0,\eta\ge0\).
The first inequality includes omitted pairs, whose reduced costs may be negative.
At an exact restricted optimum the reduced costs vanish on the support.

\begin{proposition}[Quadratic bound for the computed plan]
\label{prop:warm-start}
For squared Euclidean cost suppose~\eqref{eq:parent-slack-growth} holds and each finer centre is within \(h\) of its centre at level \(j\).
For either order of the transforms in~\eqref{eq:pyfamot-propagation} and every refinement to level \(j'\), \begin{equation} 0\le g_{j\to j'}^0\le B_j^{\rm quad}\coloneqq5\eta+(12\kappa+6)h^2. \label{eq:second-order-budget} \end{equation}
The bound also holds when we retain the potentials of singleton targets.
\end{proposition}

For \(j'=J\) take \(h\) to be the largest cell radius at level \(j\).
Bounded \(\kappa\) and \(\eta=O(h^2)\) give \(g_{j\to J}^0=O(h^2)\) for \emph{every} refinement to the atoms.
For \(j'=j+1\), suppose also that no reduced cost decreases by more than \(O(h^2)\) from propagation to pricing.
In each row the targets with nonpositive reduced cost then lie in a Euclidean ball of radius \(O(h)\).
Under~\eqref{eq:packing} at scale \(h>0\) for these finer targets, a fixed \(k\) suffices in Proposition~\ref{prop:dual-localization} at a restricted optimum.
Appendix~\ref{sec:parent-screen-proof} proves these statements, gives a test for~\eqref{eq:parent-slack-growth} and extends the estimates to other squared metrics.

\subsection{Certification and early stopping}
\label{sec:overview-certificates}
The bounds apply to every refinement to the atoms, so we use the north-west-corner rule~\cite[Section~8.5]{bradley1977applied} in Algorithm~\ref{alg:certify}.
Visiting positive blocks in a fixed order, we transfer between the first available atoms the least of their two residual masses and the remaining block mass.
We carry unused atom masses to subsequent blocks.

\begin{lemma}[Sparse refinement to the atoms]
\label{lem:lift}
For any feasible plan at level \(j\), the blockwise north-west-corner rule gives a refinement \(\widetilde\pi_j\in\Pi(\mu,\nu)\) with at most \(N+s_j-K_j\) positive entries.
In particular, a basic plan gives at most \(N-1=n+m-1\) positive entries.
Given the atom lists and positive blocks, the construction takes \(O(N+s_j)\) arithmetic operations and comparisons, with one additional cost evaluation per transfer to compute \(P\coloneqq\cost(\widetilde\pi_j)\).
\end{lemma}
Appendix~\ref{sec:aux-common} proves Lemmas~\ref{lem:inherited-graph} and~\ref{lem:lift}.

\paragraph{A certificate on the atoms.}
\notationlabel{atomgap}Given a lower bound \(L\le V^\star\), we compute the gap \(g_j^{\rm atom}\coloneqq P-L\) on the atoms.
For \(L>0\), the relative excess cost satisfies \(\epsilon_{\rm cost}\le\epsilon_{\rm plan}=(P-L)/L\).
\notationlabel{tau}Put \(\tau\coloneqq\epsilon_{\rm tol}/(1+\epsilon_{\rm tol})\) for requested accuracy \(\epsilon_{\rm tol}>0\).
For \(P>0\) we have
\[
L>0\quad\textup{and}\quad P-L\le\epsilon_{\rm tol}L
\qquad\Longleftrightarrow\qquad
P-L\le\tau P.
\]
If \(P=0\) the plan is optimal, and if \(V^\star=0\) we require \(P=0\).

\notationlabel{transformbound}To bound the gap before solving a finer problem, consider the lower bound \(L_{\rm tr}\) obtained by applying~\eqref{eq:pyfamot-propagation} directly to the atoms.
We retain the source potential of the restricted solve, or the target potential if the targets are singletons.
For the analysis we retain the same potential in the \(c\)-transform defining \(d_j\) on all cell pairs (Section~\ref{sec:cell-solves}).
\notationlabel{numerical}Let \(e_{\rm num}\) bound the increase in the gap due to numerical errors in the atom transforms, with \(e_{\rm num}=0\) in exact arithmetic.

\begin{theorem}[Accuracy on the atoms and early stopping]
\label{thm:atom-stop}
Under the assumptions of Theorem~\ref{thm:certificate} with \(j'=J\), suppose the solves return feasible basic plans and the numerical bounds and comparisons are valid.
For every refinement of the plan at level \(j\) to the atoms,
\begin{equation}
0\le \underbrace{P-V^\star}_{\textup{excess cost}}\le \underbrace{P-L_{\rm tr}}_{\textup{transform gap}}
\le \underbrace{g_j}_{\textup{gap at level }j}+\underbrace{2L_c Q_j}_{\textup{quantization}}\;+\quad\underbrace{e_{\rm num}}_{\mathclap{\textup{numerical error}}}.
\label{eq:atom-transform-gap}
\end{equation}
Under Proposition~\ref{prop:warm-start} or its extension in Appendix~\ref{sec:parent-screen-proof} we may also use \(B_j^{\rm quad}\) in place of \(g_j+2L_cQ_j\).

Consider Algorithm~\ref{alg:cascade} in plan mode (Section~\ref{sec:stopping}) with absolute tolerance \(\alpha\) as in~\eqref{eq:pyfamot-native-acceptance} and let \(\epsilon_{\rm tol}>0\) be the smallest requested upper bound on the relative excess cost.
Here \(P\) denotes the cost of the refinement chosen by Algorithm~\ref{alg:certify}.
Suppose no solver limit intervenes.
MuMOT stops by level \(j<J\) if, on reaching it, the predicted gap is at most \(\tau P_j\) and
\begin{equation}
g_j+2L_c Q_j+e_{\rm num}\le\tau P,
\label{eq:native-early-stop}
\end{equation}
with the same quadratic alternative.
If \(\alpha\) is at most \(\tau\) times the returned cost, the requested accuracy in cost holds even if the algorithm accepts the plan earlier.
\end{theorem}

The prediction schedules the check (Section~\ref{sec:schedule}).
The certificate uses only \(P,L\), without \(g_j\) or~\eqref{eq:parent-slack-growth}.
Under Proposition~\ref{prop:dual-localization}, if a pass finds no reduced cost below \(-\varepsilon_{\rm price}\), it suffices for~\eqref{eq:native-early-stop} that \(\varepsilon_{\rm price}+2L_c Q_j+e_{\rm num}\le\tau P\).
See Appendix~\ref{sec:early-proof} for the proof and sufficient radii.

\subsection{Work and storage at the requested accuracy}
\label{sec:complexity}
We now combine the counts for the individual moves through a level \(j_0\le j<J\) of Algorithm~\ref{alg:cascade} in plan mode.
We use the stateful network simplex of Section~\ref{sec:algorithms}, fix the initial pair limit, the number of neighbours and the maximum number of local passes per level, and use complete pricing only at singletons (Section~\ref{sec:one-scale}).
We include all checks for a bounded number of requested accuracies on one trajectory, with predictions taking \(O(N)\) work per level.

\notationlabel{worklevel}Suppose that the maximum number \(b_{j''}\) of children per cell is bounded uniformly over the retained levels \(j_0<j''\le j\) (Section~\ref{sec:cascade}), and that each range \(K\le K_{j''}<2K\), \(K\ge1\), contains a bounded number of levels between \(j_0\) and \(j\).
Both bounds are independent of sample sizes and requested accuracy.
For basic plans, Lemma~\ref{lem:inherited-graph} and the count for local pricing in Section~\ref{sec:support-extension} give \(O(K_{j''})\) allowed pairs per solve at level \(j''\).
Summing over solves and grouping levels by powers of two gives \(O(\sum_{j''=j_0}^j K_{j''})=O(K_j)\) pairs in all.
The accuracy bounds hold independently of these assumptions.

\notationlabel{solves}For solves performed through level \(j\), let \(M_{\le j}^{\mathrm{pairs}},M_{\le j}^{\mathrm{piv}}\) be the maximum numbers of allowed pairs and pivots per solve, including initialization and retries.
\notationlabel{visits}Let \(M_{\le j}^{\mathrm{nodes}}\) count all node visits in neighbour and \(c\)-transform searches through level \(j\), including visits on the atoms, repeated visits and visits to discarded nodes.

\begin{theorem}[Work and storage before the singleton level]
\label{thm:cascade-work}
With the preceding settings, suppose the solves through level \(j<J\) return feasible basic plans and the assumptions on branching and cell counts hold.
Assume \(c_{\mathrm{dist}}=O(1)\), the hierarchies take \(O(N\log^2(2N))\) work and \(O(N)\) words, and the depth-first ball searches of Section~\ref{sec:py-transform} make \(M_{\le j}^{\mathrm{nodes}}=O(N\log^2(2N))\) node visits.
Then the work and peak storage of Algorithm~\ref{alg:cascade} through level \(j\), including all checks on the atoms, are bounded by \begin{equation} O\!\left(N\log^2(2N)+K_j M_{\le j}^{\mathrm{piv}}\right)\qquad\textup{and}\qquad O(N), \label{eq:native-coarse-rate} \end{equation} respectively, even when the number of levels grows with \(N\).
If \(M_{\le j}^{\mathrm{piv}}=O(K_j)\), the work is \(O(N\log^2(2N)+K_j^2)\), hence near-linear for \(K_j=O(\sqrt N)\) and subquadratic for \(K_j=o(N)\).
\end{theorem}

The first term of~\eqref{eq:native-coarse-rate} includes all work apart from simplex pivots.
The second allows each pivot to scan all the pairs in its solve.
Lemma~\ref{lem:pivot-cycles} gives a linear pivot bound for feasible tree bases on graphs with edge-disjoint cycles.
Appendix~\ref{sec:proof-complexity} proves the theorem and treats arbitrary branching over a bounded number of levels and point-cloud searches in dimension \(D\).

If MuMOT stops by level \(j\),~\eqref{eq:native-coarse-rate} bounds the work of the entire run.
To relate \(K_j\) to the requested accuracy, suppose the centres have bounded diameter and satisfy the packing bound~\eqref{eq:packing} at scale \(h\) with exponent \(d\), so \(K_j=O(1+h^{-d})\).
Fix \(p,\Delta\) and a positive lower bound on \(V^\star\).

\begin{corollary}[Work to return a certified plan]
\label{cor:cascade-cells}
Under the assumptions of Theorem~\ref{thm:cascade-work} and the preceding packing and diameter bounds, suppose \(M_{\le j}^{\mathrm{piv}}=O(K_j)\), \(0<\epsilon_{\rm tol}\le1\) and \(\alpha\le\tau V^\star\).
Assume exact arithmetic, successful solves and no intervening solver limit.
At a retained level \(j<J\) suppose the radii are at most the packing scale \(h\), a sufficiently small fixed multiple of the scale in the table.
If MuMOT reaches \(j\), assume the following bounds there, uniformly in \(N,h,\epsilon_{\rm tol}\).
In the first row assume \(g_j\) and the predicted gap are \(O(L_c h)\).
In the second assume squared Euclidean cost, weighted means,~\eqref{eq:parent-slack-growth} with bounded \(\kappa\) and \(\eta=O(h^2)\), and predicted gap \(O(h^2)\).
Then MuMOT returns a certified plan by level \(j\) with \(O(N)\) words of storage and the following work bounds.
\[
\begin{array}{lccc}
\textup{Gap bound} & \textup{Scale} & \textup{Number of cells }K_j & \textup{Work to return a certified plan}\\[2pt]
O(L_c h) & \epsilon_{\rm tol} & O(\epsilon_{\rm tol}^{-d}) & O(N\log^2(2N)+\epsilon_{\rm tol}^{-2d})\\[2pt]
O(h^2) & \sqrt{\epsilon_{\rm tol}} & O(\epsilon_{\rm tol}^{-d/2}) & O(N\log^2(2N)+\epsilon_{\rm tol}^{-d}).
\end{array}
\]
\end{corollary}
Thus the quadratic estimate halves the exponent of \(1/\epsilon_{\rm tol}\) in the work bound.
At fixed requested accuracy both bounds give near-linear work and linear storage.
Packing alone controls neither the number of search nodes visited nor the number of simplex pivots.
In our numerical experiments we do see in most cases a significant jump in computational complexity as $\epsilon_{\rm tol}$ decreases, which is at least qualitatively consistent with the results above.

\section{The MuMOT cascade}
\label{sec:algorithms}

We describe how MuMOT updates the plan as the allowed pairs change and when it tests the plan on the atoms.
For the cell solves in Figure~\ref{fig:flow} we use a stateful network simplex solver based on Bonneel's adaptation of LEMON (Library for Efficient Modeling and Optimization in Networks) in the Python Optimal Transport (POT) library~\cite{dezso2011lemon,bonneel2011displacement,flamary2021pot}.
We use probability masses and the sign convention \(\phi-\psi\le c\) throughout.

\subsection{Outputs, accuracy and certificate schedule}
\label{sec:stopping}
\label{sec:schedule}

\notationlabel{bounds}Let \(P\coloneqq\cost(\widetilde\pi)\) for the feasible plan on the atoms and let \(L\le V^\star\le U\).
For \(L>0\) we distinguish the relative plan gap and the relative width of the bounds,
\begin{equation}
\epsilon_{\rm plan}=\frac{P-L}{L},\qquad \epsilon_{\rm bound}\coloneqq\frac{U-L}{L}.
\label{eq:relative-plan-gap}
\end{equation}
In exact arithmetic the bounds of Section~\ref{sec:atom-certificate} satisfy \begin{equation} L\le V^\star\le U_{\rm value}\le P. \label{eq:pyfamot-certificate} \end{equation}
\notationlabel{output}Put \(R\coloneqq P\) in plan mode (default) and \(R\coloneqq U_{\rm value}\) in scalar-bound mode.
We certify the requested accuracy if \begin{equation} R=0\qquad\textup{or}\qquad L>0\quad\textup{and}\quad R-L\le\epsilon_{\rm tol}L . \label{eq:output-relative-test} \end{equation}
When \(U_{\rm value}<P\), a certificate for the value need not certify the cost of the plan.
We check~\eqref{eq:output-relative-test} separately since the solver also allows an absolute tolerance \(\alpha\) and a numerical optimality test at singletons (Appendix~\ref{sec:benchmark-configurations}).
The flags \(\mathtt{achieved}\) and \(\mathtt{optimal}\) record acceptance and numerical optimality, respectively.
The reported \(\mathtt{gap}(R,L)=(R-L)/|L|\) for \(L\ne0\) gives a relative bound only when \(L>0\).
At \(L=0\) the solver reports zero if \(|R|\le10^{-300}\), and infinity otherwise.

\paragraph{Certification schedule.}
We always check at singletons.
For \(j<J\) we use the cell statistics and previous checks to predict \(g_j^{\rm atom}\).
For squared Euclidean cost and weighted means we use a multiple \(\beta>0\) of the sum of the within-cell variances,
\begin{equation}
\beta\bigl(\mathbb E\|X-X_j\|^2+\mathbb E\|Y-Y_j\|^2\bigr)=\beta\bigl(P_{\rm prod}-P_j\bigr),
\label{eq:variance}
\end{equation}
where \(P_{\rm prod}\) is the cost of the product refinement~\eqref{eq:pyfamot-product-upper}.
We use the smallest requested \(\epsilon_{\rm tol}\) in \(\tau=\epsilon_{\rm tol}/(1+\epsilon_{\rm tol})\).
With absolute tolerance \(\alpha\) as in~\eqref{eq:pyfamot-native-acceptance}, we schedule a full check if
\begin{equation}
\epsilon_{\rm tol}>0\qquad\textup{and}\qquad \textup{predicted gap}\le\max\{\tau P_j,\alpha\}.
\label{eq:check-due}
\end{equation}
The work estimates allow any nonnegative prediction computable in \(O(N)\) work.
Appendix~\ref{sec:benchmark-configurations} specifies the predictors used in the experiments.
If no full check is due but \(\epsilon_{\rm tol}>0\) and \(P_j\le\alpha\), we try \(L=0\), accepting only if \(R\le\alpha\).
In one run to the highest requested accuracy we identify the first saved output satisfying~\eqref{eq:output-relative-test} for each \(\epsilon_{\rm tol}\).
We time extra checks separately and preserve the state and schedule of the solve.

\subsection{Coarse-to-fine iteration}
\label{sec:cascade}

For \textbf{initialization} we construct the two hierarchies of nested partitions unless they are supplied (Remark~\ref{rmk:kmeans}).
We align the hierarchies, holding each at singletons once reached, and number the retained levels consecutively.
\notationlabel{initial}We choose the finest level \(j_0\) with at most \(B_{\rm init}\) pairs, where \(B_{\rm init}\ge1\) (\(2^{16}\) by default).
The initial cell solve uses all pairs, so support extension starts only at finer levels.

The state \(\mathcal S_j\) comprises the allowed pairs \(\cA_j\), their costs, a feasible plan \(\widehat\pi_j\), the simplex basis \(\mathcal T_j\) including zero-flow basic pairs, and the potentials \((\phi,\psi)\).
\textsc{Cell solve} applies network simplex to~\eqref{eq:restricted-lp} from the supplied basis and returns the updated state.
An empty basis specifies a cold start.
The first solve at \(j=J\) initializes \(\pi_{\rm best}\gets\widehat\pi_J\), \(L_{\rm best}\gets-\infty\) and \(\mathtt{optimal}\gets\mathtt{false}\).
The state \(\mathcal S_J\) retains all three across solves.
\begin{algorithm}[!htbp]
\caption{MuMOT with support extension, cell refinement, propagation of potentials and certification}
\label{alg:cascade}
\begin{algorithmic}[1]
\Require \(\mu,\nu,c\), a partition rule or nested partitions, initial pair limit \(B_{\rm init}\), requested accuracy \(\epsilon_{\rm tol}\ge0\), output mode and solver limits (Appendix~\ref{sec:benchmark-configurations}).
\Ensure On successful solves, \(P,L,U_{\rm value},\mathtt{gap},\mathtt{achieved},\mathtt{optimal}\) and, in plan mode, \(\widetilde\pi\).
\Statex Report an error if a restricted solve fails (Appendix~\ref{sec:benchmark-configurations}).
\State Construct the two hierarchies unless supplied and align their levels \((\cP_j^X,\cP_j^Y)_{j=0}^J\) \Comment{Initialization}
\State \(j_0\gets\max\{j:K_j^XK_j^Y\le B_{\rm init}\}\), \(\quad\cA_{j_0}\gets\cP_{j_0}^X\times\cP_{j_0}^Y\)
\State \(\mathcal S_{j_0}\gets\) \textsc{Cell solve}\((j_0,\cA_{j_0},\varnothing)\), \(\quad\mathtt{optimal}\gets\mathtt{false}\) \Comment{\eqref{eq:restricted-lp} on all pairs}
\For{\(j=j_0,\ldots,J\)}
  \If{\(j>j_0\)}
    \State \(\mathcal S_j\gets\) \textsc{Cell refinement}\((\mathcal S_{j-1})\) \Comment{Algorithm~\ref{alg:solve-scale}}
    \State \(\mathcal S_j\gets\) \textsc{Support extension}\((\mathcal S_j,\epsilon_{\rm tol},u_{\max},v_{\max},\ell)\) \Comment{Algorithm~\ref{alg:refine}}
  \EndIf
  \State \(P_j\gets\cost_j(\widehat\pi_j)\), \(\quad\mathtt{full}\gets[j=J]\) \textbf{or} \eqref{eq:check-due} holds for the chosen predictor
  \LineIf{\(\neg\mathtt{full}\) and \((\epsilon_{\rm tol}=0\) or \(P_j>\alpha)\)}{\textbf{continue}}
  \State \(\mathtt{cert}\gets\) \textsc{Certification}\((\mathcal S_j,\epsilon_{\rm tol},\mathtt{mode},\mathtt{full})\) \Comment{Algorithm~\ref{alg:certify}}
  \LineIf{\(\mathtt{cert}=\varnothing\)}{\textbf{continue}}
  \State \((\widetilde\pi,P,L,U_{\rm value},R)\gets\mathtt{cert}\)
  \LineIf{\(j_0=J\)}{\(\mathtt{optimal}\gets[P-\max\{L,0\}\le\delta(n+m,P)]\) \Comment{\eqref{eq:pyfamot-roundoff}}}
  \State \(\mathtt{achieved}\gets[R-L\le\max\{\epsilon_{\rm tol}L,\alpha\}]\) \textbf{or} \(\mathtt{optimal}\) \Comment{\eqref{eq:pyfamot-native-acceptance}}
  \LineIf{\(\mathtt{achieved}\) or \(j=J\)}{\textbf{break}}
\EndFor
\State \Return \(P,L,U_{\rm value},\mathtt{gap}(R,L),\mathtt{achieved},\mathtt{optimal}\) and \(\widetilde\pi\) if requested
\Statex \emph{Check the requested accuracy separately by~\eqref{eq:output-relative-test}.}
\end{algorithmic}
\end{algorithm}

\subsection{Cell refinement and support extension}
\label{sec:one-scale}

\paragraph{Cell solve.}
We solve~\eqref{eq:restricted-lp} by network simplex, exchanging two arcs of the tree basis at each pivot~\citep{dantzig1951transport,ahuja1993networkflows}.
When we have bounds on the omitted violations in each row, we can sharpen the uniform correction used in~\eqref{eq:restricted-gap}.
For arbitrary potentials,
\begin{equation}
\xi_C\ge\max_D(-r_{CD})_+\quad\Longrightarrow\quad d_j\coloneqq D_j(\phi-\xi,\psi)=D_j(\phi,\psi)-\sum_C\mu(C)\xi_C\le V_j^\star,
\label{eq:gap}
\end{equation}
since subtracting \(\xi_C\) from \(\phi_C\) enforces all inequalities in row \(C\).

\paragraph{Cell refinement.}
The inherited pairs support a feasible refinement with the gap bounds of Theorem~\ref{thm:certificate} and, under~\eqref{eq:parent-slack-growth}, Proposition~\ref{prop:warm-start}.
To construct the finer-level basis, the solver selects a spanning forest from the allowed pairs, favouring small absolute reduced costs under the propagated potentials.
This forest need not support a feasible plan.
We join the first vertex of each tree in the solver's ordering to an auxiliary root by an artificial arc and compute the flows by conservation from the leaves towards the root.
If a transport arc would carry negative flow, or if it points away from the root and would carry zero flow, we remove it from the basis, keeping the pair allowed.
We then join the detached subtree directly to the root by an artificial arc carrying the imbalance between supply and demand in that subtree.
The initial basis can carry artificial flows, so the gap bound applies to the feasible refinement and need not hold for this basis.
The artificial flows must vanish up to numerical tolerance before the solver returns a coupling.

\begin{algorithm}[!htbp]
\caption{Cell refinement and propagation of potentials from level \(j\) to level \(j+1\)}
\label{alg:solve-scale}
\begin{algorithmic}[1]
\Require \(\mathcal S_j\), children of the cells in \(\cP_j^X,\cP_j^Y\), their masses and centres.
\Ensure \(\mathcal S_{j+1}\) after the first cell solve on the finer partition.
\State \(\cA_{j+1}\gets\bigcup_{(C,D)\in\supp\widehat\pi_j}\bigl(\mathrm{ch}(C)\times\mathrm{ch}(D)\bigr)\) \Comment{Lemma~\ref{lem:inherited-graph}}
\State \(\phi^0_{C'}\gets\min_{D\in\cP_j^Y}\{c(z_{C'},z_D)+\psi_D\}\) for \(C'\in\cP_{j+1}^X\) \Comment{\eqref{eq:pyfamot-propagation}} \ForAll{\(D'\in\cP_{j+1}^Y\)}
  \State Choose \(C'\in\operatorname*{arg\,max}_{A\in\cP_{j+1}^X}\{\phi^0_A-c(z_A,z_{D'})\}\)
  \State \(\psi^0_{D'}\gets\phi^0_{C'}-c(z_{C'},z_{D'})\), \(\quad\cA_{j+1}\gets\cA_{j+1}\cup\{(C',D')\}\) \Comment{Tight pair}
\EndFor
\State \(\mathcal T\gets\) spanning forest of \(\cA_{j+1}\) favouring small \(\lvert r_{C'D'}\rvert\) for \((\phi^0,\psi^0)\) \Comment{\eqref{eq:reduced}}
\State Join each tree of \(\mathcal T\) to the auxiliary root by an artificial arc
\State Compute flows from the leaves upwards, repairing \(\mathcal T\) as above
\State \Return \textsc{Cell solve}\((j+1,\cA_{j+1},\mathcal T)\) \Comment{\eqref{eq:restricted-lp}}
\end{algorithmic}
\end{algorithm}

\paragraph{Support extension.}
New pairs enter with zero mass, preserving the plan and the augmented tree basis~\citep[Section~6.2]{ferris2007linear}.
If a pair joins two components of the transport graph, a spanning forest of the old graph alone no longer spans the new component.
At a pivot we augment along the unique cycle closed by the entering arc.
The smallest backward flow, possibly zero, gives the step and a minimizing arc leaves the basis.

For the pricing test \(r_{CD}<-\varepsilon_{\rm price}\) we set \(\varepsilon_{\rm price}\coloneqq10^{-12}\max\{c_{\max}^{\rm LP},10^{-300}\}\), where \(c_{\max}^{\rm LP}\) is the largest unscaled cost among the allowed pairs.

\emph{Local pricing.}
In each of the source and target partitions we find the \(k+1\) nearest centres to each centre, or all if fewer (default \(k=8\)).
For the metric construction we use \(\rho\) and the ball search of Section~\ref{sec:py-transform}.
For point clouds in low dimensions we build a \(k\)-d tree per partition and use Euclidean distance in the stored coordinates.
For distinct centres the query itself is first.
For each positive block \(C\times D\) we vary one endpoint at a time over its list and evaluate~\eqref{eq:reduced} with the transport cost.
We reuse the lists across solves.
On image grids we vary both endpoints (Appendix~\ref{sec:benchmark-configurations}), giving at most \(q^2s_j\) pairs for neighbourhoods of size at most \(q\).
In either case \(\mathcal N_j\) denotes the pairs tested for \(\widehat\pi_j\).

\FloatBarrier

At \(j_0<j<J\), Algorithm~\ref{alg:refine} uses only local pricing by default.
If the pass finds violating pairs we add them and solve again.
Otherwise we proceed to the decision~\eqref{eq:check-due} in Algorithm~\ref{alg:cascade}.
The guarantee of Proposition~\ref{prop:dual-localization} concerns a completed pass, and can fail if we suspend pricing on reaching the local pass limit or detecting a stall.

\paragraph{A fixed number of neighbours.}
Suppose the search uses \(\rho\).
For either partition \(\cP_j^Z\), \(Z\in\{X,Y\}\), the packing bound at scale \(h>0\) with constants \(C_{\mathrm{pack}},d>0\) is \begin{equation} \#\{C\in\cP_j^Z:\rho(z_C,z)\le th\}\le C_{\mathrm{pack}}(1+t)^d,\qquad z\in\mathsf X,\quad t\ge1. \label{eq:packing} \end{equation}
We count cells with coincident centres separately (Appendix~\ref{sec:quantization-details}).
For \(Z=Y\), taking \(t=\max\{1,2R_{\rm price}/h\}\) in~\eqref{eq:packing} shows that \(k+1\ge C_{\mathrm{pack}}(1+t)^d\) suffices in Proposition~\ref{prop:dual-localization}.
Thus if \(R_{\rm price}=O(h)\), a fixed \(k\) suffices and a pass tests \(O(K_j)\) pairs, although \(k=8\) may be too small.
Under the assumptions at the end of Section~\ref{sec:main-coarse}, we can check the condition on the decrease of the reduced costs from the potentials alone in \(O(K_j)\) work (\hyperref[par:price-radius]{Appendix~\ref*{sec:parent-screen-proof}}).

\paragraph{Complete pricing at singletons.}
At \(j=J\), once local pricing ends, the \(c\)-transform \begin{equation} \bar\phi_C=\min_D\{c(z_C,z_D)+\psi_D\},\qquad \min_D r_{CD}=\bar\phi_C-\phi_C \label{eq:pyfamot-complete-pricing} \end{equation} gives both the minimum reduced cost in each row and feasible potentials \((\bar\phi,\psi)\) on all atom pairs.
For support extension we test the set \(\mathcal D_\ell(C)\) of \(\ell\) targets with smallest reduced costs in row \(C\), breaking ties arbitrarily.
By default \(\ell=\min\{4,K_j^Y\}\) for squared Euclidean cost and PyMuMOT uses \(\ell=1\) for other costs.
We retain the cheapest plan and the largest lower bound \(\underline D(\bar\phi,\psi)\), possibly from different solves.
Here \(\underline D\) is the lower bound~\eqref{eq:pyfamot-atom-lower} less the rounding allowance of Appendix~\ref{sec:benchmark-configurations}.

Each complete pass in Algorithm~\ref{alg:refine} increments \(v\) and resets the local pass count \(u\).
By default \(u_{\max}=100\), with \(v_{\max}=0\) before \(J\) and \(+\infty\) at \(J\).
Appendix~\ref{sec:benchmark-configurations} covers stalls and restarts.
\begin{algorithm}[!htb]
\caption{Support extension at level \(j\) by pricing and repeated cell solves}
\label{alg:refine}
\begin{algorithmic}[1]
\Require \(\mathcal S_j\) after the first cell solve, \(\epsilon_{\rm tol}\), local pass limit \(u_{\max}\), complete pass limit \(v_{\max}\), row limit \(\ell\).
\Ensure Updated \(\mathcal S_j\), including \(\pi_{\rm best},L_{\rm best},\mathtt{optimal}\) at \(j=J\).
\State \(u\gets0\), \(v\gets0\), \(\mathtt{restarted}\gets\mathtt{false}\)
\Loop
  \State \(\mathcal B\gets\varnothing\)
  \If{\(u<u_{\max}\) and local pricing has not stalled}
    \State \(\mathcal B\gets\{(C,D)\in\mathcal N_j\setminus\cA_j:r_{CD}<-\varepsilon_{\rm price}\}\) \Comment{Local pricing, \eqref{eq:reduced}, Proposition~\ref{prop:dual-localization}}
  \EndIf
  \If{\(\mathcal B\ne\varnothing\)}
    \State \(u\gets u+1\)
  \Else
    \LineIf{\(v=v_{\max}\)}{\textbf{break}}
    \State \(v\gets v+1\), \(\quad u\gets0\) \Comment{Complete pricing}
    \State \(\bar\phi_C\gets\min_D\{c(z_C,z_D)+\psi_D\}\) and record \(\mathcal D_\ell(C)\) for each \(C\) \Comment{\eqref{eq:pyfamot-complete-pricing}}
    \State \(\mathcal B\gets\{(C,D)\notin\cA_j:D\in\mathcal D_\ell(C),\ r_{CD}<-\varepsilon_{\rm price}\}\)
    \If{\(j=J\)}
      \State \(P\gets\cost(\pi_{\rm best})\), \(\quad L_{\rm best}\gets\max\{L_{\rm best},\underline D(\bar\phi,\psi)\}\) \Comment{\eqref{eq:pyfamot-atom-lower}}
      \State \(\mathtt{optimal}\gets[P-\max\{L_{\rm best},0\}\le\delta(n+m,P)]\) \Comment{\eqref{eq:pyfamot-roundoff}}
      \LineIf{\(\mathtt{optimal}\) or \eqref{eq:pyfamot-native-acceptance} holds for \(R=P,L=L_{\rm best}\)}{\textbf{break}}
    \EndIf
    \If{complete pricing has stalled or \((j=J\) and \(\mathcal B=\varnothing)\)}
      \LineIf{\(\mathtt{restarted}\) or the last solve started cold}{\textbf{break}}
      \State \(\mathcal T_j\gets\varnothing\), \(\quad\mathtt{restarted}\gets\mathtt{true}\) \Comment{Reset the complete stall count}
    \ElsIf{\(\mathcal B=\varnothing\)}
      \State \textbf{break}
    \EndIf
  \EndIf
  \State \(\cA_j\gets\cA_j\cup\mathcal B\), \(\quad\widehat\pi_j(C,D)\gets0\) for \((C,D)\in\mathcal B\) \Comment{Support extension}
  \State \(\mathcal S_j\gets\) \textsc{Cell solve}\((j,\cA_j,\mathcal T_j)\) \Comment{\eqref{eq:restricted-lp}}
  \LineIf{\(j=J\) and \(\cost(\widehat\pi_J)<\cost(\pi_{\rm best})\)}{\(\pi_{\rm best}\gets\widehat\pi_J\)}
\EndLoop
\State \Return \(\mathcal S_j\)
\end{algorithmic}
\end{algorithm}

\subsection{Computing the \texorpdfstring{\(c\)}{c}-transforms}
\label{sec:py-transform}

Cell refinement, complete pricing and certification (Algorithms~\ref{alg:solve-scale}--\ref{alg:certify}) share a \(c\)-transform.
Given sites \(y_1,\ldots,y_s\) with potentials \(f_i\), we compute \[ F_f(x)\coloneqq\min_{1\le i\le s}\{c(x,y_i)-f_i\} \] and a minimizing index.
Thus \(\bar\phi_C=F_{-\psi}(z_C)\) in~\eqref{eq:pyfamot-complete-pricing}, and the reverse transform in \eqref{eq:pyfamot-propagation} gives \(\psi^0=-F_{\phi^0}\) with the source children as sites.
We take \(\ell=1\) outside complete pricing.
Even for squared Euclidean cost the nearest site need not minimize \(c(x,y_i)-f_i\).

\FloatBarrier

\paragraph{Search in a metric space.}
For Theorem~\ref{thm:cascade-work} we use a binary tree of balls.
For a node \(I\) choose \(z_I\in\{y_i:i\in I\}\) and set \(r_I\coloneqq\max_{i\in I}\rho(z_I,y_i)\).
Split \(I\) at the median distance to \(z_I\), breaking ties by index, down to leaves of bounded size.
The triangle inequality gives \begin{equation} \min_{i\in I}\{c(x,y_i)-f_i\}\ge\bigl(\rho(x,z_I)-r_I\bigr)_+^p-\max_{i\in I}f_i . \label{eq:metric-transform-ball} \end{equation}
At each check we reuse the trees on the atoms and update the potential maxima from the leaves up.

\paragraph{Tree search with potential bounds.}
For \(\ell_1,\ell_2,\ell_\infty\) distances the compiled tree splits the sites in \(I\) at the median along a longest side of their bounding box \(B_I\).
We use \begin{equation} \min_{i\in I}\{c(x,y_i)-f_i\}\ge \rho(x,B_I)^p-\max_{i\in I}f_i . \label{eq:py-transform-box} \end{equation}
In low dimensions we sharpen~\eqref{eq:py-transform-box} by affine bounds (Appendix~\ref{sec:proof-complexity}).

In both trees we visit the child with smaller lower bound first and evaluate costs at the leaves.
Once we have \(\ell\) candidates we discard nodes whose lower bound is at least the \(\ell\)-th smallest value found.
Taking \(f=0\) gives the \(\ell\) nearest neighbours.

\paragraph{Nearest neighbours and potential groups.}
We group sites by potential and search each group \(I\) with SciPy.
For squared Euclidean cost one extra coordinate reduces the search to a Euclidean nearest-neighbour query.
For other norm powers we visit neighbours in order of distance, using \(f_I^*\coloneqq\max_{i\in I}f_i\) to exclude more distant sites.
We take the minimum over groups (Appendix~\ref{par:mumot-searches}).

In exact arithmetic the searches return the minima and indices up to ties.
For fixed \(\ell\) the compiled tree uses \(O(Ds+n\ell)\) words including output and, once built, \(O((D+c_{\mathrm{dist}})V)\) work for \(n\) queries with \(V\) node visits.
Appendix~\ref{sec:proof-complexity} proves correctness and shows that \(V\) can be of order \(ns\).

\subsection{Certification on the original atoms}
\label{sec:atom-certificate}

\paragraph{Feasible plans give upper bounds.}
We compute \(P\) by the north-west-corner rule of Lemma~\ref{lem:lift}.
The \emph{product refinement} assigns mass
\begin{equation}
\gamma^{\rm prod}_{ik}\coloneqq\widehat\pi_j(C,D)\frac{a_i b_k}{\mu(C)\nu(D)}\qquad(x_i\in C,\ y_k\in D).
\label{eq:product-lift-definition}
\end{equation}
On Cartesian grids this is the block approximation of~\citet[Definition~2.9]{carlier2017convergence}.
For squared Euclidean cost we need only the weighted cell means \(\bar x_C,\bar y_D\) and the mean squared distances \(s_C^2,t_D^2\) to them.
Conditional independence within each block gives \begin{equation} P_{\rm prod}\coloneqq\cost(\gamma^{\rm prod})=\sum_{C,D}\widehat\pi_j(C,D) \bigl(\lVert\bar x_C-\bar y_D\rVert^2+s_C^2+t_D^2\bigr). \label{eq:pyfamot-product-upper} \end{equation}
With weighted means this gives \(P_{\rm prod}=P_j+\mathbb E\|X-X_j\|^2+\mathbb E\|Y-Y_j\|^2\), as used in~\eqref{eq:variance}.
Product refinement through the children gives the same plan on the atoms since the child masses cancel.
The intermediate plan uses only inherited pairs.
For weighted-mean child centres, product refinement adds the same \(\mathbb E\|X-X_{j+1}\|^2+\mathbb E\|Y-Y_{j+1}\|^2\) to every cost at level \(j+1\).
Thus an exact solve on the inherited pairs cannot increase the product cost on the atoms.
\notationlabel{upper}We set \(U_{\rm value}\coloneqq\min\{P,P_{\rm prod}\}\) for squared Euclidean cost and \(U_{\rm value}\coloneqq P\) otherwise.

\paragraph{Feasible potentials give a lower bound.}
For any \(\psi\) set \(\phi_i\coloneqq\min_k\{c_{ik}+\psi_k\}\).
Then \begin{equation} L\coloneqq\sum_i a_i\phi_i-\sum_k b_k\psi_k\le V^\star. \label{eq:pyfamot-atom-lower} \end{equation}
A further transform \(\psi_k\gets\max_i\{\phi_i-c_{ik}\}\) can only increase \(L\).
Algorithm~\ref{alg:certify} uses local copies of the potentials and leaves \(\mathcal S_j\) unchanged.
We give the default algorithm without user-supplied regularity bounds, discarding \(\widetilde\pi\) after computing \(P\) in scalar-bound mode.

\begin{algorithm}[H]
\caption{Certification on the original atoms from the plan and potentials at level \(j\)}
\label{alg:certify}
\begin{algorithmic}[1]
\Require \(\mathcal S_j\), \(\epsilon_{\rm tol}\), output mode, \(\mathtt{full}\) from Algorithm~\ref{alg:cascade}.
\Ensure \(\mathtt{cert}(L)\coloneqq(\widetilde\pi,P,L,U_{\rm value},R)\) or \(\varnothing\) after an unsuccessful trial with \(\mathtt{full}=\mathtt{false}\).
\If{\(j=J\)}
  \State \(\widetilde\pi\gets\pi_{\rm best}\)
\Else
  \State \(\widetilde\pi\gets\) \textsc{North-west-corner refinement}\((\widehat\pi_j)\) \Comment{\eqref{eq:coarse-plan-preservation}, Lemma~\ref{lem:lift}}
\EndIf
\State \(P\gets\cost(\widetilde\pi)\), \(\quad U_{\rm value}\gets P\)
\LineIf{\(j<J\) and \(c(x,y)=\|x-y\|^2\)}{\(U_{\rm value}\gets\min\{P,P_{\rm prod}\}\) \Comment{\eqref{eq:pyfamot-product-upper}}}
\State \(R\gets P\) in plan mode, \(R\gets U_{\rm value}\) in scalar-bound mode \Comment{Section~\ref{sec:stopping}}
\LineIf{\(j<J\), \(\epsilon_{\rm tol}>0\) and \(R\le\alpha\)}{\Return \(\mathtt{cert}(0)\) \Comment{\eqref{eq:pyfamot-native-acceptance}}}
\LineIf{\(\neg\mathtt{full}\)}{\Return \(\varnothing\)}
\If{the box construction below applies}
  \State \(L\gets\underline D(\phi_{\rm box},\psi_{\rm box})\) from~\eqref{eq:box-atom-potentials}
  \LineIf{\eqref{eq:pyfamot-native-acceptance} holds}{\Return \(\mathtt{cert}(L)\)}
\EndIf
\LineIf{\(j=J\) and the last solve had complete pricing}{\Return \(\mathtt{cert}(L_{\rm best})\)}
\If{\(K_j^Y<m\)}
  \State \(\psi_k\gets\max_{C\in\cP_j^X}\{\phi_C-c(z_C,y_k)\}\) for every \(k\)
\Else
  \State \(\psi_k\gets\psi_{D_j^Y(y_k)}\) for every \(k\) \Comment{Target singletons}
\EndIf
\State \(\phi_i\gets\min_k\{c_{ik}+\psi_k\}\) for every \(i\), \(\quad L\gets\underline D(\phi,\psi)\) \Comment{\eqref{eq:pyfamot-atom-lower}}
\If{\(j=J\)}
  \State \(L\gets\max\{L,L_{\rm best}\}\)
\ElsIf{\eqref{eq:pyfamot-native-acceptance} fails}
  \State \(\psi_k\gets\max_i\{\phi_i-c_{ik}\}\) for every \(k\), \(\quad L\gets\max\{L,\underline D(\phi,\psi)\}\)
\EndIf
\State \Return \(\mathtt{cert}(L)\)
\end{algorithmic}
\end{algorithm}

\paragraph{An optional certificate from boxes in three dimensions.}
For squared Euclidean cost in \(\R^3\), \(j<J\) and \(\epsilon_{\rm tol}>0\), the stateful point-cloud solver can try a cheaper bound before transforming on all atoms.
This requires the compiled search, \(K_{j+1}^X\le n/16\) source cells and \(K_{j+1}^Y\le m/16\) target cells.
Enclose the atoms of each such cell in a box aligned with its principal directions.
Transform the current source potentials to the target corners \(w\), then back to the source corners \(v\), obtaining potentials \(f,g\) with \(f(v)-g(w)\le\|v-w\|^2\).
For atoms \(x,y\) in these boxes, take independent corners \(V,W\) with trilinear weights, so \(\mathbb E V=x\), \(\mathbb E W=y\).
Define \begin{equation} \phi_{\rm box}(x)\coloneqq\|x\|^2+\mathbb E[f(V)-\|V\|^2],\qquad \psi_{\rm box}(y)\coloneqq\mathbb E[g(W)+\|W\|^2]-\|y\|^2 . \label{eq:box-atom-potentials} \end{equation}
Taking expectations of the corner inequalities and using \(\mathbb E\langle V,W\rangle=\langle x,y\rangle\) gives \(\phi_{\rm box}(x)-\psi_{\rm box}(y)\le\|x-y\|^2\).
This proves feasibility in exact arithmetic.
If the resulting bound fails the stopping test, we continue with the transforms on the atoms.

\FloatBarrier

\section{Plan accuracy and statistical stopping}
\label{sec:plan}

For uniform measures on two unit circles centred at the origin in orthogonal planes in \(\R^4\), all squared distances equal two.
Every coupling is optimal.
We control the plan by assuming growth of the dual slack away from the graph of the optimal map.

\subsection{From the computed gap to plan error}
\notationlabel{population}Let \(\mu^*,\nu^*\) have compact supports \(M_1,M_2\), an optimal map \(T:M_1\to M_2\) and optimal potentials \(\phi^*,\psi^*\) that are mutual \(c\)-transforms on these supports~\cite[Chapter~5]{villani2009optimal}.
\notationlabel{optplan}For \(c=\rho^p\) write \(\pi^*\coloneqq(\mathrm{id},T)_\#\mu^*\).
We assume the dual slack satisfies \begin{equation} r^*(x,y)\coloneqq c(x,y)-\phi^*(x)+\psi^*(y)\ge\lambda\rho(y,T(x))^q,\qquad r^*(x,T(x))=0 \label{eq:qg} \end{equation} on \(M_1\times M_2\), with \(\lambda>0,q\ge1\).
Every optimum is then supported on the graph of \(T\).

\begin{theorem}[Plan error from a cost certificate]
\label{thm:plan}
Under~\eqref{eq:qg}, let \(\pi\) be a plan of cost \(P\) between \(\mu,\nu\) supported on \(M_1,M_2\), respectively, and \(L\le V^\star\) a lower bound for these marginals.
For \(L_c\) as in Theorem~\ref{thm:certificate}, with \(\Delta\) bounding \(\rho\) on \(M_1\times M_2\), \begin{equation} \lambda\int\rho(y,T(x))^q\,d\pi\le P-L+2L_c\bigl[W_1(\mu,\mu^*)+W_1(\nu,\nu^*)\bigr]. \label{eq:plan-bound} \end{equation}
\end{theorem}

We displace both coordinates of the reference plan by optimal marginal couplings and compare the two slack integrals.
Lemma~\ref{lem:change-marginals} in Appendix~\ref{sec:statistical-plan-proof} also gives the statistical lower bound.

For the reference marginals themselves and \(q=2\), the root-mean-square distance from \(y\) to \(T(x)\) under \(\pi\) is at most \(\sqrt{(P-L)/\lambda}\).
For a refinement we can use the bounds in Section~\ref{sec:main-coarse} or the gap \(g_j^{\rm atom}\) measured by Algorithm~\ref{alg:certify}.

\subsection{A stopping rule for empirical measures}
\label{sec:statistical-plan-scale}
We use the computed gap and the marginal sampling errors to choose a stopping level.
For squared Euclidean cost on \(M_1\times M_2\subset\R^D\times\R^D\), assume \begin{equation} \lambda\|y-T(x)\|^2\le r^*(x,y)\le C_r\|y-T(x)\|^2,\qquad 0<\lambda\le C_r<\infty . \label{eq:two-sided-reference-slack} \end{equation}
By equality on the graph, adding the lower bounds at \((x,T(x'))\) and \((x',T(x))\) gives \(2\langle x-x',T(x)-T(x')\rangle\ge2\lambda\|T(x)-T(x')\|^2\), so Cauchy--Schwarz gives \(\|T(x)-T(x')\|\le\|x-x'\|/\lambda\).

For example, let \(T=\nabla F\) for \(F\in C^2(\R^D)\) with \(I_D/C_r\le\nabla^2 F\le I_D/\lambda\) and \(\nu^*=T_\#\mu^*\).
The potentials \(\|x\|^2-2F(x)\) and \(2F^*(y)-\|y\|^2\), with \(F^*\) the convex conjugate, have slack \[ 2\sup_u\{\langle u,y-T(x)\rangle-[F(x+u)-F(x)-\langle u,T(x)\rangle]\}. \]
Bounding the bracket between \(\|u\|^2/(2C_r)\) and \(\|u\|^2/(2\lambda)\) proves~\eqref{eq:two-sided-reference-slack} and optimality by equality on the graph.
Since \(\nabla F^*=T^{-1}\) and \(\nabla^2 F^*(T(x))=(\nabla^2 F(x))^{-1}\), the same argument gives \(r^*(x,y)\ge\|x-T^{-1}(y)\|^2/C_r\).
This also illustrates the condition in Proposition~\ref{prop:warm-start}.
If an exact restricted solve has \(|r_{AB}-r^*(z_A,z_B)|\le\omega\) on all cell pairs, then~\eqref{eq:parent-slack-growth} holds with \(\eta=2\omega,\ \kappa=2(C_r+1/\lambda)\).
Indeed \(\|z_B-y_A\|^2\le2(r_{AB}+2\omega)/\lambda\) by the triangle inequality through \(T(z_A)\) and tightness on the chosen pair, and the inverse gives the other term.

\notationlabel{empirical}Let \(\mu_n,\nu_m\) be the empirical measures of independent samples of sizes \(n,m\) from \(\mu^*,\nu^*\).
\notationlabel{joint}Write \(\mathsf W_2\) for Wasserstein distance between joint laws with Euclidean distance on the product.
Put \begin{equation} s_{n,m}^2\coloneqq W_2(\mu_n,\mu^*)^2+W_2(\nu_m,\nu^*)^2,\qquad \sigma_{n,m}^2\coloneqq\mathbb E s_{n,m}^2. \label{eq:statistical-marginal-floor} \end{equation}

\begin{theorem}[Statistical stopping]
\label{thm:statistical-plan-scale}
Under~\eqref{eq:two-sided-reference-slack}, let \(\widetilde\pi_j\) refine any feasible plan \(\widehat\pi_j\) at level \(j\) to the empirical atoms, with \(g_j^{\rm atom}=P-L\) for its cost \(P\) and a lower bound \(L\) on the empirical optimum.
\notationlabel{statconstant}For \(C\) depending only on \(\lambda,C_r\), simultaneously over all partitions and levels, \begin{equation} s_{n,m}^2\le\mathsf W_2(\widetilde\pi_j,\pi^*)^2\le C(s_{n,m}^2+g_j^{\rm atom}). \label{eq:statistical-plan-sandwich} \end{equation}
The same upper bound holds for \(\int\|y-T(x)\|^2\,d\widetilde\pi_j\) and the empirical excess cost \(P-V^\star\).
With weighted means we may replace \(g_j^{\rm atom}\) throughout by \(\min\{g_j^{\rm atom},\,g_j+\mathbb E\|X-X_j\|^2+\mathbb E\|Y-Y_j\|^2\}\), taking expectations under the empirical marginals at fixed partitions.
\end{theorem}

If the first check with \(g_j^{\rm atom}\le\sigma_{n,m}^2\) occurs almost surely, stopping there gives the smallest possible order \(\sigma_{n,m}^2\) of expected squared plan error with these marginals.
By Jensen's inequality the upper bound also holds for the mean squared error of the conditional means at the observed sources.

\begin{corollary}[Accuracy and work for manifold samples]
\label{cor:manifold-statistical-scale}
Under the assumptions of Theorem~\ref{thm:statistical-plan-scale}, suppose \(m\asymp n\) and the supports are compact \(C^2\) manifolds, possibly with boundary, of dimensions at most \(d\ge1\).
For fixed geometric and regularity constants, put \begin{equation} r_d(n)\coloneqq \begin{cases} n^{-1/2},&d<4,\\ n^{-1/2}(1+\log n),&d=4,\\ n^{-2/d},&d>4. \end{cases} \label{eq:manifold-plan-sampling-rate} \end{equation}
Then \(\sigma_{n,m}^2\lesssim r_d(n)\).
At any possibly data-dependent level \(j\) with \(\mathbb E g_j^{\rm atom}\lesssim r_d(n)\), \begin{equation} \mathbb E\mathsf W_2(\widetilde\pi_j,\pi^*)^2\lesssim r_d(n). \label{eq:manifold-plan-stopping-rate} \end{equation}
With weighted means we may again substitute the minimum in Theorem~\ref{thm:statistical-plan-scale} for \(g_j^{\rm atom}\).
Suppose MuMOT reaches such a level before singletons.
Assume Theorem~\ref{thm:cascade-work} applies and both sets of centres have bounded diameter and satisfy~\eqref{eq:packing} at \(h=\sqrt{r_d(n)}\), uniformly in the samples.
Then MuMOT uses \begin{equation} O\!\left(n\log^2(2n)+\min\{n,r_d(n)^{-d/2}\}M_{\le j}^{\mathrm{piv}}\right) \label{eq:manifold-statistical-work} \end{equation} work and \(O(n)\) words of storage through level \(j\).
\end{corollary}

For combined support diameter at most \(\Delta>0\), take \(\epsilon_{\rm tol}=r_d(n)/\Delta^2\).
A relative certificate gives \(g_j^{\rm atom}\le\epsilon_{\rm tol}L\le r_d(n)\), taking \(L=0\) if \(P=0\).
With weighted means, suppose the cell radii at the selected level \(j\) satisfy~\eqref{eq:cell-radius} almost surely with a uniform constant \(A\).
The sum of the two empirical mean squared quantization errors is then at most \(2A^2h_j^2\), so \(\mathbb E(g_j+h_j^2)\lesssim r_d(n)\) suffices for~\eqref{eq:manifold-plan-stopping-rate} even when \(j\) depends on the samples.

For \(M_{\le j}^{\mathrm{piv}}=O(K_j)\),~\eqref{eq:manifold-statistical-work} is near-linear for \(d\le2\), \(O(n^{3/2})\) for \(d=3\), \(O(n^2/(1+\log n)^4)\) for \(d=4\) and \(O(n^2)\) for \(d>4\).
The manifold assumption alone gives only the sampling bound.
Appendix~\ref{sec:statistical-plan-proof} proves these estimates and gives a matching sampling lower bound for \(d>4\) when one marginal has a bounded density on a \(d\)-dimensional manifold.

\subsection{MuMOT and entropic OT}
\label{sec:mumot-entropic-ot}
From a single run of MuMOT for unregularized OT we can approximate entropic plans for many regularization strengths.
For each \(\varepsilon_{\rm ent}>0\) we seek the saved plan whose refinement to the original atoms is closest in Kullback--Leibler divergence to the minimizer \(\pi_{\varepsilon_{\rm ent}}\) of
\begin{equation}
 F_{\varepsilon_{\rm ent}}(Q)\coloneqq\cost(Q)+\varepsilon_{\rm ent}I(Q),\qquad I(Q)\coloneqq\operatorname{KL}(Q\Vert ab^\top),\qquad Q\in\Pi(\mu,\nu).
 \label{eq:entropic-objective}
\end{equation}
Here \(I(Q)\) is the mutual information between the source and target indices under \(Q\).
For probability matrices \(Q,R\), we set \(\operatorname{KL}(Q\Vert R)\coloneqq\sum_{Q_{ik}>0}Q_{ik}\log(Q_{ik}/R_{ik})\), with value \(+\infty\) if any such \(R_{ik}\) vanishes.
For each saved MUMOT plan \(\widehat\pi_j\) we consider its product refinement \(\gamma_j^{\rm prod}\), which distributes the mass of each cell pair according to the product of the conditional measures in the two cells~\eqref{eq:product-lift-definition}.
We can minimize \(\operatorname{KL}(\gamma_j^{\rm prod}\Vert\pi_{\varepsilon_{\rm ent}})\) over \(j\) without computing \(\pi_{\varepsilon_{\rm ent}}\), since for every \(Q\in\Pi(\mu,\nu)\),
\begin{equation}
 F_{\varepsilon_{\rm ent}}(Q)-F_{\varepsilon_{\rm ent}}(\pi_{\varepsilon_{\rm ent}})=\varepsilon_{\rm ent}\operatorname{KL}(Q\Vert\pi_{\varepsilon_{\rm ent}}).
 \label{eq:entropic-objective-gap}
\end{equation}
Indeed, on expanding the difference on the left, the linear term in \(Q-\pi_{\varepsilon_{\rm ent}}\) vanishes by optimality.
The unknown minimum \(F_{\varepsilon_{\rm ent}}(\pi_{\varepsilon_{\rm ent}})\) is the same for all levels.

On each block \(C\times D\), \((\gamma_j^{\rm prod})_{ik}/(a_i b_k)=\widehat\pi_j(C,D)/(\mu(C)\nu(D))\).
Thus \(I(\gamma_j^{\rm prod})=I(\widehat\pi_j)\), computed with cell masses in place of \(a,b\).
For squared Euclidean cost and weighted-mean centres, we use~\eqref{eq:pyfamot-product-upper} and select the saved level \(j\) with the smallest value of
\begin{equation}
 F_{\varepsilon_{\rm ent}}(\gamma_j^{\rm prod})=P_j+\mathbb E\|X-X_j\|^2+\mathbb E\|Y-Y_j\|^2+\varepsilon_{\rm ent} I(\widehat\pi_j).
 \label{eq:saved-entropic-score}
\end{equation}
We compute the transport cost and mutual information only once per level.
Matching the transport cost alone can select a different level.
At matched cost, Figure~\ref{fig:entropy-swiss-scales} compares the conditional variances and Figure~\ref{fig:entropy-swiss-plans} shows the plans side by side at levels \(1,2,3\).

\begin{remark}[Sampling error at fixed entropic regularization]
\label{rem:fixed-entropic-scale}
Theorem~\ref{thm:statistical-plan-scale} bounds the error in a plan.
How well does \(\mu_n\) approximate its law \(\mu^*\) in Sinkhorn divergence?
Write \(V_{\varepsilon_{\rm ent}}(\alpha,\beta)\) for the minimum in~\eqref{eq:entropic-objective} with marginals \(\alpha,\beta\) and \(I(Q)\coloneqq\operatorname{KL}(Q\Vert\alpha\otimes\beta)\).
Since \(V_{\varepsilon_{\rm ent}}(\alpha,\alpha)\) can be positive, we subtract the average of the two self-transport values~\citep{feydy2018sinkhorndivergences} to obtain
\[
 S_{\varepsilon_{\rm ent}}(\alpha,\beta)\coloneqq V_{\varepsilon_{\rm ent}}(\alpha,\beta)-\tfrac12 V_{\varepsilon_{\rm ent}}(\alpha,\alpha)-\tfrac12 V_{\varepsilon_{\rm ent}}(\beta,\beta).
\]
For squared Euclidean cost, each Sinkhorn update convolves a reweighted marginal with the Gaussian kernel \(\exp(-\|x-y\|^2/\varepsilon_{\rm ent})\).
Choosing \(\varepsilon_{\rm ent}>0\) independently of \(n\) fixes the smoothing scale \(\sqrt{\varepsilon_{\rm ent}}\).
For compactly supported \(\mu^*\), \citet{delbarrio2023improved} proved \(\mathbb E S_{\varepsilon_{\rm ent}}(\mu_n,\mu^*)\le C(\mu^*,\varepsilon_{\rm ent})/n\).
By Jensen's inequality, \(\mathbb E\sqrt{S_{\varepsilon_{\rm ent}}(\mu_n,\mu^*)}\le\sqrt{C(\mu^*,\varepsilon_{\rm ent})/n}\), the Monte Carlo rate in every dimension.

This bound cannot in general be uniform as \(\varepsilon_{\rm ent}\downarrow0\).
Since \(S_{\varepsilon_{\rm ent}}\) then tends to \(W_2^2\)~\citep{feydy2018sinkhorndivergences}, a uniform bound on \(C(\mu^*,\varepsilon_{\rm ent})\) would give \(\mathbb E W_2(\mu_n,\mu^*)^2\lesssim n^{-1}\), which is well-known to be impossible for general \(\mu^*\) (for example, for \(\mu^*\) uniform on \([0,1]^d\), \(d>2\)).
By~\eqref{eq:statistical-plan-sandwich}, this marginal error is a lower bound on the squared \(\mathsf W_2\) error of every plan with the empirical marginals, including the entropic optimizer and the MuMOT refinements.
\end{remark}

\section{Numerical experiments}
\label{sec:benchmarks}

\looseness=-1
We measure the time and memory required to attain the requested accuracy in transport cost and record the level at which MuMOT certifies the plan.
MuMOT is run on a single Apple M3 Ultra thread, unless otherwise specified.
We vary the intrinsic and ambient dimensions and the noise level across six experiments.
\begin{enumerate}
  \setlength{\itemsep}{1pt}
  \setlength{\parskip}{0pt}
  \item Two three-dimensional ellipsoids in \(\R^8\) with a known optimal plan (Section~\ref{sec:ellipsoids}).
  \item Comparisons with other OT solvers on image and point cloud benchmarks (Section~\ref{sec:experiment-inclusion}).
  \item S-surface to Swiss roll with varying ambient dimension, noise and masses (Section~\ref{sec:swiss128}).
  \item Ten-component Gaussian mixtures in \(\R^{64}\) with covariance matrices of rank \(4\) or \(64\) (Section~\ref{sec:gaussian-mixtures-64}).
  \item Transport on the sphere with geodesic distance and its square as costs (Section~\ref{sec:sphere-geodesic}).
  \item Matching interacting particles along their trajectories in the hyperbolic plane (Section~\ref{sec:hyperbolic-particles}).
\end{enumerate}
We assess plans on the atoms using the numerical allowances of Appendix~\ref{sec:benchmark-configurations}.

\subsection{A common accuracy measure}
\label{sec:matched-comparisons}

\begingroup
\setlength{\abovedisplayskip}{5pt plus 2pt minus 2pt}
\setlength{\belowdisplayskip}{5pt plus 2pt minus 2pt}
\setlength{\belowdisplayshortskip}{4pt plus 2pt minus 2pt}
For a feasible plan \(\widetilde\pi\) after any repair, let \(0<L\le V^\star\) and \(P\coloneqq\cost(\widetilde\pi)\le U_{\rm plan}\).
Taking \(U=U_{\rm plan}\) in~\eqref{eq:relative-plan-gap} bounds the relative excess cost by \begin{equation} 0\le\epsilon_{\rm cost}=\frac{P-V^\star}{V^\star}\le\epsilon_{\rm plan}\le\epsilon_{\rm bound}=\frac{U_{\rm plan}-L}{L}. \label{eq:relative-excess-cost} \end{equation}
If \(U_{\rm plan}=P\), then \(\epsilon_{\rm plan}=\epsilon_{\rm bound}\), and if also \(L=V^\star\), both equal \(\epsilon_{\rm cost}\).
An upper bound \(U_{\rm value}<P\) as in Section~\ref{sec:stopping} certifies only the value.
We require \(\epsilon_{\rm bound}\le\epsilon_{\rm tol}\).
Then \(U^{1/p}\) estimates \(W_p\) to relative error at most \((1+\epsilon_{\rm tol})^{1/p}-1\).

\begin{remark}[Stopping tests and relative excess cost]
\label{rem:sinkhorn-marginal-residuals}
For \(n=m=2r\) consider the uniform measures on \(A\times\{0,1\}\) and \(A\times\{h,1+h\}\), where \(A\coloneqq\{0,\ldots,r-1\}\) and \(0<h\le1/2\).
For squared Euclidean cost, translation pairs each source with a nearest target, so \(V^\star=h^2\).
Swapping the two targets at each first coordinate gives a permutation of cost \(P=\tfrac12[(1-h)^2+(1+h)^2]=1+h^2\).

HALO~\citep{xia2026halo} tests primal and dual feasibility and the gap in each restricted LP.
On the support of this permutation all three residuals vanish at the restricted optimum, yet \(\epsilon_{\rm cost}=h^{-2}\).
A lower bound for the complete problem requires controlling the omitted dual constraints.

BDRS~\citep{xu2026bdrs} tests the \(\ell_2\) residual in the row sums and the absolute primal--dual gap after dividing costs by their maximum. Following \citet[Section~3.2]{xu2026bdrs}, the gap is computed using \(c\)-transformed potentials, which are dual feasible in exact arithmetic, obviating the need to evaluate the dual feasibility residual in the stopping test.
For this permutation and an optimal dual of the complete problem, \[ \frac{P-V^\star}{\max_{i,k}c_{ik}}=\frac{1}{(r-1)^2+(1+h)^2},\qquad \epsilon_{\rm cost}=\frac{1}{h^2}. \]
Both feasibility residuals vanish, so the first quantity is the normalized Karush--Kuhn--Tucker residual of~\citet{xu2026bdrs}.
For \(h=1/n\) it tends to zero while \(\epsilon_{\rm cost}=n^2\).
Section~4 of \emph{Solver comparisons for MuMOT} treats the HALO iteration bound and the first BDRS check.

FlashSinkhorn~2~\citep{ye2026flashsinkhorn2} estimates marginal residuals by sampling rows and columns.
Neither this test nor the marginal test in OTT-JAX~\citep{ottapi2026} detects entropic bias.
The Gibbs kernel factors across coordinates, so the product of the two one-dimensional entropic minimizers has the prescribed marginals and the form \(u_iK_{ik}v_k\) characterizing the minimizer of~\eqref{eq:entropic-objective}.
In the second coordinate, a coupling with off-diagonal mass \(q\) has cost \(h^2+q\).
Differentiating the regularized objective gives \(1+\varepsilon_{\rm ent}\log(q/(1-q))=0\) at the minimum.
Thus the entropic optimizer \(\pi_{\varepsilon_{\rm ent}}\) has exact marginals and relative excess cost \[ \epsilon_{\rm cost}=\frac{\cost(\pi_{\varepsilon_{\rm ent}})-V^\star}{V^\star} \ge \frac{q}{h^2} =\frac{1}{h^2\bigl(1+\exp(1/\varepsilon_{\rm ent})\bigr)}, \] with equality for \(r=1\).
For fixed \(\varepsilon_{\rm ent}>0\) and \(h=1/n\) this lower bound grows as \(n^2\).
\end{remark}
\endgroup

We use a feasible dual or a certified reference on the same input for \(L\).
Repair by~\eqref{eq:common-shifted-repair} uses \(\ell_1\) errors, so converting \(\ell_2\) residuals can cost factors \(\sqrt n,\sqrt m\) by~\eqref{eq:appendix-bdrs-l2-fallback}.
See Appendices~\ref{sec:benchmark-configurations} and~\ref{sec:accuracy-controls} for settings and bounds, and Sections~2.2 and~2.4 of \emph{Solver comparisons for MuMOT} for stopping tests.

\subsection{Inclusion, aggregation and reporting conventions}
\label{sec:reporting}

We tried several settings per solver, guided by observed times and accuracies (Appendix~\ref{sec:benchmark-configurations}).
Our familiarity with MuMOT may have helped us tune it more effectively.

\medskip\noindent\textbf{Accuracy at fixed size.}
For each saved plan we compute \(\epsilon_{\rm bound}\) by~\eqref{eq:relative-excess-cost} on the original atoms, after repair if needed (Appendix~\ref{sec:matched-protocol-accuracy}).
We use the cumulative time to that output and compute separate Pareto frontiers for wall-clock time \(T\) and TFLOPS-adjusted time \(T_{\rm hw}\) (Appendix~\ref{app:hardware-time}).

We take separate geometric means of times and bounds over all four DOTmark classes or all ten ModelNet10 classes.
The geometric mean of the bounds may be at most \(\epsilon_{\rm tol}\) even when some individual bounds exceed it.
We also report the ModelNet10 chair pair separately.

\medskip\noindent\textbf{Time to the requested accuracy.}
\looseness=-1
For each task, size, configuration and requested accuracy in Figure~\ref{fig:runtime-by-size-hardware-work}, we select the least \(T\) with \(\epsilon_{\rm bound}\le\epsilon_{\rm tol}\), using the geometric means for groups.
A filled circle gives the corresponding \(T_{\rm hw}\).
If no output qualifies, we select the smallest valid bound among completed runs that tested the requested accuracy.
A cross gives that run's final \(T_{\rm hw}\), leaving the time to attain the requested accuracy unknown.
Interruptions and failures give no cross (Appendix~\ref{sec:experiment-outcomes}).

\medskip\noindent\textbf{Time spent on intermediate checks.}
PyMuMOT can omit the checks added solely to report intermediate accuracies without changing the sequence of LPs or the stopping test for the highest requested accuracy (Section~\ref{sec:schedule}).
In eight separate runs these checks account for \(9\%\) to \(16\%\) of the total time through the final output (Appendix~\ref{sec:benchmark-configurations}).

\subsection{Transport between two ellipsoids with a known optimal plan}
\label{sec:ellipsoids}

\begingroup
\setlength{\abovedisplayskip}{5pt plus 2pt minus 2pt}
\setlength{\belowdisplayskip}{5pt plus 2pt minus 2pt}
\setlength{\belowdisplayshortskip}{4pt plus 2pt minus 2pt}
We extend the ellipse example of~\citet[Section~4.2]{gerber2017multiscale} to compare errors in cost and matching.
For \(A,B\in\R^{8\times4}\) we draw independent Haar frames and scale their columns by independent lengths uniform on \([1,3]\).
For \(\theta\) uniform on \(\mathbb S^3\) and \(g\) an independent standard Gaussian, let \(Z\coloneqq(1+\sigma g)\theta\) with noise level \(\sigma\ge0\).
We transport the law of \(AZ\) to that of \(e_1+BZ\), where \(e_1\) is the first coordinate vector.
The supports are three-dimensional ellipsoids for \(\sigma=0\) and the unbounded affine spaces \(A\R^4\) and \(e_1+B\R^4\) for \(\sigma=0.01\).

Given a singular value decomposition \(A^\top B=U\Sigma V^\top\), set
\[
 H\coloneqq BVU^\top,\qquad K\coloneqq A^\top H=U\Sigma U^\top,\qquad T(Az)\coloneqq e_1+Hz .
\]
Rotational invariance gives \(HZ\) and \(BZ\) the same law.
For \(Z,Z'\) with the same law and finite second moment, expanding the squares gives
\begin{equation}
 \mathbb E\|AZ-e_1-HZ'\|^2-\mathbb E\|AZ-e_1-HZ\|^2
 =\mathbb E\big[(Z-Z')^\top K(Z-Z')\big].
 \label{eq:ellipsoids-excess}
\end{equation}
The matrix \(K\) is positive definite almost surely, since the projection of the second Haar frame onto the span of \(A\) has full rank with probability one.
Indeed, orthonormalizing four independent standard Gaussian vectors preserves the rank of their projections, which have a joint density in that span.
Thus equality of the two costs requires \(Z=Z'\) almost surely and \(T\) gives the unique optimum.
Subtracting \((z-z')^\top K(z-z')\) from \(\|Az-e_1-Hz'\|^2\) cancels the mixed term, leaving a difference \(\phi^*(Az)-\psi^*(e_1+Hz')\).
These potentials are dual feasible, with equality at \(z=z'\).
Since the squared distance to the optimal partner is \(\|H(z-z')\|^2\), the constants in~\eqref{eq:two-sided-reference-slack} are the extreme generalized eigenvalues of \((K,H^\top H)\).
Since \(\mathbb E ZZ^\top=(1+\sigma^2)I_4/4\), the optimal population cost is \(V_{\rm pop}^\star\coloneqq 1+(1+\sigma^2)\|A-H\|_F^2/4\).

\begin{samepage}
For \(n=m=2^{10},2^{12},\ldots,2^{20}\) we use the first \(n\) draws \(z_i\) of \(Z\) with the same directions at both noise levels.
The solvers receive \(x_i=Az_i\) and shuffled targets \(y_{\tau(i)}=T(x_i)\) of mass \(1/n\), with the permutation \(\tau\) reserved for verification.
Applying~\eqref{eq:ellipsoids-excess} to the empirical law of the \(z_i\) gives the unique optimal plan and cost
\[
 \pi_n^\star\coloneqq\frac1n\sum_{i=1}^n\delta_{(x_i,y_{\tau(i)})},\qquad
 V_n^\star\coloneqq\frac1n\sum_{i=1}^n\|x_i-y_{\tau(i)}\|^2 .
\]
For a feasible plan \(\pi\) of cost \(P\), we distinguish the relative excess cost \((P-V_n^\star)/V_n^\star\) from the error \(|P-V_{\rm pop}^\star|/V_{\rm pop}^\star\) in estimating the population cost.
We measure the mean squared distance to the optimal partner and the mass sent to other targets by
\[
 E_T^2(\pi)\coloneqq\sum_{i,h}\pi_{ih}\|y_h-T(x_i)\|^2,\qquad
 \|\pi-\pi_n^\star\|_{\rm TV}=1-\sum_i\pi_{i,\tau(i)} .
\]
For a map \(\widehat T\), these give the empirical mean squared error and the fraction of mismatches.
\end{samepage}
\endgroup

\medskip\noindent\textbf{Running time and accuracy.}
\looseness=-1
For each method and input we check the cost and marginals of each plan returned and record the first attainment of each requested accuracy \(\epsilon_{\rm tol}=10^{-1},\ldots,10^{-6},10^{-10}\) (Figure~\ref{fig:ellipsoids-time}).
In~\eqref{eq:relative-excess-cost} we use MuMOT's own lower bound and \(L=V_n^\star\) for the other methods.
Tightening \(L\) alone can certify more digits (Figure~\ref{fig:ellipsoids-digits}).
The nine methods in the legend contribute \(2{,}163\) checks of feasible plans across the \(12\) inputs, with many overlapping circles.

PyMuMOT and MuMOT++ recover every pair at the first certificate for \(10^{-6}\) on all \(12\) inputs (Figures~\ref{fig:ellipsoids-time} and~\ref{fig:ellipsoids-accuracy}).
At \(n=2^{20}\) without noise, MuMOT++ first certifies \(10^{-2}\) with \(\epsilon_{\rm bound}=5.38\cdot10^{-3}\) and \(\epsilon_{\rm cost}=2.90\cdot10^{-3}\), yet mismatches \(97.1\%\) of the pairs (\(E_T=0.145\)).
At \(10^{-4}\) this fraction drops to \(1.68\%\) (\(E_T=0.00578\)).
In all \(166\) cases in which these two solvers attained the requested accuracy, the reported interval contains \(V_n^\star\) to numerical precision.
All \(22\) plans certified at \(10^{-10}\) recover every pair.
At \(n=2^{20}\) PyMuMOT also recovers every pair, but its final bounds \(\epsilon_{\rm bound}=2.08\cdot10^{-10}\) for \(\sigma=0\) and \(6.44\cdot10^{-10}\) for \(\sigma=0.01\) exceed \(\epsilon_{\rm tol}=10^{-10}\).

\newcommand{\captionEllipsoidTimePair}{Time to attain the requested accuracy in transport cost on the ellipsoids without (top) and with (bottom) radial noise.
At \(\sigma=0.01\) the root mean square displacement is \(\sigma\|A\|_F/2\approx0.021\) on the source and \(\sigma\|B\|_F/2\approx0.023\) on the target.
Circles mark first attainment and crosses the end of completed runs that missed the requested accuracy.
Appendix~\ref{par:ellipsoid-settings} gives the sizes tested for each method and identifies the runs stopped by time or memory limits.
Black outlines mark GPU runs and black dashes linear growth in \(n\).
\timingPair{fig:ellipsoids-time}{fig:ellipsoids-time-wall}}
\begingroup
\setlength{\intextsep}{7pt plus 2pt minus 2pt}
\captionsetup{skip=5pt}
\begin{figure}[H]
\centering
\includegraphics[width=\EllipsoidPlotWidth\linewidth]{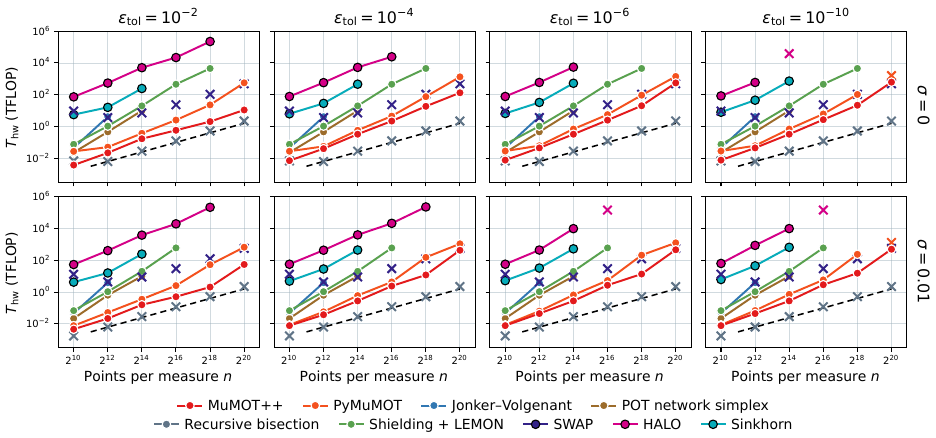}
\caption{\captionEllipsoidTimePair}
\label{fig:ellipsoids-time}
\end{figure}
\endgroup

\begin{figure}[p]
\centering
\includegraphics[trim=0 4bp 0 5bp,clip,width=\linewidth]{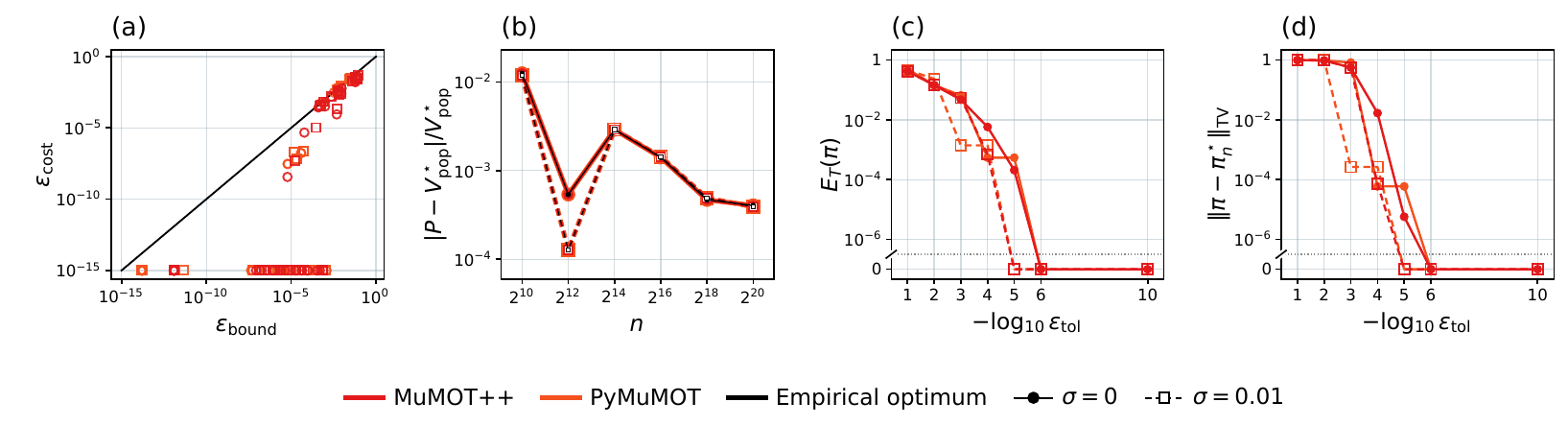}
\caption{Cost and plan errors on the ellipsoids for MuMOT++ (red) and PyMuMOT (red-orange), with circles for \(\sigma=0\) and squares for \(\sigma=0.01\).
(a) Measured versus certified relative excess cost, with values below \(10^{-15}\) shown at \(10^{-15}\). MuMOT's certificates of accuracy are consistently correct.
(b) Relative error in the population cost at the first certificate for \(\epsilon_{\rm tol}=10^{-4}\).
For each \(\sigma\) the curves nearly coincide with the discrete optimum (black).
(c,d) At \(n=2^{20}\), \(E_T\) and mismatched mass when each requested accuracy in cost is first certified.
Zeros lie below the log scale.}
\label{fig:ellipsoids-accuracy}
\end{figure}

\newcommand{\captionEllipsoidDigitsPair}{Accuracy on the ellipsoids without (top) and with (bottom) radial noise.
Circles give \(\max\{0,-\log_{10}\epsilon_{\rm bound}\}\) for feasible plans, capped at \(15\) digits.
Black outlines mark GPU runs.
The dotted line is the Pareto curve joining the nondominated points with at least one digit (dashed line).
Open squares mark interruptions at the time limit or, if the time is unknown, at the left margin.
Time decreases tenfold per unit to the right.
\timingPair{fig:ellipsoids-digits}{fig:ellipsoids-digits-wall}}
\begin{figure}[p]
\centering
\includegraphics[width=\linewidth]{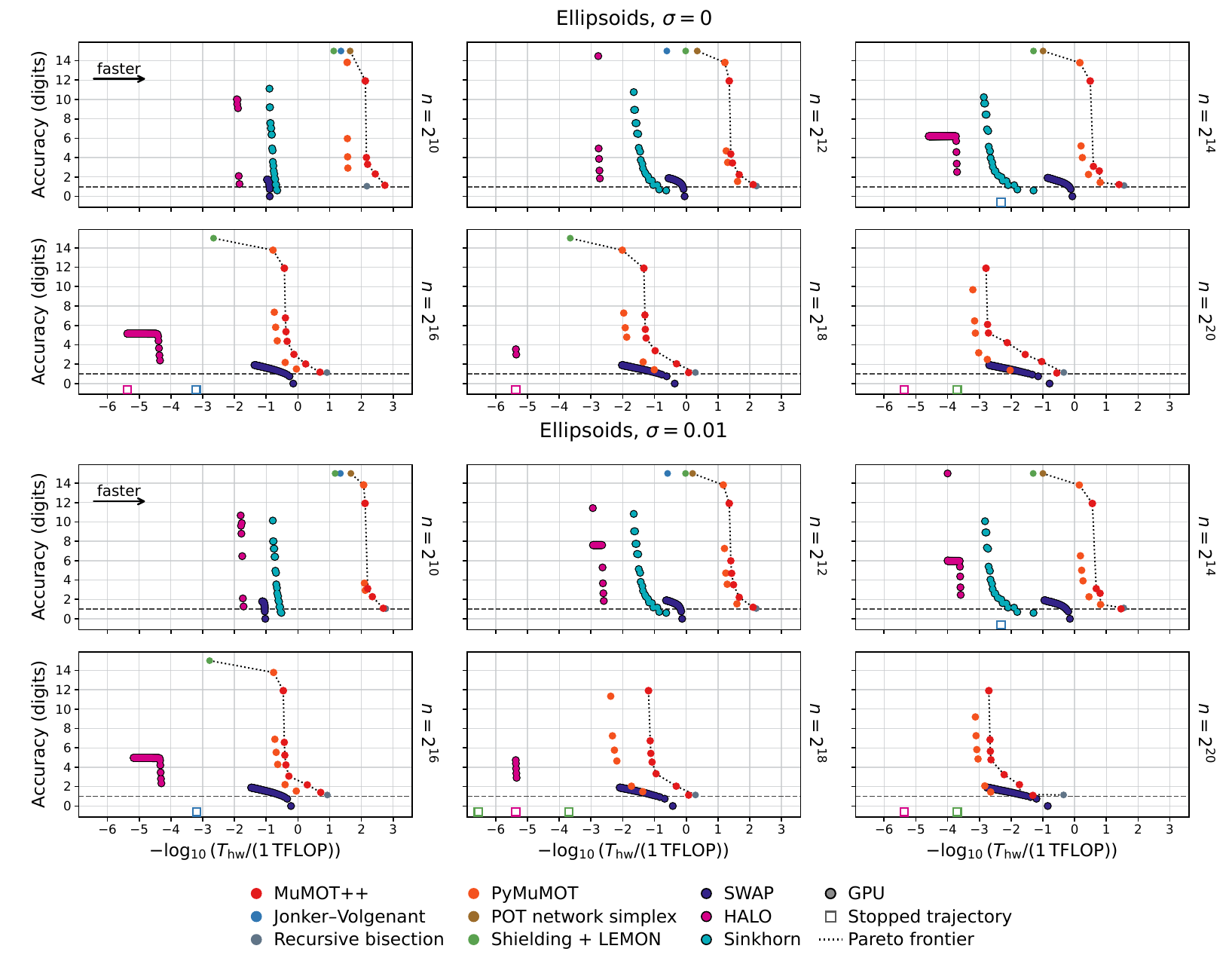}
\caption{\captionEllipsoidDigitsPair}
\label{fig:ellipsoids-digits}
\end{figure}
\FloatBarrier

\subsection{Accuracy and running time on images and point clouds}
\label{sec:experiment-inclusion}

We consider a variety of data sets used in the existing literature on computational OT.
As a cost, we use squared Euclidean cost on images and uniformly weighted point clouds in \(\R^3\) (see Appendix~\ref{sec:benchmark-datasets} for details).
DOTmark~\citep{schrieber2017dotmark} and ModelNet10~\citep{wu2015shapenets} are both used to benchmark OT solvers, including HALO~\citep{xia2026halo} and BDRS~\citep{xu2026bdrs}.
For DOTmark we transport normalized pixel intensities between two images in each of four classes (classic images, microscopy, shapes and white noise).
For ModelNet10 we sample the surfaces of two objects in each of ten classes.
For the heterogeneous measures we follow the FlashSinkhorn~2 experiments~\citep[Appendix~C.1]{ye2026flashsinkhorn2}, sampling a concentrated Gaussian, an elongated Gaussian and a uniform background in approximate proportions \(80:19:1\).
Finally we transport mass between centred samples on the \href{https://cs.nyu.edu/home/people/in_memoriam/roweis/lle/code.html}{S-surface} and the Swiss roll, two simple examples from manifold learning~\citep{roweis2000nonlinear,tenenbaum2000global}.
\citet[Figure~4]{beier2025joint} used unbalanced OT to embed both surfaces jointly in \(\R^2\).

\paragraph{Accuracy at fixed size.}
Figures~\ref{fig:matched-hardware-work} and~\ref{fig:public-hardware-work} plot \(\max\{0,-\log_{10}\epsilon_{\rm bound}\}\) for feasible plans against \(\weightedtimecoordinate\).
One unit to the right corresponds to a tenfold decrease in \(T_{\rm hw}\).
For each task and size, the dotted line joins the nondominated plans with at least one certified digit (dashed line).
MuMOT accounts for much of this frontier at high accuracy, and in fact at almost all accuracy levels on almost all the data sets.

On the point clouds, at least \(225\) runs of FlashSinkhorn~2, OTT-JAX, Screenkhorn, Nystr\"om and locally corrected Nystr\"om (LCN) gave \(\epsilon_{\rm bound}>10^{-1}\).
Of these, \(11\) FlashSinkhorn~2 and \(16\) OTT-JAX runs reported convergence.
These tests did not certify one digit in transport cost, although \(\epsilon_{\rm cost}\) may be smaller (Remark~\ref{rem:sinkhorn-marginal-residuals}).
The greedy baseline aligns the two means and fills each target in turn from the nearest sources with remaining mass (Appendix~\ref{par:greedy-baseline}).
We draw separate frontiers for the ModelNet10 chair pair and the ten-class mean.
At \(n=2^{20}\) MuMOT attains more than eleven certified digits on the point-cloud benchmarks, using the geometric mean gap for the ten-class comparison.

\newcommand{\plotModelNetWork}[1]{\includegraphics[clip,viewport=#1]{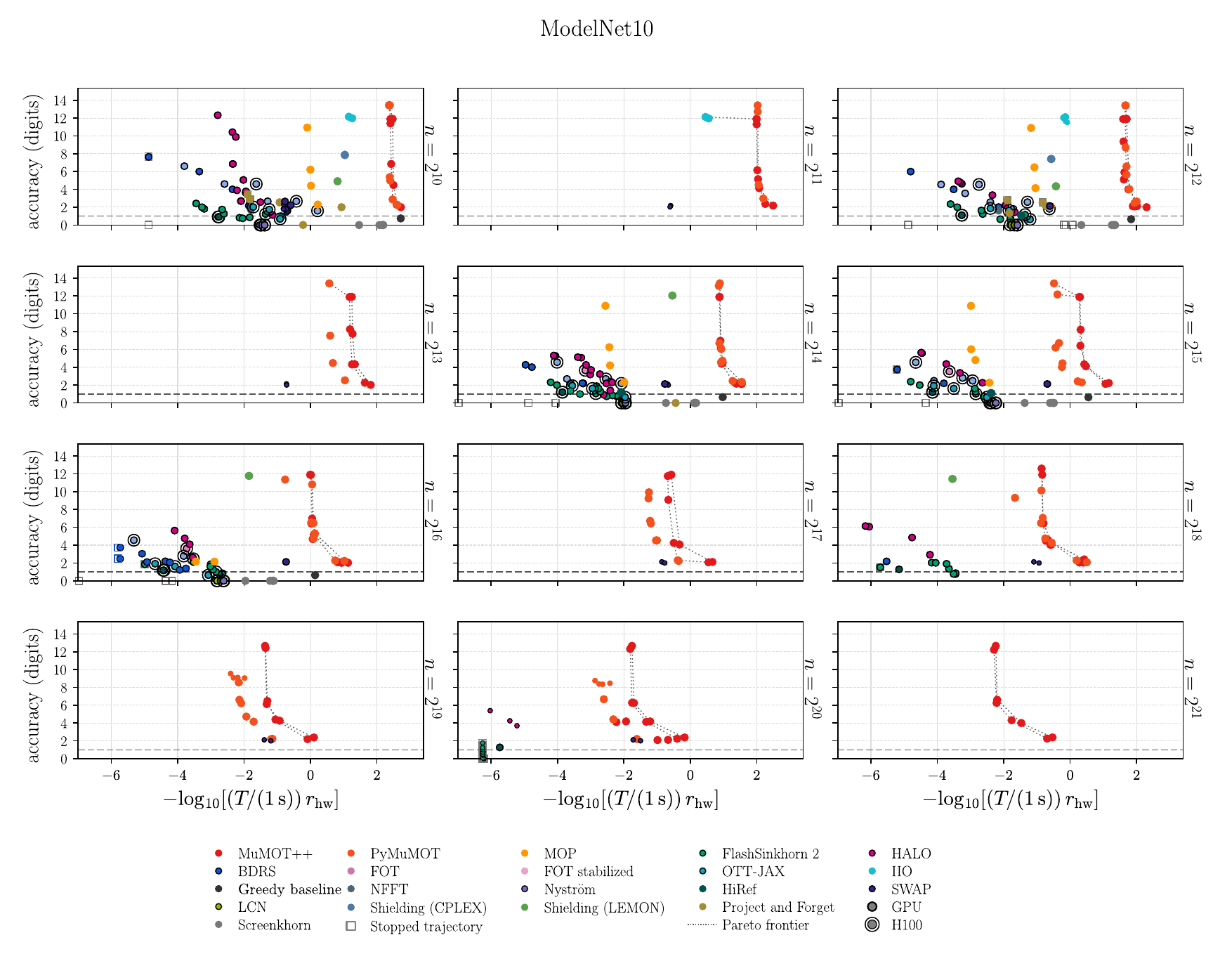}}
\newcommand{\plotHeterogeneousWork}[1]{\includegraphics[clip,viewport=#1]{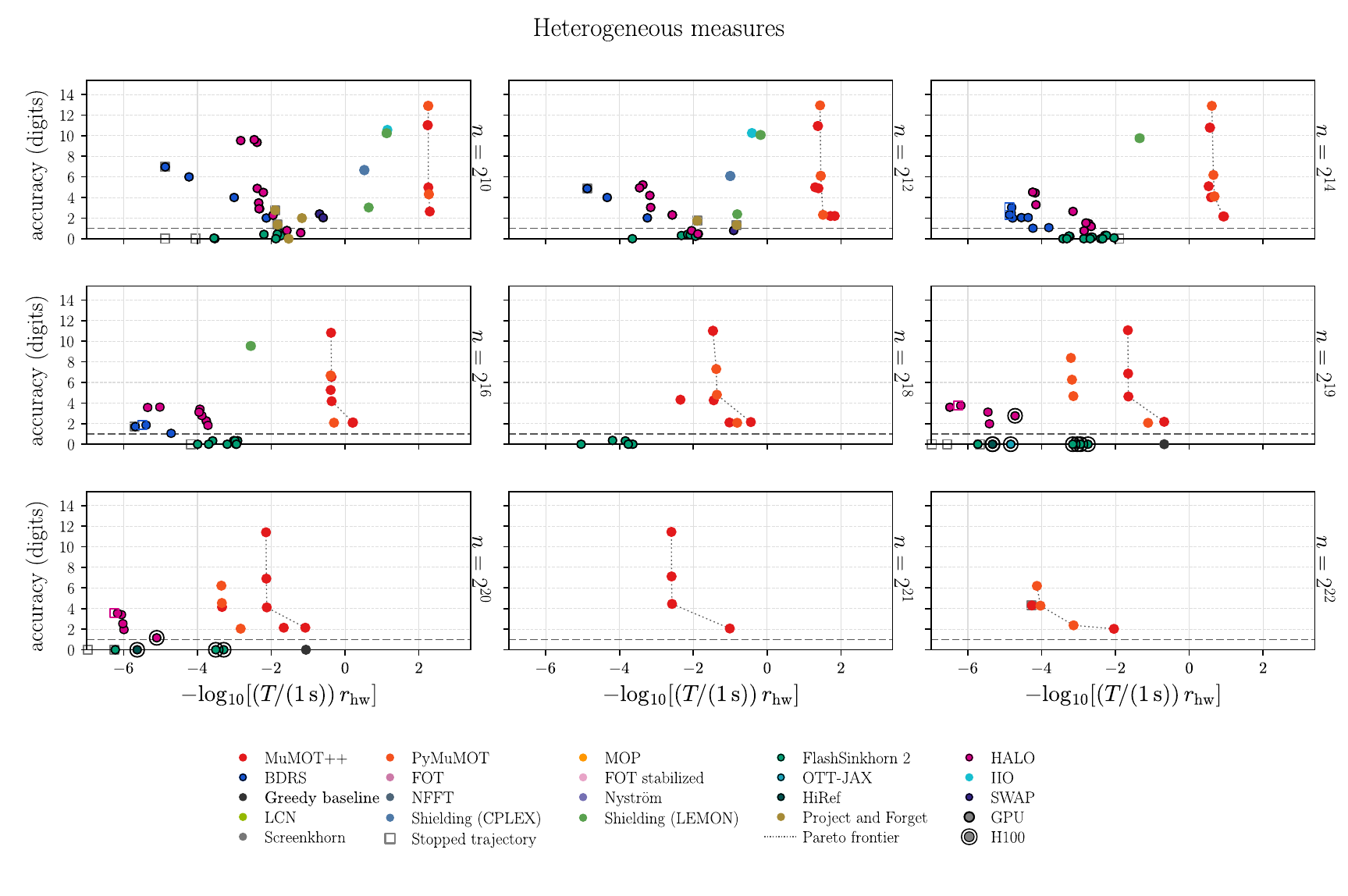}}
\newcommand{\plotSwissWork}[1]{\includegraphics[clip,viewport=#1]{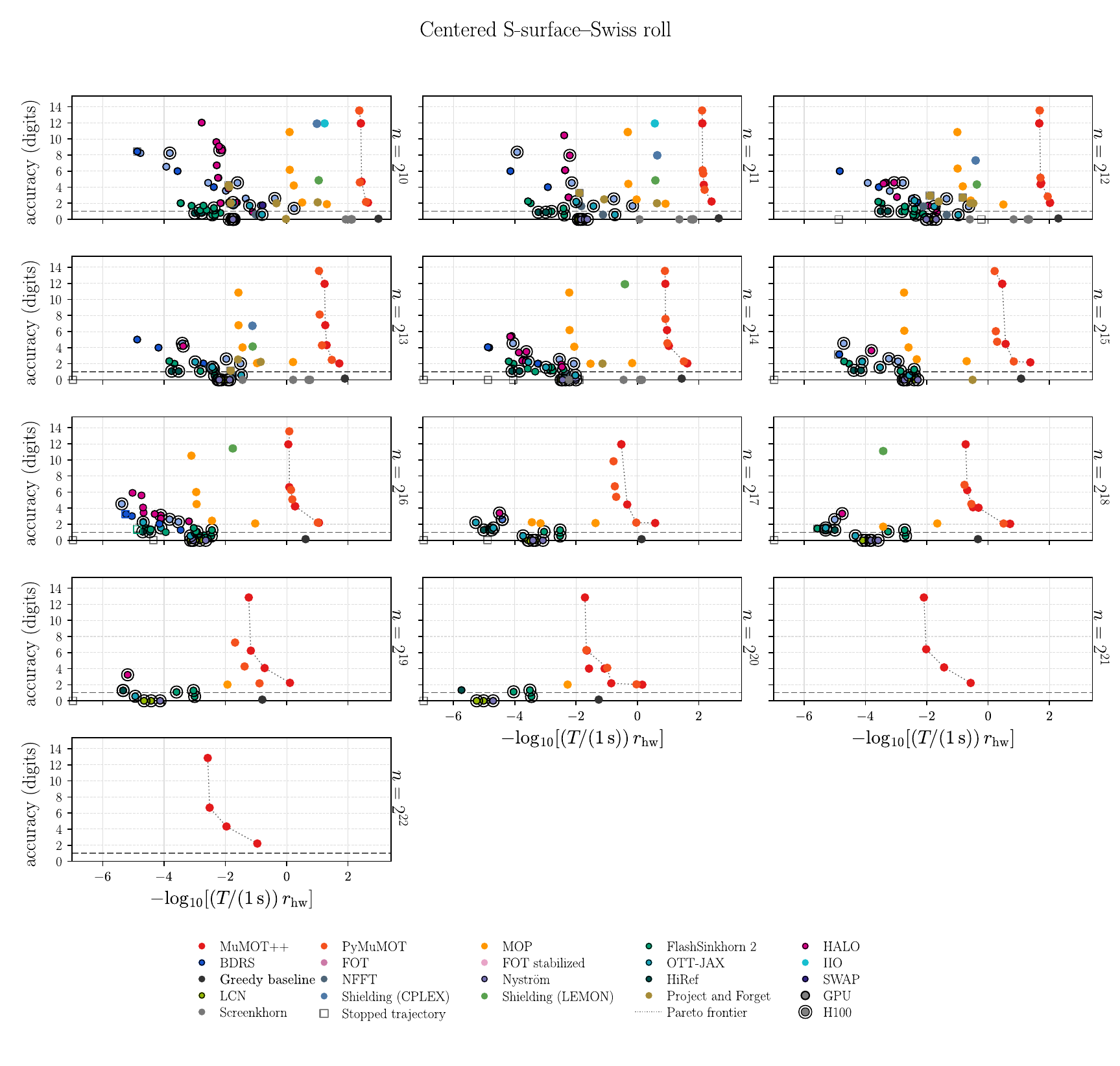}}
\newcommand{\plotModelNetTime}[1]{\includegraphics[clip,viewport=#1]{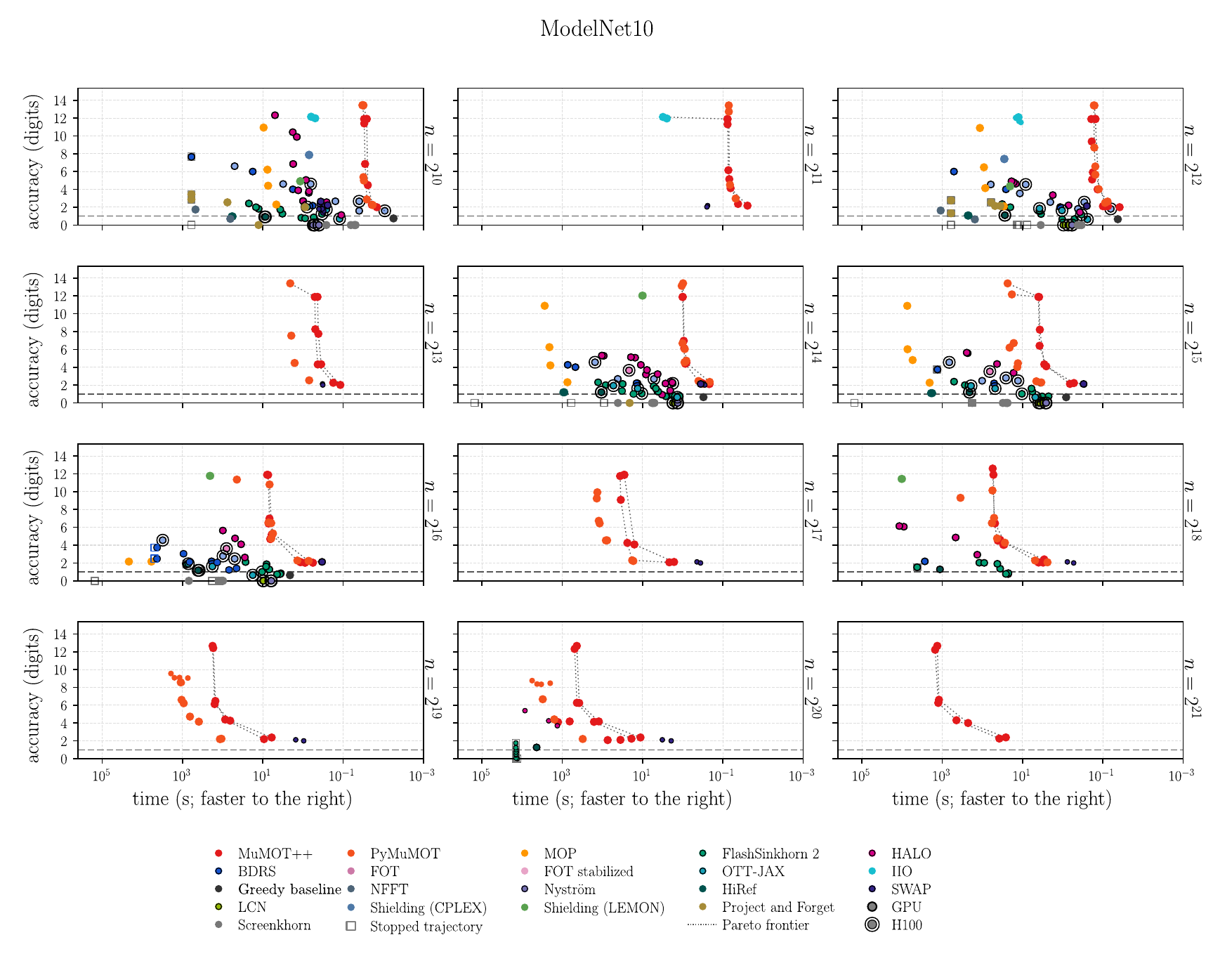}}
\newcommand{\plotHeterogeneousTime}[1]{\includegraphics[clip,viewport=#1]{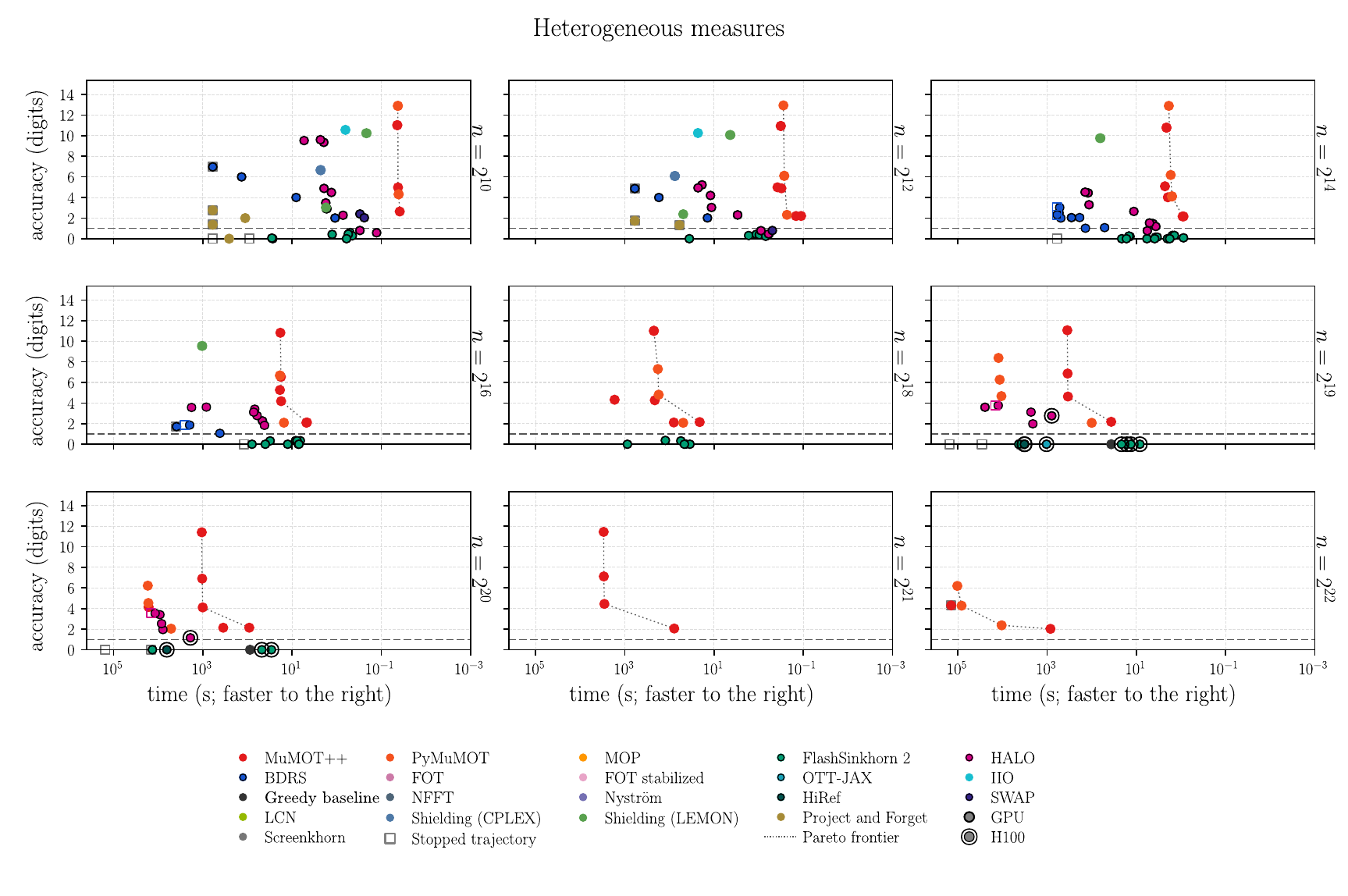}}
\newcommand{\plotSwissTime}[1]{\includegraphics[clip,viewport=#1]{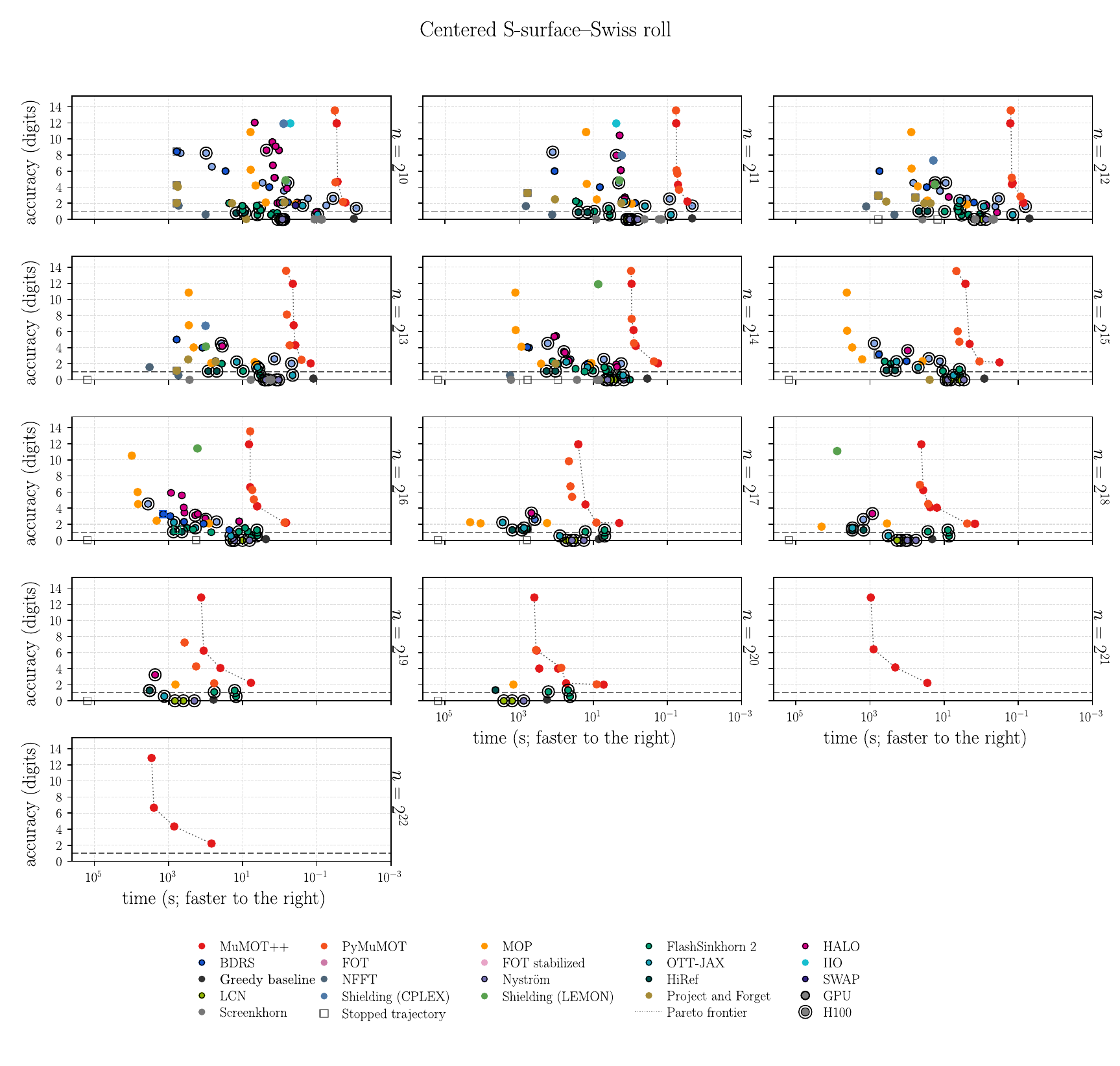}}
\newcommand{\pointcloudpanels}[5]{#4\newcommand{\cloudview}[5][]{\timepanel{##2{##3}}{\timegrid{0}{6.2}{##4}{3}##1\node[rotate=-90,font=\FigureLabel] at (251,{6.2+##4/2}) {\(n=2^{##5}\)};}}
\newcommand{\modelview}[3][]{\cloudview[##1]{#1}{##2}{93.50}{##3}}
\newcommand{\plotcolumn}[1]{\vtop{\offinterlineskip ##1}}
\newcommand{\pointaxis}{\begin{tikzpicture}[x=1bp,y=1bp,inner sep=0pt,font=\FigureTick]
    \path[use as bounding box] (0,0) rectangle (259.58,36);
    \timelabels{0}{28}{3}
    \node[font=\FigureLabel] at (123.34,10) {\(#5\)};
  \end{tikzpicture}}
\benchmarktitle{ModelNet10}\par\smallskip
\resizebox{.76\linewidth}{!}{\def\FigureScale{.627}\plotcolumn{\hbox{\cloudaxis{93.50}{106}}\vskip9bp
              \hbox{\cloudaxis{93.50}{106}}}\plotcolumn{\hbox{\modelview[\fasterarrow{5.3bp}]{307.58 388.05 549.76 494.05}{14}}\vskip9bp \hbox{\modelview{567.16 266.51 809.34 372.51}{18}}\hbox{\pointaxis}}\plotcolumn{\hbox{\modelview{48 266.51 290.18 372.51}{16}}\vskip9bp \hbox{\modelview{307.58 144.96 549.76 250.96}{20}}\hbox{\pointaxis}}}\par\medskip
\benchmarktitle{Heterogeneous measures}\par\smallskip
\newcommand{\heteroview}[3][]{\cloudview[##1]{#2}{##2}{97.23}{##3}}
\resizebox{\linewidth}{!}{\def\FigureScale{.5661}\vbox{\offinterlineskip
  \hbox{\cloudaxis{97.23}{109.5}\heteroview[\fasterarrow{5.3bp}]{48 397.8 290.18 507.3}{10}\heteroview{567.16 397.8 809.34 507.3}{14}\heteroview{48 271.4 290.18 380.9}{16}}\vskip9bp
  \hbox{\cloudaxis{97.23}{109.5}\heteroview{567.16 271.4 809.34 380.9}{19}\heteroview{48 145 290.18 254.5}{20}\heteroview{567.16 145 809.34 254.5}{22}}\hbox{\hskip48bp\pointaxis\pointaxis\pointaxis}}}
\par\medskip
\newcommand{\swissview}[3][]{\cloudview[##1]{#3}{##2}{91.33}{##3}}
\benchmarktitle{S-surface to Swiss roll}\par\smallskip
\resizebox{\linewidth}{!}{\def\FigureScale{.5661}\vbox{\offinterlineskip
  \hbox{\cloudaxis{91.33}{103.73}\swissview[\fasterarrow{5.3bp}]{567.16 619.91 809.34 723.64}{12}\swissview{307.58 501.19 549.76 604.92}{14}\swissview{48 382.46 290.18 486.19}{16}}\vskip9bp
  \hbox{\cloudaxis{91.33}{103.73}\swissview{567.16 382.46 809.34 486.19}{18}\swissview{307.58 263.73 549.76 367.46}{20}\swissview{48 145 290.18 248.73}{22}}\hbox{\hskip48bp\pointaxis\pointaxis\pointaxis}}}
\par\medskip
{\FigureLegend
\begin{tabular*}{.94\linewidth}{@{\extracolsep{\fill}}lllll@{}}
\dotkey{E31A1C}{0}MuMOT++ & \dotkey{F4511E}{0}PyMuMOT & \dotkey{FF9700}{0}MOP & \dotkey{009E73}{0}FlashSinkhorn 2 & \dotkey{D40087}{0}HALO\\
\dotkey{1554D1}{0}BDRS & \dotkey{CC79A7}{0}FOT & \dotkey{E8A4C7}{0}FOT stabilized & \dotkey{17A2B8}{0}OTT-JAX & \dotkey{17BECF}{0}IIO\\
\dotkey{333333}{0}Greedy baseline & \dotkey{4E6578}{0}NFFT & \dotkey{7570B3}{0}Nystr\"om & \dotkey{00534E}{0}HiRef & \dotkey{332288}{0}SWAP\\
\dotkey{94B800}{0}LCN & \dotkey{4E79A7}{0}Shielding (CPLEX) & \dotkey{59A14F}{0}Shielding (LEMON) & \dotkey{A68B37}{0}Project and Forget & \dotkey{DDDDDD}{1}GPU\\
\dotkey{777777}{0}Screenkhorn & \stoppedkey & & \frontierkey & \dotkey{DDDDDD}{3}H100
\end{tabular*}\par}
}
\FloatBarrier
\newcommand{\captionCloudPair}{Accuracy on point clouds, with \(n\) increasing in reading order within each group.
Time decreases tenfold per unit to the right.
Filled circles include plans that miss the requested accuracy.
Small circles mark pairs or partial groups.
Open squares mark stops, with missing data at the margins.
Black outlines mark GPU runs on the H100 (outer ring), Quadro RTX 8000 (SWAP) or RTX PRO 6000 Blackwell.
Above one digit, half opacity flags superseded inputs or bounds requiring residual checks.
The dotted frontier includes only plans with at least one certified digit (dashed line).
See also Figure~\ref{fig:intro-accuracy-time} and Supplementary Figure~1.
\timingPair{fig:matched-hardware-work}{fig:matched-accuracy-digits-inverse-log-time}}
\begin{figure}[p]
\centering
\pointcloudpanels{\plotModelNetWork}{\plotHeterogeneousWork}{\plotSwissWork}{\cloudweightedscale}{\weightedtimecoordinate}
\captionsetup{singlelinecheck=false,skip=6pt}
\caption{\captionCloudPair}
\label{fig:matched-hardware-work}
\end{figure}

On the S-surface to Swiss roll at \(n=2^{20}\), MuMOT certifies a relative cost gap of at most \(10^{-2}\) at \(T_{\rm hw}=0.692\) and \(1.07\)~TFLOP (red and red-orange points), compared with \(189\)~TFLOP for MOP with radius-two neighbourhood refinement (Appendix~\ref{par:mop-comparison}).
In the separate single-thread runs including preprocessing, MuMOT certifies \(10^{-2}\) at \(T_{\rm hw}=0.939\) and \(2.62\)~TFLOP (Figure~\ref{fig:runtime-by-size-hardware-work} and Appendix~\ref{sec:experiment-outcomes}).

\newcommand{\dotmarkgrid}[1]{\foreach \offset in {0,172.398,344.797,517.196}
    {\timegrid{\offset}{#1}{114.67}{3}}\foreach \tick in {0,4,...,16}
    \node[anchor=east,font=\FigureTick] at (43,{#1+114.67*\tick/16}) {\(\tick\)};}
\newcommand{\dotmarkaxis}[1]{\hbox{\begin{tikzpicture}[x=1bp,y=1bp,inner sep=0pt,font=\FigureTick]
    \path[use as bounding box] (0,0) rectangle (748.8,36);
    \foreach \offset in {0,172.398,344.797,517.196}
      {\timelabels{\offset}{28}{3}}
    \node[font=\FigureLabel] at (387.85,10) {\(#1\)};
  \end{tikzpicture}}}
\newcommand{\dotmarktime}{\timescalegrid{151.003}{18.8805}{-5}{-5,-3,-1,1,3}{line width=.65bp}\newcommand{\dotmarkrow}[4]{\hbox to 748.8bp{\hskip50.92bp\hbox to 673.86bp{\hfil\FigureTitle \(n=2^{##1}\)\hfil}\hfil}\hbox{\timepanel{\hspace*{45bp}\includegraphics[clip,viewport=45 ##2 725.32 ##3]{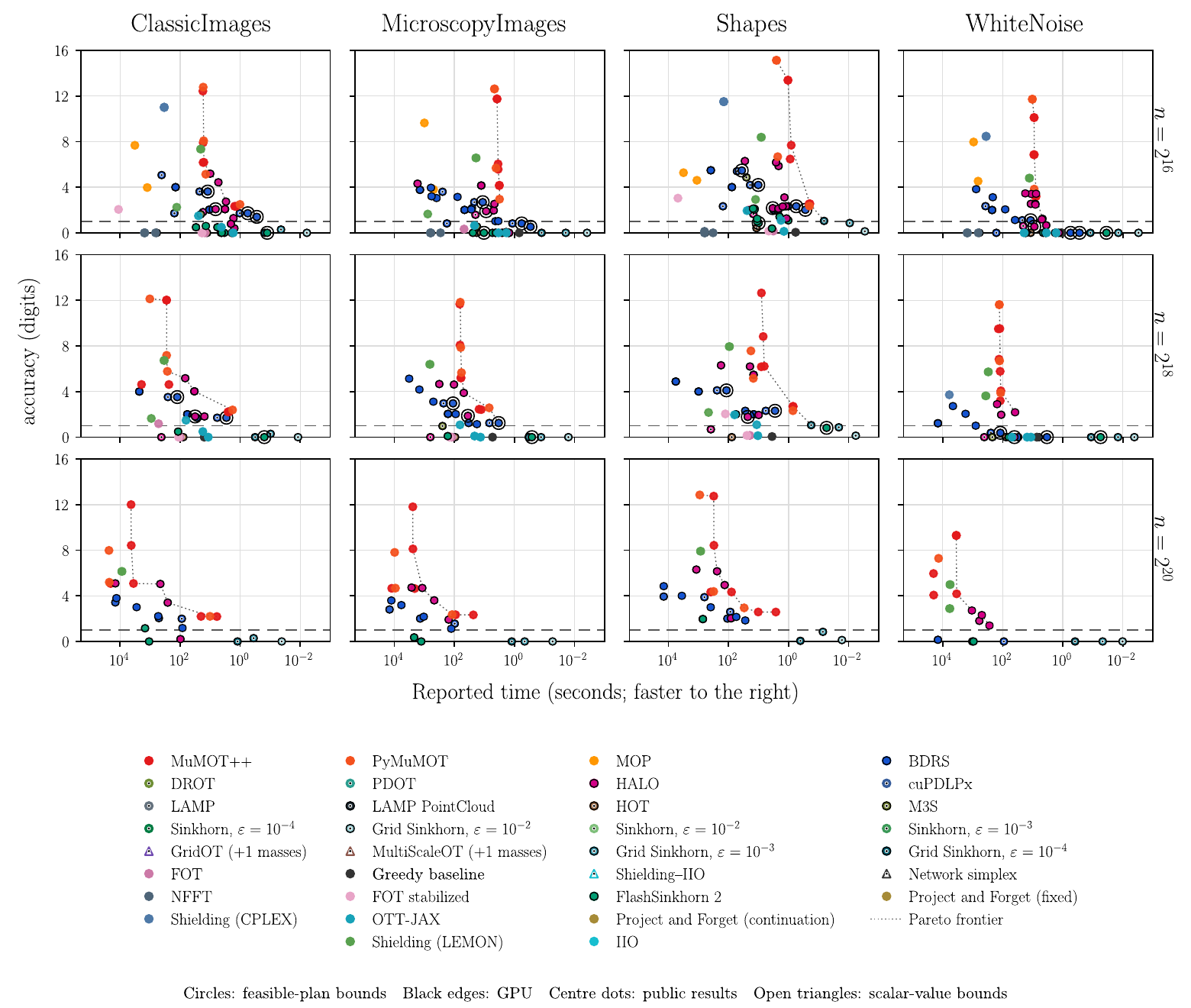}}{\dotmarkgrid{##4}\ifnum##1=16 \fasterarrow{50.92bp}\fi
      \ifnum##1=18 \node[rotate=90,font=\FigureLabel] at (20,64) {accuracy (digits)};\fi}}}\resizebox{\linewidth}{!}{\def\FigureScale{.625}\vbox{\offinterlineskip
    \dotmarkrow{16}{480.7}{608}{6.55}\vskip4bp
    \dotmarkrow{18}{352.2}{480.2}{6.63}\vskip4bp
    \dotmarkrow{20}{224}{351.7}{6.40}\dotmarkaxis{\walltimecoordinate}}}}
\newcommand{\dotmarkweightedtime}{\timescalegrid{156.406}{15.0698}{-7}{-7,-5,-3,-1,1,3}{line width=.52bp}\resizebox{\linewidth}{!}{\def\FigureScale{.625}\vbox{\offinterlineskip
    \hbox{\timepanel{\hspace*{45bp}\includegraphics[viewport=45 224 725.32 608,clip]{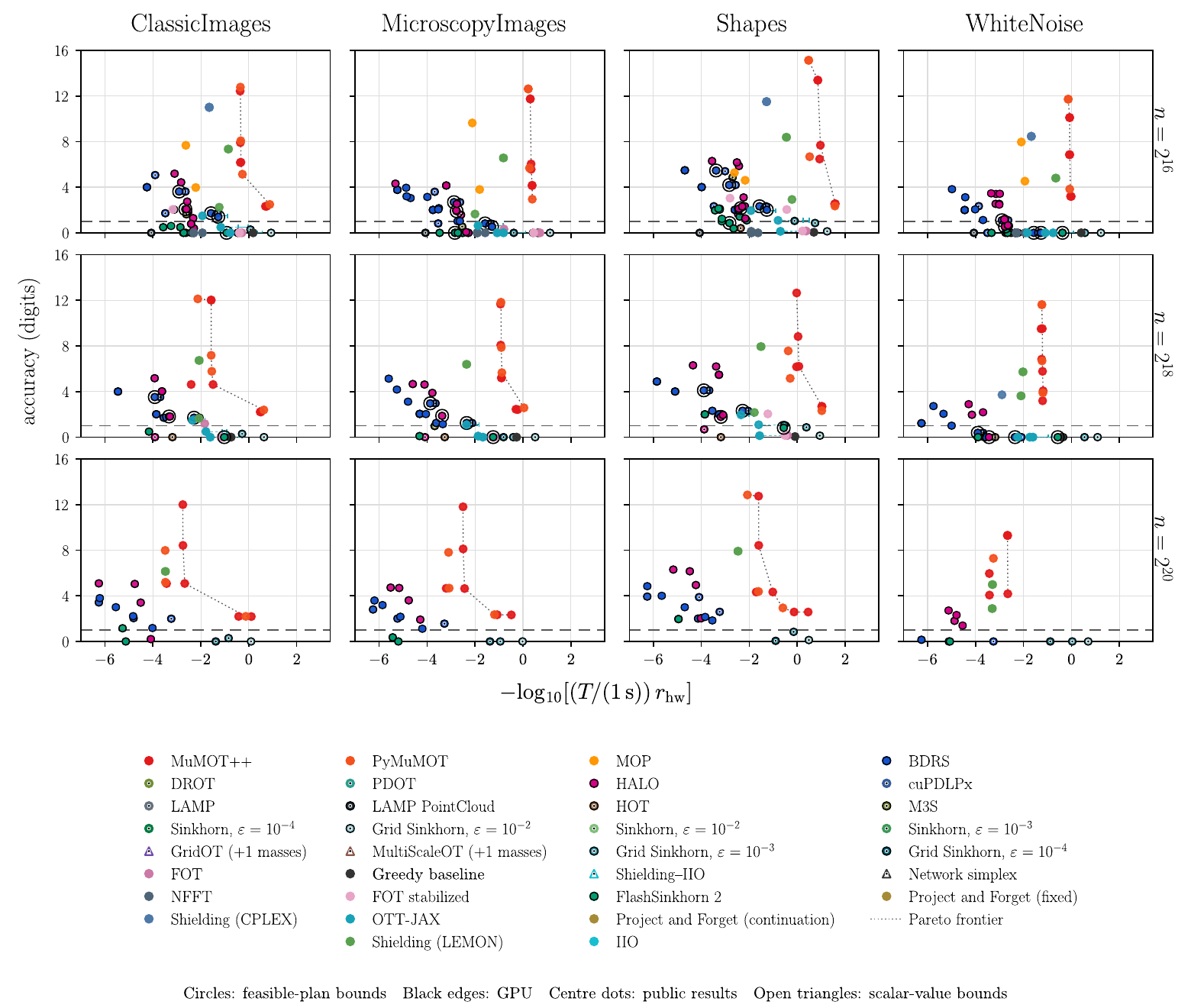}}{\foreach \bottom/\power in {263.25/16,134.83/18,6.40/20} {\dotmarkgrid{\bottom}\node[rotate=-90,font=\FigureLabel] at (735,{\bottom+57.335}) {\(n=2^{\power}\)};}
      \node[rotate=90,font=\FigureLabel] at (20,192) {accuracy (digits)};
      \fasterarrow{50.92bp}}}\dotmarkaxis{\weightedtimecoordinate}}}}
\newcommand{\dotmarkpanels}[1]{\captionsetup{skip=4pt}\newcommand{\imageclasstitle}[1]{\makebox[.23023\linewidth]{\benchmarktitle{##1}}}
\makebox[\linewidth][l]{\hspace*{.05754\linewidth}\imageclasstitle{ClassicImages}\imageclasstitle{MicroscopyImages}\imageclasstitle{Shapes}\imageclasstitle{WhiteNoise}}\par\smallskip
#1\par\medskip
\begingroup
\FigureLegend
\renewcommand{\arraystretch}{1.06}
\begin{tabular*}{.96\linewidth}{@{\extracolsep{\fill}}llll@{}}
\dotkey{E31A1C}{0}MuMOT++ & \dotkey{F4511E}{0}PyMuMOT & \dotkey{FF9700}{0}MOP & \dotkey{1554D1}{1}BDRS\\
\dotkey{D40087}{1}HALO & \dotkey{94643F}{2}HOT & \dotkey{758435}{2}M3S & \dotkey{25333D}{2}LAMP PointCloud\\
\dotkey{009E73}{1}FlashSinkhorn 2 & \dotkey{CC79A7}{0}FOT & \dotkey{E8A4C7}{0}FOT stabilized & \dotkey{93CAD0}{2}Grid Sinkhorn, $\varepsilon=10^{-2}$\\
\dotkey{333333}{0}Greedy baseline & \dotkey{4E6578}{0}NFFT & \dotkey{17A2B8}{0}OTT-JAX & \dotkey{3699AC}{2}Grid Sinkhorn, $\varepsilon=10^{-3}$\\
& \dotkey{4E79A7}{0}Shielding (CPLEX) & \dotkey{59A14F}{0}Shielding (LEMON) & \dotkey{006477}{2}Grid Sinkhorn, $\varepsilon=10^{-4}$\\
\end{tabular*}
\par\smallskip
\dotkey{DDDDDD}{1}GPU\qquad
\dotkey{DDDDDD}{3}H100\qquad
\dotkey{DDDDDD}{2}A100 (published)\qquad
\frontierkey
\par\endgroup
}
For each DOTmark pair in Figure~\ref{fig:public-hardware-work} we use a common lower bound for our runs and published results (Appendix~\ref{sec:imported-benchmark-assessment}).
On Shapes at \(n=2^{20}\), HALO attains \(\epsilon_{\rm bound}=6.99\times10^{-7}\) at \(T_{\rm hw}\approx30{,}100\)~TFLOP and MuMOT attains \(3.71\times10^{-9}\) at \(40.2\)~TFLOP.

\newcommand{\captionDotmarkPair}{Accuracy for images 1001 and 1002 in each DOTmark class.
From top to bottom, \(n=2^{16},2^{18},2^{20}\) pixels, with bilinear interpolation and integer rounding in the last row.
Time decreases tenfold per unit to the right.
Dotted lines join nondominated plans above or on the one-digit line (dashed).
Circles include feasible plans from incomplete groups and those missing the requested accuracy.
Black outlines mark GPU runs on the H100 (outer ring), A100 (centre dot)~\citep{xu2026bdrs} or RTX PRO 6000 Blackwell (all others).
For Grid Sinkhorn, \(\varepsilon\) denotes regularization.
For OTT-JAX the adjusted times use the full M3 Ultra rate and the capped bars show the range allowed by the recorded CPU times (Appendix~\ref{app:hardware-time}).
Supplementary Figure~2 includes smaller images.
\timingPair{fig:public-hardware-work}{fig:imported-benchmark-accuracy-time}}
\begin{figure}[!t]
\centering
\dotmarkpanels{\dotmarkweightedtime}
\captionsetup{singlelinecheck=false,skip=6pt}
\caption{\captionDotmarkPair}
\label{fig:public-hardware-work}
\end{figure}

\paragraph{Time at fixed requested accuracy.}
At \(n=2^{10}\) on ModelNet10, SWAP attains \(10^{-2}\) on the chair pair at \(T_{\rm hw}=3.94\)~TFLOP.
Over the ten classes its geometric mean bound is \(1.71\times10^{-2}\) and its geometric mean adjusted time is \(5.32\)~TFLOP.
The filled circle and the cross in Figure~\ref{fig:runtime-by-size-hardware-work} therefore refer to different tasks.

At \(n=2^{20}\) only MuMOT attains both \(10^{-6}\) and \(10^{-10}\) on all four benchmarks.
Its best DOTmark mean bound is \(3.90\times10^{-12}\), with \(5.03\times10^{-10}\) on WhiteNoise.

On the S-surface to Swiss roll in Figure~\ref{fig:runtime-by-size-hardware-work}, the red-orange series first certifies \(10^{-2}\) at level \(6\) and \(10^{-4}\) at level \(9\) for \(n=m=2^{16},2^{18},2^{20},2^{22}\), counting the root as level \(0\).
At the three largest sizes both certificates precede the singleton level.
The level alone does not determine the numbers of cells, simplex pivots or search nodes in Theorem~\ref{thm:cascade-work}.

\newcommand{\captionBySizePair}{Time versus the number \(n\) of points per cloud or pixels per image.
The requested accuracies in transport cost are \(10^{-2},10^{-4},10^{-6},10^{-10}\) in reading order within each group.
For each task, size and configuration, circles give the least time \(T\) to attain the requested accuracy or the corresponding adjusted time \(T_{\rm hw}\).
Otherwise crosses give final times for completed runs with the smallest valid bound, if any (Section~\ref{sec:reporting}).
We take geometric means over four DOTmark or ten ModelNet10 classes and show the chair pair separately.
P\&F denotes Project and Forget with fixed parameters or continuation.
Black outlines mark GPU runs, outer rings the H100 and black dashes linear growth.
S-surface to Swiss roll times for MuMOT include preprocessing on one M3 thread.
The three PyMuMOT crosses at \(\epsilon_{\rm tol}=10^{-10}\) correspond to final bounds \(\epsilon_{\rm bound}\approx 1.50\times10^{-10},\,3.51\times10^{-9},\,2.21\times10^{-8}\) for \(n=2^{18},2^{20},2^{22}\), respectively.
Figure~\ref{fig:peak-memory-by-size}(a) also shows the multithreaded runs at larger \(n\).
\timingPair{fig:runtime-by-size-hardware-work}{fig:matched-accuracy-runtime-by-size}}
\begin{figure}[p]
\centering
\newcommand{\runtimegroup}[4]{\begin{scope}[shift={(#1,#2)}]
      \node[font=\FigureTitle] at (100,-9) {#3};
      \foreach \row in {0,92.07}{
        \foreach \power in {-3,-1,...,7}
          \node[anchor=east] at (-3,{\row+2.82+7.051*(7-\power)}) {\(10^{\power}\)};}
      \foreach \col in {0,106.16}{
        \foreach \x/\power in {#4}
          \node at ({\col+\x},177) {\(2^{\power}\)};
        \node[font=\FigureLabel] at ({\col+47},186) {\(n\)};}
      \foreach \x/\y/\power in {91/74/2,197/74/4,91/166/6,197/166/10}
        \node[anchor=east,font=\FigureNote,fill=white,inner sep=1bp] at (\x,\y) {\(\epsilon_{\rm tol}=10^{-\power}\)};
    \end{scope}}
\begin{tikzpicture}[x=1bp,y=-1bp,inner sep=0pt,outer sep=0pt,font=\FigureTick]
  \node[anchor=north west] at (0,0) {\includegraphics[trim=0 262bp 0 0,clip]{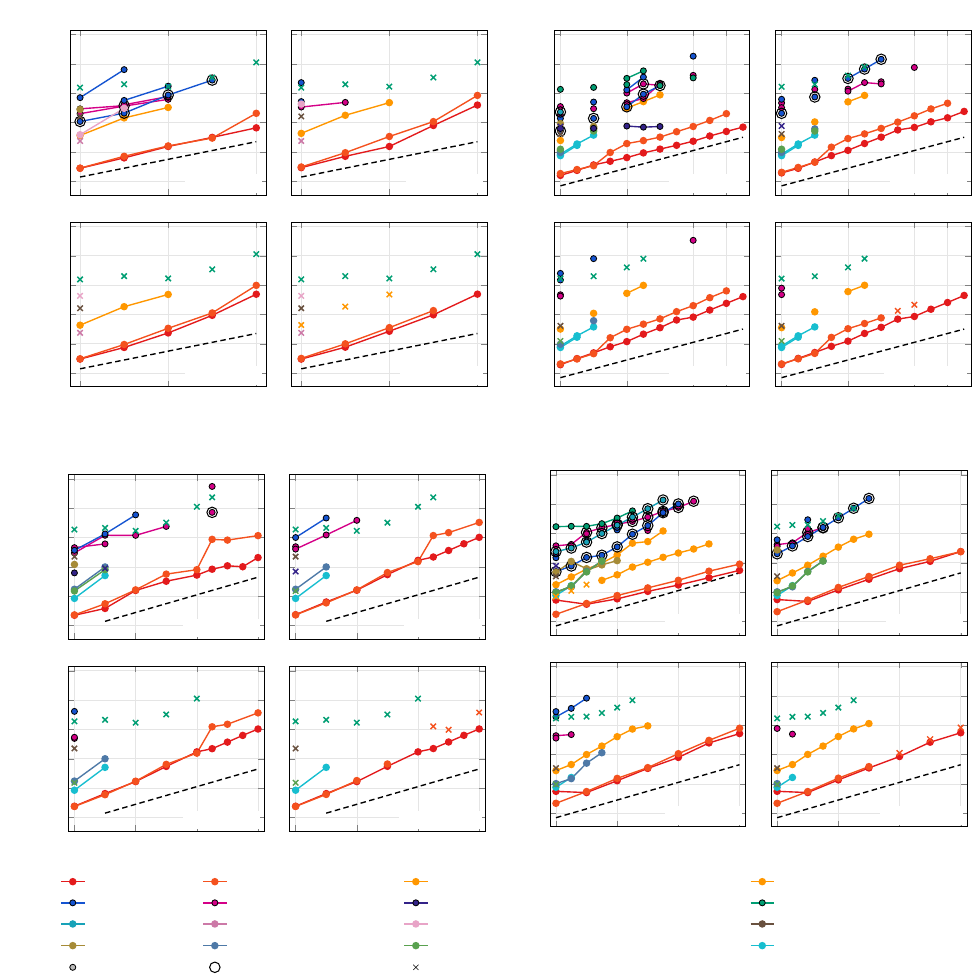}};
  \runtimegroup{33.69}{14.58}{DOTmark}{4.75/12,47.04/16,89.32/20}
  \runtimegroup{265.87}{14.58}{ModelNet10}{3.13/10,35/14,66.86/18,82.79/20}
  \foreach \y in {54.04,146.11}
    \node[rotate=90,font=\FigureLabel] at (8,\y) {\(T_{\rm hw}\) (TFLOP)};
\end{tikzpicture}
\par\medskip
\begin{tikzpicture}[x=1bp,y=-1bp,inner sep=0pt,outer sep=0pt,font=\FigureTick]
  \node[anchor=north west] at (0,211) {\includegraphics[trim=0 53bp 0 211bp,clip]{figures/hardware_work_runtime_by_size_paths.pdf}};
  \runtimegroup{32.85}{227.84}{Heterogeneous measures}{2.88/10,32.27/14,61.64/18,91.02/22}
  \runtimegroup{263.98}{225.80}{S-surface to Swiss roll}{2.88/10,32.27/14,61.64/18,91.02/22}
  \foreach \y in {267.30,359.37}
    \node[rotate=90,font=\FigureLabel] at (8,\y) {\(T_{\rm hw}\) (TFLOP)};
\end{tikzpicture}
\par\medskip
\raisebox{-0sp}[3771822sp][0sp]{\makebox[24411754sp][l]{\includegraphics{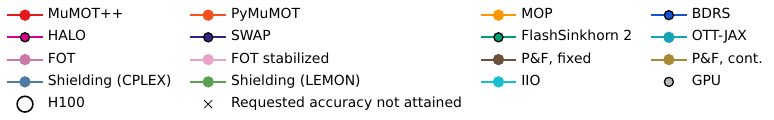}}}
\captionsetup{singlelinecheck=false,skip=6pt}
\caption{\captionBySizePair}
\label{fig:runtime-by-size-hardware-work}
\end{figure}

\begin{samepage}
\paragraph{Effect of the hardware.}
Adjusting for hardware can reverse the ordering of the methods.
For the S-surface to Swiss roll at \(n=2^{16}\), BDRS on an H100 attains \(10^{-2}\) sooner than MOP on one M3 core (Figure~\ref{fig:matched-accuracy-runtime-by-size}).
The adjusted times are \(3{,}386\) and \(10.6\)~TFLOP, respectively (Figure~\ref{fig:runtime-by-size-hardware-work}).
On the heterogeneous measures at \(n=2^{12}\), the ratio of \(T_{\rm hw}\) for BDRS on one RTX PRO 6000 Blackwell to that for MuMOT++ on one M3 core is about \(1.20\times10^5\) at \(10^{-2}\) and \(5.32\times10^5\) at \(10^{-4}\).

\end{samepage}

\paragraph{Time and memory at large sample sizes.}
For the S-surface to Swiss roll, MuMOT attains two digits of accuracy at \(n=2^{30}\) with \(T_{\rm hw}\approx 18{,}600\)~TFLOP and peak memory through certification of \(310.69\)~GiB on sixteen M3 Ultra threads (Figure~\ref{fig:peak-memory-by-size}(a)).
The thread count varies with \(n\), so the fitted log-log slopes can differ between the two time scales.
In Figure~\ref{fig:peak-memory-by-size}(b) we count peak resident memory once per run, including process and library overheads.
We measure the peak over the observed part of the run, which can extend beyond the first certificate.
At \(n=2^{20}\) the maxima across the four benchmarks range from \(4.20\) to \(5.37\)~GiB (solid curves) and from \(6.68\) to \(8.60\)~GiB (dashed curves).

\newcommand{\captionMemoryPair}{\textup{(a)} S-surface to Swiss roll, time to \(10^{-2}\) (top) and \(10^{-4}\) (bottom).
We use one M3 thread through \(2^{22}\), up to twelve M1 Ultra threads at \(2^{26}\), then eight and sixteen M3 Ultra threads at \(2^{27}\) and \(2^{30}\).
Only the runs at the largest size use FP32 (Appendix~\ref{sec:experiment-outcomes}).
We fit log-log slopes \(\alpha\) over the largest \(\lceil k/2\rceil\) of each curve's \(k\) sizes.
\par
\textup{(b)} Peak resident memory over all requested accuracies.
Curves join maxima at each \(n\) for PyMuMOT (circles) and MuMOT++ (squares).
Smaller symbols give the other runs.
Daggers mark peaks through \(10^{-2}\) (heterogeneous, \(2^{22}\)) or interruption (S-surface to Swiss roll, \(2^{26}\)).
Black dashes show linear growth.
\timingPair{fig:peak-memory-by-size}{fig:peak-memory-by-size-wall}}
\newsavebox{\memoryplot}
\newcommand{\swissTimeAndMemory}[5]{\definecolor{memDot}{HTML}{555555}
\definecolor{memModel}{HTML}{1769A6}
\definecolor{memHetero}{HTML}{8251A0}
\definecolor{memSwiss}{HTML}{008269}
\sbox{\memoryplot}{\resizebox{.65\linewidth}{!}{\def\FigureScale{.742}\begin{tikzpicture}
\pgfplotsset{
  mem cpp/.style={dashed,line width=1.15pt,mark=square*,mark size=2.96pt,
    mark options={solid,fill=white,line width=1.16pt}},
  mem py/.style={solid,line width=1.18pt,mark=*,mark size=2.54pt,
    mark options={solid,draw=white,line width=.43pt}},
  mem runs/.style={only marks,mark size=1.65pt,line width=.8pt},
  mem other cpp/.style={mem runs,mark=square},
  mem other py/.style={mem runs,mark=o},
  mem group/.style={color=##1},
}
\begin{axis}[name=memory,
  scale only axis,width=356pt,height=290pt,
  xmode=log,log basis x=2,ymode=log,log basis y=2,
  xmin=625,xmax=1640000000,ymin=.024,ymax=2550,
  xlabel={$n$},ylabel={Peak resident memory (GiB)},
  xtick={1024,4096,16384,65536,262144,1048576,4194304,16777216,67108864,268435456,1073741824},
  xticklabels={$2^{10}$,$2^{12}$,$2^{14}$,$2^{16}$,$2^{18}$,$2^{20}$,$2^{22}$,$2^{24}$,$2^{26}$,$2^{28}$,$2^{30}$},
  ytick={.03125,.0625,.125,.25,.5,1,2,4,8,16,32,64,128,256,512,1024,2048},
  yticklabels={$0.03125$,$0.0625$,$0.125$,$0.25$,$0.5$,$1$,$2$,$4$,$8$,$16$,$32$,$64$,$128$,$256$,$512$,$1024$,$2048$},
  tick align=outside,major tick length=2.4pt,minor tick num=0,
  major grid style={black!13,line width=.36pt},grid=major,
  axis line style={black!55},tick style={black!55},
  legend style={font=\FigureLegend,at={(.022,.956)},anchor=north west,draw=none,fill=white,
     inner sep=5pt,row sep=3pt,column sep=5pt},
  legend cell align=left,
]
\addlegendimage{memHetero,line width=3.4pt}
\addlegendentry{Heterogeneous measures}
\addlegendimage{memDot,line width=3.4pt}
\addlegendentry{DOTmark}
\addlegendimage{memModel,line width=3.4pt}
\addlegendentry{ModelNet10}
\addlegendimage{memSwiss,line width=3.4pt}
\addlegendentry{S-surface to Swiss roll}
\peakMemorySeries
\node[anchor=south,yshift=3pt,inner sep=0pt,font=\FigureLabel,text=memHetero]
  at (axis cs:4194304,19.29693604) {$\dagger$};
\node[anchor=south,yshift=5pt,inner sep=0pt,font=\FigureLabel,text=memSwiss]
  at (axis cs:67108864,38.3959198) {$\dagger$};
\end{axis}
\node[anchor=south east,font=\FigureLegend,
      inner sep=6pt,fill=white] at ([xshift=-10pt,yshift=14pt]memory.south east)
  {\shortstack[l]{\tikz[baseline=2pt]\draw[dashed,line width=1.15pt,mark=square*,mark size=2.96pt,
      mark options={solid,fill=white,line width=1.16pt}]
     plot[mark indices={2}] coordinates {(0,5pt) (17pt,5pt) (34pt,5pt)};\enspace MuMOT++\\[5pt]
    \tikz[baseline=2pt]\draw[line width=1.18pt,mark=*,mark size=2.54pt]
     plot[mark indices={2}] coordinates {(0,5pt) (17pt,5pt) (34pt,5pt)};\enspace PyMuMOT}};
\end{tikzpicture}}}
\begin{minipage}[t]{.33\linewidth}
\centering
\benchmarktitle{(a) S-surface to Swiss roll}\par\smallskip
\resizebox*{!}{\dimexpr\ht\memoryplot+\dp\memoryplot\relax}{\def\FigureScale{0.691}\begin{tikzpicture}
\definecolor{swissCpp}{HTML}{E31A1C}
\definecolor{swissPy}{HTML}{F4511E}
\pgfplotsset{
  swiss cpp/.style={color=swissCpp,solid,line width=1pt,mark=square*,mark size=2.35pt,
    mark options={solid,draw=swissCpp,fill=swissCpp,line width=.7pt}},
  swiss py/.style={color=swissPy,solid,line width=1pt,mark=*,mark size=2.2pt},
}
\begin{groupplot}[
  group style={group size=1 by 2,vertical sep=17pt,
    xlabels at=edge bottom,xticklabels at=edge bottom,
    ylabels at=edge left,yticklabels at=edge left},
  scale only axis,width=165pt,height=148pt,
  xmode=log,ymode=log,log basis x=2,log basis y=10,
  xmin=512,xmax=2147483648,ymin=#1,ymax=50000,
  xlabel={\(n\)},ylabel={#2},
  xtick={1024,16384,262144,4194304,67108864,1073741824},
  xticklabels={$2^{10}$,$2^{14}$,$2^{18}$,$2^{22}$,$2^{26}$,$2^{30}$},
  ytick={1e-3,1e-2,1e-1,1,1e1,1e2,1e3,1e4},
  grid=major,major grid style={black!13,line width=.36pt},
  axis line style={black!55},tick style={black!55},
  tick align=outside,major tick length=2.4pt,minor tick num=0,
  legend style={at={(.02,.988)},anchor=north west,
    draw=none,fill=white,font=\FigureLegend,inner sep=1pt,row sep=.6pt},
  legend image post style={xscale=.8},legend cell align=left,
]
\nextgroupplot
\swissTimeTwoFull
\addlegendentry{MuMOT++ \(\alpha{=}#3\)}
\addlegendentry{PyMuMOT \(\alpha{=}0.91\)}
\nextgroupplot
\linearTimeGuide[#5]{4096}{134217728}
\swissTimeFourFull
\addlegendentry{MuMOT++ \(\alpha{=}#4\)}
\addlegendentry{PyMuMOT \(\alpha{=}0.92\)}
\end{groupplot}
\foreach \panel/\power in {c1r1/2,c1r2/4}
  \node[anchor=south east,font=\FigureNote,fill=white,
    inner sep=2pt] at ([xshift=-4pt,yshift=4pt]group \panel.south east)
    {\(\epsilon_{\rm tol}=10^{-\power}\)};
\end{tikzpicture}}
\end{minipage}\hfill
\begin{minipage}[t]{.65\linewidth}
\centering
\benchmarktitle{(b) Peak resident memory}\par\smallskip
\usebox{\memoryplot}
\end{minipage}}
\FloatBarrier
\begingroup
\setlength{\intextsep}{5pt}
\begin{figure}[H]
\centering
\renewcommand{\swissFactor}[1]{*\ifnum#1<67108864 .1312\else\ifnum#1=67108864 (12*.1024)\else\ifnum#1=134217728 (8*.1312)\else (16*.1312)\fi\fi\fi}
\renewcommand{\swissGuideDivisor}{(262144/.1312)}
\swissTimeAndMemory{.001}{\(T_{\rm hw}\) (TFLOP)}{1.52}{1.33}{(65536/.1312)}
\captionsetup{singlelinecheck=false,skip=5pt}
\caption{\looseness=-1\captionMemoryPair}
\label{fig:peak-memory-by-size}
\end{figure}
\endgroup

\FloatBarrier

\subsection{Embedded surfaces, ambient noise and nonuniform masses}
\label{sec:swiss128}

\begingroup
\setlength{\abovedisplayskip}{5pt plus 2pt minus 2pt}
\setlength{\belowdisplayskip}{5pt plus 2pt minus 2pt}
We embed the surfaces isometrically in higher dimensions and time MuMOT as noise obscures their low-dimensional structure.
Machines and concurrent workloads vary, so we compare trends within each experiment.
For the centred samples in~\eqref{eq:s-swiss-surfaces} and a Haar \(3\)-frame \(Q\) in \(\R^{128}\), set \[ X_i\coloneqq Qx_i+\sigma\xi_i,\qquad Y_k\coloneqq Qy_k+\sigma\eta_k,\qquad \sigma\in\{0,10^{-4},10^{-3},10^{-2}\}, \] with independent standard Gaussian vectors \(\xi_i,\eta_k\) in \(\R^{128}\), independent of \(Q\) and the samples.
We use the same draws for all \(\sigma\).
Since \(Q^\top Q=I_3\), the embedding preserves all costs before adding noise, whose root mean squared displacement is \(\sqrt{128}\,\sigma\).
\par\endgroup

\newcommand{\timingChart}[3]{\resizebox{#1}{!}{\begin{tikzpicture}[x=1bp,y=1bp]
      \node[anchor=south west,inner sep=0pt,outer sep=0pt] at (0,0) {#2};
      #3\end{tikzpicture}}}
\newcommand{\captionNoisePair}{S-surface to Swiss roll in \(\R^{128}\), from preprocessing to the first certificate for each requested $\epsilon_{\mathrm tol}$.
\par\textbf{(a) Top.} We vary the noise level \(\sigma\).
For \(\sigma=0,10^{-4},10^{-3},10^{-2}\), the curves are orange, ochre, light green and dark green for cover trees, and red, pink, magenta and purple for \(k\)-means partitions.
\par\textbf{(b) Bottom.} We compare uniform masses (circles) with random masses (squares) at \(\sigma=0\) and \(\epsilon_{\rm tol}=10^{-4}\).
Black dashes indicate linear growth in \(n\).
Log-log slopes \(\alpha\) use the largest \(\lceil k/2\rceil\) of each curve's \(k\) sizes.
\timingPair{fig:swiss128}{fig:swiss128-wall}}
\newcommand{\captionAmbientPair}{S-surface to Swiss roll under isometric embeddings in \(\R^D\), \(n=2^{16}\), \(m=2^{17}\), uniform masses, no noise.
Times are on one M3 Ultra thread per run, up to four runs at once on the same machine.
We fit log-log slopes \(\alpha\) over \(D=64,128,256,512,1024\).
Black dashes show linear growth in \(D\).
\timingPair{fig:swiss-ambient-time}{fig:swiss-ambient-time-wall}}
\begingroup
\setlength{\textfloatsep}{10pt plus 2pt minus 2pt}
\begin{figure}[!t]
\centering
\begin{minipage}[c]{\SwissPlotWidth\textwidth}
\includegraphics[trim=0 4bp 0 2bp,clip,width=\linewidth]{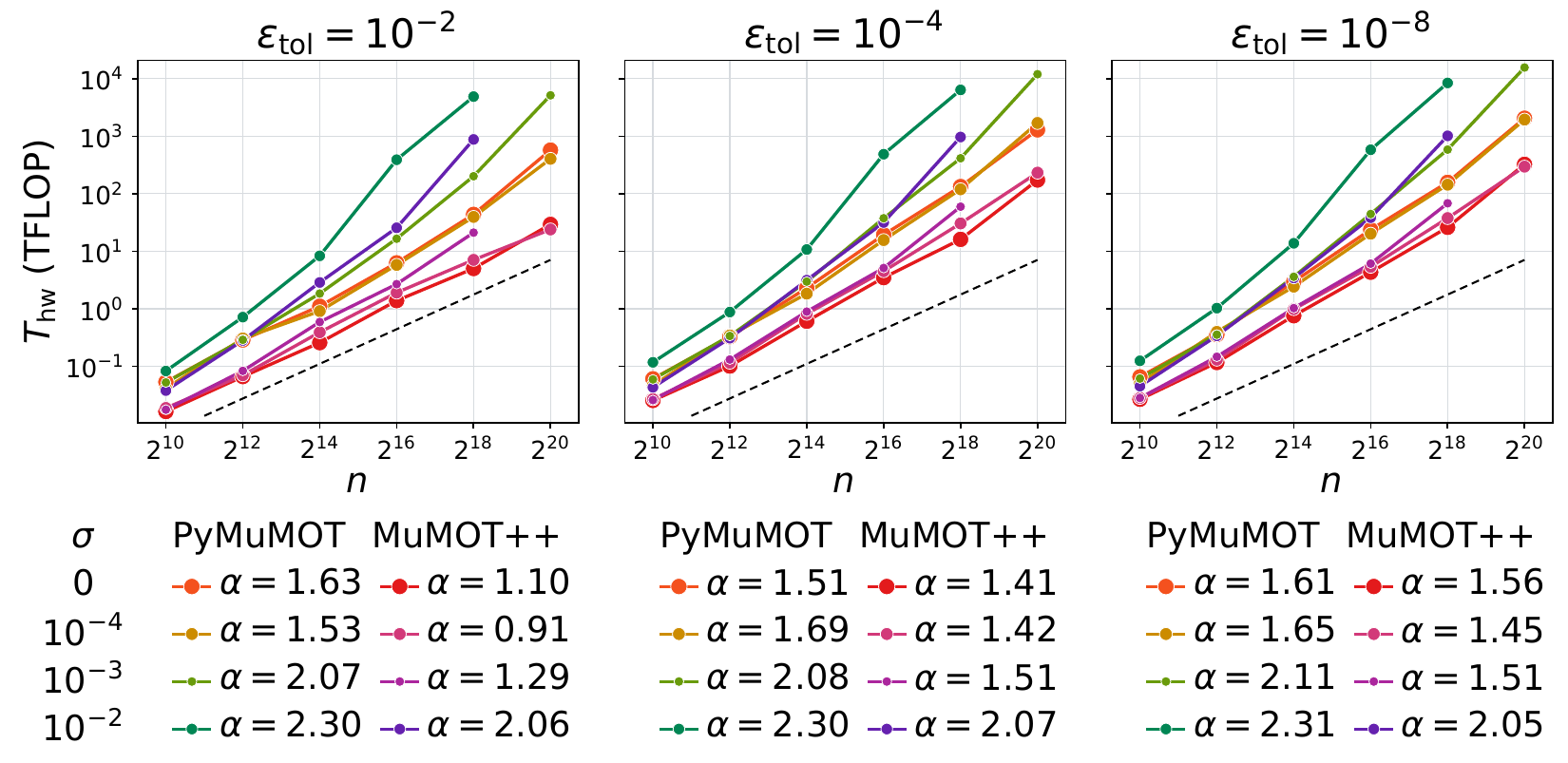}\par
\nointerlineskip
\includegraphics[trim=0 14bp 0 3bp,clip,width=\linewidth]{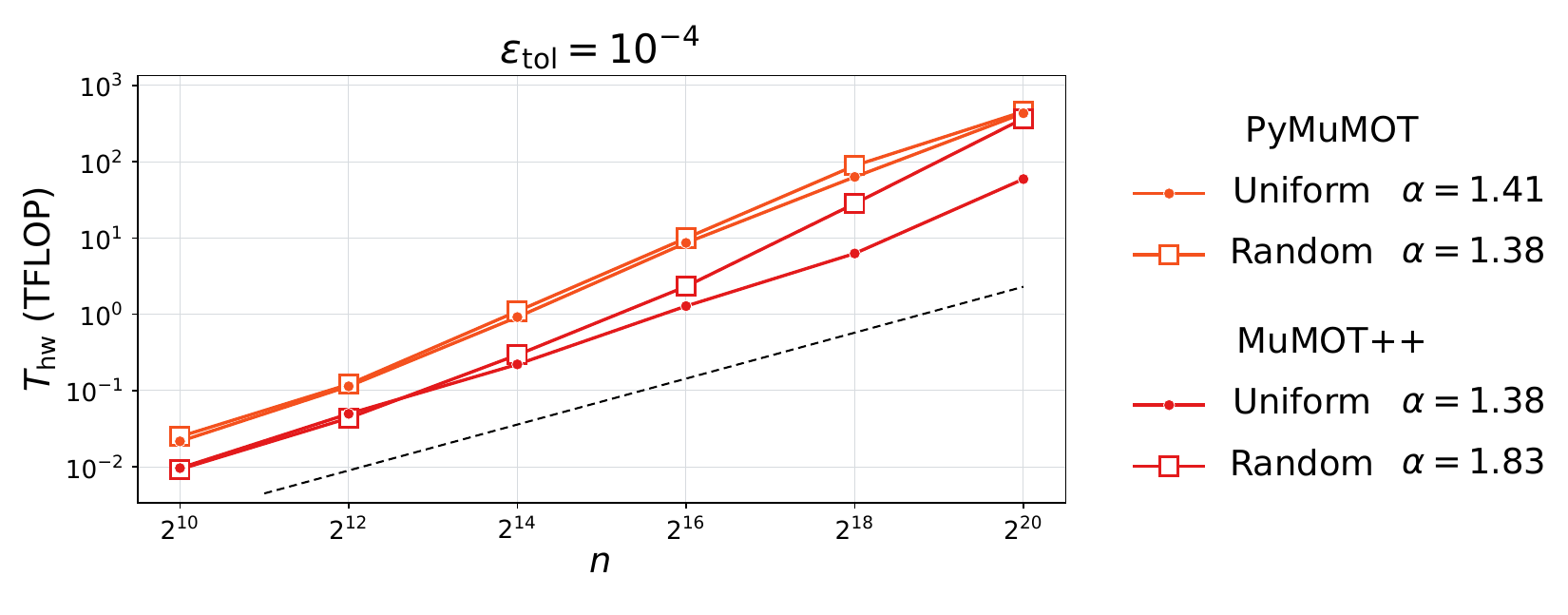}
\end{minipage}\hfill
\begin{minipage}[c]{.34\textwidth}
\captionsetup{skip=0pt,singlelinecheck=false}
\caption{\captionNoisePair}
\label{fig:swiss128}
\end{minipage}
\end{figure}

Figure~\ref{fig:swiss128}(a) uses uniform masses, squared distance and \(n=m=2^k\) with \(k=10,12,\ldots,20\).
At \(n=2^{12}\) and \(\epsilon_{\rm tol}=10^{-8}\), increasing \(\sigma\) from zero to \(10^{-2}\) nearly triples \(T_{\rm hw}\), from \(0.36\) to \(1.03\)~TFLOP with cover trees and from \(0.12\) to \(0.34\)~TFLOP with \(k\)-means.
At \(n=2^{20}\) and \(\sigma=10^{-4}\), MuMOT with \(k\)-means certifies \(10^{-2}\) at \(T_{\rm hw}=24.0\)~TFLOP.
With cover trees at the same size and \(\sigma=10^{-3}\), we certify \(10^{-4}\) at \(T_{\rm hw}\approx11{,}940\)~TFLOP and \(10^{-8}\) at \(15{,}612\)~TFLOP.

Both parametrizations in~\eqref{eq:s-swiss-surfaces} have continuous derivatives of rank two, including at \(\theta=0\) on the S-surface.
The parameter squares therefore admit finite covers by bi-Lipschitz patches.
By Appendix~\ref{sec:quantization-details},~\eqref{eq:packing} holds with \(d=2\) when the centres are \(h_j\)-separated and lie within \(h_j/8\) of their respective embedded surfaces.
A Gaussian standard deviation alone gives no such uniform bound.

\medskip\noindent\textbf{Nonuniform masses.}
At \(\sigma=0\) we compare uniform masses with independent uniform draws from \([1/2,1]\), independent of the locations and normalized separately on each cloud (Figure~\ref{fig:swiss128}(b)).
At~\(n=2^{20}\) and \(\epsilon_{\rm tol}=10^{-4}\), random masses increase \(T_{\rm hw}\) from \(431\) to \(454\)~TFLOP (orange) and from \(59.1\) to \(368\)~TFLOP (red).
At \(108.9\)~GiB we stopped the orange-square run (\(\epsilon_{\rm bound}=6.31\times10^{-5}\)).

Storing \(D\) coordinate differences per allowed pair contributed to this peak (Appendix~\ref{sec:proof-complexity}).
With uniform masses at \(n=2^{20}\), batching at most \(2^{16}\) pairs reduced peak memory through \(10^{-6}\) from \(61.14\) to \(13.67\)~GiB and \(T_{\rm hw}\) from \(652\) to \(619\)~TFLOP.
Both runs gave \(\epsilon_{\rm bound}=6.09\times10^{-7}\).

\FloatBarrier

\medskip\noindent\textbf{Dependence on ambient dimension.}
For \(D=2^k\), \(k=2,\ldots,10\), we orthonormalize the columns of the first \(D\) rows of one \(1024\times3\) standard Gaussian matrix.
We use this isometry to embed the same two samples with \(n=2^{16}\), \(m=2^{17}\), uniform masses and no noise.
The isometry preserves all costs, and the cell counts on the solid curves of Figure~\ref{fig:swiss-ambient-time} are unchanged at every level.
The work per distance grows as \(O(D)\), the affine fits can take \(O(D^2N)\) work and the number of nodes visited can change (Appendix~\ref{sec:proof-complexity}).
At \(\epsilon_{\rm tol}=10^{-4}\), increasing \(D\) from \(4\) to \(1024\) increases \(T_{\rm hw}\) from \(2.39\) to \(242\)~TFLOP (solid) and from \(1.24\) to \(13.5\)~TFLOP (dashed).

\begingroup
\setlength{\intextsep}{5pt}
\begin{figure}[H]
\centering
\includegraphics[trim=0 4bp 0 8bp,clip,width=\linewidth]{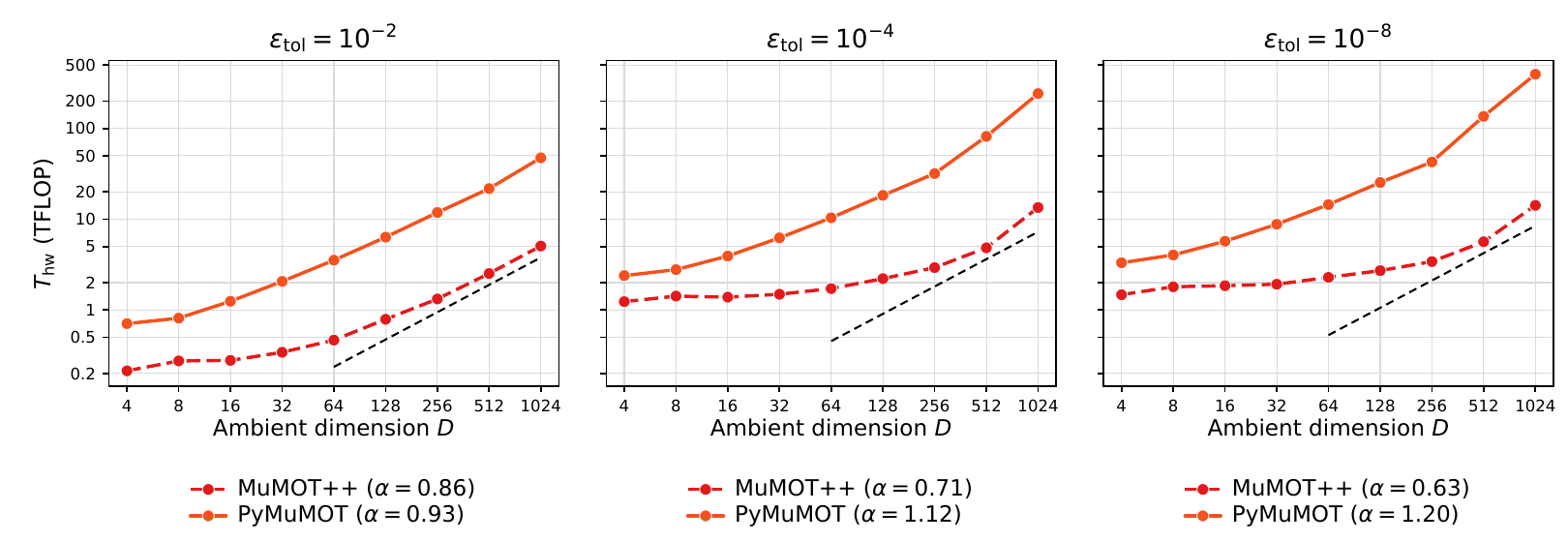}
\captionsetup{skip=5pt}
\caption{\captionAmbientPair}
\label{fig:swiss-ambient-time}
\end{figure}
\FloatBarrier
\endgroup

\clearpage
\endgroup
\subsection{Gaussian mixtures in 64 dimensions}
\label{sec:gaussian-mixtures-64}
In \(\R^D\), \(D=64\), we sample \(n\) points of mass \(1/n\) from each of two equally weighted mixtures of ten Gaussians with covariance \(0.15^2 I_D/D\).
The means are \(m_j\) and \(m_j+\delta_j\), with independent \(m_j\sim\mathcal N(0,9I_D/D)\) and \(\delta_j\sim\mathcal N(0,0.25^2I_D/D)\).
For rank four we project the same deviations onto a uniform random four-dimensional subspace per component, reducing the root mean squared radius from \(0.15\) to \(0.0375\).
We supply the projected coordinates in single precision (Appendix~\ref{sec:benchmark-configurations}).

\newcommand{\captionMixturesPair}{Gaussian mixtures in \(\R^{64}\) of rank \(64\) (top) and \(4\) (bottom).
For each method, rank and size, filled markers give the least \(T_{\rm hw}\) to attain each requested accuracy.
Otherwise a cross gives the final time of the completed run with the smallest valid bound, if any (Section~\ref{sec:reporting}).
Log-log slopes \(\alpha\) use \(n=2^{14},2^{16}\).
Black outlines mark GPUs (outer ring for H100) and black dashes linear growth.
\timingPair{fig:gaussian-mixtures-64}{fig:gaussian-mixtures-64-wall}}
\begin{figure}[!t]
\centering
\includegraphics[width=\linewidth]{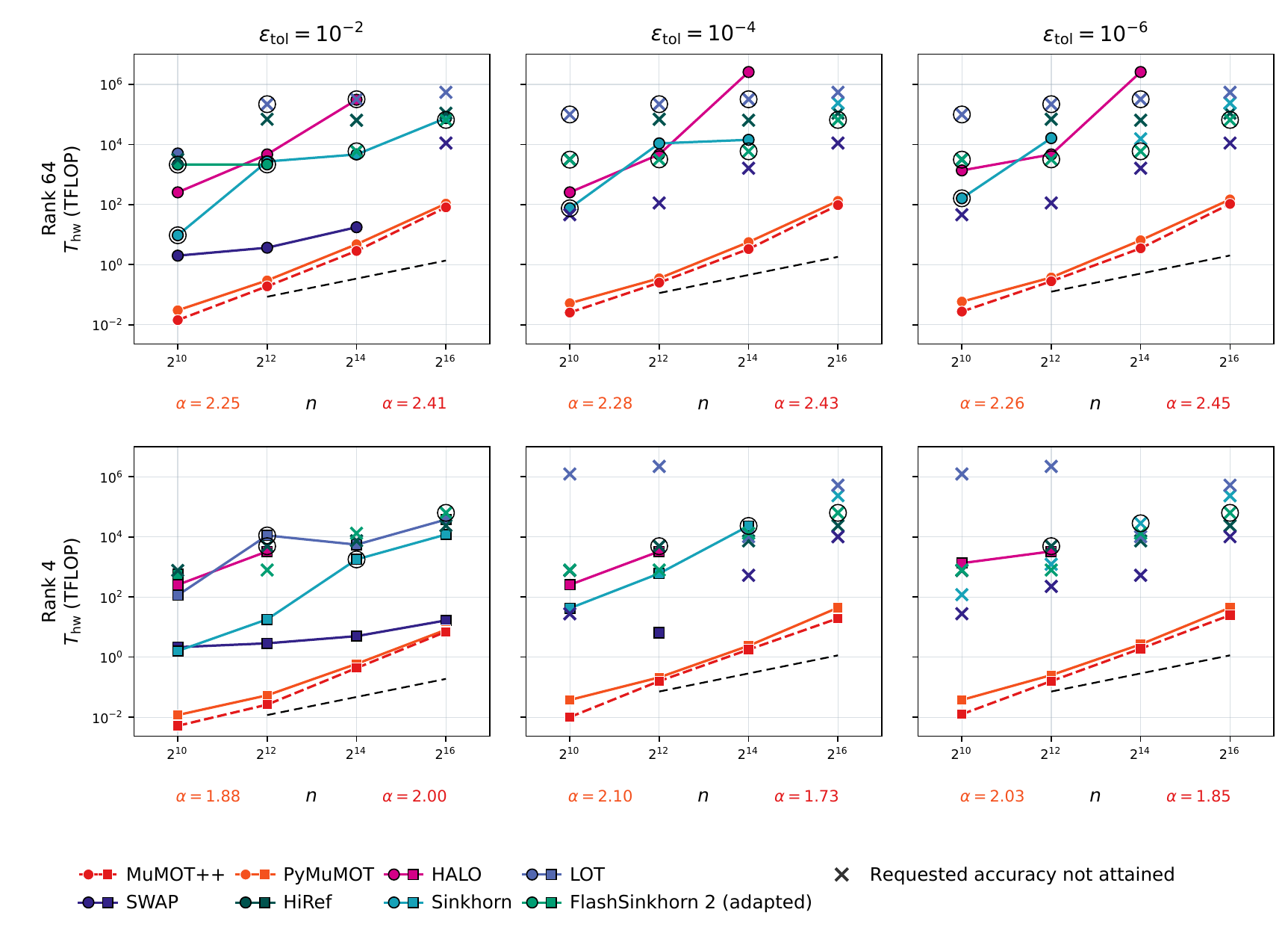}
\captionsetup{singlelinecheck=false}
\caption{\captionMixturesPair}
\label{fig:gaussian-mixtures-64}
\end{figure}
At \(n=2^{16}\) and \(\epsilon_{\rm tol}=10^{-6}\), reducing the rank from \(64\) to \(4\) reduces \(T_{\rm hw}\) from \(105\) to \(24.8\)~TFLOP for MuMOT++ and from \(148\) to \(44.0\)~TFLOP for PyMuMOT (Figure~\ref{fig:gaussian-mixtures-64}).
An earlier MuMOT run allowing global dual refinement before singletons took \(666\)~TFLOP on the same full-rank input.

\FloatBarrier

\subsection{Intrinsic transport on Earth: ``migration'' from Europe to the United States}
\label{sec:sphere-geodesic}

In each region we sample \(n\) points of mass \(1/n\) from the 2020 population density.
For unit vectors \(x,y\) let \(\rho(x,y)\coloneqq 6371\arccos(x^\top y)\) be the great-circle distance in km.
Over matchings, \(W_1\) is the minimum mean distance and \(W_2\) the minimum root mean square distance.

\begin{samepage}
For \(n=512\) and cost \(\rho^2\) the plan uses \(25\) cell pairs at level \(2\) and \(94\) at level \(3\) (Figure~\ref{fig:sphere-geodesic}(c,f)).
Of these \(94\), \(19\) carry \(97/512\) of the mass between children whose parents exchanged none.
The matchings in~(h,i) share only \(8\) pairs.
For \(W_1\) no arcs cross transversely, since exchanging destinations would strictly reduce their total length.
For \(W_2\) we find \(13{,}891\) crossing pairs.
\par\end{samepage}

At \(n=10^6\) the median times for \(W_1\) and \(W_2\) are \(395.71\) and \(146.55\)~s for MuMOT++, and \(2{,}761\) and \(381.77\)~s for PyMuMOT, respectively (Appendix~\ref{sec:earth-protocol}).

\begingroup
\setlength{\intextsep}{6pt}
\captionsetup{skip=6pt}
\begin{figure}[H]
\centering
\includegraphics[width=.965\linewidth]{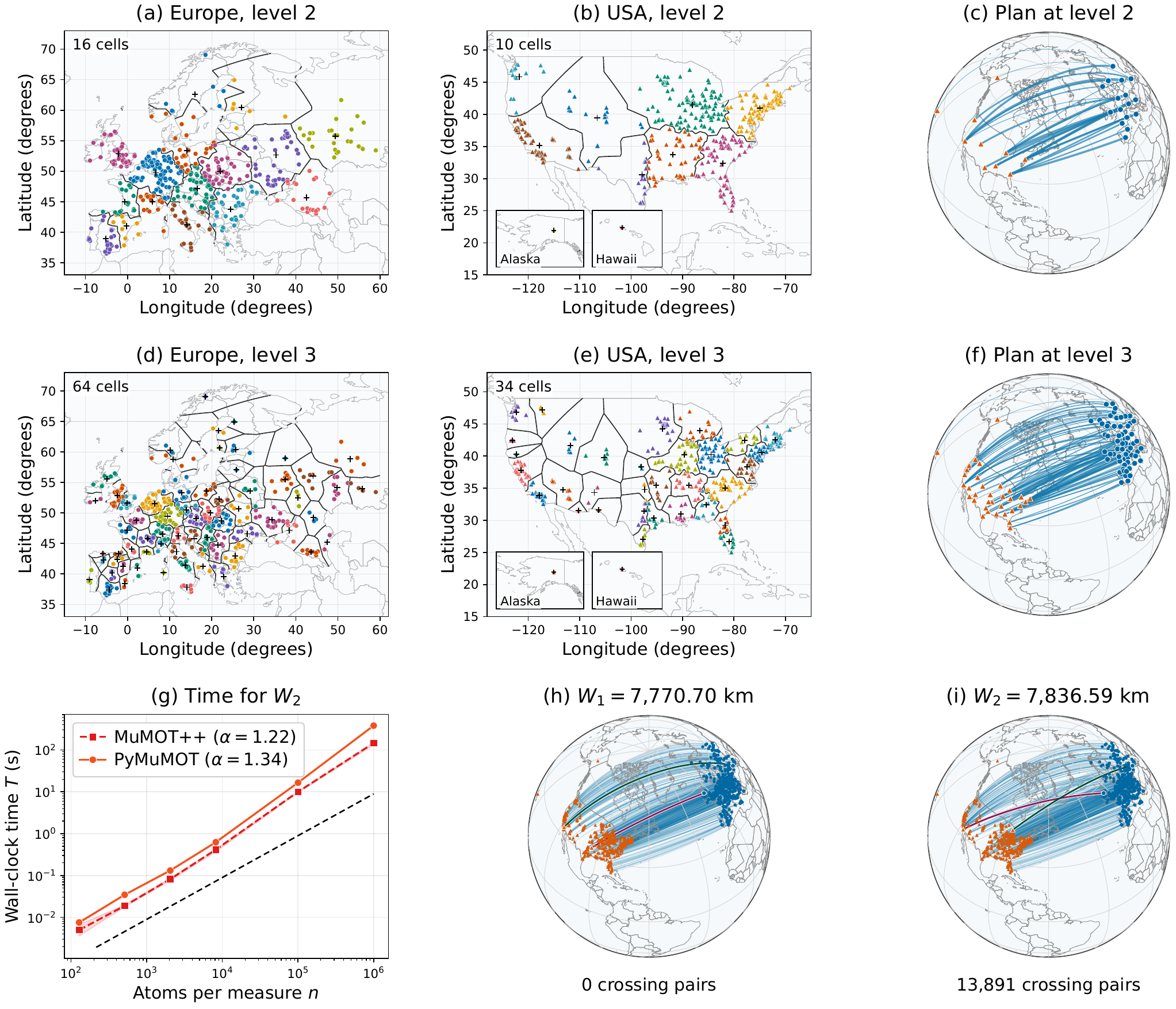}
\caption{Population-weighted transport from Europe to the United States.
(a--f)~PyMuMOT for \(\rho^2\).
Colours distinguish cells, crosses mark centres and arc widths scale as the square root of transported mass.
(g)~Wall-clock times for \(W_2\) on one M2 Ultra thread (medians and ranges over three seeds).
Dashes indicate linear growth and we fit \(\alpha\) over the three largest sizes.
Figure~\ref{fig:sphere-geodesic-wall} gives TFLOPS-adjusted times for~(g).
At \(n=10^6\) and requested relative accuracy \(10^{-5}\) in \(W_p\), the ratios of median times for \(W_1\) to those for \(W_2\) are \(2.7\) for MuMOT++ and \(7.2\) for PyMuMOT.
(h,i)~PyMuMOT matchings on the same \(512\) atoms per region.
No arcs cross for \(W_1\) in~(h).
For \(W_2\) in~(i), particles moving at constant speed on \([0,1]\) reach each crossing at different times, e.g., \(t\simeq0.302\) (magenta) and \(0.648\) (green).}
\label{fig:sphere-geodesic}
\end{figure}
\endgroup
\FloatBarrier

\clearpage
\subsection{Attraction--repulsion in the hyperbolic plane}
\label{sec:hyperbolic-particles}

\begin{figure}[H]
\centering
\includegraphics[width=\linewidth]{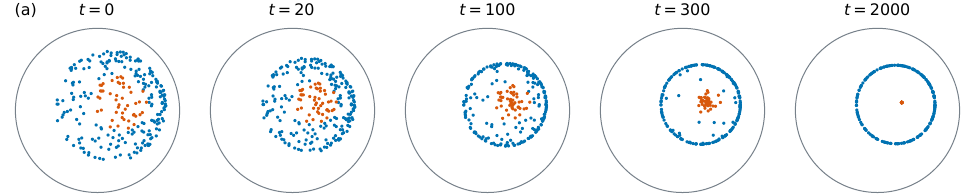}\par
\vspace{4pt}\nointerlineskip
\resizebox{\linewidth}{!}{\def\FigureScale{0.57006}\begin{tikzpicture}[x=1bp,y=1bp,inner sep=0pt,outer sep=0pt,font=\FigureTitle]
  \path (0,0) -- (820.97,0);
  \node[anchor=south west] (plans) at (48.37,0) {\includegraphics[viewport=0 20 434 270,clip]{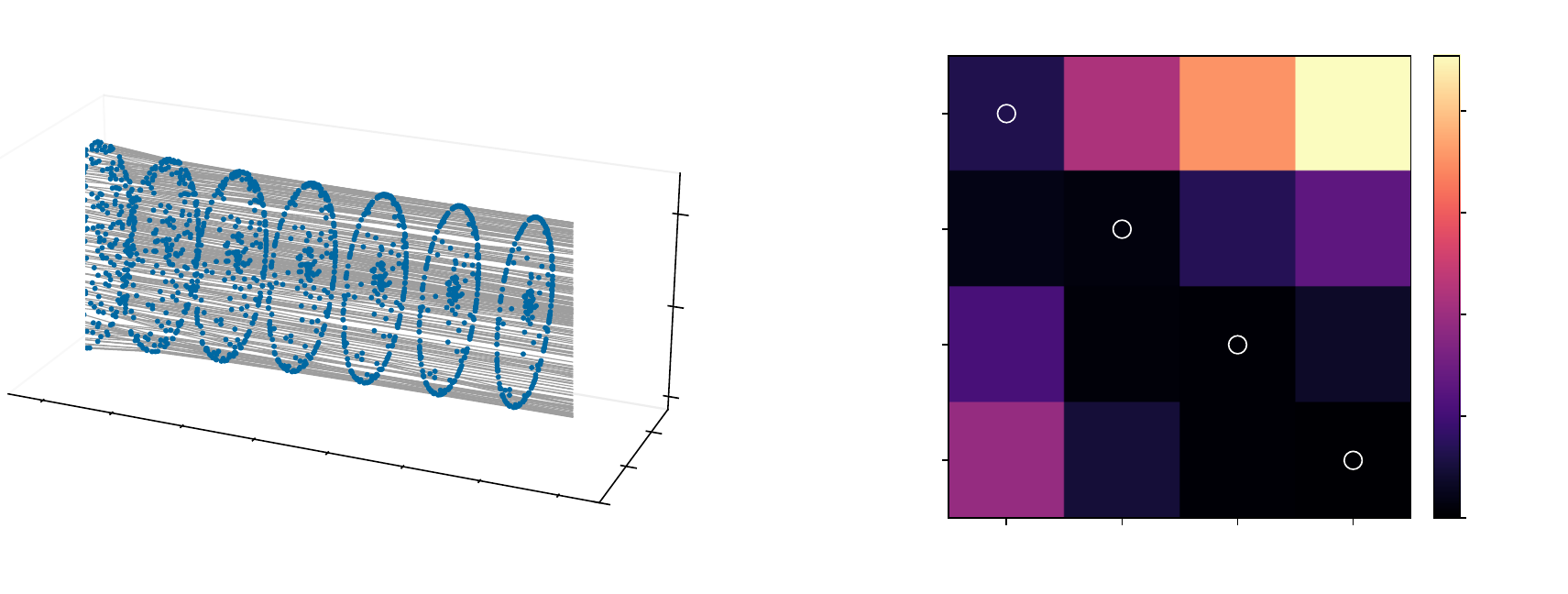}};
  \node[anchor=west] at (plans.east) {\includegraphics[trim=434bp 0 0 25bp,clip,scale=.75]{figures/hyperbolic_transport_plans_paths.pdf}};
  \begin{scope}[shift={(48.37,290.64)},y=-1bp,font=\FigureTick]
    \foreach \x/\y/\timeindex in {19/224.8/20,55.1/231.6/60,92/238.5/100,129.8/245.6/140,168.4/252.8/180,207.8/260.2/220,248.2/267.8/260,289.4/275.5/300}
      \node at (\x,\y) {\timeindex};
    \foreach \x/\y/\z in {336.5/280.2/-0.5,349.9/260.7/0.0,362.6/242.3/0.5,373.9/212.3/-0.5,376.7/165.2/0.0,379.5/116.7/0.5}
      \node at (\x,\y) {\(\z\)};
    \node[rotate=-10.6,font=\FigureLabel] at (143,264) {Time};
    \node[rotate=55.4,font=\FigureLabel] at (390,272) {\(z_1\)};
    \node[rotate=86.6,font=\FigureLabel] at (408,155) {\(z_2\)};
  \end{scope}
  \begin{scope}[shift={(plans.east)},x=.75bp,y=-.75bp,yshift=18.75bp,font=\FigureTick]
    \foreach \k in {0,...,3} {
      \node at ({93.2+60.52*\k},139.6) {\the\numexpr60+80*\k\relax};
      \node[anchor=east] at (56,{-83+60.52*\k}) {\the\numexpr20+80*\k\relax};}
    \foreach \k in {0,...,4} \node[anchor=west] at (337,{128.8-53.3*\k}) {0.0\k};
    \node[font=\FigureLabel] at (184,158) {Odd-indexed time};
    \node[rotate=90,font=\FigureLabel] at (23,7.5) {Even-indexed time};
    \node[rotate=90,font=\FigureLabel] at (375,7.5) {\(W_2^2\)};
  \end{scope}
  \node at (215.37,263) {(b) Consecutive MuMOT plans};
  \node at (620.37,263) {(c) Matching the snapshots};
\end{tikzpicture}}
\caption{Transport in the Poincar\'e disk.
(a)~Orange tracks the \(47\) particles that form the central cluster and blue the \(209\) that form the ring.
(b)~Grey geodesics join positions matched at successive times, with mass \(1/256\) per pair.
The matches recover all identities, though the simulated paths may differ.
(c)~White circles on the matrix of squared Wasserstein distances mark the matches \(20\to60\), \(100\to140\), \(180\to220\), \(260\to300\).}
\label{fig:hyperbolic-transport}
\end{figure}

We use transport first to match particles and then to match snapshots.
We evolve \(n=256\) particles in the Poincar\'e disk \(\mathbb H^2\coloneqq\{z\in\R^2:\|z\|<1\}\) with distance
\begin{equation}
 d_{\mathbb H}(z,w)\coloneqq2\operatorname{arsinh}\!\frac{\|z-w\|}{\sqrt{(1-\|z\|^2)(1-\|w\|^2)}}.
 \label{eq:hyperbolic-metric}
\end{equation}
With \(\nabla_{\mathbb H,z}\coloneqq(1-\|z\|^2)^2\nabla_z/4\) we use the dynamics of~\citet[Figure~8(d)]{fetecau2019selforganization},
\begin{equation}
 \dot z_i=-\frac1n\sum_{k\ne i}\nabla_{\mathbb H,z_i}K(d_{\mathbb H}(z_i,z_k)),\qquad K(r)\coloneqq-e^{-r^2/2}+1.2e^{-r^2/(2\cdot0.75^2)}.
 \label{eq:hyperbolic-dynamics}
\end{equation}
At \(r\simeq1.40\), \(K'\) changes sign from negative to positive, giving repulsion at shorter distances and attraction at longer ones.
Starting uniformly in a geodesic disk, by \(t=2000\) the particles form a central cluster of \(47\) and a thin ring of \(209\) (Figure~\ref{fig:hyperbolic-transport}(a)).

Let \(\mu_\ell\coloneqq n^{-1}\sum_i\delta_{z_i(t_\ell)}\) at times \(t_\ell\coloneqq20+40\ell\), \(0\le\ell\le7\).
With cost \(d_{\mathbb H}^2\), MuMOT recovers all \(256\) identities from positions alone in each of seven consecutive matchings (panel~(b)).
Thus \(W_2(\mu_\ell,\mu_{\ell+1})\) gives the root mean square displacement over \(40\) time units, decreasing from \(0.0797\) to \(0.0165\).
Panel~(c) matches snapshots \(\mu_{2k}\) to \(\mu_{2r+1}\) with mass \(1/4\) each and cost \(W_2(\mu_{2k},\mu_{2r+1})^2\).
In each row the upper bound for the next snapshot lies below all three other lower bounds.
Thus the optimal assignment \(\Gamma\) matches each \(\mu_{2k}\) to its successor using only positions.
MuMOT certifies all sixteen costs to relative accuracy \(10^{-10}\) using all \(256^2\) pairs.
For \(t=20\) to \(60\), five levels give the same matching with \(1{,}094\) retained atom pairs (Appendix~\ref{par:hyperbolic-settings}).

\FloatBarrier

\section{Conclusion and limitations}
\label{sec:related}
\label{sec:obstacles}

We introduced MuMOT, a nearly-scalable solver for optimal transport problems where the cost is related to the metric of the underlying spaces, aimed particularly to the setting where the measures are (nearly) supported on intrinsically low-dimensional sets in a large/high-dimensional metric space.
It uses ideas from multiscale analysis and multiscale optimization, refining optimal costs and plans from coarse scale to increasingly finer scales, through a data-driven hierarchy.
It uses the structure of both the primal and dual problems to find candidate transportation edges to add during refinement, keeping under control the number of explored edges, and certifying accuracy so that the requested accuracy is reached, and to enable early-stops if this happens before full refinement to the atomic level, yielding a robust, easy-to-use algorithm with guarantees that scales to million- or even billion-size problems.
We also show how it connects to statistical bersion of the problem, as well as to regularized optimal transport, which has been a workhorse in computational optimal transport in the last decade: the multiple scales can be both interpreted as multiscale approximations that can stop at the level of sampling noise/statistical accuracy for a given sample size, and as multiple regularizations, while yet being able to return -- cheaply, at subquadratic cost in many cases -- full transportation plans at the atomic level.

At fixed requested accuracy \(\epsilon_{\rm tol}\), Corollary~\ref{cor:cascade-cells} gives a conditional \(O(N\log^2(2N))\) work bound.
We have no general \(O(N\log N)\) guarantee for MuMOT, and it remains to be determined under what general conditions \(O(N\log N)\) work suffices at fixed requested accuracy and how the optimal work bound depends on \(\epsilon_{\rm tol}\).
The poor depedence on \(\epsilon_{\rm tol}\) is partially justified by lower bounds in an adversarial setting, but there might be useful scenarios in which the dependence is less severe.
In many of our numerical examples the running time grows faster than \(N\log N\) over the sizes tested (e.g., Figures~\ref{fig:swiss128} and~\ref{fig:gaussian-mixtures-64}), while still allowing for scaling to problems and accuracies well-beyond the scope of existing algorithms, even when those are optimized to run on very powerful hardware.
\(N\log N\) scaling appears to require stringent conditions on the geometry of the data, the noise level, the sampling rate and \(\epsilon_{\rm tol}\).
Our MuMOT algorithm and our analysis here likely suboptimal.

We are also investigating how to make parallelization of a single transport problem more efficient in MuMOT.
In earlier tests on an Apple M2 Ultra CPU, increasing the number of threads from one to eight reduced the median running time by a factor of only three at each of \(n=m=2^{18},2^{19},2^{20}\) for \(\epsilon_{\rm tol}=10^{-4}\).
At \(n=m=2^{30}\) in Figure~\ref{fig:intro-time-memory}, the 16-thread M3 Ultra run used \(10.25\) CPU hours in \(2.46\) hours of wall-clock time through the first certificate, or \(4.2\) cores on average.
These are quite suboptimal results.
We note however that in applications it may often be more important to be able to solve many large problems (in a trivially parallel fashion, especially with MuMOT++ running so efficiently on a single thread) than one massive problem.

We view this paper as fruitfully bring together (multiscale) analysis and geometry with optimization, discrete and continuous point of views, with regularity of the geometry, partitions, potential functions, etc.. informing optimization updates, and multiscale analysis allowing to control and regularize the problem. 
This is most natural for a problem such as geometric optimal transport, which itself combines the metric of the underlying space with optimization, but of course one wonders which other optimization problems allow for similar approaches, where the geometry is tuned to the particular structure of the optimization problem.

\section*{Acknowledgments}
The author is grateful to Prisma Analytics Inc. for providing the office space and the computational and development infrastructure, including AI subscriptions, used for the design, development, and testing of MuMOT.

The author also gratefully acknowledges the use of GPUs in scavenger mode on the Skipjack cluster at the Advanced Research Computing at Hopkins (ARCH) facility (in part supported by National Science Foundation award OAC-1920103) for a small subset of the numerical experiments involving existing GPU-optimized algorithms.

\clearpage
\appendix
\part*{Appendices}
\addcontentsline{toc}{part}{Appendices}

\section{Related work}
\label{sec:relatedwork}

For the discrete transport problem~\eqref{eq:ot} there is an optimal plan with at most \(n+m-1\) positive entries~\citep{peyre2019computational}.
How many of the \(nm\) costs must we evaluate to find such a plan, or to certify the cost of an approximate plan?
The answer depends on how we specify the costs, on whether we seek the value or a plan, and on how we measure the error.
For example, if the cost of a feasible plan exceeds \(V^\star\) by at most \(\delta\), a lower bound \(0<L\le V^\star\) bounds its relative excess cost by \(\delta/L\).
In Section~\ref{sec:matched-comparisons} we use such bounds on the original atoms, after repairing the marginals when necessary.
For background on optimal transport see~\citet{villani2009optimal,santambrogio2015optimal,peyre2019computational}.

\paragraph{Assignment and transportation.}
For two uniform measures with \(n=m\) we may restrict the minimization to permutations, as in the Hungarian and auction algorithms~\citep{kuhn1955hungarian,bertsekas1988auction}.
For arbitrary masses an atom may have to send mass to several destinations.
The resulting minimum-cost flow problem can be solved by cost scaling~\citep{goldberg1990finding} or by the network simplex~\citep{ahuja1993networkflows,orlin1997polynomial}, used for displacement interpolation in graphics~\citep{bonneel2011displacement} and in the Python Optimal Transport library~\citep{flamary2021pot}.
\citet{schrieber2017dotmark} compared several of these methods on the image pairs of DOTmark.

Each network simplex pivot exchanges one pair in the basis for another.
The shortlist method of \citet{gottschlich2014shortlist} first searches short lists of inexpensive destinations for each source, then searches complete rows to establish optimality.
Iterated Inside Out~\citep{bargetto2023iio} allows several improving moves through nonbasic feasible plans before returning to a basic plan.
In MuMOT we use the network simplex on selected pairs of cells.
A basic optimum gives us a sparse plan to refine, but the relative excess cost on the atoms can be arbitrarily large even when the gap on the selected pairs is zero (Remark~\ref{rem:sinkhorn-marginal-residuals}).

\paragraph{Strategies for retaining sparse plans.}
\citet{oberman2015efficient} refined a grid and retained pairs near the support of the coarse solution, and \citet{schmitzer2013hierarchical} used a hierarchy to check the inequalities for omitted pairs in an auction algorithm.
In MOP, \citet{gerber2017multiscale} constructed partitions adapted to the two data sets, using cover trees~\citep{beygelzimer2006covertree} or the partitions of geometric multi-resolution analysis~\citep{allard2012multiscale,liao2019adaptive}.
If a pair of cells carries mass, MOP and MuMOT both allow every pair of their children.
MOP can enlarge this set by limiting the mass on selected pairs and solving again before refinement, or by looking for violations of the dual inequalities at the new level~\citep[Sections~3.3--3.4]{gerber2017multiscale}.
In MuMOT we propagate the potentials as well as the plan.
Two \(c\)-transforms on the finer cells give feasible potentials, identify a tight pair for each target child and help initialize the simplex basis (Algorithm~\ref{alg:solve-scale} and Appendix~\ref{par:mop-comparison}).

For a feasible plan, \citet{schmitzer2015sparse,schmitzer2016sparsemultiscale} constructed a \emph{shielding neighbourhood} on which dual feasibility and equality on the support imply all the remaining dual inequalities.
For instance, suppose \((i',k')\) carries mass and \(c_{ik}\ge c_{ik'}+c_{i'k}-c_{i'k'}\).
Adding the inequalities for \((i,k')\) and \((i',k)\) and subtracting the equality for \((i',k')\) gives \(\phi_i-\psi_k\le c_{ik}\).
For squared Euclidean cost, \citet[Proposition~5.3]{schmitzer2016sparsemultiscale} bounded the number of unshielded targets per source.
The bound depends on the directions and distances to neighbouring sources, an upper bound on target density and a Lipschitz choice of one target per source from the support of the plan.
MultiScaleOT~\citep{schmitzer2026multiscaleot} and GridOT~\citep{rauch2025gridot} implement shielding, the latter for grids.
A successful shielding test at level \(j\) proves optimality for the two measures at that level.
To compare with the optimum on the atoms we must also account for the distances from the atoms to their centres.

\citet{beugnot2021quantization} replaced samples by a smaller number of representatives to estimate transport distances.
In MuMOT we retain the individual atoms and use a plan at level \(j\) to construct a feasible plan on them.
For any such refinement, Theorem~\ref{thm:certificate} bounds the gap by \(g_j+2L_cQ_j\), where \(g_j\) is the gap on all pairs of cells and \(Q_j\) measures the distances of atoms to their centres.
For squared Euclidean cost and weighted-mean centres, an exact solve on the inherited pairs cannot increase the cost of the product refinement on the atoms~\eqref{eq:pyfamot-product-upper}.
For this cost, if the radii are at most \(h\) and~\eqref{eq:parent-slack-growth} holds with bounded \(\kappa\) and \(\eta=O(h^2)\), the gap after any refinement is \(O(h^2)\) (Proposition~\ref{prop:warm-start}).
In practice we can stop even when \(g_j\) is unknown, since Algorithm~\ref{alg:certify} compares the cost of the refined plan with a lower bound computed directly on the atoms.

\paragraph{Solving restricted problems and checking optimality.}
\citet{liu2022multiscale} solved a sequence of restricted transport problems at each level by a semismooth Newton method, exploiting the sparsity of the pairs retained to reduce the size of the linear system.
HALO~\citep{xia2026halo} combines refinement and pruning of the set of pairs with a first-order primal--dual method for the restricted LP.
HALO exploits sparsity in the restricted transport problems, but checking dual feasibility may still require quadratic work at each refinement step, and its overall computational complexity remains unclear.
Primal--dual hybrid gradient methods alternate updates of the plan and potentials and admit parallel implementations for general LPs~\citep{applegate2021practical,lu2025cupdlpx} and for transport~\citep{lu2024pdot}.
HOT~\citep{zhang2025hot} uses Halpern acceleration and exploits the separability of the squared distance on rectangular grids.

\citet{mai2021fast} applied Douglas--Rachford splitting to the unregularized LP.
\citet{xu2026bdrs} implemented the Bregman variant (BDRS) of \citet{ma2025bdrs} on GPUs for dense matrices, point clouds and grids, with per-iteration cost, however, quadratic in general (but $n^{3/2}$ for square grids, e.g. for images), while avoiding quadratic storage.
In both HALO and MuMOT, even after an exact restricted solve we must bound the violations of the omitted dual inequalities to certify the cost.
For BDRS on the complete problem, a small gap in units of the largest pair cost can still be large in units of \(V^\star\).
Remark~\ref{rem:sinkhorn-marginal-residuals} exhibits both effects on the same permutation.
Section~4 of \emph{Solver comparisons for MuMOT} examines the iteration bound for HALO and the stopping test for BDRS.

Project and Forget~\citep{sonthalia2022project} also maintains a set of dual inequalities, adding violated ones, performing Bregman projections and discarding inequalities whose multipliers vanish.
In the transport example of \citet[Section~6.1]{sonthalia2022project}, each search for violations scans all \(nm\) inequalities.
The objective penalizes errors in the two marginals quadratically, as obtained by penalizing the dual potentials in Dual Regularized Optimal Transport (DROT)~\citep{sonthalia2020dual}.
Consequently even the exact optimizer may require marginal repair for~\eqref{eq:ot}.
The abbreviation DROT also denotes the Douglas--Rachford method of \citet{mai2021fast}, whose splitting parameter leaves the objective unchanged.

\paragraph{Entropic regularization and certificates for the original cost.}
For \(\varepsilon_{\rm ent}>0\), Sinkhorn iteration alternately rescales the rows and columns of \(K_{ik}\coloneqq\exp(-c_{ik}/\varepsilon_{\rm ent})\) to match the prescribed marginals~\citep{cuturi2013sinkhorn}.
These are successive projections in Kullback--Leibler divergence~\citep{benamou2015ibp}.
At convergence the marginals are exact, but the plan minimizes~\eqref{eq:entropic-objective}.
Consider the uniform measures on \(\{0,1\}\) and \(\{h,1+h\}\), with \(0<h\le1/2\), and squared distance.
Translation costs \(h^2\), and sending total mass \(q\) off the diagonal increases the cost by \(q\).
The entropic optimizer has \(q=1/(1+\exp(1/\varepsilon_{\rm ent}))\) (Remark~\ref{rem:sinkhorn-marginal-residuals}).
Thus at fixed \(\varepsilon_{\rm ent}\) the relative excess cost \(q/h^2\) grows without bound as \(h\) decreases.
To control the original cost, \citet{altschuler2017nearlinear} chose \(\varepsilon_{\rm ent}\) and the tolerance on the marginals as functions of the desired additive error, then repaired the marginals.
They also introduced Greenkhorn, which rescales one row or column at a time, choosing it according to the discrepancy in its mass.

There is a direct relation between a certificate from the scalings and the \(c\)-transform in MuMOT.
Fix a source potential \(\phi\) and let \(\varepsilon_{\rm ent}>0\) be the current regularization strength.
In the scaling step of \citet[Proposition~3]{chin2026annealed}, we normalize each column of \((\exp((\phi_i-c_{ik})/\varepsilon_{\rm ent}))_{ik}\) to have sum \(b_k\).
In our sign convention this normalization and the second \(c\)-transform in Section~\ref{sec:atom-certificate} give the respective target potentials
\[
 \psi_k^{\rm sum}\coloneqq\varepsilon_{\rm ent}\log\sum_{i=1}^n\exp\bigl((\phi_i-c_{ik})/\varepsilon_{\rm ent}\bigr),
 \qquad
 \psi_k^{\rm max}\coloneqq\max_i\{\phi_i-c_{ik}\}.
\]
Bounding the sum by its largest term and by \(n\) times that term gives \(0\le\psi_k^{\rm sum}-\psi_k^{\rm max}\le\varepsilon_{\rm ent}\log n\).
Both choices satisfy \(\phi_i-\psi_k\le c_{ik}\) for every \(i,k\).
Since \(\sum_k b_k=1\), replacing \(\psi^{\rm sum}\) by \(\psi^{\rm max}\) increases the lower bound~\eqref{eq:pyfamot-atom-lower} by at most \(\varepsilon_{\rm ent}\log n\).
The sums are available from a full scaling step, whereas in computing the maximum we may discard a whole group of sources as soon as its upper bound falls below a value already found (Section~\ref{sec:py-transform}).

Conversely, for squared Euclidean cost and weighted-mean centres, we can use the unregularized plans saved by MuMOT to approximate an entropic plan.
By~\eqref{eq:saved-entropic-score} we can select the product refinement of least Kullback--Leibler divergence to the entropic optimizer without computing that optimizer.
Matching its transport cost can select a different level (Appendix~\ref{sec:overview-entropy}).

\paragraph{Reducing the work of a Sinkhorn iteration.}
\label{sec:scaling-bottlenecks}
For \(n=m=10^6\) one dense matrix of 32-bit entries occupies \(4\) terabytes.
FlashSinkhorn~\citep{flashsinkhorn2026} evaluates the kernel in blocks on a GPU, avoiding this storage while still visiting all \(nm\) pairs per sweep.
For squared Euclidean cost on low-dimensional point clouds, FlashSinkhorn~2~\citep{ye2026flashsinkhorn2} first computes potentials on cell centres, then bounds the contributions of blocks to the row and column sums on the atoms.
This illustrates a distinction between truncating a sum and pruning a search for a maximum.
Many small terms can contribute appreciably to a sum, so the error bound must account for their total contribution.

On grids one can apply a translation-invariant kernel by convolution~\citep{solomon2015convolutional}, and on irregular point sets one can approximate such products by nonequispaced fast Fourier transforms~\citep{lakshmanan2023nfft}.
For the Gaussian kernel, \citet[Theorem~2]{altschuler2018quadratic} constructed a low-rank approximation yielding a feasible plan in factored form in near-linear time at fixed dimension and fixed additive accuracy in squared cost on the unit ball.
The rank required by the adaptive Nystr\"om approximation of \citet[Section~3.4]{altschuler2019nystrom} can depend on the intrinsic dimension under regularity assumptions on the supporting manifold.
\citet{gasteiger2021lcn} corrected selected entries of the low-rank approximation by direct evaluation, retaining the approximation for distant pairs.

As \(\varepsilon_{\rm ent}\) decreases, the kernel becomes more concentrated and direct exponentiation can underflow.
\citet{schmitzer2019stabilizedsparse} combined logarithmic stabilization with a sequence of decreasing regularization parameters and kernel truncation.
The multiscale method of \citet{chen2022wasserstein} restricts the pairs used in the regularized problem on images, while Screenkhorn~\citep{alaya2019screenkhorn} fixes some dual variables and bounds the errors in the regularized dual value and the marginals.
For registration of point clouds in \(\R^3\), \citet{schindler2025shapeshifting} used an octree to organize the multiscale Sinkhorn iterations in GeomLoss.
Domain decomposition alternates solves on overlapping families of subdomains, keeping the total mass sent to each target by the sources in each subproblem fixed during that solve~\citep{bonafini2021domain}.
The fine-partition limit describes how mass moves between subdomains~\citep{bonafini2023asymptotic}, and flow updates accelerate this redistribution~\citep{medina2025flow}.
\citet{medina2026unbalanced} extended the method to variable marginals.

\paragraph{Restricting the plan.}
Approximating the Gibbs kernel and prescribing the nonnegative rank of the plan lead to different optimization problems.
In the latter case the plan is a sum of at most \(r\) nonnegative rank-one matrices for a prescribed \(r\)~\citep{scetbon2021lowrank}.
For example, if both measures are uniform on the same \(n\) distinct points, the unique optimum is the identity matrix divided by \(n\).
It has only \(n\) positive entries, yet requires \(r\ge n\).
The refinement of Lemma~\ref{lem:lift} bounds the number of positive entries and permits full rank.

For uniform measures with \(n=m\), Hierarchical Refinement (HiRef)~\citep{halmos2025hiref} uses low-rank transport to partition the sources and targets into corresponding groups and recurses within each pair of groups.
It can thus produce a permutation even when the intermediate ranks are small.
The guarantee in \citet[Proposition~B.6]{halmos2025hiref} assumes globally optimal solutions of the clustering subproblems and strict Monge separability at the chosen ranks, which keeps optimally matched points together at each split.
A single split of rank \(n\) always suffices for the argument, but gives no reduction in problem size.
The work estimate also depends on the ranks, the number of iterations per subproblem and the cost of applying the cost matrix.
SWAP~\citep{jiang2026swap} maintains a permutation throughout and seeks rearrangements that decrease its cost.
MuMOT allows mass to cross between groups by adding pairs after refinement.
For any of these methods we can assess a feasible output by~\eqref{eq:relative-excess-cost} given a common lower bound.
Averaging costs over independently sampled minibatches~\citep{fatras2020minibatch} changes the comparison even for identical measures, since two independent samples of size one can have positive expected transport cost.

\paragraph{Work at the requested accuracy.}
Suppose \(n=m\), \(c_{ik}\in[0,1]\), and we seek additive error \(\delta\) in transport cost.
Up to logarithmic factors, the work bounds for Sinkhorn~\citep{dvurechensky2018computational} and Greenkhorn~\citep{lin2019efficient} are both \(O(n^2/\delta^2)\).
Reductions to positive linear programming or matrix scaling improve this to \(\widetilde O(n^2/\delta)\)~\citep{blanchet2018towards,quanrud2019approximating}, where the tilde suppresses logarithmic factors.
\citet{jambulapati2019direct} attained the latter bound directly with parallel depth \(\widetilde O(1/\delta)\).
\citet{lahn2019graph} adapted a combinatorial matching algorithm, with work \(O(n^2/\delta+n/\delta^2)\).
To guarantee the requested accuracy \(\epsilon_{\rm tol}\) in cost using any of these bounds, we may take \(\delta=\epsilon_{\rm tol}L\), which can be very small even after normalizing the largest cost to one.

For polynomially bounded integral demands, costs and capacities, exact minimum-cost flow on \(M\) arcs takes \(M^{1+o(1)}\) work~\citep{chen2022mincostflow,vandenbrand2023deterministic}.
These last bounds are nearly linear in the number of arcs, which is \(nm\) on the complete bipartite graph.
For point clouds in \(\R^D\), the \(ND\) coordinates determine all \(nm\) Euclidean distances.

For \(W_1\) in fixed Euclidean dimension, \citet{sharathkumar2012nearlinear} gave a near-linear time approximation scheme for matching.
\citet{agarwal2017geometric} treated integer supplies and demands, and \citet{khesin2019preconditioning} used a sparse flow problem and preconditioning to obtain near-linear dependence on the number of points with a further dependence on the logarithm of the total supply.
\citet{fox2020nearlinear} removed the dependence on the supplies and on the ratio of largest to smallest nonzero distance.
The deterministic scheme of \citet{fox2023deterministic} takes \(O(N\epsilon_{\rm tol}^{-(D+2)}\log^5 N\log\log N)\) work at requested accuracy \(\epsilon_{\rm tol}\) in \(W_1\).
For squared Euclidean cost in the plane, \citet{lahn2020rms} obtained a matching of two sets of \(n\) equally weighted points in \(\widetilde O(n^{5/4})\) time with high probability at fixed requested accuracy, with polynomial dependence on its inverse.
For image retrieval, \citet{indyk2003fast} compared histograms at several resolutions, and \citet{shirdhonkar2008approximate} used a weighted sum of absolute wavelet coefficients of their difference.
Flowtree~\citep{backurs2020scalable} computes an optimal plan for a tree metric and evaluates its cost in the original metric.
As with any feasible plan, this cost gives an upper bound which we can compare with a lower bound from the \(c\)-transforms on the atoms.

In MuMOT the packing exponent \(d\) in~\eqref{eq:packing} controls the number of cells needed at a given resolution.
For the linear and quadratic gap estimates, respectively, Corollary~\ref{cor:cascade-cells} gives work bounds \(O(N\log^2(2N)+\epsilon_{\rm tol}^{-2d})\) and \(O(N\log^2(2N)+\epsilon_{\rm tol}^{-d})\).
The second applies to squared Euclidean cost with weighted means under~\eqref{eq:parent-slack-growth} and the other hypotheses of the corollary.
Both require a positive lower bound on \(V^\star\), control of hierarchy construction and search, and \(O(K_j)\) pivots per solve through the stopping level \(j<J\).
Packing alone gives no such pivot bound.
The ambient dimension still enters the cost of evaluating distances and may affect the number of search nodes visited (Appendix~\ref{sec:proof-complexity}).

\paragraph{Lower bounds.}
Suppose we can only query entries of an arbitrary cost matrix and the two marginals are uniform with \(n=m\).
Changing one entry of the all-ones matrix to zero changes the optimum from \(1\) to \(1-1/n\).
A deterministic algorithm computing the exact value must therefore query every entry on the all-ones matrix.
Run a randomized algorithm on the two inputs with the same random bits.
If its error probability on each input is at most \(1/3\), the outputs must differ with probability at least \(1/3\), which requires querying the changed entry.
Summing these probabilities over the entries gives at least \(n^2/3\) queries in expectation on the all-ones matrix.

For Boolean costs and the same marginals, \citet[Theorems~7.1 and~7.4]{augustino2026multimarginal} proved randomized classical query lower bounds of \(\Omega(n^2/\log^2 n)\) for returning an explicit feasible plan at fixed additive accuracy \(0<\delta<1/10\), and \(\Omega(n^2/(1+\delta n))\) for estimating the value to additive error \(0<\delta<1/2\).
The first bound holds irrespective of the size of the support of the output.
In MuMOT, the triangle inequality lets us bound all the costs between two cells from a single distance between their centres and the two radii.

For Euclidean distances there are conditional lower bounds in growing dimension.
Under the Orthogonal Vectors Conjecture, \citet[Theorem~1 and Appendix~A]{rohatgi2019hardness} ruled out randomized \(O(n^{2-\gamma})\) time for any fixed \(\gamma>0\) for the exact value of \(W_1\), with a corresponding construction for \(W_2^2\).
The measures are uniform on \(n\) points each, with \(O(\log n)\)-bit integer coordinates and \(D(n)=\Omega(c_0^{\log^* n})\) for an absolute constant \(c_0>0\), where \(\log^*\) denotes the iterated logarithm.
Under the Hitting Set Conjecture, \citet[Theorem~3]{rohatgi2019hardness} also ruled out such running times for returning a Euclidean matching within a factor \(1+n^{-\gamma'}\) of optimal, for any fixed \(\gamma'>0\), on Boolean points in \(D(n)=\omega(\log n)\).
This last result requires a matching and an error tending to zero.
It leaves open the dependence on accuracy for inputs with fixed packing exponent.

\paragraph{Other formulations of transport.}
For squared Euclidean cost with one density and one atomic measure, the points assigned to a given atom form a cell on which squared distance to that atom minus its weight is minimal~\citep{aurenhammer1998minkowski}.
One varies the weights until the cells have the prescribed masses, using, for instance, multiscale initialization~\citep{merigot2011multiscale}, geometric integration~\citep{degoes2012bluenoise,levy2015numerical}, Newton iteration~\citep{kitagawa2019convergence} or stochastic optimization using samples from the density~\citep{genevay2016stochastic}.
These cells describe the transport itself.
In MuMOT we partition both supports before solving for the mass transferred between cells.

For densities one may minimize the kinetic energy of a flow subject to the continuity equation~\citep{benamou2000computational,papadakis2014proximal}, solve the Monge--Amp\`ere equation~\citep{benamou2014numerical} or alternate maximization steps for the two potentials using \(c\)-transforms~\citep{jacobs2020backandforth}.
For \(W_1\), discretizing a flux with prescribed divergence leads to local constraints on a grid and admits parallel and multilevel solvers~\citep{li2018parallel,liu2021multilevel}.
When the two measures are given on different metric spaces and only distances within each space are available, Gromov--Wasserstein transport compares pairs of such distances.
The objective is then quadratic in the coupling, even when we use quantization to reduce the size of the problem~\citep{chowdhury2021quantized}, and can incorporate an additional cost between features~\citep{vayer2019structured}.

\paragraph{Plan accuracy and sampling error.}
To estimate a map at new source points, \citet{seguy2018large} fitted a neural network to the conditional means of a regularized plan.
\citet{pooladian2024entropic} evaluated these means directly from the entropic potentials, while \citet{makkuva2020optimal} learned a convex potential and used its gradient.
\citet{merigot2020linearization,delalande2023stability} studied the change of the optimal map with the target measure for a fixed source, and \citet{bansil2022quantitative} quantified the change of the cells in semi-discrete transport.
\citet{manole2024plugin} studied estimators obtained by transporting estimated marginals, including extensions of empirical correspondences to new points.

For comparison with Section~\ref{sec:plan}, two perturbation results allow a suboptimal plan and errors in both marginals.
For quadratic cost and a Lipschitz optimal map given by the gradient of a convex potential, \citet[Corollary~3.8]{li2021quantitative} bounded the root-mean-square error relative to the map in terms of the marginal \(W_2\) errors and the excess in \(W_2\) units.
For compact supports in \(\R^D\), \(D\ge2\), \citet[Theorem~4.2]{ford2026coercivity} bounded the \(W_2\) distance between plans under a mass bound \(\mu^*(B(x,r))\le C r^{D-1+\theta}\), \(0<\theta\le1\), on the reference source.
If the marginal \(W_1\) errors and the absolute difference between the cost of the given plan and the reference optimum are at most \(\delta\), the distance between plans is \(O(\delta^{\theta/[2(1+\theta)]})\).
In Theorem~\ref{thm:plan} we assume instead that the dual slack grows at least as \(\lambda\rho(y,T(x))^q\) away from the graph of \(T\).
We bound the mean of \(\rho(y,T(x))^q\) under the computed plan by a constant times the sum of its certified gap \(P-L\) and the two marginal \(W_1\) errors.
For example, if \(T\) is the identity and the cost is squared Euclidean distance, zero potentials give~\eqref{eq:qg} with \(q=2\) and \(\lambda=1\) for any common marginal, even a discrete one.

For empirical marginals the sampling errors in Wasserstein distance depend on the dimension of the supports~\citep{fournier2015rate,weed2019sharp}.
At fixed positive regularization and under smoothness and boundedness assumptions, the empirical Sinkhorn divergence can converge at the parametric rate, with a constant depending on the regularization parameter~\citep{genevay2019sample}.
As we show in Remark~\ref{rem:fixed-entropic-scale}, the Monte Carlo bound for \(\sqrt{S_{\varepsilon_{\rm ent}}(\mu_n,\mu^*)}\) cannot in general hold uniformly as \(\varepsilon_{\rm ent}\downarrow0\).
For the unregularized population plan, let \(s_{n,m}^2\) be the sum of the squared marginal \(W_2\) errors~\eqref{eq:statistical-marginal-floor}.
Under the two-sided quadratic bound~\eqref{eq:two-sided-reference-slack} on the slack, Theorem~\ref{thm:statistical-plan-scale} gives
\[
 s_{n,m}^2\le\mathsf W_2(\widetilde\pi_j,\pi^*)^2\le C(s_{n,m}^2+g_j^{\rm atom}).
\]
The lower bound holds for every plan with the empirical marginals.
Consequently, once \(\mathbb E g_j^{\rm atom}\le\mathbb E s_{n,m}^2\), solving the empirical problem more accurately cannot improve the order of the expected squared plan error within this class.
Smoothing the marginals changes this class, and prediction at new source points entails a different loss.

\section{Supporting results for MuMOT}
\label{sec:main-proofs}

\subsection{Cell solves, inherited pairs and sparse refinement}
\label{sec:aux-common}

\begin{remark}[Implemented partitions]
\label{rmk:kmeans}
In the point-cloud implementation of Algorithm~\ref{alg:cascade}, each ordinary split gives at most four children.
A cell with at most four atoms splits into singletons.
In larger cells the first seed is farthest from the weighted mean, and each subsequent seed maximizes the distance to the nearest existing seed~\cite{gonzalez1985clustering}.
After assigning atoms to the nearest seed we alternate weighted-mean updates and nearest-centre assignments twice~\cite{lloyd1982least}.
If all atoms fall in one child, we split the list into four consecutive groups.
Starting with the root, we perform at most 63 rounds of splitting and append the singleton level if needed.
We retain an intermediate level when its cell count is at least \(1.1\) times the last retained count, dropping the last intermediate level if the final increase falls short of this factor.
Across both hierarchies each level takes \(O((D+c_{\mathrm{dist}})N)\) work for the splits, masses, centres, radii and variances, and \(O(N\log(2N))\) for sorting labels and finding child ranges by binary search.
With the fixed depth cap of this implementation the same bounds hold for the complete construction, with \(O(DN)\) words of storage.
Fixed dyadic image partitions and user-supplied nested labels are also supported.
For spherical inputs, we retain these ambient partitions, normalize each cell mean to the unit sphere, and measure radii and quantization errors in great-circle distance.
If the norm of the mean is at most \(2^{-46}\), we use the cell's first atom.
These representatives need not be intrinsic Fr\'echet means.
Section~\ref{sec:sphere-geodesic} uses this construction.

An ordinary split gives at most four children, \(s\) splits at most \(4^s\) descendants, and a step to singletons one child per atom.
For the work we count children between retained levels, even if only one measure reaches singletons.
The certificate on the atoms requires neither bounded branching nor the radius and packing bounds~\eqref{eq:cell-radius} and~\eqref{eq:packing}.
\end{remark}

\paragraph{Duality and restricted problems.}
The dual of~\eqref{eq:ot} is \begin{equation} \max_{\phi,\psi}D(\phi,\psi),\qquad \phi_i-\psi_k\le c_{ik}\quad(1\le i\le n,\ 1\le k\le m). \label{eq:intro-dual} \end{equation}
\notationlabel{slack}The reduced cost \(r_{ik}\coloneqq c_{ik}-\phi_i+\psi_k\) is the slack of the corresponding inequality.
For feasible primal and dual variables the marginal constraints give the primal--dual gap \begin{equation} \mathrm{gap}(\pi;\phi,\psi)\coloneqq\cost(\pi)-D(\phi,\psi) =\sum_{i,k}\pi_{ik}r_{ik}\ge0. \label{eq:intro-gap} \end{equation}
The transport polytope is compact and contains \(ab^\top\).
Finite LP duality~\citep{ahuja1993networkflows} gives attainment and equality of both optima.
By~\eqref{eq:intro-gap}, a feasible plan and dual pair are optimal exactly when every positive pair is tight (\(r_{ik}=0\)).
Restricting the plan to allowed pairs imposes the dual inequalities only on those pairs.
If an optimal dual pair for the restricted problem is feasible on every pair, its value still equals the cost of the restricted optimum, certifying optimality on the complete graph.
For fixed \(\psi\), the \(c\)-transform \(\phi_i\coloneqq\min_k\{c_{ik}+\psi_k\}\) gives a feasible pair, and likewise \(\psi_k\coloneqq\max_i\{\phi_i-c_{ik}\}\) for fixed \(\phi\).
The transform can lower the restricted dual value.
It certifies optimality of the given plan precisely when every positive pair remains tight.

\paragraph{Basic plans.}
The bipartite transport graph has one vertex per atom or cell and one edge per allowed pair.
A basis of the marginal equations is a spanning forest, since a cycle gives an alternating dependence and the columns of a forest are independent by successive removal of leaves.
Some basic flows may vanish.
A feasible plan is extreme precisely when it is basic.
On a positive cycle we can alternately add and subtract a small mass in either direction, expressing the plan as the midpoint of two distinct feasible plans.
Conversely, any convex decomposition uses only edges of the support, where the flows are unique if it is a forest.
The linear cost attains its minimum at an extreme point of the transport polytope.
Thus some optimum is basic, with at most \(n+m-1\) positive entries.
Applied at level \(j\), this argument gives at most \(K_j-1\) positive blocks in a basic plan.

\citet[Section~3.3.1]{gerber2017multiscale} bounded the number of inherited pairs by multiplying the parent support size by the maximum number of child pairs per block.
The additional pair per target cell in Algorithm~\ref{alg:solve-scale} contributes at most \(K_{j+1}^Y\le K_{j+1}\) pairs.

\begin{proof}[Proof of Lemma~\ref{lem:inherited-graph}]
Root each tree of the parent support, taking a cell with \(b_{j+1}\) children as one root.
Charge each edge to its endpoint farther from the root.
The roots together have at least \(b_{j+1}\) children.
Each nonroot cell is charged once, and each of its children pairs with at most \(b_{j+1}\) children across the charged edge.
This gives at most \(b_{j+1}(K_{j+1}-b_{j+1})\) inherited pairs.
\end{proof}

We sort the inherited pairs for membership tests (Proposition~\ref{prop:cascade-counts}).
For \(A,h_0>0\),~\eqref{eq:Qj} gives \(Q_j\le2Ah_j\) whenever the source and target cell radii satisfy
\begin{equation}
r_C\le Ah_j\quad(C\in\cP_j^X),\qquad r_D\le Ah_j\quad(D\in\cP_j^Y),\qquad h_j\coloneqq h_0 2^{-j}.
\label{eq:cell-radius}
\end{equation}
Under~\eqref{eq:cell-radius} at two successive retained levels, each child centre is within \(A(h_j+h_{j-1})=3Ah_j\) of its parent centre by the triangle inequality through any atom of the child.
Applying~\eqref{eq:packing} to the source and target partitions at scale \(h_j\) gives \(b_j\le C_{\mathrm{pack}}(1+\max\{1,3A\})^d\).
Thus the radius and packing bounds at consecutive retained scales imply the branching assumption of Section~\ref{sec:complexity}.

\begin{proof}[Proof of Lemma~\ref{lem:lift}]
Consider the residual atom and block masses during the construction in Section~\ref{sec:overview-certificates}.
In each source cell the residual masses of its atoms and of its blocks have equal sums, and likewise in each target cell.
These identities hold initially by the marginal constraints, and each transfer preserves them.
Thus both cells of a block with positive residual have available atoms, and completing the blocks exhausts all atoms.
Each transfer exhausts at least one of the \(N+s_j\) positive residuals.
The last atom in each cell finishes with its last block, giving one additional exhaustion per cell, two if both cells finish together.
This leaves at most \(N+s_j-K_j\) transfers.
A single scan of each list gives the work bound.
The bound of \(N-1\) transfers for a basic plan is attained with one source atom and \(N-1\) target atoms of positive mass.
\end{proof}

\subsection{Packing of the centres}
\label{sec:quantization-details}
Fix either the source partition \(\cP_j^X\) or the target partition \(\cP_j^Y\).
Suppose its centres lie in a space of doubling dimension \(d\), so each closed ball is covered by at most \(2^d\) closed balls of half its radius~\citep{krauthgamer2004navigating}.
If every closed ball of radius \(h/3\) contains the centres of at most \(M_0\) cells, then \(\overline B(z,th)\), \(t\ge1\), contains the centres of at most \(M_0(12t)^d\) cells.
Indeed, if the intersection with the centres is nonempty, take a ball of radius \(2th\) about one of them and halve its radius \(\lceil\log_2(6t)\rceil\) times.
In particular \(M_0=1\) suffices for \(h\)-separated centres.

The source and target partitions may have different packing exponents \(d_X,d_Y\).
Let \(R_X,R_Y\) bound the diameters of the sets of source and target centres, respectively.
For \(Z\in\{X,Y\}\), apply the bound in~\eqref{eq:packing} for \(\cP_j^Z\) with exponent \(d_Z\), \(z\) any centre of this partition and \(t=\max\{1,R_Z/h\}\).
With \(n_X\coloneqq n,n_Y\coloneqq m\), this gives \[ K_j\lesssim\sum_{Z\in\{X,Y\}}\min\{n_Z,(1+R_Z/h)^{d_Z}\}. \]
For example, to construct level \(j\), process the source and target atoms separately.
Within each sample, visit the atoms in any order, assigning each to a centre within distance \(h\) or making it a new centre if none exists.
This gives \(h\)-separated centres and \(Q_j\le2h\).
On a doubling space the preceding packing estimate applies.
For nested partitions repeat the construction on these centres at radii \(2h,4h,\ldots\), making each centre a child of the centre to which it is assigned.
The cell radius at scale \(2^a h\) is at most \(\sum_{b=0}^a2^b h<2^{a+1}h\).
At a fixed number of levels, including singletons, scanning the centres for each assignment takes \(O(c_{\mathrm{dist}}NK_j)\) work and \(O(N)\) auxiliary words.

For multiscale constructions see~\citet{cole2006dynamic,maggioni2026geometric}, for cover trees~\citet*{beygelzimer2006covertree} and for corrections and compressed trees~\citet{elkin2022covertree,elkin2022paired,elkin2023compressed}.
In dyadic cubes or cover trees~\citep{christ1990tb,hytonen2012dyadic}, suppose each cell lies in a ball of radius \(A_0h\) about its tree centre and these centres are \(\gamma h\)-separated, for fixed \(A_0,\gamma>0\).
For Euclidean data the weighted mean lies in the same ball, so we count tree centres in \(\overline B(z,(t+A_0)h)\).
Applying the preceding bound at scale \(\gamma h\) with \(\max\{1,(t+A_0)/\gamma\}\) in place of \(t\) gives~\eqref{eq:packing} for the means.
Since they minimize the within-cell sum of squares, \(Q_j\le2A_0h\) for \(p=2\).

\paragraph{Noisy samples.}
Suppose \(\mathcal M\subset\R^D\) is compact and \(\mathcal M\cap\overline B(z,R)\) is covered by \(O((1+R/r)^d)\) balls of radius \(0<r\le R\), uniformly in \(z,R,r\).
This holds for finite unions of bounded bi-Lipschitz patches of dimension at most \(d\), including compact smooth manifolds with boundary.
In each patch the preimage has diameter \(O(R)\) and is covered by \(O((1+R/r)^d)\) cubes with images of diameter at most \(r\).
For \(h\)-separated centres within \(h/8\) of \(\mathcal M\), project those in \(\overline B(z,th)\) to nearest points on \(\mathcal M\).
The projections lie in \(\overline B(z,(t+1/8)h)\) and are at least \(3h/4\) apart.
Taking \(r=h/8\) proves~\eqref{eq:packing}.
For weighted means, proximity to \(\mathcal M\) must be checked for the means themselves.

\subsection{Accuracy after refinement and propagation of potentials}
\label{sec:parent-screen-proof}
\paragraph{Quantization errors.}
By the triangle inequality \(E\le Q_j+Q_{j'}\).
For weighted means \[ X_{j'}-X_j=\mathbb E[X-X_j\mid C_{j'}^X(X)],\qquad Y_{j'}-Y_j=\mathbb E[Y-Y_j\mid D_{j'}^Y(Y)]. \]
For a norm metric, conditional Jensen gives \(E\le Q_j\), which need not hold for other metrics.

By projecting an optimal plan onto the cells, \citet[Proposition~1]{gerber2017multiscale} bounded \(V_j^\star-V^\star\) from above.
For \(c=\rho^p\) we obtain a two-sided bound in \(W_p\) units between any two levels in terms of the \(L^p\) errors in~\eqref{eq:Qj}.
For every refinement we have \begin{equation} \left|(P_{j'}^0)^{1/p}-P_j^{1/p}\right|\le E,\qquad \left|(V_{j'}^\star)^{1/p}-(V_j^\star)^{1/p}\right|\le E. \label{eq:certificate} \end{equation}

\begin{proof}[Proof of Theorem~\ref{thm:certificate}]
We first prove~\eqref{eq:certificate}.
Replacing finer centres by their parents at level \(j\) changes the \(p\)-th root of any cost by at most \(E\), by Minkowski's inequality.
This proves the first inequality since the refinement projects to \(\widehat\pi_j\).
For the second, project an optimum at level \(j'\) and refine an optimum at level \(j\).
Since \((d_j)_+\le V_j^\star\) and \(P_j\le(d_j)_++g_j\), \eqref{eq:refined-distance} follows by subadditivity of the \(p\)-th root.
For~\eqref{eq:warm-cost-gap}, \(c\) is \(L_c\)-Lipschitz in each argument.
Thus the cost increases by at most \(L_c E\) on refinement.
Write \(d_j=D_j(\bar\phi,\psi)\) with \((\bar\phi,\psi)\) feasible on all parent pairs and \(\psi\) the retained potential.
For \(C'\subseteq C,D'\subseteq D\), feasibility and the two transforms give \[ \phi^0_{C'}\ge\bar\phi_C-L_c\rho(z_{C'},z_C),\qquad \psi^0_{D'}\le\psi_D+L_c\rho(z_{D'},z_D). \]
The first bound holds for every term in the minimum.
For the second, use \(\phi^0_{C'}\le c(z_{C'},z_D)+\psi_D\) in the maximum.
Averaging and using \(\|\cdot\|_{L^1}\le\|\cdot\|_{L^p}\) bounds the dual loss by \(L_c E\).
The last transform gives feasibility.
For singleton targets their centres do not move, so the first transform suffices with the original \(\psi\) and the target loss vanishes.
Interchange the measures and use \((-\psi,-\phi)\) to obtain the same loss bound in the reverse order.
\end{proof}

\paragraph{Quadratic bound and localization.}
For \(c=\rho^2\) write \(\delta c(x,x';y,y')\coloneqq c(x',y')-c(x,y')-c(x',y)+c(x,y)\).
Suppose for some \(\Lambda\ge0\) that \begin{equation} |\delta c(x,x';y,y')|\le \Lambda\,\rho(x',x)\rho(y',y) \label{eq:metric-mixed-difference} \end{equation} for all source centres \(x,x'\) and target centres \(y,y'\) at the two levels.
Under~\eqref{eq:parent-slack-growth} with \(S_{AB}\coloneqq\rho(z_B,y_A)^2+\rho(z_A,x_B)^2\), suppose each finer centre lies within distance \(h\) of its centre at level \(j\).
Then Proposition~\ref{prop:warm-start} holds with \(B_j^{\rm quad}\coloneqq5\eta+3(\kappa\Lambda^2+\Lambda)h^2\).
For squared Euclidean cost the mixed difference is \(-2\langle x'-x,y'-y\rangle\), so \(\Lambda=2\) gives~\eqref{eq:second-order-budget}.
For cells \(C,D\) at level \(j'\) with \(C\subseteq A,D\subseteq B\), the propagated reduced costs satisfy \begin{equation} r^0_{CD}\coloneqq c(z_C,z_D)-\phi_C^0+\psi_D^0\ge S_{AB}/(2\kappa)-B_j^{\rm quad}. \label{eq:parent-radius} \end{equation}
The same inequality holds when we retain the potentials of singleton targets.

\begin{proof}[Proof of Proposition~\ref{prop:warm-start} and its metric extension]
For \(C\subseteq A,D\subseteq B\), set \[ \tilde\phi_C\coloneqq\phi_A+c(z_C,y_A)-c(z_A,y_A),\qquad \tilde\psi_D\coloneqq\psi_B+c(x_B,z_B)-c(x_B,z_D). \]
Put \(q_{CD}\coloneqq c(z_C,z_D)-\tilde\phi_C+\tilde\psi_D\) and \(q_{CB}\coloneqq c(z_C,z_B)-\tilde\phi_C+\psi_B\).
We have \(q_{CD}-r_{AB}=\delta c(z_A,z_C;y_A,z_D)+\delta c(x_B,z_A;z_B,z_D)\).
Applying~\eqref{eq:metric-mixed-difference} twice gives \[ |q_{CD}-r_{AB}|\le\Lambda h\bigl(\rho(z_D,y_A)+\rho(z_A,x_B)\bigr)\le\Lambda h\sqrt{2S_{AB}}+\Lambda h^2\le\frac{S_{AB}}{2\kappa}+(\kappa\Lambda^2+\Lambda)h^2. \]
The same estimate holds for \(q_{CB}\) by taking \(z_D=z_B\).
With \(H\coloneqq\eta+(\kappa\Lambda^2+\Lambda)h^2\),~\eqref{eq:parent-slack-growth} gives \[ q_{CD},q_{CB}\ge S_{AB}/(2\kappa)-H,\qquad q_{CD}\le H+\eta\quad\textup{if }\widehat\pi_j(A,B)>0, \] since on the support \(S_{AB}\le2\kappa\eta\).

In this notation,~\eqref{eq:pyfamot-propagation} reads \(\phi_C^0=\min_B\{c(z_C,z_B)+\psi_B\}\) and \(\psi_D^0=\max_C\{\phi_C^0-c(z_C,z_D)\}\).
Thus \(\phi_C^0-\tilde\phi_C=\min_B q_{CB}\in[-H,\eta]\), taking the chosen partner of \(A\) for the upper bound.
Similarly \(\psi_D^0-\tilde\psi_D=\max_C(\phi_C^0-\tilde\phi_C-q_{CD})\in[-2H-\eta,H+\eta]\), taking any finer cell in the chosen partner of \(B\) for the lower bound.
The latter interval also contains zero when singleton target potentials are retained.
Substituting in \(r^0_{CD}=q_{CD}-(\phi_C^0-\tilde\phi_C)+(\psi_D^0-\tilde\psi_D)\) proves~\eqref{eq:parent-radius} and gives \(r^0_{CD}\le3H+2\eta=B_j^{\rm quad}\) on every positive parent block.
Averaging over the refinement bounds \(g_{j\to j'}^0\) by \(B_j^{\rm quad}\), proving~\eqref{eq:second-order-budget}.
Transposition with \((-\psi,-\phi)\) gives the other order.
\end{proof}

For example, on the unit sphere with angular distance, suppose all source--target inner products at the two levels lie in a compact subinterval of \((-1,1]\).
The same holds on the product of the two Euclidean convex hulls by bilinearity.
The mixed derivative of \((x,y)\mapsto(\arccos(x^\top y))^2\) is bounded there, since \((\arccos t)^2\) has a convergent power series in \(1-t\) near \(t=1\).
Integrating along the two line segments gives~\eqref{eq:metric-mixed-difference}, since chord lengths are at most angular distances.
For the Poincar\'e distance~\eqref{eq:hyperbolic-metric}, the same argument applies on any closed disk of radius less than one centred at the origin.
Indeed, the squared distance is smooth there since \(\operatorname{arsinh}^2(\sqrt t)\) has a convergent power series in \(t\) near zero, and \(\|z-w\|\le\sinh(d_{\mathbb H}(z,w)/2)\lesssim d_{\mathbb H}(z,w)\) on this disk.

Whenever~\eqref{eq:metric-mixed-difference} and the growth condition hold with bounded \(\Lambda,\kappa\) and \(\eta=O(h^2)\), the gap bound is \(O(h^2)\).
If the predicted gap is \(O(h^2)\), the quadratic stopping argument of Appendix~\ref{sec:early-proof} follows from \(P_j^{1/2}\ge (V^\star)^{1/2}-2h\) by~\eqref{eq:certificate}.

\paragraph{Radius for local pricing in Algorithm~\ref{alg:refine}.}
\label{par:price-radius}
From the potentials propagated by Algorithm~\ref{alg:solve-scale} and the current potentials we compute the largest decrease in reduced cost in \(O(K_j)\) work, \[ \delta_j\coloneqq\max_{C,D}(r^0_{CD}-r_{CD})=\max_C(\phi_C-\phi_C^0)+\max_D(\psi_D^0-\psi_D). \]
Apply Proposition~\ref{prop:warm-start} or its metric extension above from level \(j-1\) to \(j\), with \(A,B\) the parents of \(C,D\).
If \(r_{CD}\le0\), then~\eqref{eq:parent-radius} gives \(S_{AB}/(2\kappa)\le B_{j-1}^{\rm quad}+r^0_{CD}\le B_{j-1}^{\rm quad}+\delta_j\).
Hence \[ \rho(z_D,y_A)\le h+\rho(z_B,y_A)\le h+\sqrt{2\kappa\bigl(B_{j-1}^{\rm quad}+(\delta_j)_+\bigr)}. \]
For searches in \(\rho\) this gives the radius \(R_{\rm price}\) in Proposition~\ref{prop:dual-localization}, with \(R_{\rm price}=O(h)\) for bounded \(\kappa,\Lambda\) and \(\eta,(\delta_j)_+=O(h^2)\).

\paragraph{Checking the growth condition for squared Euclidean cost.}
For fixed \(\kappa\) the first inequality of~\eqref{eq:parent-slack-growth} can itself be checked by a single \(c\)-transform in \(\R^{2D}\).
Indeed, for fixed \(A\), expansion shows that \(r_{AB}-S_{AB}/\kappa\) differs by a constant independent of \(B\) from \[ \big\|(z_A-y_A/\kappa,-z_A/\kappa)-(z_B,x_B)\big\|^2+\psi_B-\|x_B\|^2-\frac{\|z_B\|^2+\|x_B\|^2}{\kappa}. \]
Test the minimizing pair in each row and check the second inequality on the support.
This optional test can still take quadratic work in the worst case.

\subsection{Certification and sufficient cell radii}
\label{sec:early-proof}
\begin{proof}[Proof of Theorem~\ref{thm:atom-stop}]
Consider the lower bound \(L_{\rm tr}\) from the transforms on the atoms, whether or not the algorithm needs to compute it.
The cell dual defining \(g_j\) retains the starting potential of these transforms.
Apply Theorem~\ref{thm:certificate} with \(j'=J\), \(E=Q_j\) and \(L_c=p\Delta^{p-1}\), interchanging source and target when the source potential is retained.
In exact arithmetic this gives \(P-L_{\rm tr}\le g_{j\to J}^0\le g_j+2L_cQ_j\).
For squared Euclidean cost with weighted means the centres lie in the convex hulls of the supports, so any positive bound \(\Delta\) on the combined support diameter gives \(g_j+4\Delta Q_j\).
Proposition~\ref{prop:warm-start} also gives \(g_{j\to J}^0\le B_j^{\rm quad}\) from the computed potentials.
In exact arithmetic further transforms preserve feasibility and can only increase the dual value.
Allowing for \(e_{\rm num}\) gives~\eqref{eq:atom-transform-gap}.

If MuMOT reaches level \(j\) and the prediction is at most \(\tau P_j\), it schedules a full check by~\eqref{eq:check-due}.
If the check reaches the atom transforms,~\eqref{eq:native-early-stop} gives \(P-L_{\rm tr}\le\tau P\), hence acceptance.
Alternatively, the algorithm can accept at an earlier level or during the same check with \(L=0\) or the bound from boxes.
All these exits precede the singleton level and use~\eqref{eq:pyfamot-native-acceptance}.
Writing \(P_{\rm ret},L_{\rm ret}\) for the returned cost and lower bound, either the relative test holds or \(P_{\rm ret}-L_{\rm ret}\le\alpha\).
When \(\alpha\le\tau P_{\rm ret}\), the latter inequality gives \(L_{\rm ret}\ge P_{\rm ret}/(1+\epsilon_{\rm tol})\).
This proves~\eqref{eq:output-relative-test}, including the case \(P_{\rm ret}=0\).
\end{proof}

By~\eqref{eq:certificate}, we can replace \(P\) in~\eqref{eq:native-early-stop} by \((P_j^{1/p}-Q_j)_+^p\) before refinement.
A lower bound on \(V^\star\) can replace both \(P\) in that inequality and \(P_{\rm ret}\) in the condition on \(\alpha\).
One possible prediction for \(c=\rho^p\) is the quantization term \(2L_cQ_j\) in~\eqref{eq:native-early-stop}.
In \(O(c_{\mathrm{dist}}N)\) work we can take \(\Delta\) to be twice the largest distance from a fixed atom to any atom or level-\(j\) centre, choosing any positive bound if all distances vanish.

\begin{proof}[Proof of Corollary~\ref{cor:cascade-cells}]
We first check the two stopping conditions of Theorem~\ref{thm:atom-stop}.

\emph{Powers of a metric.}
Suppose \(g_j\) and the predicted gap are \(O(L_c h)\) and \(h\) is at most a sufficiently small multiple of \(\epsilon_{\rm tol}V^\star/L_c\).
Since \(Q_j\le2h\), the left side of~\eqref{eq:native-early-stop} is at most \(g_j+4L_c h\), and the cost of a refinement is at most \(P_j+2L_c h\), so \(P_j\ge V^\star-2L_c h\).

\emph{Squared Euclidean cost.}
Assume the hypotheses of the second row.
It suffices that \(h\) be at most a sufficiently small multiple of \(\sqrt{\epsilon_{\rm tol}V^\star}\).
Indeed, the prediction is \(O(h^2)\) by hypothesis (at most \(2\beta h^2\) for~\eqref{eq:variance}), Proposition~\ref{prop:warm-start} gives \(B_j^{\rm quad}=O(h^2)\), and the product refinement~\eqref{eq:pyfamot-product-upper} gives \(P_j\ge V^\star-2h^2\).
For other squared metrics see Appendix~\ref{sec:parent-screen-proof}, where we also assume~\eqref{eq:metric-mixed-difference} with bounded \(\Lambda\) and an \(O(h^2)\) prediction.

In both cases, if MuMOT reaches level \(j\), we have \(P_j\ge V^\star/2\) and \(P\ge V^\star\).
Since \(\tau\ge\epsilon_{\rm tol}/2\), choosing the multiple small enough makes the prediction at most \(\tau P_j\) and the bound on the gap at most \(\tau P\), as required by Theorem~\ref{thm:atom-stop}.
Since \(\alpha\le\tau V^\star\le\tau P_{\rm ret}\), the returned plan meets the requested accuracy in cost even if MuMOT stopped earlier.
With \(p,\Delta\) and a positive lower bound on \(V^\star\) fixed, we may therefore choose \(h\) proportional to \(\epsilon_{\rm tol}\) and \(\sqrt{\epsilon_{\rm tol}}\), respectively.
Substituting \(K_j=O(1+h^{-d})\) and \(M_{\le j}^{\mathrm{piv}}=O(K_j)\) into~\eqref{eq:native-coarse-rate} gives the two work bounds.
\end{proof}

Regarding the hypotheses of the first row of Corollary~\ref{cor:cascade-cells}, under Proposition~\ref{prop:dual-localization}, if local pricing in Algorithm~\ref{alg:refine} finds no reduced cost below \(-\varepsilon_{\rm price}\), then \(g_j\le\varepsilon_{\rm price}\).
On the sphere and the Poincar\'e disk the prediction is \(O(L_c h)\) for bounded \(\beta\) (Appendix~\ref{sec:benchmark-configurations}).

\paragraph{Certification from cell data alone.}
The following alternative test can certify every refinement before constructing one.
Algorithm~\ref{alg:certify} instead computes bounds on the atoms.
Given any lower bound \(d_j\le V_j^\star\) for the complete cell problem, the bounds in~\eqref{eq:certificate} give \(L_j^Q\le V^\star\le P\le U_j^Q\), where \begin{equation} L_j^Q\coloneqq\bigl((d_j)_+^{1/p}-Q_j\bigr)_+^p,\qquad U_j^Q\coloneqq\bigl(P_j^{1/p}+Q_j\bigr)^p. \label{eq:metric-cell-certificate} \end{equation}
A \(c\)-transform of either potential gives such a \(d_j\) in one scan of all \(K_j^XK_j^Y\) pairs with \(O(K_j)\) words.
Testing \(U_j^Q\le(1+\epsilon_{\rm tol})L_j^Q\) requires no knowledge of \(W\coloneqq W_p(\mu,\nu)\).
For \(W>0\) and \(\theta_p\coloneqq1-(1+\epsilon_{\rm tol})^{-1/p}\), a sufficient condition is \begin{equation} P_j^{1/p}-(d_j)_+^{1/p}+2Q_j\le\theta_p W. \label{eq:metric-cell-threshold} \end{equation}
Indeed, the left side bounds \((U_j^Q)^{1/p}-(L_j^Q)^{1/p}\) from above, and \(\theta_p W\le\theta_p(U_j^Q)^{1/p}\).
If \(P_j=d_j\), it therefore suffices that \(Q_j\le\theta_p W/2\), independently of \(\Delta\).
Condition~\eqref{eq:metric-cell-threshold} alone does not ensure that MuMOT schedules or passes a check on the atoms.

\subsection{Searches and work of MuMOT with early stopping}
\label{sec:proof-complexity}

\paragraph{Exactness and cost of the searches.}
For every \(i\in I\), \(\rho(x,y_i)\ge\rho(x,B_I)\) and \(f_i\le f_I^*\), which proves~\eqref{eq:py-transform-box}.
For Euclidean distance and its square in dimensions two and three we fit a slope \(a\) to \(-f\) on \(I\).
For Euclidean distance we first normalize \(a\) if it is nonzero.
With this final choice of \(a\) set \(b\coloneqq\min_{i\in I}(-f_i-\langle a,y_i\rangle)\).
Thus \(\langle a,y_i\rangle+b\le-f_i\) for all \(i\in I\), regardless of the quality of the fit.
For squared distance we minimize \(\|x-y\|^2+\langle a,y\rangle+b\) over \(B_I\) by projecting \(x-a/2\) onto the box.
For Euclidean distance, \(\|x-y\|\ge\langle u,x-y\rangle\) for every \(\|u\|\le1\), so \[ \min_{i\in I}\{\|x-y_i\|-f_i\}\ge\langle u,x\rangle+b+\min_{y\in B_I}\langle a-u,y\rangle . \]
The last minimum is attained at a corner.
We use \(u=a\) and, when defined, the unit direction from the box centre to \(x\).
For the planar \(\ell_1\) distance the four signed linear forms give the lower bound \[ \max_{u\in\{-1,1\}^2}\big\{\langle u,x\rangle+ \min_{i\in I}(-f_i-\langle u,y_i\rangle)\big\}. \]
We take the maximum of the available bounds.

For the search in one extra coordinate, write the fitted polynomial as \(Q(y)\coloneqq b+2\langle t,y\rangle+\langle y,(\mathrm{Id}-S^2)y\rangle\), where \(S\) is symmetric positive definite.
With \(r_i\coloneqq f_i-Q(y_i)\), \(r^*\coloneqq\max_{i\in I}r_i\) and \(u\coloneqq S^{-1}(x+t)\), expansion gives \[ \big\|(u,0)-(Sy_i,\sqrt{r^*-r_i})\big\|^2 =\|x-y_i\|^2-f_i+\|u\|^2-\|x\|^2+b+r^* . \]
The last four terms are independent of \(i\).
Hence the ordering is unchanged, also for an affine fit (\(S=\mathrm{Id}\)) or \(Q=0\).
We need at most the best \(\min\{\ell,|I|\}\) values from each group and may discard those no smaller than the current \(\ell\)-th value.
For the other powers every unseen site in a group is at distance at least the last distance queried.
Together with~\eqref{eq:metric-transform-ball}, these bounds show that discarded sites cannot improve the retained values in any of the searches.

The median splits give \(O(s)\) nodes of depth \(O(\log(2s))\), each storing \(O(D)\) numbers.
Depth-first traversal needs only the current path and the output row.
Testing a node, including a scan of a bounded leaf and insertion into the sorted row, costs \(O(D+c_{\mathrm{dist}}+\ell)\).
For the worst case take \(c(x,y)=\|x-y\|^{3/2}\), \(f=0\), all queries at the origin and \(s=32\cdot2^a\) distinct sites on the open first-quadrant arc of the unit circle, with \(a\) a positive integer.
The median splits give leaves of size \(32\).
Every value is one, but the lower left corner of every node box lies strictly inside the circle, since its two coordinates are minimized at different sites.
Thus every query visits every leaf.

\paragraph{Work in terms of allowed pairs.}
\notationlabel{hierarchies}Write \(\mathsf T_{\rm hier},\mathsf S_{\rm hier}\) for the work and peak storage of constructing the two hierarchies, including the input representation, centres, masses, atom lists and quantization errors.
This includes aligning the hierarchies and choosing the initial level.
For general metrics we use the ball searches of Section~\ref{sec:py-transform}, index the points and charge \(c_{\mathrm{dist}}\ge1\) per distance.
Sorting \(s\) keys takes \(O(s\log(2s))\) work and \(O(s)\) auxiliary words.

\begin{proposition}[Work and storage in terms of allowed pairs]
\label{prop:cascade-counts}
Consider Algorithm~\ref{alg:cascade} with the settings of Section~\ref{sec:complexity} and feasible basic plans, allowing arbitrary branching and cell counts.
For a bounded number of levels from \(j_0\) through \(j<J\), the work, including certification, is bounded by \begin{equation} \mathsf T_{\rm hier}+O\!\left((N\log(2N)+M_{\le j}^{\mathrm{pairs}})(c_{\mathrm{dist}}+\log(2N))+c_{\mathrm{dist}}M_{\le j}^{\mathrm{nodes}}+M_{\le j}^{\mathrm{pairs}}\,M_{\le j}^{\mathrm{piv}}\right), \label{eq:cascade-counts} \end{equation} and peak storage including the output by \(\mathsf S_{\rm hier}+O(N+M_{\le j}^{\mathrm{pairs}})\) words.
\end{proposition}
\begin{proof}
\emph{Cell solves and refinement.}
The limits on local pricing and retries give \(O(1)\) solves per visited level \(j''\le j<J\).
Let \(M_{j''}^{\mathrm{pairs}}\) be the largest number of allowed pairs in a solve at level \(j''\), taking \(M_{j''}^{\mathrm{pairs}}=0\) if this level is not reached.
At a visited level \(K_{j''}\le2M_{j''}^{\mathrm{pairs}}\) since every cell has positive mass and meets an allowed pair.
A basic plan has fewer than \(K_{j''}\) positive pairs, so each pass with a fixed number of neighbours tests \(O(K_{j''})\) local candidates.
Enumerating the inherited pairs, evaluating costs and sorting indices take \(O(M_{j''}^{\mathrm{pairs}}(c_{\mathrm{dist}}+\log(2M_{j''}^{\mathrm{pairs}})))\) work per solve.
A warm start joins forest components using \(O(M_{j''}^{\mathrm{pairs}})\) root searches with path halving and \(O(K_{j''})\) links, hence \(O(M_{j''}^{\mathrm{pairs}}\log(2M_{j''}^{\mathrm{pairs}}))\) work~\cite[Lemma~7]{tarjan1984setunion}.
Setting the nonbasic flows to zero takes one scan of the arcs, and computing the tree flows and repairing the basis take a bounded number of tree traversals, for \(O(M_{j''}^{\mathrm{pairs}}+K_{j''})\) additional work.
A cold start selects a cheapest incoming arc per target in one scan.
The counter \texttt{lp\_solve\_pivots} includes the ensuing pivots and any cold retry of a stalled warm solve.
Each pivot costs \(O(M_{j''}^{\mathrm{pairs}})\) for pricing with the stored costs and updating the tree.
With a fixed set of priced arcs, rebuilding the potentials twice without a pivot gives the same potentials, and an unsuccessful scan leaves the starting arc unchanged.
Thus only \(O(1+M_{\le j}^{\mathrm{piv}})\) scans and rebuilds occur per solve, including the possible switch to pricing artificial arcs.
The cell solves at level \(j''\) therefore cost \(O(M_{j''}^{\mathrm{pairs}}(c_{\mathrm{dist}}+\log(2N)+M_{\le j}^{\mathrm{piv}}))\) since \(M_{j''}^{\mathrm{pairs}}\le N^2\).
Prediction takes \(O(N)\) work per level.
By Lemma~\ref{lem:lift}, each refinement to the atoms and evaluation of its cost, including any sorting of interval endpoints, takes \(O(N(c_{\mathrm{dist}}+\log(2N)))\) work.
The simplex, pair lists, local candidates, refinement and sparse output together use \(O(N+M_{\le j}^{\mathrm{pairs}})\) words.

\emph{Searches in a metric space.}
At each retained level we form neighbour lists at most once and perform a bounded number of \(c\)-transforms, including checks for the other requested accuracies.
For \(s\) sites, the tree in Section~\ref{sec:py-transform} has \(O(s)\) nodes and depth \(O(\log(2s))\).
The site sets at each depth are disjoint, so computing distances, sorting and finding the radii and potential maxima take \(O(s(c_{\mathrm{dist}}+\log(2s)))\) work per depth and \(O(s\log(2s)(c_{\mathrm{dist}}+\log(2s)))\) work in all.
We partition a single index array, store a centre index, radius, potential maximum and index range per node, and reuse linear sorting space.
Depth-first search with a fixed number of candidates costs \(O(c_{\mathrm{dist}})\) per node tested by~\eqref{eq:metric-transform-ball}.
For a bounded number of levels we have \(\sum_{j''=j_0}^j M_{j''}^{\mathrm{pairs}}=O(M_{\le j}^{\mathrm{pairs}})\) and the total number of sites over the trees is \(O(N)\).
Summing the preceding bounds and adding the hierarchy construction gives~\eqref{eq:cascade-counts}.
\end{proof}

\begin{proof}[Proof of Theorem~\ref{thm:cascade-work}]
At \(j_0\) the initial pair limit is fixed.
At each subsequent level \(j''\le j\), Lemma~\ref{lem:inherited-graph} gives at most \(b_{j''}(K_{j''}-b_{j''})+K_{j''}^Y=O(K_{j''})\) initial pairs, and local pricing adds \(O(K_{j''})\) more.
Hence \(\sum_{j''=j_0}^j M_{j''}^{\mathrm{pairs}}=O(\sum_{j''=j_0}^j K_{j''})=O(K_j)\).
All pivots together cost \(O(K_j M_{\le j}^{\mathrm{piv}})\).

There are \(O(\log(2N))\) visited levels, so even checking on the atoms at every level costs \(O(N\log^2(2N))\) apart from the searches.
The trees on cells have \(O(\sum_{j''=j_0}^j K_{j''})=O(K_j)\) sites in all.
For the trees on the atoms the centres, radii and splits are independent of the potentials, so we construct them once and update the maxima in \(O(N)\) work per transform.
With \(c_{\mathrm{dist}}=O(1)\) all tree construction and updates thus take \(O(N\log^2(2N))\) work.
The depth-first ball searches take \(O(1)\) work per node tested, hence \(O(M_{\le j}^{\mathrm{nodes}})=O(N\log^2(2N))\) work in all.
Adding the assumed hierarchy construction work proves the time bound.
Reusing the workspace from one level to the next gives \(O(N)\) words including the hierarchies and output.
For example, ordering the atoms by a depth-first traversal lets us represent each cell by a range of indices, so all atom lists together use \(O(N)\) words if the complete hierarchies have \(O(N)\) cells.
For \(M_{\le j}^{\mathrm{piv}}=O(K_j)\) the second term in~\eqref{eq:native-coarse-rate} is \(O(K_j^2)\), giving both rates.
\end{proof}

The same argument applies without bounded branching whenever the number of visited levels is \(O(\log(2N))\) and \(\sum_{j''=j_0}^j M_{j''}^{\mathrm{pairs}}=O(K_j)\), since \(K_{j''}\le2M_{j''}^{\mathrm{pairs}}\) at each visited level.

\paragraph{Bounds on the number of simplex pivots.}
\label{par:pivot-counts}
Consider one restricted transport problem at level \(j''\) with \(v\coloneqq K_{j''}\) cells, \(e\) allowed pairs and \(b\) connected components.
We first bound the number of pivots needed for optimality in a special case, independently of any limit on the number of iterations.

\begin{lemma}[Pivots on edge-disjoint cycles]
\label{lem:pivot-cycles}
Suppose the initial basis restricts to a spanning tree in each component and carries a feasible transport plan.
Suppose each allowed edge belongs to at most one simple cycle.
In exact arithmetic, entering pairs of strictly negative reduced cost suffice to reach a restricted optimum in at most \(e-v+b\) pivots, including pivots that move zero mass.
\end{lemma}
\begin{proof}
Each of the \(e-v+b\) nonbasic pairs closes a unique cycle in its component.
These cycles have disjoint edge sets.
The reduced cost of the entering pair is the alternating sum of costs around its cycle, since the potentials cancel and every tree edge is tight.
The leaving pair is one of those whose flow the pivot decreases, possibly by zero, so it has the opposite sign to the entering pair in this sum.
After the pivot it closes the same cycle with the signs reversed, so its reduced cost is positive.
All other cycles retain their tree edges and alternating sums.
Each pivot thus removes one negative reduced cost and creates none.
When none remain, the potentials certify restricted optimality.
\end{proof}

Even on the line the bound can be attained with zero initial cost gap.
For squared distance take sources \(0,1,2\) and targets \(1,2,3\) with equal masses.
The diagonal matching is optimal since every coupling has mean displacement one and the matching has constant displacement.
Complete the diagonal to a tree with the zero-flow pairs \((1,3),(2,3)\) and allow one more pair \((1,2)\), indexing from one.
Its reduced cost is \(c_{12}+c_{23}-c_{22}-c_{13}=4+4-1-9=-2\).
The pivot removes \((1,3)\) and moves no mass.
Take \(b\) disjoint translated copies with equal atom masses and no pairs between copies.
Starting from these trees, the simplex method with strictly negative reduced costs for entering pairs takes exactly \(b=v/6\) such pivots to obtain dual feasibility.
The choice of basis matters even for this example.
If we attach this tree to the auxiliary root at source \(3\), both zero-flow arcs point towards the root and the repair in Algorithm~\ref{alg:solve-scale} preserves the tree.
Attachment at source \(1\) instead removes \((1,3)\) from the basis during repair.

\emph{Overlapping cycles.}
Retain the assumption on the initial tree in each component and let \(G\) be the initial cost minus any valid lower bound for the restricted problem.
Suppose every positive step transfers mass at least \(m_0>0\), every entering pair has reduced cost at most \(-\gamma<0\), and at most \(z\) consecutive pivots move zero mass.
A pivot of size \(t\) with entering reduced cost \(r\) decreases the cost by \(t(-r)\), by cancellation of the tree potentials around the cycle.
There are therefore at most \(\lfloor G/(m_0\gamma)\rfloor\) positive steps and at most \[ (z+1)\left\lfloor\frac{G}{m_0\gamma}\right\rfloor+z \] pivots in all, counting the runs of zero steps before, between and after the positive steps.

For example, suppose the cell masses are multiples of \(1/B\) for a positive integer \(B\) and the centres belong to \(h\mathbb Z^D\) for some \(h>0\).
Deleting a tree edge shows that its flow is the absolute difference between supply and demand on one side of the cut, so \(m_0=1/B\) suffices.
For squared Euclidean cost the terms \(\|x\|^2,\|y\|^2\) cancel in the alternating sum around a cycle, leaving an integer multiple of \(2h^2\).
Thus we may take \(\gamma=2h^2\).
For \(G=O(h^2)\), \(B=O(v)\) and \(z=O(1)\) we obtain \(O(v)\) pivots.
The bound on \(G\) is for the initial basis, which need not give the plan of Proposition~\ref{prop:warm-start}.

\emph{Pivots attempted by PyMuMOT.}
The stateful simplex first prices the transport arcs and may then include the artificial arcs used for initialization.
When a scan finds no entering arc, the solver recomputes potentials from the current tree and scans the same set again.
Let \(q\) count the occasions on which this second scan finds an entering arc, including any cold retry.
The stalling test bounds each uninterrupted loop by \(50(v+e)+10^6+1\) pivots.
Each start uses at most two sets of arcs, a stalled warm start permits one cold retry, and each further loop requires one of the \(q\) successful rechecks.
The preliminary pivots of a cold start occur at most once per call, with at most one pivot per target.
Thus the total number of pivots in this call is at most \[ K_{j''}^Y+(4+q)\bigl[50(v+e)+10^6+1\bigr]. \]
In exact arithmetic the potentials on the same tree differ by an additive constant, so pricing by the sign of the reduced cost gives \(q=0\).
Floating-point errors and tolerances depending on the magnitudes of the potentials can change the result of a scan.
If \(q=O(1)\) uniformly over the solves, then \(e=O(K_{j''})\) under the assumptions of~\eqref{eq:native-coarse-rate} gives \(M_{\le j}^{\mathrm{piv}}=O(K_j)\).
A persistent stall or a pivot limit can end the solve without a feasible plan (Appendix~\ref{sec:benchmark-configurations}).

\paragraph{Point-cloud searches.}
For the fixed depth cap of Remark~\ref{rmk:kmeans}, the bounds of Proposition~\ref{prop:cascade-counts} also hold in fixed dimension for the point-cloud searches of Section~\ref{sec:py-transform}, with \((c_{\mathrm{dist}}+\log(2N))M_{\le j}^{\mathrm{nodes}}\) in place of \(c_{\mathrm{dist}}M_{\le j}^{\mathrm{nodes}}\) in~\eqref{eq:cascade-counts}, under the following assumptions.
We assume logarithmic tree depths, bounded leaf sizes, numbers of potential groups and workers, linear workspace for searches, fits and sorting, and \(O(s\log(2s))\) work to sort or partition \(s\) keys.
We include in \(M_{\le j}^{\mathrm{nodes}}\) all visits from repeated queries with increasing numbers of neighbours.
For a bounded number of groups, scanning the queries once per group takes \(O(N)\) work.
Direct scans of the last group of at most \(32\) sites take \(O(DN)\) work in total, and sorting the queries by search radius takes \(O(N\log(2N))\).

In three dimensions the optional box construction and interpolation take \(O(N)\) work apart from two transforms on at most eight corners per box, which we include in the search count.
At each tree depth the site sets are disjoint.
Sorting or partitioning, forming boxes and fitting the low-dimensional affine bounds thus cost \(O(DN\log^2(2N))\) over all trees.
For the search in one extra coordinate an affine least-squares fit on \(s\) sites costs \(O(sD^2)\) at fixed precision.
We fit only for \(s\ge2(D+1)(D+2)\) and try a full quadratic only for \(D\le8\), for a total of \(O(D^2N)\) work.

Testing a node costs \(O(D+c_{\mathrm{dist}})\) apart from priority queues.
We allow \(O(\log(2N))\) per queue operation, charging returned neighbours to the leaves examined.
The same count applies to the intrinsic distance bounds of Appendix~\ref{sec:benchmark-configurations} on the sphere and the Poincar\'e disk.
Adding the hierarchy of Remark~\ref{rmk:kmeans} and taking \(c_{\mathrm{dist}}=O(D)\) gives total work \[ O\!\left(D^2N+DN\log^2(2N)+(D+\log(2N))M_{\le j}^{\mathrm{nodes}}+M_{\le j}^{\mathrm{pairs}}\bigl(D+\log(2M_{\le j}^{\mathrm{pairs}})+M_{\le j}^{\mathrm{piv}}\bigr)\right). \]
The hierarchies, trees, transformed points, query batches and design matrices occupy \(O(DN)\) words since we try quadratic fits only for \(D\le8\).
Batched costs can use \(O(DM_{\le j}^{\mathrm{pairs}})\) more words.

\section{Saved plans and entropic regularization}
\label{sec:entropy-statistics}
\label{sec:overview-entropy}
We justify~\eqref{eq:entropic-objective-gap} and examine how well the product refinement selected by~\eqref{eq:saved-entropic-score} approximates the entropic optimizer.
Strict convexity of~\eqref{eq:entropic-objective} gives uniqueness.
If \(Q\) has a zero entry, replacing it by \((1-t)Q+t ab^\top\) decreases the objective by a term of order \(t|\log t|\) as \(t\downarrow0\).
Hence \(\pi_{\varepsilon_{\rm ent}}\) is positive.
At the minimizer, \(c_{ik}+\varepsilon_{\rm ent}\log((\pi_{\varepsilon_{\rm ent}})_{ik}/(a_i b_k))\) is a sum of row and column terms.
Its pairing with \(Q-\pi_{\varepsilon_{\rm ent}}\) vanishes for every \(Q\in\Pi(\mu,\nu)\) since all row and column sums of this difference are zero.
Subtracting the pairing from \(F_{\varepsilon_{\rm ent}}(Q)-F_{\varepsilon_{\rm ent}}(\pi_{\varepsilon_{\rm ent}})\) gives~\eqref{eq:entropic-objective-gap}.

For any lower bound \(L\le V^\star\), nonnegativity of the mutual information gives \(L\le F_{\varepsilon_{\rm ent}}(\pi_{\varepsilon_{\rm ent}})\).
Hence the divergence of the selected product refinement to \(\pi_{\varepsilon_{\rm ent}}\) is at most \((F_{\varepsilon_{\rm ent}}(\gamma_j^{\rm prod})-L)/\varepsilon_{\rm ent}\).
The sparse refinement returned by Algorithm~\ref{alg:certify} can have different mutual information.
Even the best product refinement can have large divergence.

For example, give each atom of \(\{0,1\}\) and \(\{1,2\}\) mass \(1/2\).
A plan with total off-diagonal mass \(q\) has diagonal entries \((1-q)/2\), off-diagonal entries \(q/2\) and cost \(1+q\).
The derivative of its regularized objective is \(1+\varepsilon_{\rm ent}\log(q/(1-q))\), so at \(\varepsilon_{\rm ent}=1/\log 3\) the minimizer has \(q=1/4\).
For the hierarchy consisting of the root and the singletons, the product refinements of the exact optimal plans have \(q=1/2\) and \(q=0\), respectively.
Both have total variation distance \(1/4\) from the entropic optimizer and absolute error \(1/4\) in the transport cost.
Their divergences to the optimizer are \(\tfrac12\log(4/3)\) and \(\log(4/3)\), respectively.

For the uniform measures on \(\{0,1\}^D\) and \(\{1,2\}^D\) with the same two levels, both refinements are products of their one-dimensional counterparts.
Indeed, independence gives the root refinement, and translation is the unique optimal coupling at singletons since it attains the squared distance between the means with constant displacement.
The product of the one-dimensional entropic optimizers satisfies the stationarity equations above by additivity of the cost and of the log density ratio.
Relative entropy adds over independent coordinates, so even the smaller divergence is \(\tfrac D2\log(4/3)\).

\paragraph{S-surface to Swiss roll.}
How similar are the plans at equal cost?
We use the centred samples from~\eqref{eq:s-swiss-surfaces}, uniform masses and squared Euclidean cost.
We take \(n=m=512\) with seeds \(0,1,2\) and extend the seed-zero samples to \(1024\) points each before centring anew.
PyMuMOT saves every plan in the four-way weighted \(k\)-means hierarchy with two Lloyd iterations per split and complete pricing at each level.

\begin{samepage}
As we decrease \(\varepsilon_{\rm ent}\) along one trajectory per input, we solve the entropic semi-dual, balance in the log domain and repair the marginals by row and column contractions and a rank-one correction.
An independent assignment solve gives \(V^\star\).
\par\nopagebreak
At each interior level \(j\) we bracket \(P_{\rm prod}\) in~\eqref{eq:pyfamot-product-upper} by the costs of successive feasible entropic plans \(Q_1,Q_2\) at coefficients \(\varepsilon_1,\varepsilon_2\).
We choose \(t\in[0,1]\) so that \(tQ_1+(1-t)Q_2\) has cost \(P_{\rm prod}\).
This plan approximates the optimizer at \(\widehat\varepsilon_j\coloneqq\varepsilon_1^t\varepsilon_2^{1-t}\).
For \(n=m=512\) and seed zero, the last row gives the level minimizing~\eqref{eq:saved-entropic-score} over all seven levels at each \(\widehat\varepsilon_j\).
\begin{center}
\small
\renewcommand{\arraystretch}{1.2}
\begin{tabular}{@{}lrrrrr@{}}
\toprule
Level \(j\)&1&2&3&4&5\\
\midrule
\(\widehat\varepsilon_j\)&\(7.8529\cdot10^{-2}\)&\(2.5865\cdot10^{-2}\)&\(7.4315\cdot10^{-3}\)&\(1.3323\cdot10^{-3}\)&\(6.0326\cdot10^{-5}\)\\
\(\dfrac{\widehat\varepsilon_j}{\mathbb E\|X-X_j\|^2+\mathbb E\|Y-Y_j\|^2}\)&1.474&1.561&1.949&3.182&19.149\\
Closest level&0&2&3&4&6\\
\bottomrule
\end{tabular}
\end{center}
\end{samepage}
At \(\widehat\varepsilon_1\) and \(\widehat\varepsilon_5\) the divergence is smallest for the independent coupling (level \(0\)) and the singleton solution (level \(6\)), respectively.

\begin{figure}[!b]
\centering
\includegraphics[width=\linewidth]{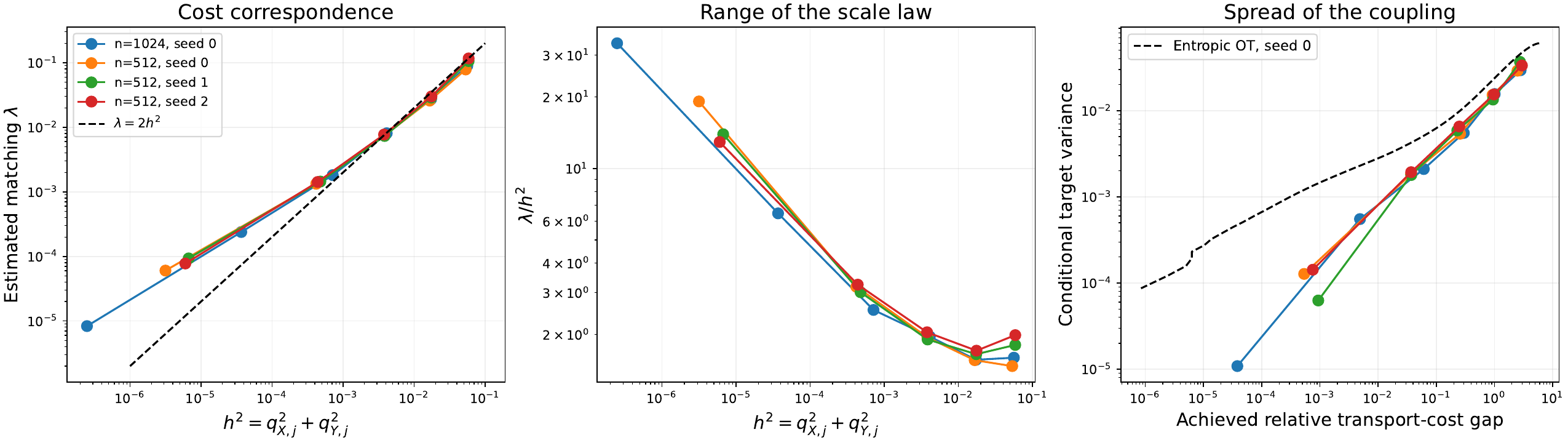}
\caption{S-surface to Swiss roll with uniform masses and squared Euclidean cost.
Each colour identifies a sample size and seed.
\textbf{Left.} The coefficient \(\lambda\) estimated by matching transport costs, denoted by \(\widehat\varepsilon_j\) in the text, versus the sum \(h^2\) of the within-cell variances.
The dashed line gives the Gaussian reference \(\lambda=2h^2\).
\textbf{Middle.} The ratio \(\lambda/h^2\) increases as the cells approach singletons.
\textbf{Right.} The mean conditional variance \(\mathbb E\|Y-\mathbb E[Y\mid X]\|^2\) versus the relative excess cost~\eqref{eq:relative-excess-cost} for the product refinements (colours) and the entropic trajectory with \(512\) points per measure and seed zero (black dashes).}
\label{fig:entropy-swiss-scales}
\end{figure}

Figure~\ref{fig:entropy-swiss-scales} compares \(\widehat\varepsilon_j\) with the sum \(h^2\coloneqq q_{X,j}^2+q_{Y,j}^2\) of the mean squared quantization errors \(q_{X,j}^2\coloneqq\mathbb E\|X-X_j\|^2\) and \(q_{Y,j}^2\coloneqq\mathbb E\|Y-Y_j\|^2\).
For the sample above, \(\widehat\varepsilon_j/h^2\) ranges from \(1.47\) to \(1.95\) at levels \(1\) through \(3\) but exceeds \(19\) at level \(5\), where \(498\) source cells contain \(512\) points.

For the reference line in Figure~\ref{fig:entropy-swiss-scales}, translate a one-dimensional Gaussian of variance \(\sigma^2\) and its interval partition.
The product refinement matching corresponding cells has covariance \(v\coloneqq\sigma^2-h^2/2\).
Matching the transport cost amounts to matching \(v\).
At fixed covariance the joint Gaussian maximizes entropy and hence minimizes mutual information.
Minimizing \(-2v-(\varepsilon_{\rm ent}/2)\log(1-v^2/\sigma^4)\) over \(v\) gives the matching coefficient \(2(\sigma^4-v^2)/v\sim2h^2\) as \(h^2/\sigma^2\to0\).

\begin{figure}[!t]
\centering
\includegraphics[width=\linewidth]{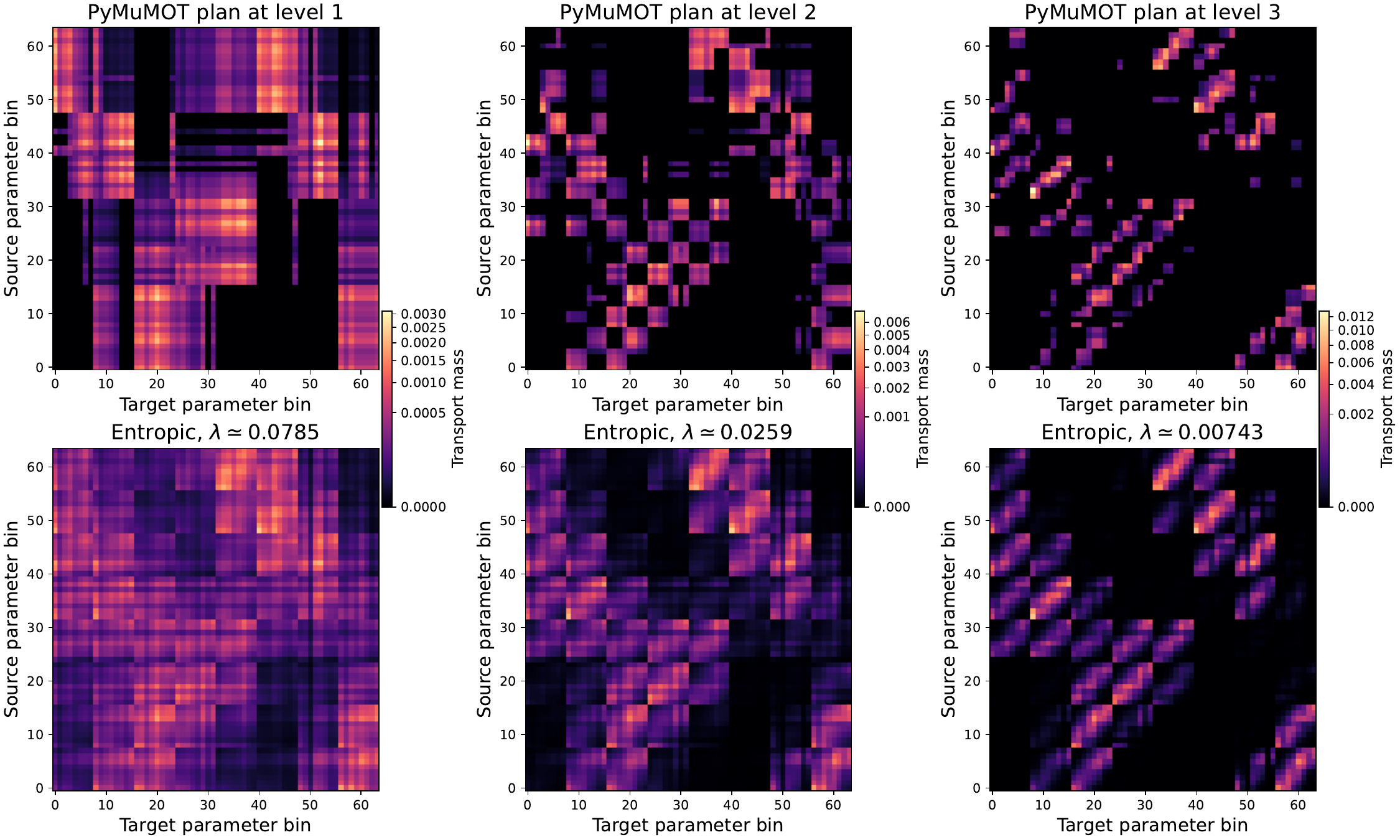}
\caption{Transport from the S-surface to the Swiss roll, \(512\) points per measure, seed zero.
\textbf{Top.} Product refinements of the PyMuMOT plans at levels \(1,2,3\), from left to right.
\textbf{Bottom.} In each column we interpolate between two consecutive feasible entropic outputs to match the transport cost of the plan above.
The titles give the estimated coefficients \(\lambda=\widehat\varepsilon_j\).
We divide each parameter square in~\eqref{eq:s-swiss-surfaces} into \(8\times8\) bins ordered lexicographically.
Each entry gives the mass transported from a source bin (row) to a target bin (column).
We raise the masses to the power \(0.4\) and use a common colour scale within each column of panels, with brighter colours indicating larger masses.}
\label{fig:entropy-swiss-plans}
\end{figure}

In each column of Figure~\ref{fig:entropy-swiss-plans} the two plans concentrate mass in similar regions, with sharp cell boundaries and blocks of zero mass visible in the product refinements.
At level \(3\), for example, both plans have transport cost \(0.03071\), yet the mean conditional variance of the target given the source is \(0.00539\) for the product refinement and \(0.00997\) for the interpolated entropic plan.

\FloatBarrier
\section{Proofs for plan accuracy and statistical stopping}
\label{sec:statistical-plan-proof}

\begin{lemma}[Change of marginals]
\label{lem:change-marginals}
Let \(\alpha,\alpha'\) be probability measures on one compact metric space and \(\beta,\beta'\) on another.
For \(\theta\ge1\) use \(\mathsf W_\theta\) on the \(\ell_\theta\) product space.
For \(\pi\in\Pi(\alpha,\beta)\), \[ \min_{\gamma\in\Pi(\alpha',\beta')}\mathsf W_\theta(\pi,\gamma)^\theta = W_\theta(\alpha,\alpha')^\theta+W_\theta(\beta,\beta')^\theta . \]
\end{lemma}
\begin{proof}
Projecting any coupling of \(\pi,\gamma\) onto the two pairs of corresponding coordinates gives the lower bound.
Conversely, draw \((X,Y)\sim\pi\) and, conditionally on \((X,Y)\), draw \(X',Y'\) independently from the conditional laws given \(X\) and \(Y\) in optimal marginal couplings for \(W_\theta\).
The law of \((X',Y')\) belongs to \(\Pi(\alpha',\beta')\), and the expected cost of this coupling is the sum on the right.
\end{proof}

\begin{proof}[Proof of Theorem~\ref{thm:plan}]
For any \(\gamma\in\Pi(\mu,\nu)\) the potential terms cancel, so \begin{equation} \int r^*\,d\pi=\int r^*\,d\gamma+P-\cost(\gamma)\le\int r^*\,d\gamma+P-L. \label{eq:slack-comparison} \end{equation}
Apply Lemma~\ref{lem:change-marginals} with \(\theta=1\) to \(\pi^*\) and choose a minimizing \(\gamma\in\Pi(\mu,\nu)\).
The cost and its \(c\)-conjugate potentials are \(L_c\)-Lipschitz in each argument, so \(r^*\) is \(2L_c\)-Lipschitz in the sum metric.
Since \(r^*=0\) on the graph of \(T\), \(\int r^*\,d\gamma\le2L_c[W_1(\mu,\mu^*)+W_1(\nu,\nu^*)]\).
Combining this bound with~\eqref{eq:qg} and~\eqref{eq:slack-comparison} proves~\eqref{eq:plan-bound}.
\end{proof}
\begin{proof}[Proof of Theorem~\ref{thm:statistical-plan-scale}]
Write \(\pi\coloneqq\widetilde\pi_j\) and \(s\coloneqq s_{n,m}\).
Lemma~\ref{lem:change-marginals} with \(\theta=2\) gives the lower bound in~\eqref{eq:statistical-plan-sandwich} and a plan \(\gamma\in\Pi(\mu_n,\nu_m)\) with \(\mathsf W_2(\gamma,\pi^*)=s\).
Since \((x,y)\mapsto y-T(x)\) is Lipschitz with constant \(A\coloneqq(1+\lambda^{-2})^{1/2}\), Minkowski's inequality gives the same constant for \(E_T(Q)\coloneqq(\int\|y-T(x)\|^2\,dQ)^{1/2}\) in \(\mathsf W_2\).
Thus \(E_T(\gamma)\le As\).
By~\eqref{eq:slack-comparison} and~\eqref{eq:two-sided-reference-slack}, \[ \lambda E_T(\pi)^2\le C_r E_T(\gamma)^2+g_j^{\rm atom}\le C_r A^2s^2+g_j^{\rm atom} . \]

For weighted means let \(Q'\) denote the product refinement of the projection of \(Q\) onto the cells.
Keep the indices of \(\pi\) and in \(\gamma\) split repeated observations uniformly among their indices.
Resample each index independently from its empirical marginal conditional on its cell.
This couples \(Q\) to \(Q'\), and within each cell the expected squared displacement is twice the variance about the cell mean.
Thus \(\mathsf W_2(Q,Q^\prime)^2\le2\bigl(\mathbb E\|X-X_j\|^2+\mathbb E\|Y-Y_j\|^2\bigr)\).
By~\eqref{eq:pyfamot-product-upper}, \(\cost(\pi')-\cost(\gamma')\le g_j\) since the variance terms cancel and the projection of \(\gamma\) is feasible.
The same comparison now gives \[ \lambda E_T(\pi')^2\le C_r E_T(\gamma')^2+g_j\le C_r A^2\bigl(s+\mathsf W_2(\gamma,\gamma')\bigr)^2+g_j . \]
Combining this with \(E_T(\pi)\le E_T(\pi')+A\mathsf W_2(\pi,\pi')\) gives \(E_T(\pi)^2\lesssim s^2+g_j+\mathbb E\|X-X_j\|^2+\mathbb E\|Y-Y_j\|^2\).
For either bound on \(E_T(\pi)\), couple \(\pi\) to \((\mathrm{id},T)_\#\mu_n\) at the same source, then couple the graphs by an optimal source coupling.
Since \(x\mapsto(x,T(x))\) is \(A\)-Lipschitz, we obtain \(\mathsf W_2(\pi,\pi^*)\le E_T(\pi)+A W_2(\mu_n,\mu^*)\).
Dual feasibility on the supports gives \(P-V^\star\le\int r^*\,d\pi\le C_r E_T(\pi)^2\).
\end{proof}

\begin{proof}[Proof of Corollary~\ref{cor:manifold-statistical-scale}]
Cover the compact manifold by finitely many Lipschitz coordinate patches with bounded parameter domains.
Assign overlaps to the first patch and subdivide each domain by dyadic cubes.
With a common root this gives fixed nested partitions with diameters \(O(2^{-u})\) and \(O(2^{u d})\) cells at level \(u\), independently of the fitted hierarchy.
For a marginal \(\alpha\) sampled \(n\) times, the expected \(\ell_1\) discrepancy of the cell masses at level \(u\) is at most \(\min\{2,\sqrt{k_u/n}\}\), where \(k_u\) is the cell count, by the binomial variances and Cauchy--Schwarz.
Match common mass in each cell of a fine partition and then successively within its parents~\citep[Proposition~1]{weed2019sharp}.
The mass left after matching at level \(u\) is half the \(\ell_1\) discrepancy there, and each match in a parent costs \(O(2^{-2u})\) per unit mass.
Letting the finest diameter tend to zero gives \[ \mathbb E W_2(\alpha_n,\alpha)^2\lesssim\sum_{u\ge1}2^{-2u}\min\{1,n^{-1/2}2^{u d/2}\}\lesssim r_d(n), \] splitting at \(2^{u d}\asymp n\) as in~\cite{fournier2015rate,weed2019sharp}.
The same bound holds with \(m\asymp n\), so Theorem~\ref{thm:statistical-plan-scale} gives~\eqref{eq:manifold-plan-stopping-rate}.
The diameter bound is automatic for weighted means, which lie in the convex hulls of the compact supports.
Thus~\eqref{eq:packing} for the two partitions gives \(K_j\lesssim\min\{n,r_d(n)^{-d/2}\}\).
By assumption \(\sum_{j''=j_0}^j K_{j''}=O(K_j)\) even for growing \(j-j_0\).
Now~\eqref{eq:native-coarse-rate} gives~\eqref{eq:manifold-statistical-work}.

A bounded density on a compact \(d\)-dimensional manifold gives \(\sup_z\alpha(\overline B(z,r))\le Cr^d\) for small \(r\).
Choose \(r\) a sufficiently small multiple of \(n^{-1/d}\).
The union of at most \(\max\{m,n\}\) balls of this radius then has \(\alpha\)-mass at most \(1/2\).
At least half the mass must travel a distance of at least \(r\) to reach the empirical support.
Since \(m\asymp n\), \(\sigma_{n,m}^2\gtrsim n^{-2/d}\), matching the upper bound for \(d>4\).
\end{proof}

\section{Experimental protocols and benchmark coverage}
\label{sec:matched-protocol-details}

We specify the inputs, solver parameters and timing conventions used in Section~\ref{sec:benchmarks}.
Appendix~\ref{sec:benchmark-configurations} gives the settings for the matched comparisons, and Section~\ref{sec:reporting} specifies how we select outputs from these runs.
In Sections~\ref{sec:ellipsoids}--\ref{sec:gaussian-mixtures-64} the requested accuracy bounds the relative excess transport cost of the returned plan.
On the sphere it specifies the maximum relative error in \(W_1\) or \(W_2\) (Appendix~\ref{sec:earth-protocol}).
Appendix~\ref{par:hyperbolic-settings} gives the simulation parameters and transport checks for the particle system of Section~\ref{sec:hyperbolic-particles}.

\subsection{Experimental datasets}
\label{sec:benchmark-datasets}

For the four families of examples in Section~\ref{sec:experiment-inclusion} we use \(c_{ik}\coloneqq\|x_i-y_k\|^2\).
For our comparisons on a common input we check the hashes of the coordinates and masses after preprocessing.
In the three point-cloud examples in that section each measure has \(n\) atoms of mass \(1/n\).

\paragraph{DOTmark.}
We use images 1001 and 1002 in each of the classes ClassicImages, MicroscopyImages, Shapes and WhiteNoise.
For an image of side length \(s\), the \(n=s^2\) locations are the pixel coordinates and the mass at a pixel is its intensity divided by the sum of the intensities in that image.
Here \(n\) counts all pixels, including those of zero mass.
In applying the results for positive marginals we omit zero-mass rows and columns, whose entries necessarily vanish in any feasible plan.
We measure cost in squared pixel units.
We use the native images at \(s=32,64,128,256,512\).
For \(s=1024\) we place the original \(512\times512\) intensities at the even indices in both coordinates, indexing from zero.
We fill odd indices by bilinear interpolation, repeating the last available row and column at the boundary.
We round to the nearest integer with ties to even, clip to the original intensity range and then normalize to unit mass.
Figure~\ref{fig:public-hardware-work} shows \(s=256,512,1024\).
An average requires a measurement for each of the four classes.
Appendix~\ref{sec:imported-benchmark-assessment} converts published costs to our units.

\paragraph{ModelNet10.}
We distinguish the single chair pair from the ten pairs obtained by selecting the first two test meshes in lexicographic order in each of the classes bathtub, bed, chair, desk, dresser, monitor, night stand, sofa, table and toilet.
For the ten-class experiment we triangulate each mesh and draw \(2^{20}\) independent points uniformly on its surface, selecting triangles with probabilities proportional to their areas.
A seed derived from the mesh filename fixes the sample and its permutation.
We subtract the coordinatewise minimum of the cloud and divide by its largest coordinate range.
For \(j=10,\ldots,20\), the first \(n=2^j\) points give nested samples.
The two experiments use different chair samples.

\paragraph{Heterogeneous mixtures.}
Each cloud contains \(\lfloor0.80n\rfloor\) points from a concentrated Gaussian and \(\lfloor0.19n\rfloor\) from a thin Gaussian, with the remaining points uniform on \([-0.9,0.9]^3\).
For the first Gaussian the source and target means are \((-0.35,-0.15,0)\) and \((-0.325,-0.16,0.008)\), respectively, with independent coordinates of standard deviations \((0.04,0.025,0.02)\).
For the second, we rotate centred independent Gaussian coordinates of standard deviations \((0.20,0.008,0.008)\) by \(0.6\) radians about the third axis before adding the means \((0.35,0.10,0)\) and \((0.332,0.118,-0.006)\), respectively.
For the common inputs we initialize a PyTorch CPU generator with seed zero at each \(n\), draw and shuffle the source cloud and then the target cloud, centre them jointly and round to TensorFloat-32 (TF32).
For the additional MuMOT sample at \(n=2^{18}\) we use the NumPy generator with seed zero and the same centring and rounding.

\paragraph{S-surface to Swiss roll.}
For \(u,v\in[0,1]\), set \(\theta\coloneqq3\pi(u-\tfrac12)\), \(\zeta\coloneqq\tfrac32\pi+3\pi u\), and \(r\coloneqq2\zeta/(9\pi)\).
With \(\operatorname{sgn}(0)\coloneqq0\), the parametrizations are \begin{equation} \begin{split} f(u,v)&\coloneqq\frac{(\sin\theta,\,2v-1,\, \operatorname{sgn}(\theta)(\cos\theta-1))}{\sqrt{24}},\\ g(u,v)&\coloneqq\frac{(r\cos\zeta,\,1.2(v-\tfrac12),\,r\sin\zeta)}{\sqrt{9.44}}. \end{split} \label{eq:s-swiss-surfaces} \end{equation}
We draw independent uniform samples of sizes \(n,m\) from the two parameter squares, using seeds \(0\) and \(10{,}000\), respectively, for the comparisons in Sections~\ref{sec:experiment-inclusion} and~\ref{sec:swiss128}.
We subtract the empirical mean of each cloud, obtaining \(x_i\coloneqq f(u_i,v_i)-\bar f_n\) and \(y_k\coloneqq g(s_k,t_k)-\bar g_m\).
Uniform parameters give nonuniform surface density on the Swiss roll.
For uniform masses, centring subtracts \(\|\bar f_n-\bar g_m\|^2\) from every coupling's cost.
It preserves the minimizers but can change the absolute error allowed at fixed requested accuracy.
We keep the centred coordinates when randomizing the masses.

\paragraph{Embeddings, noise and masses.}
For Section~\ref{sec:swiss128} we generate a Gaussian matrix with three columns using seed \(230001\).
For each ambient dimension \(D\) we use the thin QR factorization of its first \(D\) rows, with positive diagonal in the triangular factor.
Both samples use the same orthonormal frame \(Q_D\).
For the top row of Figure~\ref{fig:swiss128}, the two arrays of standard Gaussian perturbations use seeds \(230002\) and \(230003\).
We multiply the same arrays by each of the four values of \(\sigma\).
For the bottom row, the independent uniform draws on \([1/2,1]\) use seeds \(230004\) and \(230005\), and we normalize the source and target masses separately.
Both rows use \(n=m=2^k\), \(k=10,12,\ldots,20\), and \(D=128\).
In Figure~\ref{fig:swiss-ambient-time} we fix \(n=2^{16}\), \(m=2^{17}\), uniform masses and no noise, and vary \(D=2^k\), \(k=2,\ldots,10\).
For these isometric runs we also check the plan costs in the original three coordinates.

\paragraph{Gaussian mixtures in \(\R^{64}\).}
For Section~\ref{sec:gaussian-mixtures-64} we use seed \(3059\) for the ten centres, their displacements and the common orthogonal transformation, in this order.
For each \(n=2^{10},2^{12},2^{14},2^{16}\) we initialize the source and target generators with seeds \(0\) and \(10{,}000\), draw all component labels and then draw the Gaussian deviations.
For the rank-four covariances we orthonormalize the columns of twenty independent \(64\times4\) standard Gaussian matrices, using seed \(20261214\) and drawing the ten source matrices first.
We hold the centres, displacements and subspaces fixed across sizes and apply a common orthogonal map to both samples, projecting deviations before this map and rounding to single precision in the rank-four experiment.
For each rank and size we use the same pair of samples for every solver and configuration.

\subsection{Accuracy assessment}
\label{sec:matched-protocol-accuracy}

We count the requested accuracy as attained at the first saved output with \(U_{\rm plan}=0\) or with \(L>0\) and \(U_{\rm plan}-L\le\epsilon_{\rm tol}L\).
We apply~\eqref{eq:output-relative-test} with \(R=U_{\rm plan}\) regardless of the solver's stopping flag.
One run can test several requested accuracies, and a single plan can meet several of them.
We do not interpolate between outputs.
A stopping tolerance, regularization parameter or marginal residual alone cannot certify the cost (Remark~\ref{rem:sinkhorn-marginal-residuals}).
For a nonnegative iterate \(X\) with mass \(M\), put \(h\coloneqq(\|X\mathbf1-a\|_1+\|X^\top\mathbf1-b\|_1)/2\).
With costs in \([c_-,c_+]\), clip excess rows and then columns by scaling.
If mass is missing, couple the deficits by their normalized product~\citep[Algorithm~2 and Lemma~7]{altschuler2017nearlinear}.
The resulting plan satisfies \begin{equation} \cost(\overline X)\le\cost(X)+c_-(1-M)+(c_+-c_-)\min\{1,h\}. \label{eq:common-shifted-repair} \end{equation}
Indeed, row clipping leaves the original row deficit and column clipping removes at most the original column excess.
Their sum is \(h\), so completion adds at most \(\min\{1,h\}\) units of mass.
Apply this to \(c-c_-\) and restore the constant.
If only the larger marginal residual is available we use it in place of their average.
With only \(\ell_2\) errors we use \(h_2\) for \(h\), since Cauchy--Schwarz gives \begin{equation} h\le h_2\coloneqq\tfrac12\bigl(\sqrt n\,\|X\mathbf1-a\|_2+ \sqrt m\,\|X^\top\mathbf1-b\|_2\bigr). \label{eq:appendix-bdrs-l2-fallback} \end{equation}
For MuMOT in plan mode we use the cost of the returned plan and the lower bound on the original atoms from Section~\ref{sec:atom-certificate}.
For the native BDRS certificate, let \(\alpha,\beta\) be the returned potentials in the convention \(\alpha_i+\beta_k\le c_{ik}\), and set \(\delta\coloneqq\max_{i,k}(\alpha_i+\beta_k-c_{ik})_+\).
The uniform correction \(\xi_C=\delta\) in~\eqref{eq:gap} gives the lower bound \(a^\top\alpha+b^\top\beta-\delta\).
When the comparison also uses a reference lower bound for the same input, we take the larger of the two valid lower bounds.
For a run with intermediate certificates we retain the cumulative time of first attainment, including preceding checks.
At fixed size we plot each saved plan at the time we obtained it, even if its bound is the smallest attained in the run.
At fixed requested accuracy a cross records the full time of a completed run that missed the requested accuracy (Section~\ref{sec:reporting}).
Section~2.3 of \emph{Solver comparisons for MuMOT} gives the bounds for implicit couplings and scalar outputs.

\subsection{Solver configurations and timings}
\label{sec:benchmark-configurations}

For Figures~\ref{fig:ellipsoids-time}--\ref{fig:runtime-by-size-hardware-work} we list settings across sizes and report cumulative elapsed times within each run, timing independent solves separately.
Appendices~\ref{sec:matched-protocol-accuracy} and~\ref{sec:accuracy-controls} describe the accuracy checks and DOTmark runs, respectively.
The supplement \emph{Solver comparisons for MuMOT} gives the native stopping tests and extends the TFLOPS-adjusted comparisons to all sizes.

\paragraph{Ellipsoids (Figures~\ref{fig:ellipsoids-time}--\ref{fig:ellipsoids-digits}).}
\label{par:ellipsoid-settings}
We use the same target permutation for both noise conditions at each size.
On one Apple M3 Ultra thread per run, PyMuMOT uses cover trees and the stateful network simplex, and MuMOT++ uses four-way \(k\)-means splits with two Lloyd iterations and bounded certification.
For both implementations the cumulative times include hierarchy construction and exclude checkpoint export and independent plan checks.
For PyMuMOT and MuMOT++ we also checked first attainment with \(U_{\rm plan}\) replaced by the largest of the reported upper bound, the recomputed plan cost and \(V_n^\star\).
This accounts for rounding differences when the recovered matching is exact and leaves all first attainments unchanged.
The CPU baselines on the Threadripper 9960X use SciPy's Jonker--Volgenant algorithm (\(n\le2^{16}\)), POT network simplex~\citep{flamary2021pot} (\(n\le2^{14}\)), shielding with LEMON~\citep{schmitzer2016sparsemultiscale} and recursive bisection.
For these four methods we allow \(\min\{14{,}400,\max\{600,100T_{\rm ref}\}\}\) seconds, where \(T_{\rm ref}\) is the cumulative time in seconds for PyMuMOT to certify \(10^{-10}\) on the same input.
We allow four hours when this certificate is unavailable and for each GPU run.
We bisect both clouds at their medians along the leading eigenvector of the sum of their covariance matrices and solve assignments in blocks of \(64\).
We run SWAP~\citep{jiang2026swap} (up to \(2{,}048\) directions) and HALO~\citep{xia2026halo} on two Quadro RTX 8000 GPUs, using one GPU per run.
For \(n\le2^{14}\) we run log-domain Sinkhorn~\citep{cuturi2013sinkhorn} on a GeForce RTX 2080 Ti, multiplying the regularization by \(0.35\) every \(40\) iterations.

In Figures~\ref{fig:ellipsoids-digits} and~\ref{fig:ellipsoids-digits-wall} a circle represents one check of a feasible plan, which may satisfy several requested accuracies.
At \(n=2^{20}\) each panel contains \(80\) circles from four methods, including \(65\) closely spaced checks of SWAP, eight of MuMOT++, six of PyMuMOT and one of recursive bisection.
At this size HALO and shielding with LEMON returned no plan within four hours.
We ran the other three methods only at smaller sizes.

Of \(93\) runs on \(92\) method--input pairs, \(80\) completed, \(12\) reached a time limit and one exhausted its memory allowance.
Completion does not imply attainment of every requested accuracy.
For instance, recursive bisection and SWAP attained \(10^{-1}\) on all \(12\) inputs and \(10^{-2}\) on none.
The open squares mark four interruptions of Jonker--Volgenant, four of shielding with LEMON and five of HALO.
Jonker--Volgenant timed out at \(n=2^{14},2^{16}\) for both noise levels.
At \(n=2^{18}\) and \(\sigma=0.01\), shielding exhausted its \(64\)~GiB memory allowance before returning a plan.
The square at the left margin marks this memory limit.
The independent repeat with \(112\)~GiB and both shielding runs at \(n=2^{20}\) timed out.
HALO timed out at \(n=2^{16}\) without noise and at \(n=2^{18},2^{20}\) for both noise levels.
Before stopping, HALO attained \(10^{-5}\) at \(n=2^{16}\) without noise and, at \(n=2^{18}\), \(10^{-3}\) without noise and \(10^{-4}\) with noise.
These three runs contribute both circles and open squares.

\paragraph{Gaussian mixtures (Figure~\ref{fig:gaussian-mixtures-64}).}
We time each MuMOT run separately on one M2 Ultra thread, including hierarchy construction and certification.
The solid red-orange curves show PyMuMOT with the stateful network simplex and block factor \(0.05\), and the dashed red curves show MuMOT++.
For both we use four-way \(k\)-means splits with two Lloyd iterations and request \(10^{-1},\ldots,10^{-6}\) in cost in one run per input.
Both implementations use the same single-precision coordinates for rank four.
PyMuMOT converts these coordinates to double precision, while MuMOT++ builds the hierarchies and solves in single precision and checks the cost bounds in double precision.
Both implementations use double precision for the full-rank CPU runs.
For both ranks we restrict global refinement in MuMOT++ to the singletons (\path{only_singletons=true}), add at most four pairs per source cell per round and set \path{lp_gap_fraction=0} and \path{local_gap_fraction=0.25}.
The earlier run in Section~\ref{sec:gaussian-mixtures-64} permits global refinement before singletons with \path{lp_gap_fraction=0.25}.

We use one GPU per run and the same settings for both ranks.
HiRef and the HALO restricted solver use single precision, SWAP, Sinkhorn and low-rank transport (LOT) double precision.
For HALO we use a \(k\)-d tree and restricted tolerances \(10^{-6},10^{-8},10^{-10}\).
For the latter two we allow \(500\) refinements with up to \(2n\) violated constraints per step at the finest level and check all pairs, in blocks for \(n\ge2^{14}\).
For HiRef we select ranks starting at one with depth \(6\), maximum intermediate rank \(16\) and maximum terminal rank \(1{,}024\).
We set the lower and upper limits on outer iterations to \(30\) and \(100\) and allow \(300\) inner iterations.
We also test two levels of ranks \((r,n/r)\), \(r=\sqrt n/4\), with limits of \(50\) and \(250\) outer iterations and at most \(600\) inner iterations.
SWAP uses batches of \(128\) directions, up to \(2^{17}\) for seed \(200\) and \(2^{19}\) for seeds \(201,202\).

For FlashSinkhorn~2~\citep{ye2026flashsinkhorn2} we centre jointly, round to TF32 and order blocks of \(64\) by the Morton keys of the first three coordinates, using all \(64\) coordinates for means, boxes and costs.
We anneal with factors \(0.95,0.98,0.99995\) to \(\varepsilon_{\rm ent}=2^{-4},2^{-4},2^{-10}\), respectively, extend the potentials to the points and halve \(\varepsilon_{\rm ent}\) down to \(2^{-18},2^{-18},2^{-16}\).
The respective marginal tolerances are \(5\times10^{-4},10^{-6},10^{-5}\), iteration limits per value of \(\varepsilon_{\rm ent}\) are \(128,768,512\) and checks occur every \(32,96,128\) iterations.
We reduce \(\varepsilon_{\rm ent}\) early when the remaining mass falls below half the marginal tolerance.
At \(n=2^{14},2^{16}\) we repeat the last configuration increasing the cell limit from \(2^{13}\) to \(n\) subject to the same cache limit.

Sinkhorn halves \(\varepsilon_{\rm ent}\) to \(2^{-22}\) in the log domain.
Starting at \(1\) we check every \(20\) iterations, allowing \(100\) per value of \(\varepsilon_{\rm ent}\) and \(1{,}000\) at the last value.
Starting at \(4\) with relaxation \(1.7\) we check every \(100\) iterations and halve after \(5{,}000\) or when both marginal \(\ell_1\) errors fall below \(\min\{10^{-5},\max\{5\times10^{-10},10^{-4}\varepsilon_{\rm ent}\}\}\).
For LOT~\citep{scetbon2021lowrank} in OTT-JAX~\citep{ottapi2026} we use \(k\)-means initialization and \(1{,}000\) iterations at ranks \(40,100\), or \(5{,}000\) with marginal projection tolerance \(10^{-8}\) at ranks \(200,500,1{,}000\).

For each saved GPU plan we repair by~\eqref{eq:common-shifted-repair} and evaluate the original cost in double precision.
We use the assignment cost as \(L\) at the two smaller sizes and the larger of the two MuMOT lower bounds at the others.
For each GPU method, rank, size and requested accuracy we minimize \(T_{\rm hw}\) over the parameter settings and devices tested.
We exclude time spent on compilation, independent evaluation, reference solves and other configurations.
For the GPU runs still in progress or awaiting execution on Galileo and Skipjack on December 14, 2026, we imposed a cumulative computation limit of \(\min\{14{,}400,\max\{600,100T_{\rm ref}\}\}\) seconds, excluding measured checkpoint writes.
We verify the input hashes and use the first cumulative PyMuMOT time to certify the next unattained requested accuracy as \(T_{\rm ref}\).
For a run returning a single plan, \(T_{\rm ref}\) is the corresponding time for the highest requested accuracy.
Without a matched full-algorithm time the limit is four hours.
The clock continues across successive accuracies, and we retain all earlier measurements, including first attainments from runs stopped later.

\paragraph{Hyperbolic particles (Figure~\ref{fig:hyperbolic-transport}).}
\label{par:hyperbolic-settings}
We sample uniformly in hyperbolic area within radius \(1.8\) of \((0.30,0.10)\) (seed \(12\)) and integrate~\eqref{eq:hyperbolic-dynamics} by DOP853 with relative and absolute tolerances \(10^{-10},10^{-12}\) and maximum step \(2\).
At \(t=2000\) distances to the hyperbolic Fr\'echet mean are below \(0.0133\) for the orange particles and in \([1.1399,1.1405]\) for the blue ones.

We use disk coordinates for four-way \(k\)-means, weighted means and neighbour searches, and~\eqref{eq:hyperbolic-metric} for costs, complete searches and certificates.
We check all dual inequalities and marginals.
The sixteen PyMuMOT runs underlying the snapshot assignment start at the complete atomic problem, since the default initial pair limit is \(256^2\).
Their maximum relative gap is \(1.24\times10^{-11}\) with zero measured marginal error.
Independent assignments recover the same consecutive matches and agree within \(6.94\times10^{-18}\) in cost.
The two \(4\times4\) assignments with lower and upper costs give outer cost \(0.00207286\) with relative gap \(1.57\times10^{-12}\).
Building the eight hierarchies, solving the sixteen inner problems and computing the two outer assignments takes \(0.193\)~s on one Apple M2 Ultra thread, excluding simulation, output writes and independent verification.
For \(t=20\to60\), an initial limit of \(64\) pairs gives four cells per measure and a five-level descent.
With the hierarchies already built, this separate solve takes \(0.0108\)~s and attains relative gap \(5.93\times10^{-14}\).

\paragraph{Stopping and restarts in PyMuMOT.}
In double precision, with \(\epsilon_{\rm mach}\coloneqq 2^{-52}\), the cascade of Section~\ref{sec:algorithms} subtracts \(64\epsilon_{\rm mach}(\sum_i a_i|\phi_i|+\sum_k b_k|\psi_k|)\) from the computed dual value on the atoms~\eqref{eq:pyfamot-atom-lower}.
This allowance alone does not bound all errors in the transforms or in evaluating the plan cost.
The numerical conclusion of Theorem~\ref{thm:atom-stop} assumes valid bounds and comparisons.
As in Section~\ref{sec:stopping}, \(R=P\) in plan mode and \(R=U_{\rm value}\) in scalar-bound mode.
Write \(c_{\rm box}\) for an upper bound on pair costs.
For norm powers we use the \(p\)-th power of the diameter of the coordinate box containing both inputs in the given norm.
On the unit sphere we take \(\pi^p\) and on the Poincar\'e disk we use \((\max_i d_{\mathbb H}(x_i,0)+\max_k d_{\mathbb H}(0,y_k))^p\) by the triangle inequality.
For unit total mass and \(\epsilon_{\rm tol}>0\), the solver accepts when \begin{equation} R-L\le\max\{\epsilon_{\rm tol} L,\alpha\},\qquad \alpha\coloneqq10^{-13}c_{\rm box}. \label{eq:pyfamot-native-acceptance} \end{equation}
Thus \(R\le\alpha\) permits acceptance with zero potentials.
For \(\epsilon_{\rm tol}=0\) the solver sets \(\alpha\coloneqq0\) and continues the cell solves through the atomic level.

For a transport LP with \(K\) vertices and cost \(v\), let \(c_{\max}^{\rm LP}\) be the maximum unscaled cost of an allowed pair.
We use the empirical roundoff threshold \begin{equation} \delta(K,v)\coloneqq\epsilon_{\rm mach}K \min\{4c_{\max}^{\rm LP},100\max\{v,0\}\}. \label{eq:pyfamot-roundoff} \end{equation}
At the atom level the solver tests numerical optimality by \(P-\max\{L,0\}\le\delta(n+m,P)\) during complete pricing or after a dense or screened solve.
Passing this test also sets \texttt{achieved} for the highest requested accuracy, even when \(\epsilon_{\rm tol}=0\).
For example, when \(0<V^\star\le P\le\alpha\), \(L=0\) passes~\eqref{eq:pyfamot-native-acceptance} regardless of \(\epsilon_{\rm cost}\).
We therefore check~\eqref{eq:relative-excess-cost} independently of the flag.

We count an improvement only if it exceeds~\eqref{eq:pyfamot-roundoff}.
Three consecutive solves without such a cost decrease from the preceding solve suspend local pricing, even if the local pass count has been reset.
Complete pricing stalls after three passes without a sufficient cost decrease or increase in the corrected dual lower bound, measured against the best values at the last significant improvement.

Algorithm~\ref{alg:refine} permits one cold restart per level after a warm solve if complete pricing stalls or if, at the atom level, it finds no new pair and the stopping test fails.
A cold restart discards the basis and potentials and resets the count of stalled complete passes.
A stalled warm solve can retry once from a cold start.
The stateful simplex counts initialization pivots but checks the limit only after a main-loop pivot.
Thus initialization can exceed the limit if no further pivot is needed.
We report an error if the simplex signals the limit.

For squared Euclidean cost with weighted means we predict the gap by \(\beta\bigl(\mathbb E\|X-X_j\|^2+\mathbb E\|Y-Y_j\|^2\bigr)\) as in~\eqref{eq:variance}.
For the other point-cloud costs we use \(\beta p P_j^{(p-1)/p}\bigl(\|\rho_0(X,X_j)\|_{L^2}+\|\rho_0(Y,Y_j)\|_{L^2}\bigr)\), with \(P_j^{(p-1)/p}\coloneqq1\) when \(p=1\), including at \(P_j=0\).
Here \(\rho_0\) is Euclidean distance for the norm costs and the intrinsic distance on the sphere or disk.
In particular, on the sphere and disk the predicted gap is \(O(L_c h)\) for radii at most \(h\) and bounded \(\beta\), even if a quadratic bound holds for the actual gap.
The multiplier \(\beta\) starts at \(2\).
If the prediction is positive when we check the highest requested accuracy, we multiply \(\beta\) by the ratio of \(R-L\) to the prediction, flooring the result at \(10^{-3}\).
Lower requested accuracies use a separate multiplier and the same absolute allowance.
We record their first acceptance by~\eqref{eq:pyfamot-native-acceptance} independently of numerical optimality and assess attainment by the bounds in Section~\ref{sec:matched-protocol-accuracy}.

\paragraph{Searches in PyMuMOT.}
\label{par:mumot-searches}
For norm powers we use SciPy or, for \(\ell_1,\ell_2,\ell_\infty\), the compiled tree of Section~\ref{sec:py-transform} if available.
It allows for roundoff and limits leaves to \(32\) sites (\(64\) for \(D>8\) or planar Euclidean distance).
For squared Euclidean cost we switch to SciPy if \(\ell>8\), \(D>8\) or both \(D>3\) and \(s>4096\).
For \(s\ge4096\) we also switch if a rescaled quadratic least-squares fit to \(f\) at \(128\) evenly spaced indices has residual norm at most \(10^{-3}\) times the centred sample norm.

\emph{Squared Euclidean cost.}
In group \(I\) SciPy queries \((x,0)\) against \((y_i,\sqrt{f_I^*-f_i})\) since their squared distance is \(\|x-y_i\|^2-f_i+f_I^*\).
For \(H_\alpha\) the \(1+\lfloor\alpha(s-1)\rfloor\)-th smallest potential, we first group sites with \(f_i\le H_{0.9}+8(H_{0.9}-H_{0.1})\) to limit roundoff.
We then group excesses \(f_i-H_{0.9}\) within a factor nine of the smallest remaining excess until at most \(32\) sites remain, which we scan directly.

For the fit of Appendix~\ref{sec:proof-complexity} we centre each group at its coordinatewise median and divide coordinates by the root mean squared radius and \(f\) by its square.
We skip the fit at zero radius.
With \(H_\alpha,R_\alpha\) the group quantiles of potentials and site norms, the fit must reduce the residual norm by over \(10\%\) and satisfy \(\|u\|\le8(\|x\|+R_{0.9}+\sqrt{H_{0.9}-H_{0.1}})\) for all queries.
We recompute values in original coordinates and retry without the fit if estimated roundoff increases more than \(64\)-fold.

\emph{Other norm powers.}
SciPy sorts sites by decreasing \(f_i\) into \(\max\{\min\{32,\lceil\log_2(s+1)\rceil\},\lceil s/2^{18}\rceil\}\) nearly equal groups.
In group \(I\) we query the \(1,4,16,\ldots\) nearest sites up to \(|I|\), with at most \(2^{18}\) pairs per batch.
For the last distance \(r\) (initially zero) we stop when the lower bound \(r^p-f_I^*\) for unseen sites reaches the best value found.

On the sphere and disk we use compiled trees when available and potential groups otherwise.
For potential groups a Euclidean lower bound \(r\) gives \(2\arcsin(r/2)\) on the sphere and \(2\operatorname{arsinh}(r/\sqrt{a_x\max_{i\in I}a_{y_i}})\) on the disk, with \(a_z\coloneqq1-\|z\|^2\) in~\eqref{eq:hyperbolic-metric}.
We raise the bound to \(p\) and subtract \(f_I^*\).
The spherical tree uses affine bounds for \(p=1,2\) (Appendix~\ref{sec:earth-protocol}).

\paragraph{Timings for the four benchmarks of Section~\ref{sec:experiment-inclusion}.}
The fixed-size comparisons in Figures~\ref{fig:matched-hardware-work} and~\ref{fig:public-hardware-work} and the comparison at fixed requested accuracy in Figure~\ref{fig:runtime-by-size-hardware-work} need not use the same run.
In particular, for the S-surface to Swiss roll, Figures~\ref{fig:runtime-by-size-hardware-work} and~\ref{fig:peak-memory-by-size}(a) use a separate series including construction of both hierarchies (Appendix~\ref{sec:experiment-outcomes}).

For the December runs on the four benchmarks, both implementations use double precision and, for point clouds, four-way weighted \(k\)-means splits with two Lloyd iterations.
In PyMuMOT we retain the network-simplex basis between pricing passes.
In MuMOT++ we propagate the potentials and add at most four pairs per source cell in each round of global refinement, in order of increasing reduced cost.
We use \path{local_gap_fraction=0.25} to limit further local pricing and \path{lp_gap_fraction=0.25} for early stopping of the restricted LP.
For the separate MuMOT++ FP64 series we set \path{lp_gap_fraction=0} to disable the latter test.
When refining by assignment we predict a translation and use two symmetric passes, blocks of \(16\), eight neighbours and a lookahead of four.
We certify by bounded search.
If the gap exceeds the threshold by a factor of at most \(20\), we may correct the potentials using at most \(20\) evaluations per attempt.

To measure the time spent on intermediate checks we run PyMuMOT separately on the centred surfaces and the ModelNet10 chair pair at \(n=m=2^k\), \(k=15,16,17,18\), on one Apple M2 Ultra thread per run.
We use the stateful network simplex with block factor \(0.05\).
For each pair of samples we request \(10^{-1},\ldots,10^{-6},10^{-8},10^{-10}\) in one run and exclude the time to write earlier outputs.
We charge a check to the additional time only if the solver would have skipped it in a run requesting \(10^{-10}\) alone.
At the final output those checks take \(9.3\%\) to \(16.0\%\) of elapsed time across the eight runs.
Through the first certificate for \(10^{-2}\) on the centred surfaces at \(n=2^{17}\), they take \(47.5\%\) of elapsed time.
The runs on the centred surfaces at \(n=2^{17},2^{18}\) finish without certifying \(10^{-10}\).

Except for these timings and the runs on the centred surfaces described in Appendix~\ref{sec:experiment-outcomes}, we use the following timing conventions for the December comparisons through \(n=2^{22}\).
We use one thread on an Apple M3 Ultra or M3 Max.
We request \(10^{-1},\ldots,10^{-6},10^{-10}\) in transport cost in one run per input and configuration.
For Figures~\ref{fig:matched-hardware-work} and~\ref{fig:public-hardware-work} and their wall-clock counterparts we repeat the MuMOT experiments successively on one performance core of an M3 Max.
We time both hierarchies, optimization and certification, excluding input loading, checkpoint export and independent checks of the returned plans.
At each requested accuracy we replace an earlier measurement only when the new run attains that accuracy in less time, using the new plan and its measured bound in both figures.
For a ten-class mean we require all ten new measurements and compare geometric mean times.
Some earlier PyMuMOT times retained in these figures start after construction of the hierarchies.
In Figure~\ref{fig:runtime-by-size-hardware-work}, on the heterogeneous measures at \(n=2^{22}\), the MuMOT++ result at \(10^{-2}\) uses the \(331.04\)~s M3 Ultra run.
The tighter results use cumulative times from an independent run on one M3 Max thread with the same input and solver settings.

For the point clouds in this experiment we use the weighted \(k\)-means hierarchy of Remark~\ref{rmk:kmeans} and at most \(2^{16}\) initial pairs.
For the interpolated DOTmark images we start with 256 cells per measure.
The separate image-grid variant uses nested dyadic blocks, their geometric centres, half-diagonal radii and grid neighbourhoods, retaining weighted barycentres for~\eqref{eq:pyfamot-product-upper}.
Since the centre of a coarse block with one occupied pixel can differ from that pixel, Algorithm~\ref{alg:certify} retains the target potentials in this variant only at the finest target grid.
We start with one cell per measure.
One local pass before complete pricing tests the product of the two grid neighbourhoods of each positive block, by default with radius equal to the sum of the parent radii (root radius at the root).
Both variants retain the network-simplex basis across pricing passes.

On the native \(32\times32\) images we run one trajectory per image pair and method on one thread of the respective processors.
For MuMOT with the stateful network simplex we use the dyadic hierarchy.
On the heterogeneous example with \(n=2^{20}\), the MuMOT run with the stateful network simplex at \(\epsilon_{\rm tol}=10^{-10}\) starts a separate descent.

\paragraph{Timings for the embedded surfaces.}
For Figures~\ref{fig:swiss128} and~\ref{fig:swiss-ambient-time} MuMOT uses one numerical thread in double precision and requests \(10^{-1},\ldots,10^{-6},10^{-8}\) in each run.
We include hierarchy construction, solution and certification, excluding input loading and the time spent recording earlier outputs.
The two rows of Figure~\ref{fig:swiss128} have separate uniform-mass runs at \(\sigma=0\).
In the top row we run up to four problems concurrently on distinct physical cores of a Threadripper 9960X.
For the noise experiment we use nested partitions from cover trees of base \(1.3\) with at most eight children per cell, or four-way \(k\)-means splits with two Lloyd iterations.
We retain verified certificates recorded after the nominal time limit of \(24{,}000\)~s.
At \(n=2^{18}\) and \(\sigma=10^{-2}\), we repeat the run with cover trees after it times out at \(10^{-5}\).
We impose no time limit on this repeat or on the run with \(k\)-means partitions at \(n=2^{20}\) and \(\sigma=10^{-4}\).
At each size and noise level we record all requested accuracies for a given hierarchy in a single run.
For the bottom row we run the four tests successively on an M2 Ultra.
At \(n=2^{20}\) the run with random masses shown in orange stops after certifying \(10^{-4}\).
The separate memory test with blocks of \(2^{16}\) pairs does not enter these curves.
For Figure~\ref{fig:swiss-ambient-time} we run at most $4$ problems concurrently on an M3 Ultra.
All \(18\) runs certify all seven requested accuracies, giving \(54\) timings for the three values displayed.

\paragraph{Comparison with MOP.}
\label{par:mop-comparison}
In both methods, if a cell \(C\) sends mass to a cell \(D\), we allow all pairs of their children at the next level~\citep[Section~3.3.1]{gerber2017multiscale}.
MOP can generate additional pairs by imposing capacity constraints on the pairs carrying mass and solving again before cell refinement.
Its search for pairs of negative reduced cost, if carried to completion, certifies optimality at the current level~\citep[Sections~3.3.2 and~3.4.1]{gerber2017multiscale}.
In MuMOT we also use the potentials across levels.
Two \(c\)-transforms give feasible potentials on the finer cells, identify a tight pair for each target child and guide the choice of the initial simplex basis (Algorithm~\ref{alg:solve-scale}).
We can also refine the plan at level \(j\) directly to the original atoms and compare its cost \(P\) with a dual lower bound \(L\) computed on those atoms (Algorithm~\ref{alg:certify}).
If \(L>0\) and \(g_j^{\rm atom}\le\epsilon_{\rm tol}L\), we can stop even if we have solved only a restricted problem on the cells.
For the comparisons in Section~\ref{sec:experiment-inclusion} we assess the saved MOP plans on the original masses and costs by the same relative cost criterion as MuMOT, independently of the native stopping test~\citep[Algorithm~1]{gerber2017multiscale}.
We plot neighbourhood refinement with radius \(r=2\) and iterated potential refinement as separate configurations under the common label MOP~\citep[Sections~3.4 and~4.2]{gerber2017multiscale}.
The iterated potential-refinement runs use one capacity iteration, at most \(100\) refinement rounds per level and native tolerance \(5\times10^{-11}\).
Their LEMON interface represents total mass by \(2^{62}\) integer units and scales costs by \(2^{50}\).
The separate radius-two runs use one capacity iteration, with potential refinement disabled, and request only \(10^{-2}\) in cost on the centred S-surface to Swiss roll.
These one-thread M3 Max runs supply the \(81.0\)~s result at \(n=2^{16}\) and the \(189\)~TFLOP result at \(n=2^{20}\).
After checking the full timing sequences, we exclude \(1{,}813\) intermediate checks from the archived radius-one and iterated potential-refinement runs in both time coordinates: \(684\) on the centred surfaces, \(721\) on DOTmark and \(408\) on ModelNet10.
The exclusions preserve the first attainments, best bounds and cumulative times in the archive.
Appendix~\ref{sec:experiment-outcomes} also records the omission of the radius-one configuration from the plotted comparisons.

\paragraph{Greedy baseline.}
\label{par:greedy-baseline}
We translate the sources by \(t\coloneqq\sum_k b_k y_k-\sum_i a_i x_i\) and visit the targets in a random order.
For a target \(y_k\) with remaining demand \(d>0\) we choose a nearest translated source \(x_i+t\) of positive residual mass \(r_i\), send \(\min\{d,r_i\}\) and repeat until the demand is met.
We maintain a cover tree on the translated sources and delete each exhausted source.
We use one CPU thread and allow for roundoff by~\eqref{eq:common-shifted-repair}.
For the S-surface to Swiss roll we report the run with seed \(0\).
For the ModelNet10 chair pair, the heterogeneous measures and DOTmark we use seeds \(0\) through \(4\) and report the plan of median cost and the median time.

\paragraph{BDRS.}
We use BDRS v2.1 Grid for DOTmark and PointCloud for the other three examples.
The native tolerance applies to the absolute feasible gap on normalized costs and to the marginal residuals.
On the H100 (\(80\) GB) we use \(10^{-2},10^{-4},10^{-6},10^{-10}\), restricting the separate runs on the centred surfaces to \(10^{-4},10^{-6}\).
The iteration limits are \(10^7\) at \(10^{-10}\) and \(10^6\) otherwise, increased in later runs to \(10^8\) and \(2\times10^7\), respectively.
On the RTX PRO 6000 Blackwell (\(96\) GB) we use \(10^{-1},3\times10^{-2},10^{-2},3\times10^{-3},10^{-3},10^{-4},10^{-5},10^{-6},10^{-8},10^{-10}\) with a limit of \(2\times10^7\) iterations.

\paragraph{HALO.}
We use cuPDLPx for the restricted LPs.
At each level we set the budget for additional pairs to one eighth of the sum of the numbers of source and target cells.
We use the same relative tolerance for the objective and for primal and dual feasibility.
On the H100 we use \(10^{-6}\) and at most \(30\) refinement rounds per level.
On the Blackwell GPU we use \(10^{-3},10^{-4},10^{-5},10^{-6},10^{-8},10^{-10}\) and \(3\times10^{-j}\) for \(j=3,4,5,6\), with at most \(100\) rounds per level.
In the earlier eight-hour series on the heterogeneous measures at \(n=2^{19},2^{20}\), the retained HALO output uses \(10^{-8}\) at \(n=2^{19}\).
Appendix~\ref{par:additional-parameter-choices} specifies the settings for the additional comparisons.

\paragraph{FlashSinkhorn~2.}
Write \(\bar\varepsilon\coloneqq\varepsilon_{\rm ent}/c_{\max}\) for the regularization parameter in units of the cost scale \(c_{\max}\).
The input parameter \(h\) below is \(\varepsilon_{\rm ent}\) in the original cost units on the heterogeneous measures and \(\bar\varepsilon\) on the other three examples.
We give the settings for which we retain outputs, with the work limit expressed as a multiple of the default.

We time the solve after warm-up and include the evaluation of the repairs.
When we compute both the product completion and the monotone matching of deficits ordered by interleaving the bits of the spatial coordinates, we take the cheaper of the two.
Appendix~\ref{sec:common-accuracy-campaign} gives the continuation schedules for BDRS, HALO and FlashSinkhorn~2 and the settings for Project and Forget and shielding.

\begin{center}
\small
\setlength{\tabcolsep}{4pt}
\renewcommand{\arraystretch}{1.15}
\begin{tabular}{@{}lllcc@{}}
\toprule
GPU & Input & \(h\) & Marginal tolerance & Work \\
\midrule
H100 & Chair, DOTmark & \(10^{-3}\) & \(5\times10^{-3}\) & \(1\) \\
     & Heterogeneous & \(10^{-2},10^{-3}\) & \(5\times10^{-3}\) & \(1\) \\
     & S-surface to Swiss roll & \(10^{-2},10^{-3},10^{-4}\) & \(5\times10^{-3}\) & \(1\) \\
\midrule
Blackwell & All four & \(10^{-3},\ldots,10^{-7}\) & \(\min\{10^{-6},h\}\) & \(1\) \\
          & Chair & \(3\times10^{-4},10^{-4},3\times10^{-5},10^{-5}\) & \(10^{-8}\) & \(1\) \\
          & Chair & \(3\times10^{-4}\) & \(10^{-8}\) & \(4\) \\
          & Chair & \(10^{-4},10^{-5}\) & \(10^{-10}\) & \(4\) \\
          & Heterogeneous & \(10^{-4},\ldots,10^{-7}\) & \(10^{-9}\) & \(1\) \\
          & Heterogeneous & \(10^{-5},10^{-6}\) & \(10^{-10}\) & \(4\) \\
\bottomrule
\end{tabular}
\end{center}

\paragraph{FOT.}
We run the separable-grid Sinkhorn iteration of~\citet{torchylo2026fast} in Julia~1.11.7 with one OpenBLAS thread on an Apple M3 performance core.
On an image of side \(s\), FOT divides the cost by \(2s^2\), so its regularization \(\varepsilon\) corresponds to \(2s^2\varepsilon\) in squared pixel units.
At \(\varepsilon=2\cdot10^{-4}\) we allow \(20{,}000\) iterations.
For the additional fixed values \(10^{-4},5\cdot10^{-5},2\cdot10^{-5}, 10^{-5},2\cdot10^{-6},10^{-6}\) we allow \(100{,}000\).
After each iteration we evaluate the cost and both marginal residuals of the implicit coupling.
The time includes kernel construction, updates and monitoring, excluding compilation and input loading.
We allow four hours.
We stop for stagnation if, over two successive windows of \(1{,}000\) iterations, each pending assessment varies by at most \(0.1\%\) of the larger of its magnitude and the smallest \(\epsilon_{\rm tol}\) still under consideration.
We restart this test at each certification.

Our stabilized variant~\citep{schmitzer2019stabilizedsparse} starts at \(\varepsilon=2\cdot10^{-4}\), preserves the dual potentials and halves \(\varepsilon\) after at least 100 iterations when the larger marginal \(\ell_1\) residual is at most \(10^{-4}\), or after \(10{,}000\) iterations at that value.
We stop decreasing the regularization at \(0.02\) in squared pixel units.
We use logarithmic updates when direct scaling is unsafe and recheck every apparent attainment in logarithms.
At the final value we test for stagnation over two windows of \(5{,}000\) iterations with threshold \(0.01\%\).
We also use a variant with marginal threshold \(10^{-8}\), at most \(100{,}000\) iterations per value and \(500{,}000\) per trajectory, with the same four-hour limit.

\paragraph{OTT-JAX.}
For the point clouds we run OTT-JAX~0.6.0 with JAX and jaxlib~0.6.2 in double precision on one NVIDIA H100 (\(80\) GB).
We use log-domain Sinkhorn with batches of \(512\) points, marginal tolerance \(10^{-6}\) and at most \(5{,}000\) iterations.
The online computation avoids storing the dense cost matrix.
We use \(\bar\varepsilon=10^{-2},10^{-3},10^{-4}\) on the centred surfaces and the ModelNet10 chair pair.
On the heterogeneous measures we retain an output at \(\bar\varepsilon=10^{-2}\).
For our DOTmark runs we use the three values of \(\bar\varepsilon\) in kernel mode on an M3 Ultra with multithreaded XLA, marginal tolerance \(10^{-9}\) and at most \(20{,}000\) iterations.
We evaluate and repair the last iterate even when the native marginal tolerance is unmet.
The time includes evaluation and repair and excludes compilation.

\paragraph{Iterated Inside Out.}
We run the C++ implementation of~\citet{bargetto2023iio} once per input on one M2 Ultra thread, with absolute tolerance \(10^{-13}\).
Since the code rounds transported quantities, we supply unit masses for the point clouds and integer pixel counts for DOTmark, rescaling the plan and cost to unit total mass.
The time includes construction of the dense cost matrix, initialization, optimization, plan export and independent checks of the cost, marginals and full dual bound.
We limit allocations to \(4\,\mathrm{GiB}\), resident memory to \(8\,\mathrm{GiB}\) and computation to one hour.
Of 42 instances with \(n\le4096\), 35 attain \(\epsilon_{\rm tol}=10^{-10}\).
We stopped the other seven when their process time reached 100 times the local time for MuMOT with the stateful network simplex at \(\epsilon_{\rm tol}=10^{-2}\).

\paragraph{SWAP and HiRef.}
For the three point-cloud examples we run SWAP on one NVIDIA Quadro RTX 8000.
For each requested accuracy we start afresh with the sliced initialization, seed \(200\) and batches of \(128\) directions.
We allow at most \(10^9\) directions and \(3{,}570\) seconds for the solver within the one-hour limit.
For \(n\le 2^{12}\), after \(1{,}024\) directions without an accepted swap we test all pairs, spacing successive tests by at least \(2{,}048\) directions.
If no swap improves the cost we stop.
This test establishes optimality only with respect to pairwise swaps.

We run HiRef on an M3 Ultra, an H100 or an RTX PRO 6000 Blackwell.
We use the authors' PyTorch implementation of HiRef in double precision, with initial rank one, depth \(6\) and maximum terminal rank \(1{,}024\).
We limit the intermediate ranks to \(16\) for \(n\le 2^{17}\) and \(64\) for larger \(n\).
We also test a limit of \(16\) on the chair pair at \(n=2^{18},2^{20}\) and the centred surfaces at \(n=2^{20}\).
We set \(\gamma=90\), \(\tau_{\rm in}=10^5\), the minimum number of outer iterations to \(15\) and the maximum to \(30\) or \(100\).
We allow \(300\) inner iterations for each of the balanced and relaxed problems.
We verify each permutation and evaluate its cost in double precision.

\paragraph{Nystr\"om and locally corrected Nystr\"om (LCN).}
We obtain the Nystr\"om approximation by disabling the local corrections in LCN.
On an NVIDIA H100 we select \(32\) or \(128\) landmarks by \(k\)-means++ sampling and perform \(200\) Sinkhorn iterations in single precision with \(\bar\varepsilon=0.05,0.1\).
For LCN we use one band with one hash obtained by hierarchical \(k\)-means with eight children per cell and depth \(\max\{2,\lceil\log_8(n/32)\rceil\}\).
In double precision we measure and discard negative weights in both approximations, cap row and column sums at their prescribed masses and fill the deficits.

\paragraph{Screenkhorn and NFFT.}
We use \(\bar\varepsilon=10^{-2},10^{-3},10^{-4}\) for both methods.
In POT's Screenkhorn we set the source and target budgets to the same fraction, \(1/4\) or \(1/2\), of the respective numbers of atoms.
We use a projected gradient tolerance of \(10^{-9}\) and limits of \(10{,}000\) iterations and \(10{,}000\) function evaluations.
For NFFT we set the inverse temperature to \(1/\bar\varepsilon\) and use Fourier bandwidth \(64\) at all three values of \(\bar\varepsilon\) and also \(128\) at \(\bar\varepsilon=10^{-4}\).
The separate test at the default bandwidth \(256\) and \(\bar\varepsilon=10^{-2}\) on the chair pair at \(n=2^{10}\) returned no valid output.
We evaluate the scalings with the original Gaussian kernel in three tiled passes in double precision, so the measured residuals include the Fourier approximation error.
For both methods we use one M1 Ultra thread for the S-surface to Swiss roll and one M3 Ultra thread for the other inputs.
We include startup costs within the first solver call, evaluation and saving the outputs.

\subsection{Coverage, exclusions and unsuccessful requests}
\label{sec:experiment-outcomes}

\paragraph{Coverage.}
In Figure~1 of \emph{Solver comparisons for MuMOT} we count \(1{,}797\) measurements (\(1{,}236\) on point clouds and \(561\) on DOTmark), one per saved output or class average.
From \(1{,}921\) entries and \(14\) additional DOTmark averages we omit \(51\) duplicate FOT checks, six results on a superseded DOTmark input, two nonpositive gaps, \(57\) single-precision MuMOT++ results and \(22\) MOP measurements with \(r=1\) and no potential refinement.
We count the additional runs of Appendix~\ref{par:additional-parameter-choices} separately.
The \(225\) distinct runs with \(\epsilon_{\rm bound}>10^{-1}\) in Section~\ref{sec:experiment-inclusion} comprise \(77\) FlashSinkhorn~2, \(16\) OTT-JAX, \(55\) Screenkhorn, \(34\) Nystr\"om and \(43\) LCN runs.

\paragraph{Accuracy at fixed size.}
The fixed-size comparisons include intermediate plans and plans that miss the requested accuracy.
Filled points at height zero have \(\epsilon_{\rm bound}\ge1\).
Individual pairs and partial groups may appear separately but cannot replace a complete class average.
On point clouds, open squares mark stops even if the time or bound is missing.
We exclude these squares from the Pareto frontiers.

\paragraph{Time at fixed requested accuracy.}
Figures~\ref{fig:runtime-by-size-hardware-work} and~\ref{fig:matched-accuracy-runtime-by-size} use a common set of selected runs and certificates.
We distinguish configurations and timing protocols even when they share a colour and count coincident markers separately.
A cross records the final time even if the run attained its best bound earlier.
For groups we take the geometric mean of the final times.
If neither selection in Section~\ref{sec:reporting} applies, we omit the marker.
A run can enter several columns.
\begin{center}
\begin{tabular}{@{}lrrrr@{}}
\toprule
Requested accuracy in cost & \(10^{-2}\) & \(10^{-4}\) & \(10^{-6}\) & \(10^{-10}\) \\
\midrule
Attained (filled markers) & 229 & 145 & 111 & 77 \\
Unmet at completion (crosses) & 22 & 29 & 29 & 40 \\
\bottomrule
\end{tabular}
\end{center}
\paragraph{S-surface to Swiss roll at increasing sample sizes.}
Figures~\ref{fig:intro-time-memory}, \ref{fig:runtime-by-size-hardware-work}, \ref{fig:peak-memory-by-size} and~\ref{fig:matched-accuracy-runtime-by-size} use the same runs at \(n=m=2^k\), \(k=10,12,\ldots,22\).
We use double precision and one Apple M3 Ultra performance core per run.
All runs use the same centred samples at each size, with seed zero.
For the red-orange points we use the stateful network simplex with block factor \(0.05\).
MuMOT can use the box interpolation bound of~\eqref{eq:box-atom-potentials}.
In each run we request \(10^{-1},\ldots,10^{-6},10^{-8},10^{-10}\) in transport cost.
Cumulative times include both hierarchies and certification and exclude loading the inputs and recording earlier outputs.
MuMOT attains all four requested accuracies in Figure~\ref{fig:runtime-by-size-hardware-work} at each size except for \(10^{-10}\) in the red-orange series at \(k=18,20,22\).
For example, at \(k=20\) the red-orange run attains \(10^{-6}\) in \(695.36\)~s and ends after \(815.76\)~s with a bound of \(3.51\times10^{-9}\).
Figure~\ref{fig:matched-accuracy-runtime-by-size} shows a filled circle at the first time for \(10^{-6}\) and a cross at the second for \(10^{-10}\).
Figures~\ref{fig:peak-memory-by-size}(a) and~\ref{fig:peak-memory-by-size-wall}(a) show \(10^{-2}\) and \(10^{-4}\) and add the following three multithreaded runs.

At \(n=2^{26}\) we use up to twelve M1 Ultra threads in double precision.
MuMOT certifies \(\epsilon_{\rm bound}=5.21\times10^{-3}\) in \(1{,}046.56\)~s.
The process reaches its \(50\)~GiB memory footprint limit during the check for \(10^{-4}\), before the request for \(10^{-8}\).
The largest observed resident memory is \(38.40\)~GiB.

At \(n=2^{27}\) one double-precision run on eight M3 Ultra threads requests \(10^{-2}\) and \(10^{-4}\).
Both trees extend beyond the first check.
For each requested accuracy we count construction through the last level used in each tree, excluding deeper levels and earlier output writes.
The times are \(1{,}098.31\) and \(12{,}530.76\)~s, with respective gaps \(8.56\times10^{-3}\) and \(8.27\times10^{-5}\).

In the first run at \(n=2^{30}\), MuMOT++ certified a relative transport cost gap of \(8.49\times10^{-3}\) in \(9{,}176.68\)~s with \(311.22\)~GiB of peak resident memory.
For the centered S-surface and Swiss roll with \(n=m=2^{30}\) points, we run MuMOT++ on sixteen threads of an Apple M3 Ultra with \(512\)~GiB of memory.
We center each sample in double precision, store the coordinates and construct the hierarchies in single precision, and certify the transport cost in double precision on the stored coordinates.
On the same samples as in the run with \(\epsilon_{\rm tol}=10^{-2}\), we seek successive certificates at \(\epsilon_{\rm tol}=10^{-2}\) and \(10^{-4}\), with a planned stop after verification of the second plan.
For each requested accuracy we time the computation from the start of hierarchy construction through the first certificate, excluding the preparation and storage of restart data, plan writes and independent checks of the marginals and cost.
We stop the computation if either the resident memory or the physical footprint of the process reaches \(436\)~GiB, or earlier if the available system memory falls below \(64\)~GiB, memory pressure increases or swap usage grows by more than \(256\)~MiB.
The figure uses the verified \(10^{-2}\) checkpoint from the progressive run.
The returned plan uses every point once on each side with mass \(1/n\).
\begin{center}
\small
\begin{tabular}{@{}rrrr@{}}
\toprule
\(\epsilon_{\rm tol}\)&Relative gap&Time (s)&Peak memory (GiB)\\
\midrule
\(10^{-2}\)&\(8.49\times10^{-3}\)&\(8{,}871.42\)&\(310.69\)\\
\bottomrule
\end{tabular}
\end{center}

For Figure~\ref{fig:peak-memory-by-size}(b) we count each run once and take the maximum peak resident memory at each size for each curve and dataset.
The two partial measurements extend through the \(10^{-2}\) check for the heterogeneous measures at \(n=2^{22}\) and through interruption for the S-surface to Swiss roll at \(n=2^{26}\).
For \(n=2^{30}\), the time curves use the run with successive requested accuracies.
For this run we include the peak resident memory through the last reported certificate.

\paragraph{Unsuccessful requests.}
A run may end without attaining the requested accuracy after stalling or exhausting its iteration limit or regularization schedule.
We distinguish these completions from interruptions (time or memory limits), numerical failures (nonfinite results) and solver errors.
We retain earlier valid outputs.
We exclude defective interfaces and incompatible inputs.
Unsupported, pending and skipped cases supply no observations.

On the S-surface to Swiss roll at \(n=2^{16}\), FlashSinkhorn~2 timed out at \(T_{\rm hw}\approx75{,}000\)~TFLOP with \(\epsilon_{\rm bound}=2.96\times10^{-2}\).
Thus Figure~\ref{fig:matched-hardware-work} shows an open square at \(1.53\) digits and Figure~\ref{fig:runtime-by-size-hardware-work} shows no cross.
The November comparisons record \(1{,}670\) unsuccessful or unrun requests in \(357\) source records.
We skipped \(500\) FOT requests after failing to attain the requested accuracy on a smaller image in the same configuration, class and assessment.
Of the remaining \(1{,}170\) requests, \(469\) ended without attaining the requested accuracy, \(294\) reached a time limit and \(4\) reached a memory limit.
We recorded \(297\) numerical failures, \(26\) interface, type or normalization errors, \(24\) support or marginal errors, \(23\) solver errors and \(33\) interruptions or cases of undetermined cause.
Several requests can share a run (Section~\ref{sec:reporting}).

We exclude all \(25\) attempts made with a defective HALO interface from the solver comparisons.
Of \(42\) SWAP permutations checked independently against MuMOT bounds, \(28\) met the requested accuracy and \(14\) stopped at a pairwise-swap fixed point before meeting it.
The permutation interface does not support weighted DOTmark inputs.
\FloatBarrier

\subsection{Population-weighted transport on the sphere}
\label{sec:earth-protocol}

\paragraph{Sampling.}
For each seed \(0,1,2\) we draw \(10^6\) points independently per region and take prefixes of lengths \(128,512,2048,8192,10^5,10^6\).
We sample pixels of the 2020 GHS-POP R2023A equal-area Mollweide grid (1 km) in proportion to their counts~\citep{schiavina2023population}, draw uniformly within them and reject points outside the region.
We use Natural Earth country polygons, version 5.1.2, scale 1:50 million~\citep{naturalearthcountries}.
We clip European countries to \([-25^\circ,60^\circ]\) longitude and \([34^\circ,90^\circ]\) latitude and use all fifty U.S. states, excluding separately coded territories.

\paragraph{Spherical \(c\)-transforms in MuMOT.}
We use four-way ambient \(k\)-means splits with two Lloyd iterations and normalize the means (Remark~\ref{rmk:kmeans}).
We propose pairs using the eight nearest neighbours in chord distance, which gives the same ordering as great-circle distance.
We compute on the unit sphere and multiply the cost for \(\rho^p\) by \(6371^p\) to express it in \(\mathrm{km}^p\), for \(p=1,2\).

For unit vectors \(x,y\) let \(s\coloneqq\arccos(x^\top y)\) and \(f(t)\coloneqq(\arccos t)^2\).
Since \(f''(\cos u)=2(\sin u-u\cos u)/\sin^3u\ge0\) for \(0<u<\pi\), each tangent to \(f\) bounds \(s^2=f(x^\top y)\) from below.
For sites \(y\) in a spherical cap of centre \(z\) and angular radius \(r\), \(|s-u|\le r\) for \(u\coloneqq\arccos(x^\top z)\).
For \(W_1\) the tangent at \(\cos u\) in \(2us=s^2+u^2-(s-u)^2\) gives
\[
 s\ge u-\frac{x^\top(y-z)}{\sin u}-\frac{r^2}{2u}.
\]
We add an affine lower bound on the potential, obtained by shifting a local fit by its minimum residual.
For \(W_1\) we also use \(s\ge\max\{0,u-r\}\) with the minimum potential, and use only this bound near \(u=0,\pi\).
We discard a group if its bound reaches the current minimum in a \(c\)-transform or the threshold for adding pairs in pricing.
At the leaves we test the nonnegative part of a tabulated tangent for \(W_2\) and its square root for \(W_1\) before evaluating the angle.

\paragraph{Accuracy and timing.}
In Figure~\ref{fig:sphere-geodesic}(g) both solvers certify relative accuracy \(10^{-5}\) in \(W_2\) on all \(18\) inputs.
For PyMuMOT we request \((1+10^{-5})^2-1\) in cost.
We check the \(36\) plans independently, bounding chord distances between Euclidean balls and testing the remaining dual inequalities directly.
The largest marginal residual is \(6.42\times10^{-19}\).
For PyMuMOT and MuMOT++ the largest gaps \(\sqrt{P/L}-1\) are \(2.88\times10^{-6}\) and \(9.22\times10^{-6}\), and the medians at \(n=10^6\) are \(1.66\times10^{-9}\) and \(3.07\times10^{-6}\), respectively.
At the three smallest sizes full assignments~\citep{kuhn1955hungarian} bound the relative errors in \(W_2\) by \(1.10\times10^{-7}\) and \(6.21\times10^{-6}\), respectively.

For \(W_1\) at \(n=10^6\) we recompute all six costs and find a maximum marginal residual of \(6.97\times10^{-18}\).
The largest gaps \(P/L-1\) are \(1.44\times10^{-8}\) for PyMuMOT and \(5.66\times10^{-6}\) for MuMOT++.
For an independent lower bound we decrease the PyMuMOT source potentials by \(10^{-10}\) and check all \(10^{12}\) dual constraints per sample using \(\cos(\phi_i-\psi_k)\ge x_i^\top y_k\), since the potential differences lie in \([0,\pi]\).
Both solvers then have relative gaps at most \(1.38\times10^{-7}\).

We request relative accuracy \(10^{-5}\) in \(W_p\), using the same samples at \(n=10^6\) for both costs.
We run the three seeds concurrently in FP64 on one M2 Ultra thread each.
We time both hierarchies, optimization, construction of the point coupling and certification, excluding file I/O, state preparation and independent checks.
Figure~\ref{fig:sphere-geodesic-wall} gives TFLOPS-adjusted times for~(g).

Compared with the previous searches (bounding boxes for PyMuMOT and balls for MuMOT++), the median times for \(W_1\) fall by factors of \(11.0\) for PyMuMOT and \(44.4\) for MuMOT++.
For \(W_1\) and \(W_2\), respectively, PyMuMOT spends \(1{,}974\) and \(252\)~s solving LPs and \(613\) and \(74\)~s propagating potentials.
MuMOT++ spends \(224\) and \(53\)~s on certification including the dual computations, and \(60\) and \(69\)~s solving LPs.
Fixing the PyMuMOT trees and final potentials, we draw \(256\) source atoms without replacement per seed.
For \(W_1\) the affine bounds and leaf tests reduce the mean number of angles evaluated at the leaves per source from \(180{,}629\) to \(989\), compared with \(126\) for \(W_2\).
For both costs the minima agree with exhaustive search to within \(2\times10^{-15}\) on the unit sphere.

For panels~(a--f,h,i) we run PyMuMOT at \(n=512\), seed zero, with complete pricing and \(\epsilon_{\rm tol}=0\).
Allowing \(256\) initial pairs gives level \(2\) instead of \(4\).
Full assignments verify both matchings and, repeating centres by cell size, both cell costs to machine precision.
With the affine bounds all \(11\) runs for~(h) give the same matching (median \(68.50\)~ms, range \(67.29\)--\(71.05\)~ms).
The timed run in~(g) also gives~(i).
Exchanging the highlighted destinations in~(i) decreases total length by \(357\)~km and increases the sum of squared lengths by \(7.0\%\).
We draw cells by nearest regional sample and centre the orthographic projection at \(60^\circ\)W, \(45^\circ\)N.

\paragraph{Simplex pivots.}
All PyMuMOT runs in~(g) reach singletons.
For \(n\ge512\) let \(j\) be the preceding level and \(K_j\) the total number of source and target cells there.
In~\eqref{eq:native-coarse-rate}, \(M_{\le j}^{\mathrm{piv}}\) is the largest pivot count through level \(j\) in a single solve, including initialization and retries.
For \(n=8192,10^5,10^6\) the ratios \(M_{\le j}^{\mathrm{piv}}/K_j\) range over \([1.14,1.22]\), \([1.12,1.13]\) and \([1.00,1.10]\), respectively, across seeds.
At \(n=10^6\) and seed zero, \(M_{\le j}^{\mathrm{piv}}=1{,}720{,}158\) and \(K_j=1{,}596{,}473\).
At \(n=8192\) and seed two the initial complete solve takes \(12{,}376\) pivots for \(412\) cells.

\FloatBarrier
\subsection{Published DOTmark runs and continuation experiments}
\label{sec:accuracy-controls}
For bounds from Gibbs matrices and other outputs see \emph{Solver comparisons for MuMOT}, Sec.~2.3.

\paragraph{Published DOTmark comparisons.}
\label{sec:imported-benchmark-assessment}

For each image pair in Figure~\ref{fig:public-hardware-work}, we take the largest lower bound \(L_{\rm ref}\) and smallest feasible upper bound \(B_{\rm ref}\) available for the original marginals.
In~\eqref{eq:relative-excess-cost} we use \(L=L_{\rm ref}>0\) and each plan's own \(U\).
We recompute the gaps since \texttt{rel\_cost\_gap} divides by \(1+|\texttt{obj\_star}|\) and \texttt{obj\_star} need not be exact.

\paragraph{GPU runs.}
The \href{https://github.com/mrhoggboss/BDRS-for-DOT/releases/tag/v2.1}{BDRS v2.1 release} (\path{figs1-5/pareto.csv.gz}) includes the authors' runs of HALO, HOT, M3S, cuPDLPx, DROT, PDOT, Log-Averaged Mirror Prox (LAMP) and Sinkhorn.

We report the \texttt{native\_stop} settings and the regularization parameters in the Sinkhorn run names.
The authors use an NVIDIA A100 SXM4 (\(80\) GB), with single precision for HALO and DROT and double precision otherwise.
We assess each plan by its measured residuals.

\begin{center}
\small
\setlength{\tabcolsep}{4pt}
\renewcommand{\arraystretch}{1.15}
\begin{tabular}{@{}ll@{}}
\toprule
Method & Native settings for the published DOTmark runs \\
\midrule
BDRS (Grid, PointCloud, General) & Absolute feasible gap on normalized costs \(10^{-4},10^{-6},10^{-8}\) \\
HALO & Primal, dual and objective tolerances \(10^{-6}\), final refinement \(10^{-8}\) \\
HOT & Tolerance \(10^{-6}\) \\
M3S & Maximum error \(10^{-4}\), final regularization parameter \(0.1\) \\
cuPDLPx & Relative optimality and feasibility tolerances \(10^{-4}\) \\
PDOT & Absolute and relative optimality tolerances \(10^{-4}\) \\
DROT & Tolerance \(10^{-4}\), check every \(100\) iterations \\
LAMP (both variants) & \(10^{-4}\), check every \(100\) iterations, at most \(10^6\) iterations or \(600\) s \\
Sinkhorn (POT) & \(\varepsilon=10^{-2},10^{-3},10^{-4}\), threshold \(10^{-9}\), at most \(1{,}000\) iterations \\
Grid Sinkhorn (OTT) & \(\varepsilon=10^{-2},10^{-3},10^{-4}\), threshold \(10^{-3}\), at most \(2{,}000\) iterations \\
\bottomrule
\end{tabular}
\end{center}

\paragraph{Bounds for the GPU runs.}
For \(1024\times1024\) images we use the interpolation and rounding in Appendix~\ref{sec:benchmark-datasets}.
In units of the maximum ground cost, let \(p_A,d_A\) denote the primal cost and dual value for record \(A\).
Let \(\widehat c_{ik}\coloneqq c_{ik}/\max_{i',k'}c_{i'k'}\) and let \(\alpha,\beta\) be the dual potentials of the record, in the convention \(\alpha_i+\beta_k\le\widehat c_{ik}\).
With \((W_A)_{ik}\coloneqq(\alpha_i+\beta_k-\widehat c_{ik})_+\), \(F_A\coloneqq\|W_A\|_F\) and \(w_A\coloneqq\max_{i,k}(W_A)_{ik}\), we use \begin{equation} \delta_{D,A}\coloneqq\min\{w_A,\|a\|_2F_A,\|b\|_2F_A\},\qquad L_A\coloneqq\max\{0,d_A-\delta_{D,A}\}. \label{eq:imported-dual-correction} \end{equation}
Indeed, the row correction in~\eqref{eq:gap} costs at most \(\sum_i a_i\max_k(W_A)_{ik}\le\min\{w_A,\|a\|_2F_A\}\).
Transposition gives the column bound.
For the published runs used in the comparison we compute both norms from the original pixel masses.
For nonnegative outputs,~\eqref{eq:common-shifted-repair} and~\eqref{eq:appendix-bdrs-l2-fallback} give \(U_A\coloneqq\min\{1,p_A+h_2\}\), since the normalized cost of any feasible plan is at most one.

\paragraph{Reported costs.}
The published GridOT and MultiScaleOT times are means over ten runs per image pair.
For \href{https://github.com/johannesrauch/GridOT/tree/94979d4c431f956341fde90425608db9dd1584d5/docs/data}{GridOT and MultiScaleOT} we enclose the integer cost in the interval of values that round to the reported three significant digits, including both endpoints.
We divide by the original image mass plus \(n\), since the code adds one unit per pixel.
For the \href{https://github.com/INFORMSJoC/2024.0642/tree/e2b34384cda1fd2109bdc3dff9b7862eb21a5786/results}{IIO archive} (shielding with IIO+, \(\beta=28\), and Bonneel's network simplex) we divide the full integer cost by the original mass.
The IIO+ records specify mode \(4111\) and, for sides \(32\) and \(64\), northwest-corner initialization.
The \(128\times128\) records omit the initialization.
We express both estimates in units of the maximum ground cost.
For a reported cost \(z\in[z_-,z_+]\) we bound the relative error in value by \begin{equation} |z/V^\star-1|\le\max\{|z_-/B_{\rm ref}-1|,|z_+/L_{\rm ref}-1|\}, \label{eq:imported-scalar-interval} \end{equation} since \(0\le z_-/B_{\rm ref}\le z/V^\star\le z_+/L_{\rm ref}\).
Since \([L_{\rm ref},B_{\rm ref}]\) refers to the original marginals, this bound includes the effect of adding one unit per pixel.

\paragraph{Timings and data.}
We retain the reported hardware and CPU times, and use Appendix~\ref{sec:benchmark-configurations} for our runs.
The GPU times are \path{t_solve} for BDRS and \path{t_total} for the baselines, adding \path{t_eval} for HALO, HOT, DROT and M3S and subtracting the timed file transfers for DROT.
We exclude the time to obtain the common reference bounds.
We round the scalar corrections and reported gap bounds outward, using the saved floating-point costs and residuals.
We compare costs by symmetry and retain the original direction for timings.
In \path{code/FAMOT/test/imported_benchmarks_20261114/}, \path{build.py} checks the archives and records the comparison in \path{sources.json}, \path{points.csv} and \path{manifest.json}.

On the four \(32\times32\) pairs in the supplement, MuMOT attained \(10^{-1},\ldots,10^{-6},10^{-10}\) in a single trajectory per pair and configuration on one Apple M3 thread.
We checked the bounds by untimed dense network simplex and verified the marginals and costs of the \(28\) saved MuMOT++ plans in the archived comparison (\path{papers/FAMOT/figures/dotmark32_multieps_20261125.json}).

\paragraph{Continuation with measured marginal errors.}
\label{sec:common-accuracy-campaign}

For \(38\) inputs at \(10^{-2},10^{-4},10^{-6},10^{-10}\) in cost, we use both measured marginal errors in~\eqref{eq:common-shifted-repair} and a common lower bound per input.
We record first attainments along each continuation trajectory and resume HALO only at completed outer iterations.
Each shielding run evaluates the final output of a single solve against all four requested accuracies.
We use our own schedules for FlashSinkhorn~2 and the continuation variant of Project and Forget.
We allow \(\min\{14{,}400,\max\{600,100T_{\rm ref}\}\}\) seconds for setup, optimization and certification, excluding checkpoint writes.
Here \(T_{\rm ref}\) is the saved cumulative PyMuMOT time on the same input for the requested accuracy under consideration.
If that time is unavailable we allow four hours.
If a run fails to attain the requested accuracy, we skip that accuracy and all higher requested accuracies at larger sizes in the same series (Table~\ref{tab:common-accuracy-campaign}).

\begin{table}[htbp]
\centering\small
\caption{Reruns with measured marginal errors.
Each row counts \(38\times4=152\) requests.
\emph{Stopped} counts requests left unmet at termination, including interruptions and failures.
\emph{Pruned} counts those skipped after a miss at a smaller size.
Only completed runs with valid bounds can give crosses in Figure~\ref{fig:runtime-by-size-hardware-work}.}
\label{tab:common-accuracy-campaign}
\renewcommand{\arraystretch}{1.15}
\begin{tabular}{lrrrr}
\toprule
Method & Reached & Stopped & Pending & Pruned \\
\midrule
BDRS & 61 & 27 & 0 & 64 \\
HALO & 16 & 28 & 0 & 108 \\
FlashSinkhorn 2 & 1 & 28 & 0 & 123 \\
Project and Forget (fixed) & 0 & 28 & 0 & 124 \\
Project and Forget (continuation) & 5 & 28 & 0 & 119 \\
Shielding (CPLEX) & 46 & 28 & 0 & 78 \\
Shielding (LEMON) & 17 & 28 & 0 & 107 \\
\bottomrule
\end{tabular}
\end{table}

In the stopping rules below \(L\) is the reference lower bound, \(c_{\max}\) the cost scale and \(\epsilon_{\rm tol}\) the next requested accuracy in cost.

\paragraph{BDRS and HALO.}
For BDRS we set the step size to \(0.7\) times the arithmetic mean of the entries of the normalized cost matrix and the lower threshold on marginal weights to \(10^{-12}\).
We check every \(100\) iterations for \(n\le 2^{12}\) and every \(500\) thereafter, with a limit of \(2\times10^9\) iterations.
For HALO we use grid refinement on images and tree refinement on point clouds.
We solve one LP at the coarsest level and allow up to \(10^6\) refinement rounds per finer level, using cuPDLPx for each restricted LP.
We start with tolerances \(10^{-6}\) for primal feasibility, dual feasibility and the objective.
If HALO stops at the finest level before we attain all the requested accuracies, we retain the active set and divide all three tolerances by \(100\), down to \(10^{-12}\).

\paragraph{FlashSinkhorn~2.}
We start the iterations on the points at \(\varepsilon_{\rm ent}=\max\{10^{-2}c_{\max},10^{-8}\}\).
Every \(16\) iterations we compute the cost and both marginal \(\ell_1\) errors.
We divide \(\varepsilon_{\rm ent}\) by ten and retain the potentials when the larger error is at most \(\max\{10^{-7},0.1\epsilon_{\rm tol}L/c_{\max}\}\) or stays at or above \(99\%\) of its preceding value at each of six consecutive checks.
We allow up to \(12\) reductions.

\paragraph{Project and Forget.}
For a nonnegative matrix with row and column sums \(r,s\), we add the penalty \(\tfrac{\gamma}{2}(\|r-a\|_2^2+\|s-b\|_2^2)\) to its transport cost.
We start at \(\gamma=10^3c_{\max}\) and alternate a scan of all the constraints with \(100\) projection and forgetting sweeps at fixed \(\gamma\).
We end a stage when the primal--dual gap for the penalized problem is at most \(\max\{10^{-12}c_{\max},0.05\epsilon_{\rm tol}L\}\).
The fixed-penalty run then stops.
In the continuation run we multiply \(\gamma\) by ten, retain the matrix and reset the potentials to \(\gamma(a-r)\) and \(\gamma(b-s)\).

\paragraph{Shielding.}
On point clouds in \(\mathbb R^d\) we use five nearest neighbours per source point and trees of depth \(\lceil(\log_2 n)/d\rceil\).
On \(s\times s\) images we use grid shielding with \(\log_2 s\) levels of subdivision.
We use the dual stopping test with CPLEX and the primal test with LEMON.
For LEMON we use mass and cost units of \(10^{-9}\) and \(10^{-7}\), respectively.
We check the final plan from each solve against all four requested accuracies on the original input.

\paragraph{Additional parameter choices for Figures~\ref{fig:matched-hardware-work} and~\ref{fig:public-hardware-work}.}
\label{par:additional-parameter-choices}
In \(55\) further runs on \(24\) inputs we request the six relative accuracies \(10^{-1},\ldots,10^{-6}\) in cost.
We use these runs only for the fixed-size comparisons and count them separately from Table~\ref{tab:common-accuracy-campaign}.
We use the same cumulative time limit as above, with the next unmet accuracy for continuation and \(10^{-6}\) for a single solve.
We retain the first plan meeting each request and the plan with the smallest bound, counting each plan once.
Of the \(115\) distinct plans obtained in \(52\) runs, we show \(51\) on point clouds (Figures~\ref{fig:matched-hardware-work} and~\ref{fig:matched-accuracy-digits-inverse-log-time}) and \(63\) on DOTmark (Figures~\ref{fig:public-hardware-work} and~\ref{fig:imported-benchmark-accuracy-time}).
The remaining plan is for the heterogeneous measures at \(n=2^{12}\), a size omitted from these panels, for which Shielding with LEMON attains \(\epsilon_{\rm bound}=8.44\times10^{-11}\) in \(4.36\)~s.
The nine additional open squares on point clouds mark time limits.
For DOTmark we recompute the bounds with \(L_{\rm ref}\) for each image pair.
For HALO and Shielding we also evaluate the cost of the product coupling of the deficits after clipping rows and columns.

On the Blackwell GPU we use BDRS step sizes of \(0.25\) or \(0.1\) times the mean normalized cost and a grid mass floor of \(10^{-15}\).
On grids we check every \(250\) iterations and allow at most \(300{,}000\).
On point clouds with \(n=2^{14}\) and \(2^{16}\) we check every \(100\) and \(50\) iterations and allow at most \(120{,}000\) and \(30{,}000\), respectively.
For HALO we pair budgets \(1/4,1/2\) with \(45,60\) rounds per stage, respectively.
At the finest level we divide tolerances \(10^{-7},10^{-6}\) by \(10,100\), respectively, down to \(10^{-12}\).
For FlashSinkhorn~2 we use \(\varepsilon_{\rm ent}/c_{\max}=10^{-3}(0.5)^k\), \(0\le k<22\), or \(2.5\times10^{-4}(0.7)^k\), \(0\le k<32\), at stage \(k\).
We check every \(32\) iterations and allow at most \(512\) per stage.

Shielding with LEMON uses one Threadripper core, ten tree neighbours and mass and cost units \(2^{-44},2^{-30}\), respectively.
If rounding leaves zero masses, we build trees on the positive supports and check the plan against the original marginals.
We set the support and basis refinement thresholds to \(2^{-47}\) on MicroscopyImages, on images with \(n\ge 2^{18}\) and on point clouds with \(n\ge 2^{16}\).
For WhiteNoise at \(n=2^{18},2^{20}\) we also use a mass unit of \(2^{-51}\) and thresholds of \(2^{-54}\).

\FloatBarrier

\section{Wall-clock times and hardware rates}
\label{app:hardware-time}

We plot wall-clock times \(T\) for Figures~\ref{fig:ellipsoids-time} and~\ref{fig:ellipsoids-digits}--\ref{fig:gaussian-mixtures-64}, and TFLOPS-adjusted times for Figure~\ref{fig:sphere-geodesic}(g).
We compute \(T_{\rm hw}\) by multiplying \(T\) in seconds by the nominal peak dense FP32 rate in TFLOPS, irrespective of the solver's precision.
The resulting capacity in TFLOP need not approximate the number of operations performed.
For groups we take geometric means after adjusting each time for the hardware used.

We select the runs once for each pair of figures, minimizing \(T\) for Figures~\ref{fig:runtime-by-size-hardware-work} and~\ref{fig:matched-accuracy-runtime-by-size}, and \(T_{\rm hw}\) for Figures~\ref{fig:gaussian-mixtures-64} and~\ref{fig:gaussian-mixtures-64-wall}, among the runs that attain the requested accuracy.

For one performance core of an Apple M1, M2 or M3 we use \(0.1024\), \(0.1120\) or \(0.1312\)~TFLOPS, respectively.
For one core of the AMD Threadripper 9960X we use \(0.3456\)~TFLOPS and for the Intel Core i7-8700K and i7-1165G7 we use \(0.1504\)~TFLOPS.
For the multithreaded runs in Figure~\ref{fig:peak-memory-by-size}(a) we multiply the per-core rate by the configured thread count (\(12,8,16\) at \(n=2^{26},2^{27},2^{30}\), respectively), irrespective of utilization.

\begin{figure}[H]
\centering
\includegraphics[width=\EllipsoidPlotWidth\linewidth]{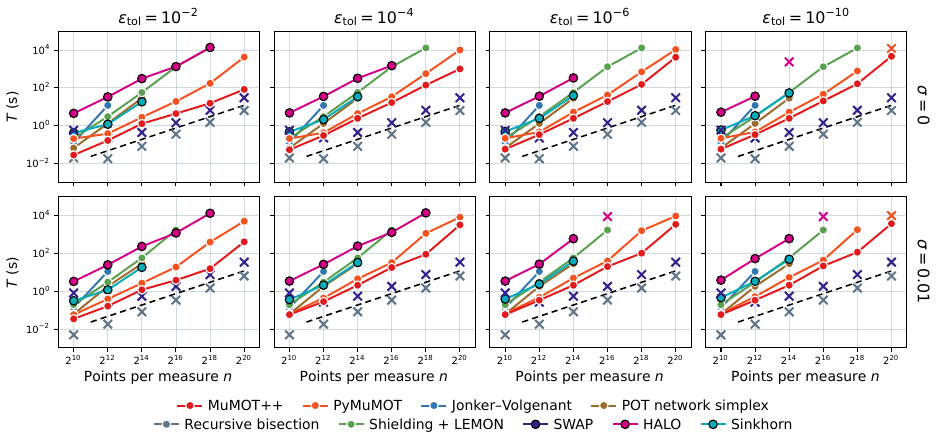}
\caption{\captionEllipsoidTimePair}
\label{fig:ellipsoids-time-wall}
\end{figure}

\begin{figure}[H]
\centering
\includegraphics[width=\linewidth]{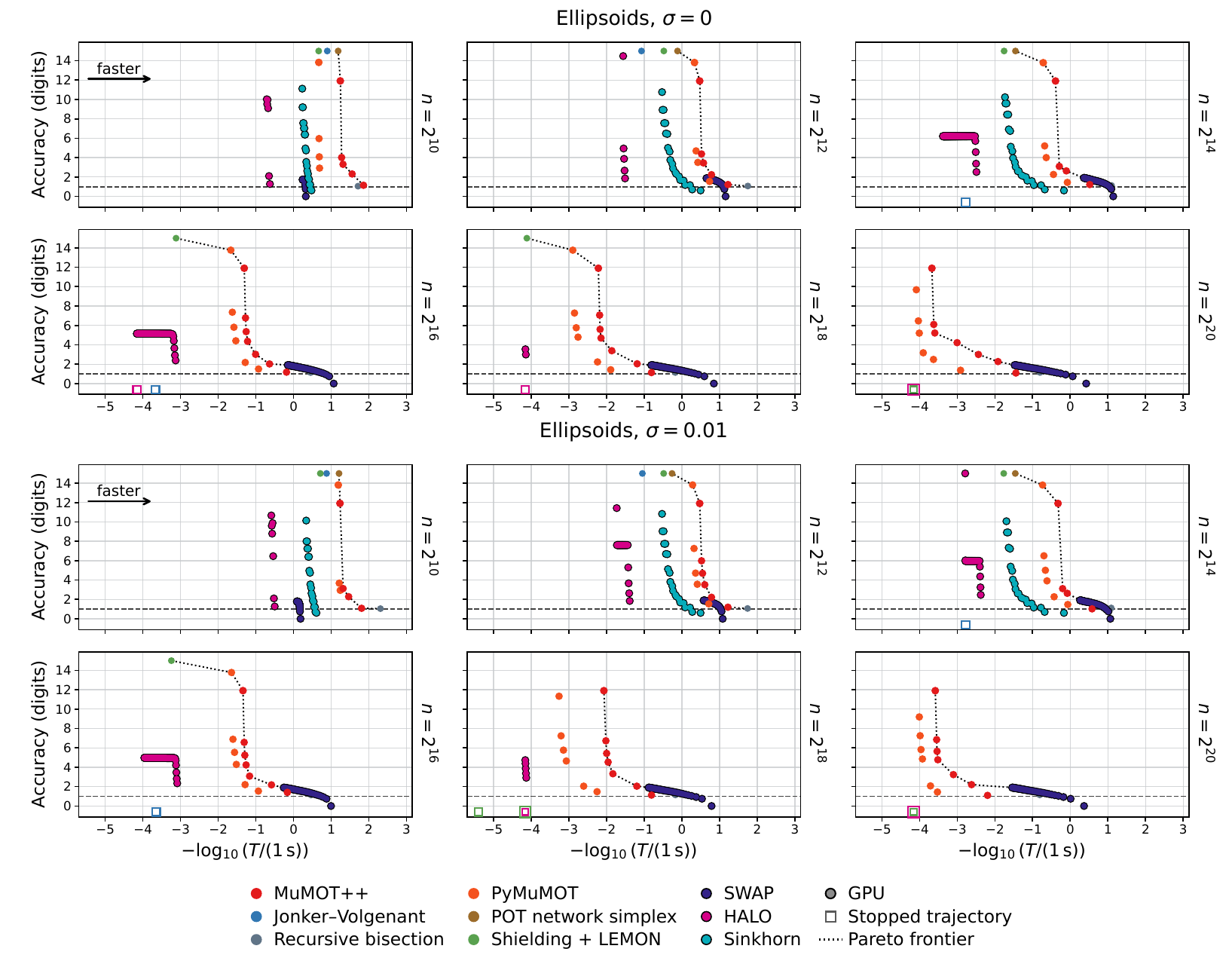}
\caption{\captionEllipsoidDigitsPair}
\label{fig:ellipsoids-digits-wall}
\end{figure}

For OTT-JAX on DOTmark we use the full M3 Ultra rate of \(3.5072\)~TFLOPS for the markers and frontier.
The bars in Figure~\ref{fig:public-hardware-work} allow for the recorded CPU times and possible allocations between performance and efficiency cores.

We count one GPU over the full interval, including host work.
For the GeForce RTX 2080 Ti we use \href{https://images.nvidia.com/aem-dam/Solutions/design-visualization/technologies/turing-architecture/NVIDIA-Turing-Architecture-Whitepaper.pdf}{NVIDIA's reference rate} of \(13.4\)~TFLOPS.
The rates for the Quadro RTX 8000, A100 SXM4, H100 NVL and H100 SXM are \(16.3,19.5,60\) and \(67\)~TFLOPS, respectively.
For the RTX PRO 6000 Blackwell we use \(125\)~TFLOPS for the Workstation Edition and \(120\)~TFLOPS for the Server Edition (\emph{Solver comparisons for MuMOT}, Section~3).

On the S-surface to Swiss roll at \(n=2^{16}\), BDRS attains \(10^{-2}\) in \(50.5\)~s on the H100 and MOP in \(81.0\)~s on one M3 core (Figure~\ref{fig:matched-accuracy-runtime-by-size}).
For heterogeneous measures at \(n=2^{12}\), BDRS takes \(126\) times as long as MuMOT++ at \(10^{-2}\) and \(558\) times at \(10^{-4}\).

\begin{figure}[p]
\centering
\pointcloudpanels{\plotModelNetTime}{\plotHeterogeneousTime}{\plotSwissTime}{\cloudwallscale}{\walltimecoordinate}
\captionsetup{singlelinecheck=false,skip=6pt}
\caption{\captionCloudPair}
\label{fig:matched-accuracy-digits-inverse-log-time}
\end{figure}

\FloatBarrier
\begin{figure}[H]
\centering
\dotmarkpanels{\dotmarktime}\captionsetup{singlelinecheck=false}
\caption{\captionDotmarkPair}
\label{fig:imported-benchmark-accuracy-time}
\end{figure}

For example, on Shapes at \(n=2^{20}\), HALO takes \(241\)~s on an RTX PRO 6000 Blackwell and MuMOT takes \(307\)~s on one M3 core.
The corresponding values of \(T_{\rm hw}\) are about \(30{,}100\) and \(40.2\)~TFLOP, respectively (Figures~\ref{fig:public-hardware-work} and~\ref{fig:imported-benchmark-accuracy-time}).

On WhiteNoise at \(n=2^{20}\), three plans from one HALO run lie on the wall-clock frontier in Figure~\ref{fig:imported-benchmark-accuracy-time}.
After \(277\), \(496\) and \(1{,}064\)~s, their bounds are \(4.02\times10^{-2}\), \(4.82\times10^{-3}\) and \(1.92\times10^{-3}\), respectively.
In Figure~\ref{fig:public-hardware-work} the first of these plans has \(T_{\rm hw}\approx34{,}600\)~TFLOP.
MuMOT++ attains \(\epsilon_{\rm bound}=6.64\times10^{-5}\) at \(450\)~TFLOP, improving on all three bounds at a smaller adjusted time.

\begin{figure}[p]
\centering
\raisebox{-6905963sp}[7149057sp][6905963sp]{\makebox[30468877sp][l]{\includegraphics{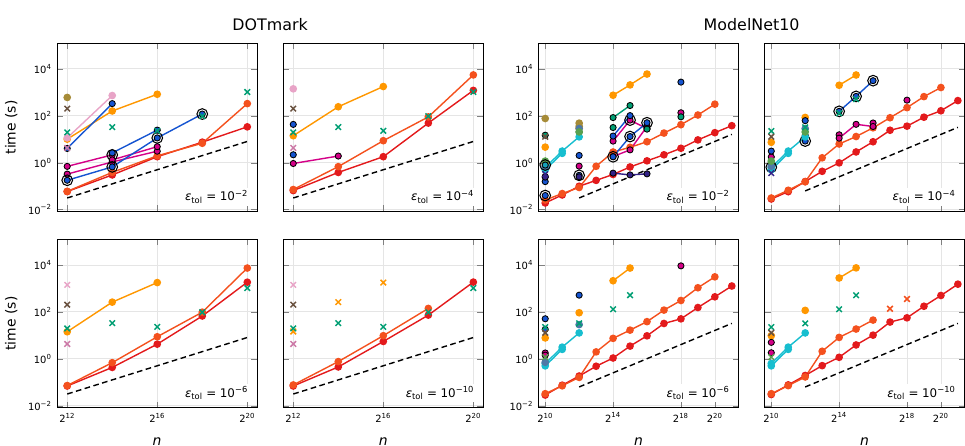}}}
\par\medskip
\raisebox{-6945664sp}[7188759sp][6945664sp]{\makebox[30788231sp][l]{\includegraphics{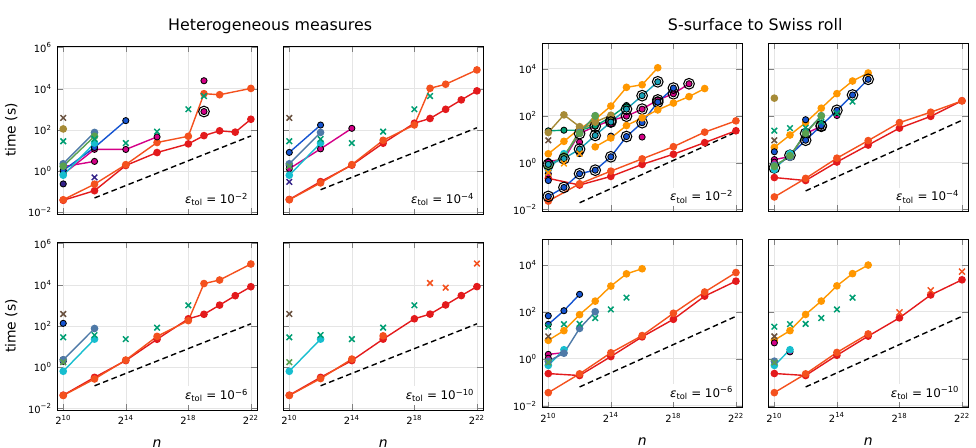}}}
\par\medskip
\raisebox{-0sp}[3091034sp][0sp]{\makebox[22002596sp][l]{\includegraphics{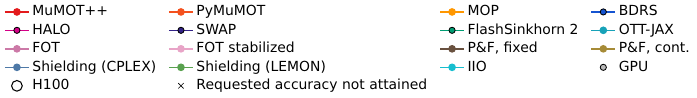}}}
\captionsetup{singlelinecheck=false,skip=6pt}
\caption{\captionBySizePair}
\label{fig:matched-accuracy-runtime-by-size}
\label{fig:matched-accuracy-selected-time}
\label{fig:matched-accuracy-runtime-dotmark}
\label{fig:matched-accuracy-runtime-modelnet}
\label{fig:matched-accuracy-runtime-heterogeneous}
\label{fig:matched-accuracy-runtime-centered-swiss}
\end{figure}
\FloatBarrier

\begingroup
\setlength{\intextsep}{4pt}
\captionsetup{skip=4pt}
\begin{figure}[H]
\centering
\swissTimeAndMemory{.01}{Time (s)}{1.06}{0.98}{65536}
\captionsetup{singlelinecheck=false}
\caption{\captionMemoryPair}
\label{fig:peak-memory-by-size-wall}
\end{figure}

\begin{figure}[H]
\centering
\begin{minipage}[c]{\SwissPlotWidth\textwidth}
\includegraphics[width=\linewidth]{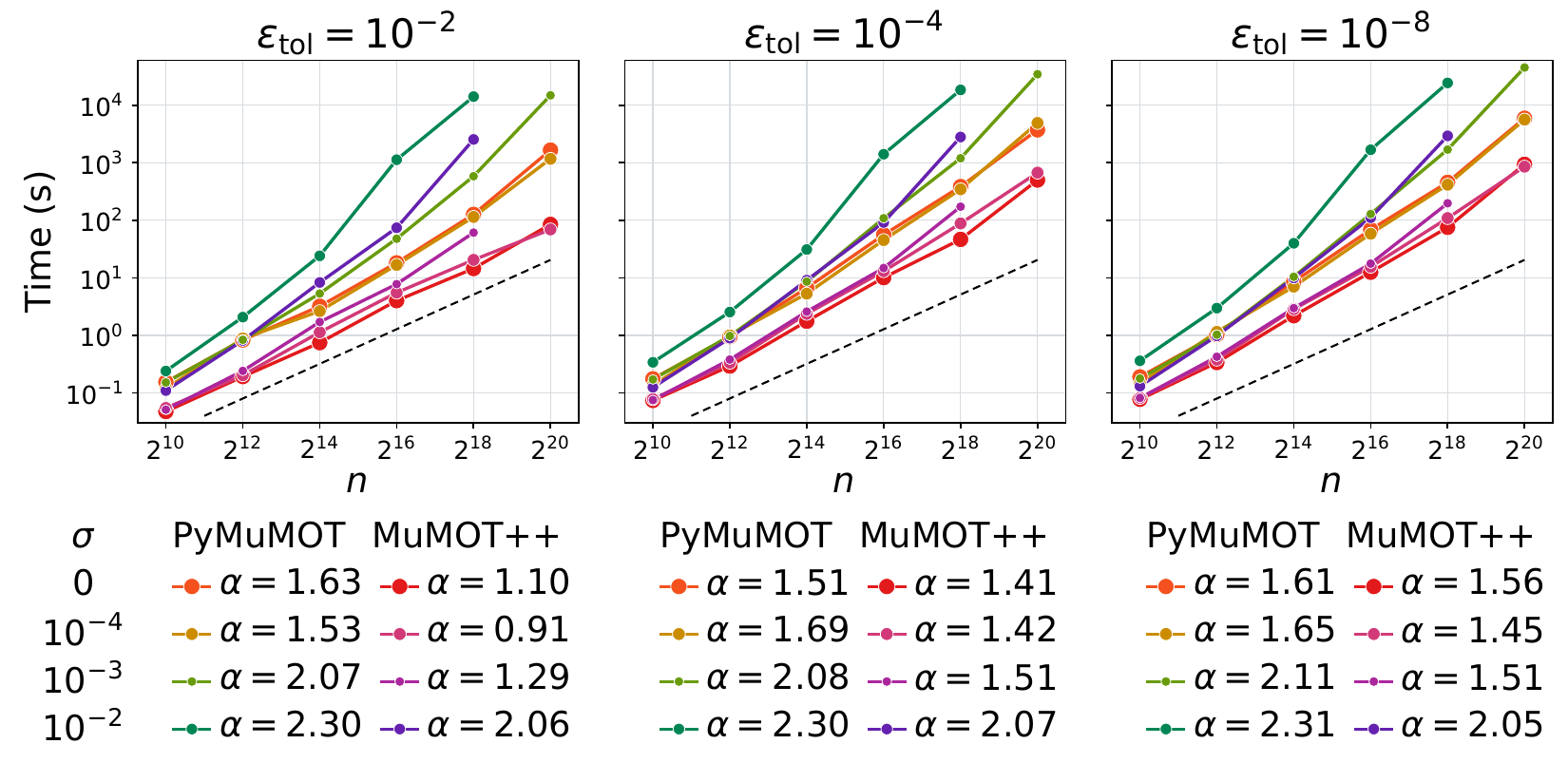}\par
\nointerlineskip
\includegraphics[width=\linewidth]{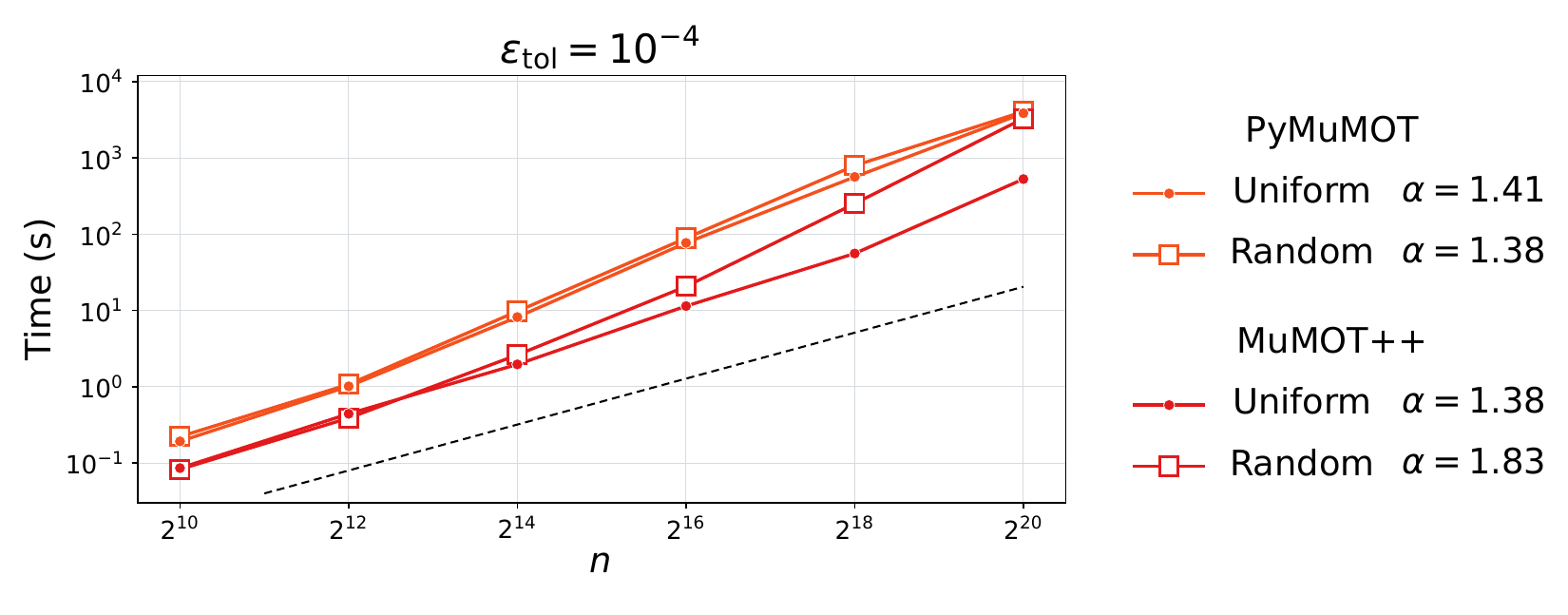}
\end{minipage}\hfill
\begin{minipage}[c]{.34\textwidth}
\captionsetup{skip=0pt,singlelinecheck=false}
\caption{\captionNoisePair}
\label{fig:swiss128-wall}
\end{minipage}
\end{figure}

\begin{figure}[H]
\centering
\includegraphics[trim=0 4bp 0 8bp,clip,width=\linewidth]{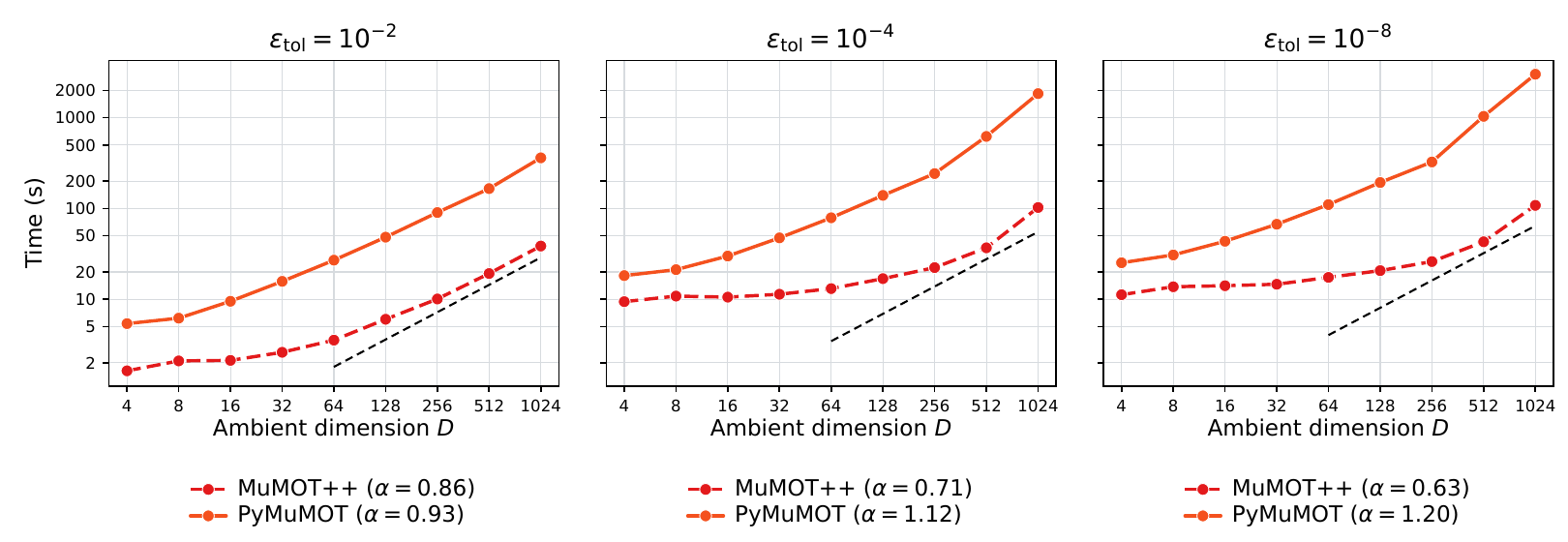}
\caption{\captionAmbientPair}
\label{fig:swiss-ambient-time-wall}
\end{figure}

\begin{figure}[H]
\centering
\includegraphics[trim=0 2bp 0 5bp,clip,width=\linewidth]{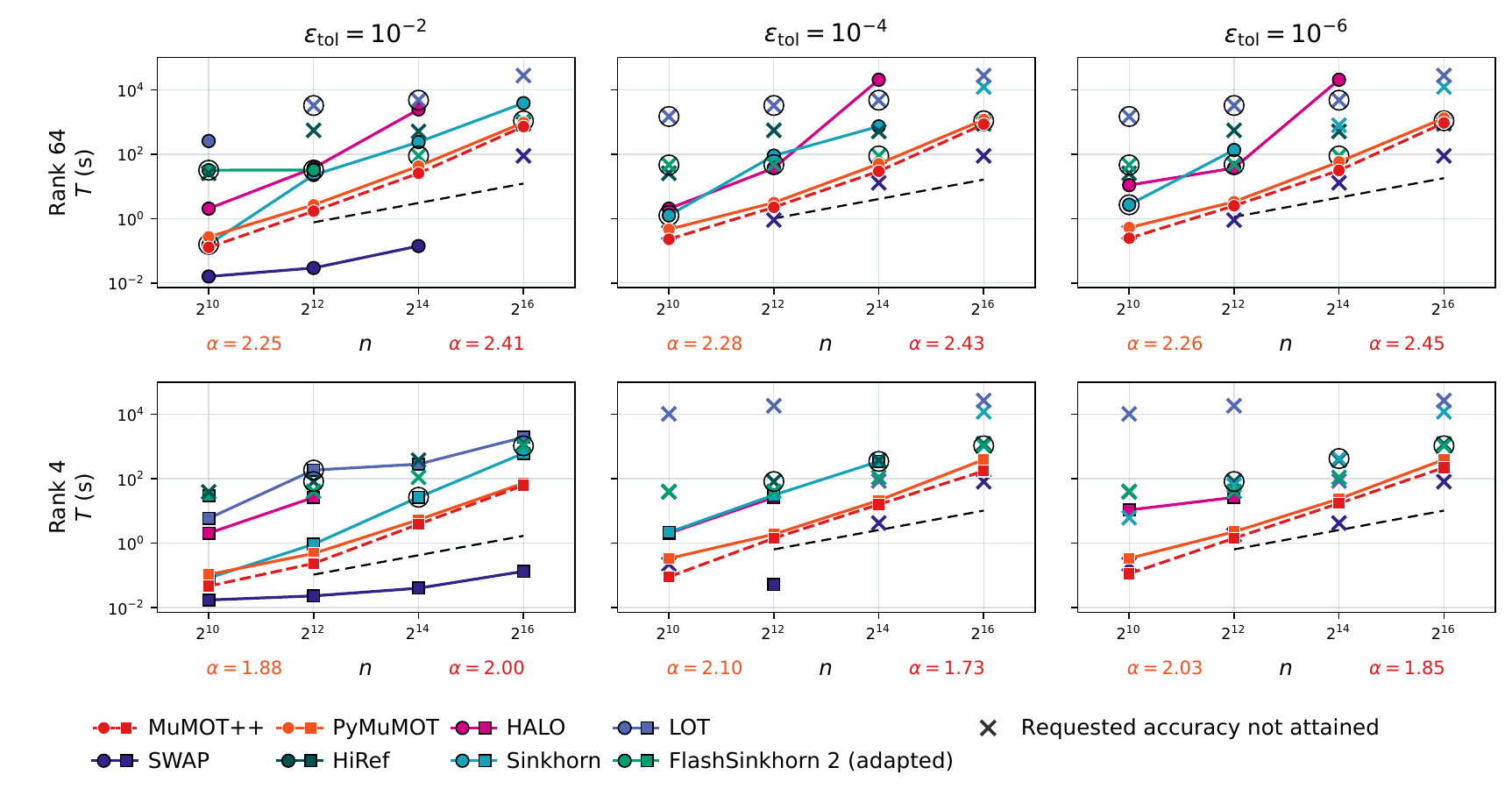}
\captionsetup{singlelinecheck=false}
\caption{\captionMixturesPair}
\label{fig:gaussian-mixtures-64-wall}
\end{figure}

\begin{figure}[H]
\centering
\begin{minipage}[c]{.332\linewidth}
\includegraphics[width=\linewidth,viewport=0 0 334 250,clip]{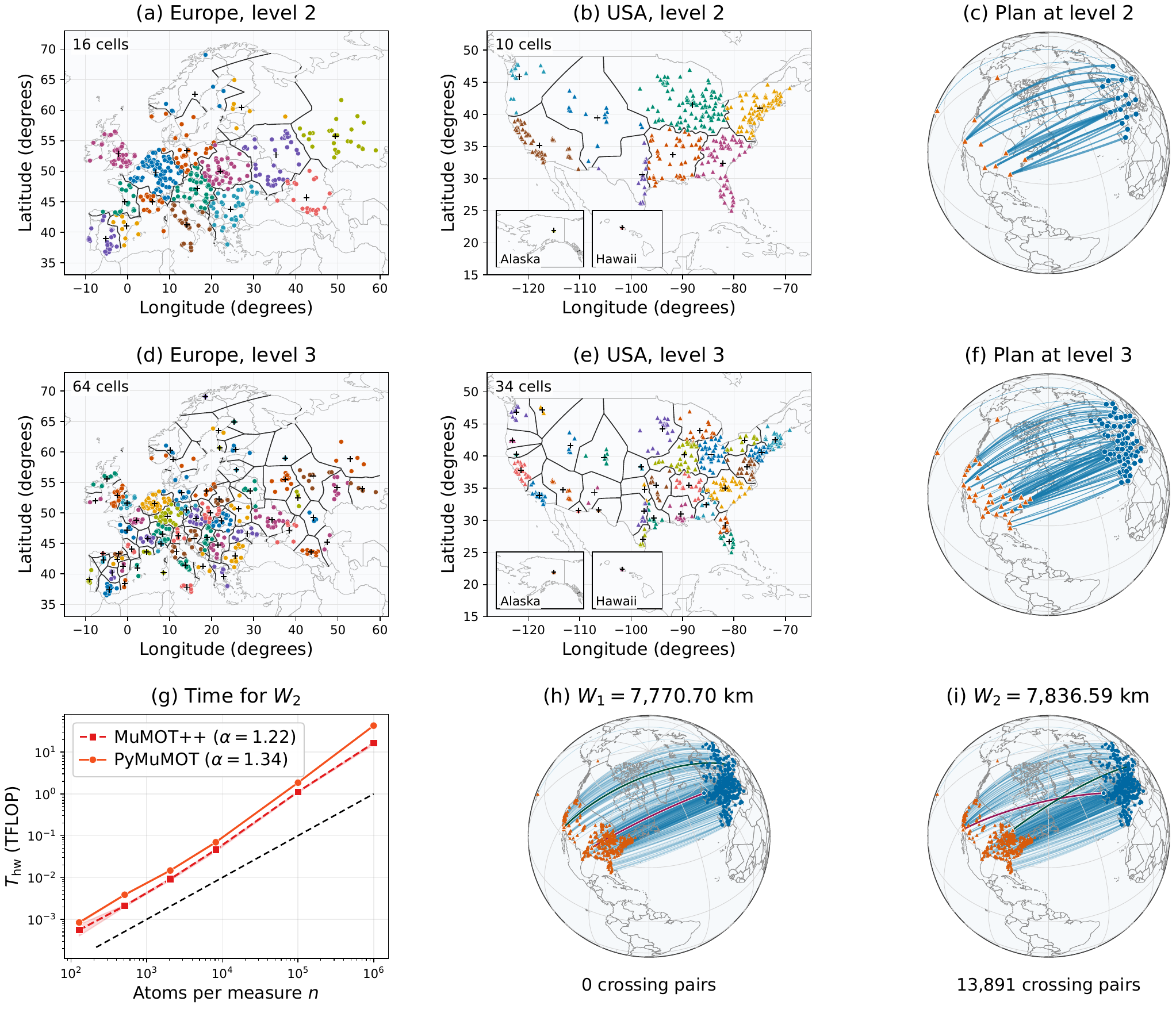}
\end{minipage}\hfill
\begin{minipage}[c]{.64\linewidth}
\captionsetup{skip=0pt,singlelinecheck=false}
\caption{Population-weighted transport from Europe to the United States.
We give the median and range of the TFLOPS-adjusted time \(T_{\rm hw}\) over three seeds for the \(W_2\) runs of Figure~\ref{fig:sphere-geodesic}(g).
Black dashes show linear growth in \(n\).
We fit slopes \(\alpha\) over the three largest sizes.}
\label{fig:sphere-geodesic-wall}
\end{minipage}
\end{figure}
\endgroup

\FloatBarrier

\clearpage
\section{Notation}
\label{app:notation}
{\small For nonnegative \(f,g\), we write \(f\lesssim g\) if \(f\le Cg\) uniformly in scale and sample size, and \(f\asymp g\) if also \(g\lesssim f\).
We write \(\widetilde O\) for \(O\) up to logarithmic factors.
Near-linear work is \(O(n(1+\log n)^C)\) for some fixed \(C\ge0\).\par}
\smallskip
\begingroup
\renewcommand{\arraystretch}{.94}
\setlength{\intextsep}{0pt}
\begin{table}[H]
\centering\footnotesize
\captionsetup{font=footnotesize,skip=6pt}
\caption{Notation for MuMOT.
Each entry in the first column links to its definition.}
\label{tab:overview-notation}
\newcommand{\symref}[2]{\hyperref[#1]{\(#2\)}}
\begin{tabular}{@{}p{.25\linewidth}>{\raggedright\arraybackslash}p{\dimexpr.75\linewidth-2\tabcolsep\relax}@{}}
\toprule
Symbol & Definition\\
\midrule
\multicolumn{2}{@{}l}{\textbf{Transport on the atoms}}\\
\symref{not:metric}{\mathsf X,\rho}, \symref{not:cost}{p,c}, \symref{not:distance}{c_{\mathrm{dist}}} & Metric space, distance, exponent \(p\ge1\), cost \(c\coloneqq\rho^p\) and work per evaluation.\\
\symref{not:atoms}{\mu,\nu,\ x_i,y_k,\ a_i,b_k} & Source and target measures, their atoms and masses.\\
\symref{not:atoms}{n,m}, \symref{not:sizes}{N} & Numbers of source and target atoms and their sum \(N\coloneqq n+m\).\\
\symref{not:couplings}{\Pi(\mu,\nu)}, \symref{not:plan}{\pi}, \symref{not:value}{\cost(\pi)} & Set of couplings, a plan on the atoms and its cost \(\int c\,d\pi\).\\
\symref{eq:ot}{W_p,W_1,W_2}, \symref{not:value}{V^\star} & Wasserstein distances and optimal cost \(V^\star\coloneqq W_p(\mu,\nu)^p\).\\
\symref{not:dual}{\phi,\psi,\ D(\phi,\psi)} & Source and target potentials and dual value \(a^\top\phi-b^\top\psi\)~\eqref{eq:intro-dual}.\\
\symref{not:slack}{r_{ik}}, \symref{not:positive}{t_+} & Reduced cost \(c_{ik}-\phi_i+\psi_k\) and positive part \(t_+\coloneqq\max\{t,0\}\).\\
\symref{not:bounds}{\widetilde\pi,P,L,U} & Feasible plan on the atoms, its cost \(P\) and bounds \(L\le V^\star\le U\).\\
\addlinespace[3pt]
\multicolumn{2}{@{}l}{\textbf{Cells, refinement and propagation of potentials}}\\
\symref{not:initial}{j_0}, \symref{not:levels}{j}, \symref{not:finer}{j'}, \symref{not:worklevel}{j''}, \symref{not:levels}{J} & Initial level, current level, finer level \(j'>j\), index \(j_0\le j''\le j\) and finest level.\\
\symref{not:levels}{\cP_j^X,\cP_j^Y}, \symref{not:measures}{\mu_j,\nu_j} & Partitions and measures on their centres at level \(j\).\\
\symref{not:counts}{K_j^X,K_j^Y,K_j}, \symref{lem:inherited-graph}{b_j} & Cell counts, their sum and maximum number of children per cell at \(j-1\).\\
\symref{not:radii}{C,D,\ z_C,z_D,\ r_C,r_D}, \symref{eq:cell-radius}{h_j} & Cells, centres, radii and radius scale \(h_j\coloneqq h_0 2^{-j}\)~\eqref{eq:cell-radius}.\\
\symref{not:pairs}{\cA_j}, \symref{not:cellplan}{\widehat\pi_j}, \symref{not:support}{s_j} & Allowed cell pairs, computed plan and number of positive blocks.\\
\symref{not:cellplan}{P_j,V_j^\star}, \symref{not:cellgap}{d_j} & Cost of \(\widehat\pi_j\), minimum over all cell pairs and lower bound \(d_j\le V_j^\star\).\\
\symref{not:random}{X,Y,\ X_j,Y_j} & Random atoms with laws \(\mu,\nu\) and their cell centres at level \(j\).\\
\symref{eq:Qj}{E,Q_j} & Sum of \(L^p\) centre displacements to \(j'\) and sum of \(L^p\) quantization errors~\eqref{eq:Qj}.\\
\symref{not:refinedcost}{P_{j'}^0}, \symref{not:cellplan}{V_{j'}^\star}, \symref{eq:warm-cost-gap}{D_{j'}(\phi^0,\psi^0)} & Cost after refinement, optimal cost and propagated dual value at level \(j'\).\\
\symref{eq:pyfamot-propagation}{\phi^0,\psi^0,\ \phi_C^0,\psi_D^0} & Propagated potentials~\eqref{eq:pyfamot-propagation} and their values on \(C,D\).\\
\symref{eq:reduced}{r_{CD}}, \symref{eq:parent-radius}{r^0_{CD}} & Reduced costs for the current and propagated potentials~\eqref{eq:reduced}, \eqref{eq:parent-radius}.\\
\symref{eq:warm-cost-gap}{\Delta,L_c} & Bound on source--target distances and Lipschitz constant \(L_c\coloneqq p\Delta^{p-1}\).\\
\symref{prop:warm-start}{A,B,h} & Cells at level \(j\) containing \(C,D\) and bound on centre displacement to \(j'\).\\
\symref{not:partners}{y_A,x_B}, \symref{eq:parent-slack-growth}{S_{AB}} & Partner centres and \(S_{AB}\coloneqq\|z_B-y_A\|^2+\|z_A-x_B\|^2\).\\
\symref{eq:reduced}{r_{AB}}, \symref{eq:parent-slack-growth}{\kappa,\eta} & Reduced cost and constants in \(S_{AB}\le\kappa(r_{AB}+\eta)\)~\eqref{eq:parent-slack-growth}.\\
\addlinespace[3pt]
\multicolumn{2}{@{}l}{\textbf{Gaps and certificates}}\\
\symref{eq:intro-gap}{\mathrm{gap}(\pi;\phi,\psi)} & Primal--dual gap \(\cost(\pi)-D(\phi,\psi)=\sum_{i,k}\pi_{ik}r_{ik}\)~\eqref{eq:intro-gap}.\\
\symref{not:cellgap}{g_j} & Absolute gap \(P_j-d_j\) at level \(j\), with \(0\le P_j-V_j^\star\le g_j\).\\
\symref{eq:warm-cost-gap}{g_{j\to j'}^0} & Primal--dual gap \(P_{j'}^0-D_{j'}(\phi^0,\psi^0)\) after refinement to \(j'\)~\eqref{eq:warm-cost-gap}.\\
\symref{eq:second-order-budget}{B_j^{\rm quad}} & Quadratic bound \(5\eta+(12\kappa+6)h^2\) on \(g_{j\to j'}^0\) for squared Euclidean cost~\eqref{eq:second-order-budget}.\\
\symref{not:atomgap}{g_j^{\rm atom}}, \symref{not:transformbound}{L_{\rm tr}} & Absolute gap \(P-L\) on the atoms and lower bound from \(c\)-transforms on the atoms.\\
\symref{not:excesscost}{\epsilon_{\rm cost}}, \symref{not:target}{\epsilon_{\rm tol}} & Relative excess cost \((P-V^\star)/V^\star\) for \(V^\star>0\) and requested accuracy.\\
\symref{eq:relative-plan-gap}{\epsilon_{\rm plan},\epsilon_{\rm bound}} & Relative plan gap \((P-L)/L\) and relative width \((U-L)/L\) for \(L>0\)~\eqref{eq:relative-plan-gap}.\\
\symref{eq:relative-excess-cost}{U_{\rm plan}}, \symref{not:upper}{U_{\rm value}}, \symref{not:output}{R} & Bounds \(U_{\rm plan}\ge P\), \(V^\star\le U_{\rm value}\le P\) and cost tested \(R\in\{P,U_{\rm value}\}\).\\
\symref{not:tau}{\tau}, \symref{eq:pyfamot-native-acceptance}{\alpha} & Relative threshold \(\epsilon_{\rm tol}/(1+\epsilon_{\rm tol})\) and absolute tolerance.\\
\symref{eq:variance}{\beta}, \symref{not:numerical}{e_{\rm num}} & Prediction multiplier~\eqref{eq:variance} and bound on the numerical increase in \(g_{j\to J}^0\).\\
\addlinespace[3pt]
\multicolumn{2}{@{}l}{\textbf{Work and local pricing}}\\
\symref{not:hierarchies}{\mathsf T_{\rm hier},\mathsf S_{\rm hier}} & Work and peak storage for both hierarchies, including the input.\\
\symref{not:solves}{M_{\le j}^{\mathrm{pairs}},\ M_{\le j}^{\mathrm{piv}}} & Maximum numbers of allowed pairs and pivots per solve through level \(j\).\\
\symref{not:visits}{M_{\le j}^{\mathrm{nodes}}} & Total number of node visits in all searches through level \(j\).\\
\symref{prop:dual-localization}{D_0,k,R_{\rm price}} & Target receiving mass from \(C\), neighbour count and radius in Proposition~\ref{prop:dual-localization}.\\
\symref{not:pricing}{\varepsilon_{\rm price}} & Pricing tolerance for adding omitted pairs with \(r_{CD}<-\varepsilon_{\rm price}\).\\
\addlinespace[3pt]
\multicolumn{2}{@{}l}{\textbf{Plan accuracy and statistical stopping}}\\
\symref{not:population}{\mu^*,\nu^*,\ M_1,M_2}, \symref{eq:qg}{x,y} & Population measures, their supports and points in those supports.\\
\symref{not:population}{T}, \symref{not:optplan}{\pi^*}, \symref{not:population}{\phi^*,\psi^*} & Optimal map, induced plan and optimal population potentials.\\
\symref{eq:qg}{r^*(x,y),q,\lambda}, \symref{eq:two-sided-reference-slack}{C_r} & Dual slack, exponent and constants in~\eqref{eq:qg} and~\eqref{eq:two-sided-reference-slack}.\\
\symref{not:empirical}{\mu_n,\nu_m}, \symref{not:joint}{\mathsf W_2} & Empirical measures and \(W_2\) between joint laws on the product space.\\
\symref{eq:statistical-marginal-floor}{s_{n,m}^2,\sigma_{n,m}^2} & Sum of squared marginal \(W_2\) errors and its expectation~\eqref{eq:statistical-marginal-floor}.\\
\symref{lem:lift}{\widetilde\pi_j} & Refinement of \(\widehat\pi_j\) to the atoms (Lemma~\ref{lem:lift}).\\
\symref{not:statconstant}{C}, \symref{cor:manifold-statistical-scale}{d}, \symref{eq:manifold-plan-sampling-rate}{r_d(n)} & Constant depending only on \(\lambda,C_r\), dimension bound and rate~\eqref{eq:manifold-plan-sampling-rate}.\\
\bottomrule
\end{tabular}
\end{table}
\endgroup
\clearpage

\begingroup
\setlength{\emergencystretch}{4em}
\hbadness=1500
\addtolength{\bibsep}{-1.5pt}
\bibliographystyle{plainnat}
\bibliography{MuMOT}
\endgroup

\end{document}